\documentclass[11pt,reqno]{amsart}

\usepackage[utf8]{inputenc}
\usepackage[T1]{fontenc}
\usepackage[margin=1in]{geometry}
\usepackage{amsmath,amssymb,amsthm,mathrsfs,mathtools}
\usepackage{enumitem}
\usepackage[colorlinks=true,linkcolor=blue,citecolor=blue,urlcolor=blue]{hyperref}
\usepackage[nameinlink,noabbrev]{cleveref}

\newcommand{\ZZ}{\mathbb{Z}}
\newcommand{\ZZpos}{\mathbb{Z}_{+}}
\newcommand{\NN}{\mathbb{N}}
\newcommand{\QQ}{\mathbb{Q}}
\newcommand{\CC}{\mathbb{C}}
\newcommand{\Fq}{\mathbb{F}_{q}}
\newcommand{\Fqn}[1]{\mathbb{F}_{q^{#1}}}
\newcommand{\Fp}{\mathbb{F}_{p}}
\newcommand{\Qlb}{\overline{\mathbb{Q}}_{\ell}}
\newcommand{\basefield}{K}
\newcommand{\Oint}{\mathcal{O}_{\basefield}}
\newcommand{\algk}{\mathrm{k}}
\newcommand{\algclos}[1]{\overline{#1}}
\newcommand{\Ga}{\mathbb{G}_{\mathrm{a}}}
\newcommand{\Gm}{\mathbb{G}_{\mathrm{m}}}
\newcommand{\Aff}{\mathbb{A}}
\newcommand{\Proj}{\mathbb{P}}
\newcommand{\mun}[1]{\mu_{#1}}
\newcommand{\Hom}{\operatorname{Hom}}
\newcommand{\End}{\operatorname{End}}
\newcommand{\Aut}{\operatorname{Aut}}
\newcommand{\uAut}{\underline{\operatorname{Aut}}}
\newcommand{\uAutLie}{\underline{\operatorname{Aut}}_{\mathrm{Lie}}}
\newcommand{\isomto}{\xrightarrow{\sim}}
\newcommand{\Surj}{\relbar\joinrel\twoheadrightarrow}
\newcommand{\Inj}{\hookrightarrow}
\newcommand{\ip}[3]{\langle #1, #2 \rangle_{#3}}
\newcommand{\pair}[2]{\langle #1, #2 \rangle}
\newcommand{\Spec}{\operatorname{Spec}}
\newcommand{\Lie}{\operatorname{Lie}}
\newcommand{\Ad}{\operatorname{Ad}}
\newcommand{\ad}{\operatorname{ad}}
\newcommand{\Int}{\operatorname{Int}}
\newcommand{\Ind}{\operatorname{Ind}}
\newcommand{\Tr}{\operatorname{Tr}}
\newcommand{\rk}{\operatorname{rk}}
\newcommand{\Irr}{\operatorname{Irr}}
\newcommand{\Stab}{\operatorname{Stab}}
\newcommand{\Ann}{\operatorname{Ann}}
\newcommand{\diag}{\operatorname{diag}}
\newcommand{\id}{\mathrm{id}}
\newcommand{\pr}{\mathrm{pr}}
\newcommand{\res}{\mathrm{res}}
\newcommand{\supp}{\operatorname{supp}}
\newcommand{\charf}{\operatorname{char}}
\newcommand{\Frob}{\operatorname{Frob}}
\newcommand{\ExpG}{\operatorname{Exp}}
\newcommand{\Norm}{\mathrm{N}}
\newcommand{\red}{\mathrm{red}}
\newcommand{\der}{\mathrm{der}}
\newcommand{\adform}{\mathrm{ad}}
\newcommand{\scform}{\mathrm{sc}}
\newcommand{\open}{\mathrm{open}}
\newcommand{\gen}{\mathrm{gen}}
\newcommand{\sreg}{\mathrm{sreg}}
\newcommand{\sm}{\mathrm{sm}}
\newcommand{\ev}{\mathrm{ev}}
\newcommand{\sing}{\mathrm{sing}}
\newcommand{\rssub}{\mathrm{rs}}
\newcommand{\crs}{c\text{-}\mathrm{rs}}
\newcommand{\Kill}{\mathrm{Kill}}
\newcommand{\Chev}{\mathrm{Chev}}
\newcommand{\FT}{\mathrm{FT}}
\newcommand{\base}{\mathrm{base}}
\newcommand{\ns}{\mathrm{ns}}
\newcommand{\spl}{\mathrm{sp}}
\newcommand{\gp}{\mathrm{gp}}
\newcommand{\LieTag}{\mathrm{Lie}}
\newcommand{\trivF}{\mathrm{triv}\text{-}F}
\newcommand{\gitquot}[2]{#1 /\!\!/ #2}
\newcommand{\redquot}[1]{\mathrm{d}_{#1}}
\newcommand{\fqrank}[1]{\sigma(#1)}
\newcommand{\MapMT}{\mathrm{M}_{T}}
\newcommand{\GL}{\mathrm{GL}}
\newcommand{\SL}{\mathrm{SL}}
\newcommand{\Sp}{\mathrm{Sp}}
\newcommand{\slLie}{\mathfrak{sl}}
\newcommand{\IC}{\operatorname{IC}}
\newcommand{\RGamma}{R\Gamma}
\newcommand{\RGaC}{R\Gamma_{\mathrm{c}}}
\newcommand{\Hc}{H_{\mathrm{c}}}
\newcommand{\Derived}{D_{\mathrm{c}}^{\mathrm{b}}}
\newcommand{\Rsheaf}[3]{\mathscr{R}_{#1, #2}^{#3}}
\newcommand{\Qsheaf}[2]{\mathscr{Q}_{#1}^{#2}}
\newcommand{\Lsheaf}[1]{\mathscr{L}_{#1}}
\newcommand{\Xvar}{\mathcal{X}}
\newcommand{\Bflag}{\mathcal{B}}
\newcommand{\Qbase}{\mathcal{Q}}
\newcommand{\Unip}{\mathcal{U}}
\newcommand{\Nilp}{\mathcal{N}}
\newcommand{\Jset}{\mathcal{J}}
\newcommand{\Iset}{\mathcal{I}}
\newcommand{\Pprog}[1]{\mathcal{P}_{#1}}
\newcommand{\Cset}[1]{\mathfrak{C}_{#1}}
\newcommand{\Omegamax}{\Omega_{T}^{\max}}
\newcommand{\Phimax}{\Phi_{T}^{\max}}
\newcommand{\Bmax}[1]{\mathcal{B}_{\max}(#1)}
\newcommand{\Bmaxgp}[1]{\mathcal{B}_{\max}^{\mathrm{gp}}(#1)}
\newcommand{\Wgp}[1]{\mathcal{W}_{#1}^{\mathrm{gp}}}
\newcommand{\transp}[2]{\mathsf{T}(#1, #2)}
\newcommand{\transpcirc}[2]{\mathsf{T}_{\circ}(#1, #2)}
\newcommand{\DLchar}[3]{R_{#1, #2}^{#3}}
\newcommand{\DLnu}[4]{R_{#1, #2}^{#3, #4}}
\newcommand{\Green}[3]{Q_{#1}^{#2, #3}}
\newcommand{\Perfn}{\mathrm{P}}
\newcommand{\Weyl}[1]{W_{#1}}
\newcommand{\bWeyl}[1]{\mathbf{W}_{#1}}
\newcommand{\trivrep}{\mathbf{1}}
\newcommand{\Four}[1]{\mathcal{F}_{#1}}
\newcommand{\cotTag}{\mathrm{cot}}
\newcommand{\Ft}{\mathbb{F}_{2}}
\newcommand{\Tor}{\operatorname{Tor}}
\newcommand{\Derivedm}{D_{\mathrm{m}}^{\mathrm{b}}}
\newcommand{\centTag}{\mathrm{cent}}
\newcommand{\Honep}{\mathrm{H1}'}
\newcommand{\Htwop}{\mathrm{H2}'}
\newcommand{\ResW}{\operatorname{Res}}
\newcommand{\wlen}{\operatorname{len}}
\newcommand{\et}{\text{\'et}}
\newcommand{\Vgptw}[3]{V_{#1, #2, #3}^{\gp}}
\newcommand{\Vcottw}[3]{V_{#1, #2, #3}}
\newcommand{\Ttw}[2]{T_{#1}^{*}#2}
\newcommand{\Ztw}[2]{\mathcal{Z}_{#1, #2}}
\newcommand{\afaktortw}[2]{\widetilde{\mathfrak{a}}_{#1, #2}}
\newcommand{\Mfibtw}[3]{\mathcal{M}_{#1, #2, #3}}
\newcommand{\Pisett}[4]{\Pi_{#1, #2, #3, #4}}
\newcommand{\Omegatildetw}[1]{\widetilde{\Omega}_{T, #1}}
\newcommand{\Bmaxgptw}[2]{\mathcal{B}_{\max}^{\mathrm{gp}}(#1, #2)}
\newcommand{\Bmaxtw}[2]{\mathcal{B}_{\max}(#1, #2)}
\newcommand{\Htwoptau}{\ensuremath{\mathrm{H2}'_{\tau}}}
\newcommand{\Gal}{\operatorname{Gal}}
\newcommand{\indf}{\mathbf{1}}
\newcommand{\Atorz}{A_{\tau, 0}}
\newcommand{\Ator}{A_{\tau}}

\numberwithin{equation}{section}

\theoremstyle{plain}
\newtheorem{theorem}{Theorem}[section]
\newtheorem{proposition}[theorem]{Proposition}
\newtheorem{lemma}[theorem]{Lemma}

\theoremstyle{definition}
\newtheorem{definition}[theorem]{Definition}

\theoremstyle{remark}
\newtheorem{remark}[theorem]{Remark}

\AddToHook{env/theorem/begin}{\crefalias{theorem}{theorem}}
\AddToHook{env/proposition/begin}{\crefalias{theorem}{proposition}}
\AddToHook{env/lemma/begin}{\crefalias{theorem}{lemma}}
\AddToHook{env/corollary/begin}{\crefalias{theorem}{corollary}}
\AddToHook{env/definition/begin}{\crefalias{theorem}{definition}}
\AddToHook{env/remark/begin}{\crefalias{theorem}{remark}}

\crefname{theorem}{Theorem}{Theorems}
\Crefname{theorem}{Theorem}{Theorems}
\crefname{proposition}{Proposition}{Propositions}
\Crefname{proposition}{Proposition}{Propositions}
\crefname{lemma}{Lemma}{Lemmas}
\Crefname{lemma}{Lemma}{Lemmas}
\crefname{corollary}{Corollary}{Corollaries}
\Crefname{corollary}{Corollary}{Corollaries}
\crefname{definition}{Definition}{Definitions}
\Crefname{definition}{Definition}{Definitions}
\crefname{remark}{Remark}{Remarks}
\Crefname{remark}{Remark}{Remarks}
\crefname{section}{Section}{Sections}
\Crefname{section}{Section}{Sections}
\crefname{subsection}{Subsection}{Subsections}
\Crefname{subsection}{Subsection}{Subsections}

\begin{document}

\title[Twisted Periods of Deligne--Lusztig Characters on Spherical Varieties]{Twisted Periods of Deligne--Lusztig Characters on Spherical Varieties, Shifted Cotangent Bundles, and Twisted Little Weyl Groups}
\author{Fang Shi}
\address{School of Mathematical Sciences, Xiamen University, Xiamen 361005, Fujian, P.R. China}
\email{11935007@zju.edu.cn}
\date{}

\begin{abstract}
We study periods of Deligne--Lusztig characters on smooth connected spherical varieties over a finite field $\Fq$ of characteristic~$p$ twisted by characters combining an additive character with a torus-valued multiplicative character. For any integral spherical triple and all sufficiently large primes~$p$, we express the period under any nontrivial additive character uniformly across all inner and outer $\Fq$-forms as a signed sum of toral averages over the $\Fq$-rational components of a shifted cotangent fiber product, governed by a twisted little Weyl group matching characteristic~$0$. In arbitrary positive characteristic, Jordan decomposition decouples the multiplicative and additive twists and reduces the period to compactly supported cohomology on unipotent centralizer strata. For nontrivial additive characters, under explicit prime-to-$p$ and linearization hypotheses, the relative Fourier--Deligne transform transfers this group-side cohomology directly to the shifted cotangent side, yielding invariance of the period under $\Fq^\times$-rescaling of the additive character and, when Borel-stabilizer intersections are smooth, the twisted little Weyl group formula.
\end{abstract}

\maketitle

\section{Introduction}\label{sec:intro}

\subsection{Setup, twisted local systems, and geometric index sets}\label{subsec:intro-setup}

Fix a finite field $\Fq$ ($\charf \Fq = p > 0$ and $q \ge 2$), an algebraic closure $\algk = \algclos{\Fq}$, and a prime $\ell \neq p$. Let $G_0$ be a connected reductive $\Fq$-group and $H_0 \subset G_0$ a smooth connected closed $\Fq$-subgroup, with base change $(G, H)$ over $\algk$, geometric Frobenius endomorphism $F : G \to G$ stabilizing $H$, and homogeneous variety $\Xvar := G/H$. Throughout this paper, $H_0$ is \emph{spherical} in $G_0$: every Borel subgroup $B \subset G$ admits an open orbit in $\Xvar$ (cf.\ \cite{BLV86}), or equivalently $|B(\algk) \backslash \Xvar(\algk)| < \infty$ \cite[Cor.~2.6]{K} (see \cref{subsec:conventions} for Frobenius-fixed-point and quotient conventions).

Fix an $F$-stable maximal torus $T \subset G$ and a character $\chi : T^F \to \Qlb^\times$, writing $\DLchar{T}{\chi}{G}$ for the Deligne--Lusztig virtual character of $G^F$ \cite{DL}. Let $\Lsheaf{\psi}$ be an Artin--Schreier local system on $\Ga$ over $\Fq$ (rigidified at~$0$, with dual $\Lsheaf{\psi^{-1}} := \Lsheaf{\psi}^\vee$) of trace character $\psi : \Fq \to \Qlb^\times$. Fix an $\Fq$-torus $\Atorz$ (with base change $\Ator$ over $\algk$) and a character $\theta^1 : \Ator^F \to \Qlb^\times$. Via Lang's finite \'etale $\Ator^F$-cover $\Ator \to \Ator$, $z \mapsto z^{-1} F(z)$, attach the multiplicative $\Fq$-Weil local system $\Lsheaf{\theta}$ of rank~$1$ on $\Atorz$ (rigidified at~$1$, with dual $\Lsheaf{\theta^{-1}} := \Lsheaf{\theta}^\vee$) of trace character $\theta^1$ (\cite[1.9 \& Prop.~1.16]{DL} and \cite[Sommes trig., \S\S 1.4--1.8]{SGA45}; \cref{lem:jordan-kummer}(2)). Given an $\Fq$-group homomorphism $\tau = (\tau_1, \tau_2) : H_0 \to \Ga \times \Atorz$ ($d\tau_1 := \Lie(\tau_1)$), the $\Fq$-Weil local system $\Lsheaf{\phi} := \tau_1^*\Lsheaf{\psi} \otimes_{\Qlb} \tau_2^*\Lsheaf{\theta}$ of rank~$1$ induces the character $\phi(h) := \psi(\tau_1(h)) \, \theta^1(\tau_2(h))$ of $H^F$. By Schur orthogonality of the $\ZZ$-virtual character $\DLchar{T}{\chi}{G}|_{H^F}$ \cite[0.3, 1.20, \& Cor.~4.3]{DL}, we evaluate the integer period
\begin{equation}\label{eq:period-tw-def}
\ip{\DLchar{T}{\chi}{G}}{\phi}{H^F} := \frac{1}{|H^F|} \sum_{h \in H^F} \DLchar{T}{\chi}{G}(h) \, \psi\bigl(-\tau_1(h)\bigr) \, \theta^1\bigl(\tau_2(h)\bigr)^{-1} \in \ZZ.
\end{equation}

At $\tau = (0, 1)$, the work \cite{Per} evaluated the period~\eqref{eq:period-tw-def}---motivated by symmetric varieties \cite{Spr,Lu1}, Whittaker models \cite{Kos78}, branching and Fourier--Jacobi periods \cite{R,GGP,LMS,NH}, and relative Langlands duality \cite{BZSV,WZ}---under \emph{Assumption~$\star$}: the intersection $B(\algk) \cap H(\algk)$ contains an open dense semisimple locus for every Borel subgroup $B \subset G$. Going beyond \cite{Per}, spherical pairs may fail~$\star$ already at $\tau = (0, 1)$ (as for horospherical subgroups or $(\SL_{2n+1}, \Sp_{2n})$, cf.\ \cite{Kr79}), carry multiplicative twists on toric subgroups or abelian quotients of $H_0$, or carry additive twists on subgroups $H_0$ failing~$\star$ as in Whittaker \cite{DL,Kos78}, Shalika \cite{JR96,Pra00,Nie09,SW}, and Bessel models \cite{GGP,WZ}. Our strategy has two stages:
\begin{itemize}[leftmargin=*, itemsep=2pt]
\item \emph{Stage 1 (\cref{sec:group-backbone}):} Jordan decomposition decouples $\phi$ into $\tau_2$ and $\tau_1$, while weight bounds eliminate sub-maximal $G_c$-orbits to leave orbit-dependent toral averages $t_{c, \mathcal{O}, \chi, \theta}$ on a Borel-free set $\Omegamax$ (for smooth closed cosets $c \subset T$ below, with $G_c := C_G(c)^\circ$). Over each $(c, \mathcal{O}) \in \Omegamax$, the additive twist pulls $\Lsheaf{\psi^{-1}}$ back to the unipotent incidence variety with $\ZZ$-valued traces and kills those non-$\star$ strata on whose connected unipotent stabilizers the pullback of $\Lsheaf{\psi^{-1}, \algk}$ is nontrivial (\cref{thm:group-side-twisted}).
\item \emph{Stage 2 (\cref{sec:fourier-bridge,sec:shifted-conormal}):} Under prime-to-$p$, quasi-logarithmic linearization, and Borel-intersection smoothness hypotheses, relative Laumon duality identifies the group-side module with top compactly supported cohomology of a $2\dim \mathcal{O}$-dimensional Gorenstein local complete intersection (LCI) shifted conormal scheme, governed via a zero-shift slice by a twisted little Weyl group (\cref{thm:shifted-conormal-lci,thm:twisted-little-weyl}).
\end{itemize}

Fix a Borel subgroup $B_T = T \ltimes U_T \subset G$ (with unipotent radical $U_T := R_u(B_T)$ and reductive quotient $\redquot{T} : B_T \Surj T$; for any Borel subgroup $B = T' \ltimes R_u(B)$, we write $\redquot{B} : B \Surj B/R_u(B) \isomto T'$ for its reductive quotient, so $\redquot{T} = \redquot{B_T}$) and recall the following structural ingredients:
\begin{enumerate}[leftmargin=*, itemsep=2pt]
\item Writing $\Irr(Y)$ for the set of irreducible components of a scheme~$Y$, for $y = gH \in \Xvar(\algk)$ ($H_y = H_g := \Stab_G(y) = g H g^{-1}$) and $w := B_T(\algk) g H(\algk)$, the smooth groups $R_y = R_g := (B_T \cap H_g)_{\red}$ and $U_y = U_g := (R_g \cap U_T)_{\red} = R_g \cap U_T$ yield the smooth subgroup and component set
\[
D_{T, y} = D_{T, g} := \redquot{T}(R_g) \subset T, \qquad \Cset{w} := \Irr(D_{T, g}),
\]
with $R_g / U_g \isomto D_{T, g}$ canonically, $D_{T, b g h} = D_{T, g}$ for all $b \in B_T(\algk)$ and $h \in H(\algk)$ (making $\Cset{w}$ well-defined on~$w$), and $|\bigcup_{w \in B_T(\algk) \backslash G(\algk) / H(\algk)} \Cset{w}| < \infty$ (\cref{prop:centralizer-sphericity}(3)).
\item Each $c \in \Cset{w}$ is a coset $c = s_0 \cdot T_c$ ($s_0 \in c(\algk)$) of $T_c := \Stab_T(c)^\circ = D_{T, g}^\circ$, with $\mathfrak{t}_c := \Lie(T_c)$ and smooth closed subgroup $D_c := \algclos{\langle c \rangle} \subset T$. The connected reductive group $G_c := C_G(c)^\circ \supset T$ ($\mathfrak{g}_c := \Lie(G_c)$, flag variety $\Bflag_{G_c}$, and $\dim B_c = \dim G_c - \dim \Bflag_{G_c}$ for any Borel subgroup $B_c \subset G_c$) acts on the smooth $D_c$-fixed subscheme, partitioning it into its connected components $\pi_0(\Xvar^c)$ of spherical $G_c$-orbits:
\[
\Xvar^c := \Xvar^{D_c} = \bigsqcup_{\mathcal{O}' \in \pi_0(\Xvar^c)} \mathcal{O}',
\]
each satisfying $\dim \mathcal{O}' \le \dim B_c - \dim c$ with smooth stabilizers $M_y := G_c \cap H_y = G_c \cap x H x^{-1}$ ($\mathfrak{m}_y := \Lie(M_y)$) at $y = xH \in \mathcal{O}'(\algk)$ (\cref{prop:centralizer-sphericity,lem:demazure-rank-equality}).
\item Under $\mathfrak{g}_c = \mathfrak{t} \oplus \bigoplus_{\alpha \in \Phi(G_c, T)} \mathfrak{g}_{c, \alpha}$ ($\mathfrak{t} := \Lie(T)$ and coroots $\alpha^\vee \in X_*(T)$), extend $\xi \in \mathfrak{t}^*$ by~$0$ on root spaces to embed canonically
\[
\mathfrak{t}^* \isomto \Ann_{\mathfrak{g}_c^*}\Bigl(\bigoplus_{\alpha \in \Phi(G_c, T)} \mathfrak{g}_{c, \alpha}\Bigr) \Inj \mathfrak{g}_c^*,
\]
so restriction to~$\mathfrak{t}$ induces $\gitquot{\mathfrak{t}^*}{\Weyl{G_c}(T)} \to \gitquot{\mathfrak{g}_c^*}{G_c}$ for $\Weyl{G_c} = \Weyl{G_c}(T) := N_{G_c}(T)/T$, and set
\begin{equation}\label{eq:t-crs-def}
\begin{aligned}
\mathfrak{t}_{\crs}^* &:= \bigl\{ \xi \in \mathfrak{t}^* : \pair{\xi}{d\alpha^\vee(1)} \neq 0 \text{ for all } \alpha \in \Phi(G_c, T) \bigr\}, \\
\mathfrak{g}_{c, \rssub}^* &:= \Ad^*(G_c) \cdot \mathfrak{t}_{\crs}^* \subset \mathfrak{g}_c^*.
\end{aligned}
\end{equation}
Choosing $X_{\pm\alpha} \in \mathfrak{g}_{c, \pm\alpha} \setminus \{0\}$ with $[X_\alpha, X_{-\alpha}] = d\alpha^\vee(1)$ for each $\alpha \in \Phi(G_c, T)$ \cite[Thm.~21.11 \& 21.24]{M}, invertibility of $\pair{\xi}{[X_\alpha, X_{-\alpha}]}$ makes $G_c \times^T \mathfrak{t}_{\crs}^* \to \mathfrak{g}_c^*$ ($[g, \xi] \mapsto \Ad^*(g)\xi$) \'etale onto an open subscheme $\mathfrak{g}_{c, \rssub}^* \subset \mathfrak{g}_c^*$ for all $p > 0$ \cite[Thm.~2.4.6 \& Cor.~17.11.2]{EGA4}. When $p \nmid |\Weyl{G_c}(T)|$, the locus $\mathfrak{t}_{\crs}^* \subset \mathfrak{t}^*$ is nonempty open dense, restriction gives $\gitquot{\mathfrak{t}^*}{\Weyl{G_c}(T)} \isomto \gitquot{\mathfrak{g}_c^*}{G_c}$ canonically, and $G_c \times^T \mathfrak{t}_{\crs}^* \to \mathfrak{g}_{c, \rssub}^*$ is a finite \'etale $\Weyl{G_c}(T)$-Galois cover onto open dense $\mathfrak{g}_{c, \rssub}^* \subset \mathfrak{g}_c^*$ (\cref{lem:central-isogeny-crs}(2)).
\end{enumerate}

\begin{definition}\label{def:omega-twisted}
Write $\fqrank{J_0}$ (and $\fqrank{J} := \fqrank{J_0}$ for $J = J_0 \times_{\Spec \Fq} \Spec \algk$) for the $\Fq$-rank of any connected $\Fq$-group $J_0$.
\begin{enumerate}
\item Let $\Omegamax$ (initially $\Omegamax(B_T)$, proved canonically independent of $B_T \supset T$ and hence $F$-stable in \cref{thm:incarnation-omega-max}(1)) be the finite $F$-set of pairs $(c, \mathcal{O})$ with $c \in \Irr(D_{T, g})$ ($g \in G(\algk)$) and $\mathcal{O} \in \pi_0(\Xvar^c)$ obeying
\begin{equation}\label{eq:max-rank-dim}
\dim \mathcal{O} = \dim B_c - \dim c.
\end{equation}
\item For smooth closed diagonalizable $D \subset T$ and $\mathcal{O}' \in \pi_0(\Xvar^D)$ (e.g., $D = D_c$ for a \emph{smooth closed coset} $c \subset T$, meaning a connected component $c = s_0 \cdot T_c$ of a smooth closed subgroup of~$T$ with connected subtorus $T_c = \Stab_T(c)^\circ \subset T$ and some finite-order $s_0 \in c(\algk)$, so $D_c^\circ = T_c$), define the canonical $x_0$-independent homomorphism $\tau_{2, \mathcal{O}'} : D \to \Ator$ by $s \mapsto \tau_2(x_0^{-1} s x_0)$ for $x_0 H \in \mathcal{O}'(\algk)$ (\cref{prop:collapse-transporter-tw}(1)). When $(c, \mathcal{O}')$ is $F$-stable, write $c_0 \subset G_0$ and $G_{c, 0} := C_{G_0}(c_0)^\circ$ for the $\Fq$-models, noting $|c^F| = |T_c^F| \ge 1$ by \cite[Prop.~1.34]{M} and \cite[Thm.~4.4.17]{Spr98}. For any $s_0 \in c^F$ and indicator $\indf(\mathsf{P}) \in \{0, 1\}$, set
\begin{equation}\label{eq:t-c-O-def}
\begin{aligned}
t_{c, \mathcal{O}', \chi, \theta} &:= \frac{1}{|c^F|} \sum_{s \in c^F} \chi(s) \, \theta^1\bigl(\tau_{2, \mathcal{O}'}(s)\bigr)^{-1} \\
&\phantom{:}= \chi(s_0) \, \theta^1\bigl(\tau_{2, \mathcal{O}'}(s_0)\bigr)^{-1} \cdot \indf\bigl(\chi|_{T_c^F} = (\theta^1 \circ \tau_{2, \mathcal{O}'})|_{T_c^F}\bigr).
\end{aligned}
\end{equation}
\item For a smooth closed coset $c \subset T$ and $\mathcal{O}' \in \pi_0(\Xvar^c)$, let $\tilde{\tau}_{1, \mathcal{O}'} : \mathcal{G}_{\mathcal{M}_{\mathcal{O}'}} := \{(g, y) \in G_c \times \mathcal{O}' : g \in M_y\} \to \Ga$ restrict on $M_y$ ($y = xH \in \mathcal{O}'(\algk)$) to $\tau_{1, y}(m) := \tau_1(x^{-1} m x)$, with differential $d\tau_{1, y} := \Lie(\tau_{1, y}) : \mathfrak{m}_y \to \algk$ (\cref{prop:collapse-transporter-tw}(1)). Along $\widetilde{\mathfrak{g}}_c^* := \{(\tilde{B}_c, \xi) \in \Bflag_{G_c} \times \mathfrak{g}_c^* : \xi|_{\Lie(R_u(\tilde{B}_c))} = 0\} \xrightarrow{\pi_c^*} \mathfrak{g}_c^*$ ($(\tilde{B}_c, \xi) \mapsto \xi$), form the smooth $2\dim \mathcal{O}'$-dimensional \emph{$d\tau_1$-shifted cotangent torsor} ($\mu_{\mathcal{O}', d\tau_1} : (y, \xi) \mapsto \xi$; \cref{subsec:shifted-laumon}) and the \emph{shifted conormal scheme}
\begin{align*}
\Ttw{d\tau_1}{\mathcal{O}'} &:= \bigl\{(y, \xi) \in \mathcal{O}' \times \mathfrak{g}_c^* : \xi|_{\mathfrak{m}_y} = d\tau_{1, y}\bigr\} \xrightarrow{\mu_{\mathcal{O}', d\tau_1}} \mathfrak{g}_c^*, \\
\Ztw{\mathcal{O}'}{d\tau_1} &:= \Ttw{d\tau_1}{\mathcal{O}'} \times_{\mathfrak{g}_c^*} \widetilde{\mathfrak{g}}_c^*,
\end{align*}
with $(\Ttw{d\tau_1}{\mathcal{O}'})_{\crs} := \mu_{\mathcal{O}', d\tau_1}^{-1}(\mathfrak{g}_{c, \rssub}^*)$. For $(c, \mathcal{O}) \in \Omegamax$, form the fiber product along $(\Ttw{d\tau_1}{\mathcal{O}})_{\crs} \xrightarrow{\mu_{\mathcal{O}, d\tau_1}} \mathfrak{g}_{c, \rssub}^* \to \gitquot{\mathfrak{g}_c^*}{G_c}$ and $\mathfrak{t}_{\crs}^* \to \gitquot{\mathfrak{t}^*}{\Weyl{G_c}(T)} \to \gitquot{\mathfrak{g}_c^*}{G_c}$:
\begin{equation}\label{eq:m-fib-tw-def}
\Mfibtw{T}{\mathcal{O}}{d\tau_1} := (\Ttw{d\tau_1}{\mathcal{O}})_{\crs} \times_{\gitquot{\mathfrak{g}_c^*}{G_c}} \mathfrak{t}_{\crs}^*,
\end{equation}
and let $\Omegatildetw{d\tau_1}$ be the finite $F$-set of triples $\tilde{\omega} = (c, \mathcal{O}, \mathcal{C})$ with $(c, \mathcal{O}) \in \Omegamax$ and $\mathcal{C} \in \Irr(\Mfibtw{T}{\mathcal{O}}{d\tau_1})$ \textup{(}once $\Omegamax$ is $F$-stable in \cref{thm:incarnation-omega-max}(1), the canonical $\Fq$-structure of \cref{prop:collapse-transporter-tw}(1) on $\bigsqcup_{(c, \mathcal{O}) \in \Omegamax} \Mfibtw{T}{\mathcal{O}}{d\tau_1}$ maps $\Mfibtw{T}{\mathcal{O}}{d\tau_1} \to \Mfibtw{T}{F(\mathcal{O})}{d\tau_1}$ under~$F$, sending $\tilde{\omega} \mapsto (F(c), F(\mathcal{O}), F(\mathcal{C}))$\textup{)}.
\end{enumerate}
\end{definition}

\begin{remark}[Equivalence of condition~\eqref{eq:max-rank-dim} with $\dim \mathcal{O} = \dim \Xvar^c$ under $c \in \Irr(D_{T, g})$]\label{rem:max-rank-vs-fixed-dim}
Given the prerequisite $c \in \Irr(D_{T, g})$ (for some $g \in G(\algk)$) of \cref{def:omega-twisted}(1), every component $\mathcal{O}' \in \pi_0(\Xvar^c)$ satisfies $\dim \mathcal{O}' \le \dim B_c - \dim c$ (\cref{lem:demazure-rank-equality}) while \cref{thm:incarnation-omega-max}(1) establishes $\dim \Xvar^c = \dim B_c - \dim c$, so condition~\eqref{eq:max-rank-dim} on $\mathcal{O} \in \pi_0(\Xvar^c)$ is equivalent to $\dim \mathcal{O} = \dim \Xvar^c$ (cf.\ \cite[Def.~1.1]{Per}). Without the prerequisite $c \in \Irr(D_{T, g})$, this equivalence fails for general smooth closed cosets $c \subset T$. For instance, whenever a positive-dimensional subtorus $Z_1 \subset Z(G)^\circ$ lies in~$H$ (as for $Z_1 = Z(\GL_2)$ on the $\GL_2$ pairs below), every $g \in G(\algk)$ satisfies $Z_1 \subset R_g$ and hence $Z_1 \subset D_{T, g}^\circ$, so the trivial coset $c = \{1\} \subset T$ obeys $c \notin \Irr(D_{T, g})$ for all $g \in G(\algk)$ and fixes $\Xvar = G/H$ pointwise. Its connected fixed locus $\Xvar^c = \Xvar$ thus yields a single component $\mathcal{O} = \Xvar$ of dimension $\dim \mathcal{O} = \dim \Xvar^c = \dim \Xvar$, whereas $G_c = G$ and an open $B_T$-orbit representative $g_{\open} H \in \Xvar(\algk)$ give $\dim B_c - \dim c = \dim B_T \ge \dim \Xvar + \dim Z_1 > \dim \mathcal{O}$, violating condition~\eqref{eq:max-rank-dim}. Formulating condition~\eqref{eq:max-rank-dim} as $\dim \mathcal{O} = \dim B_c - \dim c$ rules out such sub-maximal semisimple strata in \cref{lem:demazure-rank-equality} and conversely forces $c \in \Irr(D_{T, g})$ for some $g \in G(\algk)$ whenever a smooth closed coset $c \subset T$ and $\mathcal{O} \in \pi_0(\Xvar^c)$ obey condition~\eqref{eq:max-rank-dim} (\cref{prop:centralizer-sphericity}(3) and \cref{lem:demazure-rank-equality}), underlying the Borel-free bijection $\Phimax \isomto \Omegamax$ of \cref{thm:incarnation-omega-max}(1).
\end{remark}

\subsubsection*{Rank-\texorpdfstring{$1$}{1} warm-up in \texorpdfstring{$\GL_2$}{GL\_2}}
For the diagonal $\Fq$-split maximal torus $T_{\spl} \subset B_0 = T_{\spl} \ltimes U_2 \subset \GL_2$ ($U_2 := \{u(x) := \begin{psmallmatrix} 1 & x \\ 0 & 1 \end{psmallmatrix}\}$) and a non-split $\Fq$-maximal torus $T_{\ns} \subset \GL_2$:
\begin{itemize}[leftmargin=*, itemsep=2pt]
\item \emph{Shalika pair $H_0 = Z(\GL_2) U_2$ with $\Atorz = Z(\GL_2)$ and $\phi(z u(x)) = \psi(a x)\theta^1(z)$ \textup{(}$a \in \Fq$\textup{)}:} Here $\Omegamax = \{(Z(\GL_2), \Xvar)\}$ fails~$\star$. At $a = 0$ ($p > 2$), the scheme $\Mfibtw{T}{\Xvar}{0}$ has two components ($2 \cdot \indf(\chi|_{Z(\GL_2)^F} = \theta^1)$ on $T_{\spl}$, and $0$ on $T_{\ns}$ as $F$ swaps them); for $a \in \Fq^\times$ and $\psi \neq 1$, the scheme $\Mfibtw{T}{\Xvar}{d\tau_1}$ is irreducible for $p > 2$, and for all $p > 0$ the period is $(-1)^{\fqrank{\GL_2} - \fqrank{T}} \indf(\chi|_{Z(\GL_2)^F} = \theta^1)$.
\item \emph{Waldspurger torus $H_0 = T_{\spl}$ with $\tau_1 = 0$, $\Atorz = T_{\spl}$, and $\tau_2 = \id_{T_{\spl}}$:} At $T = c = T_{\spl}$, the set $\pi_0(\Xvar^{T_{\spl}}) = \{\{1 H_0\}, \{\dot{w}_0 H_0\}\}$ ($\dot{w}_0 := \begin{psmallmatrix} 0 & -1 \\ 1 & 0 \end{psmallmatrix}$) has $\tau_{2, \{1 H_0\}} = \id_{T_{\spl}} \neq \Int(\dot{w}_0^{-1})|_{T_{\spl}} = \tau_{2, \{\dot{w}_0 H_0\}}$ (distinguishing $\theta^1(\diag(t_1, t_2)) = \eta_1(t_1)\eta_2(t_2)$ when $\eta_1 \neq \eta_2$), adding $t_{T_{\spl}, \{1 H_0\}, \chi, \theta} + t_{T_{\spl}, \{\dot{w}_0 H_0\}, \chi, \theta}$ to $(Z(\GL_2), \Xvar)$.
\end{itemize}

\subsection{Main results}\label{subsec:main-results}

We begin with our headline multiplicity formula for almost all primes~$p$ (\cref{thm:almost-all-p-twisted}), which matches characteristic~$0$. The subsequent theorems establish its two-stage positive-characteristic refinement: \cref{thm:group-side-twisted} supplies a group-side trace formula in positive characteristic $p > 0$, \cref{thm:shifted-conormal-lci,thm:twisted-little-weyl} pass under explicit hypotheses to shifted conormal geometry and twisted little Weyl groups, and \cref{thm:psi-scaling-dichotomy} settles the scaling behavior of $\psi$ across $\Fq^\times$.

To state the uniform large-prime theorem, let $\basefield$ be a number field with ring of integers $\Oint$ and algebraic closure $\algclos{\basefield}$, and let $N \in \ZZpos$ and $\mathcal{S} := \Spec \Oint[1/N]$. Consider an \emph{integral spherical triple} $(\mathcal{G}, \mathcal{H}, \tilde{\tau}_1)$ over $\mathcal{S}$, consisting of a reductive $\mathcal{S}$-group scheme $\mathcal{G}$ with connected fibers, a smooth closed $\mathcal{S}$-subgroup scheme $\mathcal{H} \subset \mathcal{G}$ with connected fibers whose geometric generic fiber $(\mathcal{G}_{\algclos{\basefield}}, \mathcal{H}_{\algclos{\basefield}})$ is spherical, and an $\mathcal{S}$-group homomorphism $\tilde{\tau}_1 : \mathcal{H} \to \Ga \times_{\Spec \ZZ} \mathcal{S}$.

Over $E \in \{\algk, \algclos{\basefield}\}$, apply the geometric setup of \cref{subsec:intro-setup} to any connected reductive $E$-group $G$, smooth connected spherical $H \subset G$, homomorphism $\tau_1 : H \to \Ga$, and maximal torus $T \subset G$ (such as $(\mathcal{G}_{\algclos{\basefield}}, \mathcal{H}_{\algclos{\basefield}}, \tilde{\tau}_{1, \algclos{\basefield}})$ at $E = \algclos{\basefield}$, where divisibility of $T_c(E)$ still gives finite-order $s_0 \in c(E)$). Suppose $(c, \mathcal{O}) \in \Omegamax$, a Borel pair $(T', B')$ of $G_c$ ($B' = T' \ltimes U' \subset G_c$, $\mathfrak{t}' := \Lie(T')$, $\mathfrak{u}' := \Lie(U')$, open orbit $\mathcal{V}_{\open} \subset \mathcal{O}$, and $\Weyl{G_c}(T') := N_{G_c}(T')/T'$ with $(\mathfrak{t}')^* \Inj \mathfrak{g}_c^*$ as at~$T$), and $y_{\gen} \in \mathcal{V}_{\open}(E)$ satisfy $\charf E \nmid |\Weyl{G_c}(T')|$ with the group scheme $B' \cap M_y$ smooth for all $y \in \mathcal{O}(E)$ (hence for every Borel subgroup of $G_c$ by $G_c(E)$-conjugacy). By \cref{prop:stein-twisted-weyl}, the Weyl group $\Weyl{G_c}(T')$ acts faithfully on $V := \Ann_{(\mathfrak{t}')^*}(\mathfrak{t}_c)$ ($T_c \subset Z(G_c)^\circ \subset T'$), the projection $(y_{\gen}, \xi) \mapsto \xi|_{\mathfrak{t}'}$ maps the slice $\Sigma_{d\tau_1} := \{(y_{\gen}, \xi) \in \Ttw{d\tau_1}{\mathcal{O}} : \xi|_{\mathfrak{u}'} = 0\} \isomto V$ (canonical relative to $(T', B', y_{\gen})$) with $G_c \cdot \Sigma_{d\tau_1}$ dense in irreducible $\Ttw{d\tau_1}{\mathcal{O}}$ under $g \cdot (y, \xi) := (g \cdot y, \Ad^*(g)\xi)$, and restricting $E(\Ttw{d\tau_1}{\mathcal{O}})^{G_c}$ to $\Sigma_{d\tau_1}$ cuts out an intermediate subfield $E(V)^{\Weyl{G_c}(T')} \subset E_\Sigma \subset E(V)$. Via Galois correspondence on $E(V)/E(V)^{\Weyl{G_c}(T')}$, the equality $E_\Sigma = E(V)^{W_{(T', B')}(\mathcal{O}, d\tau_1)}$ defines the unique $y_{\gen}$-independent \emph{twisted little Weyl group} $W_{(T', B')}(\mathcal{O}, d\tau_1) \subset \Weyl{G_c}(T')$ and $W_{(T', B')}(\mathcal{O}) := W_{(T', B')}(\mathcal{O}, 0)$ (abbreviated $W(\mathcal{O}, d\tau_1)$ and $W(\mathcal{O})$ at $T' = T$ for fixed $B' \supset T$, matching Knop's little Weyl group \cite{Kn90,Kn94} when $\charf E = 0$ and $\tau_1 = 0$).

Over $\bar{s} : \Spec \algk \to \mathcal{S}$ (writing $(-)_{\bar{s}}$ for base change along~$\bar{s}$), write $(G, H, \tau_{1, \algk}) \cong (\mathcal{G}, \mathcal{H}, \tilde{\tau}_1) \times_{\mathcal{S}} \Spec \algk$ when an $\algk$-group-scheme isomorphism $\alpha : G \isomto \mathcal{G}_{\bar{s}}$ restricts to $H \isomto \mathcal{H}_{\bar{s}}$ with $\tau_{1, \algk} = a_0(\tilde{\tau}_{1, \bar{s}} \circ \alpha|_H)$ for some $a_0 \in \algk^\times$ ($\algk^\times \isomto \Aut_{\algk\text{-}\gp}(\Ga)$). For $B' \supset T$, say that $W(\mathcal{O}, d\tau_1)$ (and analogously $W(\mathcal{O})$) \emph{matches its $\algclos{\basefield}$-counterpart} if, after lifting $\bar{s}$ to $\mathcal{S}'' := \Spec \mathcal{O}_{\basefield''}[1/N'']$ ($\charf \algk \nmid N''$) and spreading out a split Borel pair $(\mathcal{T}, \mathscr{B})$ and maximal-rank strata $(\mathcal{C}, \widetilde{\mathcal{O}})$ ($\mathcal{G}_{\mathcal{C}} := C_{\mathcal{G}_{\mathcal{S}''}}(\mathcal{C})^\circ$) over $\mathcal{S}''$ for some finite extension $\basefield''/\basefield$ and multiple $N'' \in \ZZpos$ of~$N$, the isomorphism $\alpha$ and $\mathcal{G}_{\bar{s}}(\algk)$-conjugation to the $\bar{s}$-fiber together with canonical Weyl specialization $\Weyl{\mathcal{G}_{\mathcal{C}, \bar{s}}}(\mathcal{T}_{\bar{s}}) \xleftarrow{\sim} \Weyl{\mathcal{G}_{\mathcal{C}}}(\mathcal{T}) \isomto \Weyl{\mathcal{G}_{\mathcal{C}, \algclos{\basefield}}}(\mathcal{T}_{\algclos{\basefield}})$ identify $W(\mathcal{O}, d\tau_1) \subset \Weyl{G_c}(T)$ (invariant under $a_0 \in \algk^\times$ via $(y, \xi) \mapsto (y, a_0\xi)$) with its $\algclos{\basefield}$-fiber subgroup (\cref{sec:shifted-conormal}).

\begin{theorem}[Uniform geometric multiplicity formula for almost all primes $p$]\label{thm:almost-all-p-twisted}
For any integral spherical triple $(\mathcal{G}, \mathcal{H}, \tilde{\tau}_1)$ over $\mathcal{S} = \Spec \Oint[1/N]$, there exists $C_{(\mathcal{G}, \mathcal{H}, \tilde{\tau}_1)} \ge 1$ such that for every prime $p > C_{(\mathcal{G}, \mathcal{H}, \tilde{\tau}_1)}$, every $\Fq$ \textup{(}$\charf \Fq = p$ and $q \ge 2$\textup{)}, and every \emph{$\Fq$-triple} $(G_0, H_0, \tau_1)$ \textup{(}consisting of an $\Fq$-group scheme $G_0$, a closed $\Fq$-subgroup scheme $H_0 \subset G_0$, and an $\Fq$-group homomorphism $\tau_1 : H_0 \to \Ga$\textup{)} with $(G, H, \tau_{1, \algk}) \cong (\mathcal{G}, \mathcal{H}, \tilde{\tau}_1) \times_{\mathcal{S}} \Spec \algk$ over some $\Spec \algk \to \mathcal{S}$, the group $G_0$ is connected reductive and the pair $(G_0, H_0)$ is smooth, connected, and spherical over $\Fq$. For all $\Fq$-tori $\Atorz$, $\Fq$-group homomorphisms $\tau_2 : H_0 \to \Atorz$, characters $\theta^1 : \Ator^F \to \Qlb^\times$, nontrivial $\psi : \Fq \to \Qlb^\times$, $F$-stable maximal tori $T \subset G$, and $\chi : T^F \to \Qlb^\times$ \textup{(}$\ell \neq p$\textup{)}, we have
\begin{equation}\label{eq:omega-tw-mult}
\ip{\DLchar{T}{\chi}{G}}{\phi}{H^F} = \sum_{\tilde{\omega} = (c, \mathcal{O}, \mathcal{C}) \in \Omegatildetw{d\tau_1}^F} (-1)^{\fqrank{T} + \fqrank{G_c}} \, t_{c, \mathcal{O}, \chi, \theta}.
\end{equation}
Moreover, for every maximal torus $T \subset G$, each $(c, \mathcal{O}) \in \Omegamax$, and any Borel subgroup $B' \subset G_c$ containing~$T$, we have $p \nmid |\Weyl{G_c}(T)|$, the group scheme $B' \cap M_y$ is smooth for all $y \in \mathcal{O}(\algk)$, and the $(T, B')$-canonical subgroups $W(\mathcal{O}) \subset W(\mathcal{O}, d\tau_1) \subset \Weyl{G_c}(T)$ match their $\algclos{\basefield}$-counterparts and satisfy $|\Irr(\Mfibtw{T}{\mathcal{O}}{d\tau_1})| = |\Weyl{G_c}(T)/W(\mathcal{O}, d\tau_1)|$; when $W(\mathcal{O}, d\tau_1) = \Weyl{G_c}(T)$ across $\Omegamax$, the map $(c, \mathcal{O}, \mathcal{C}) \mapsto (c, \mathcal{O})$ induces a canonical bijection $\Omegatildetw{d\tau_1} \isomto \Omegamax$.
\end{theorem}

In \cref{sec:shifted-conormal}, we establish \cref{thm:almost-all-p-twisted} with the integral spreading-out threshold $C_{(\mathcal{G}, \mathcal{H}, \tilde{\tau}_1)} = C_{7, (\mathcal{G}, \mathcal{H}, \tilde{\tau}_1)}$ of \cref{thm:spreading-out-tw}.

\begin{remark}[Inner and outer $\Fq$-forms]\label{rem:forms-and-cst}
\Cref{thm:almost-all-p-twisted} applies uniformly to all inner and outer $\Fq$-forms $(G_0, H_0, \tau_1)$ of $(\mathcal{G}, \mathcal{H}, \tilde{\tau}_1) \times_{\mathcal{S}} \Spec \algk$, including unitary Gan--Gross--Prasad, Bessel \cite{GGP,WZ,Per}, and Shalika pairs \cite{SW}.
\end{remark}

We now return to an arbitrary smooth connected spherical $\Fq$-pair $(G_0, H_0)$ ($p > 0$, $q \ge 2$, and $\ell \neq p$) with the twist data $(T, \chi, \Atorz, \tau, \psi, \theta^1, \phi)$ of \cref{subsec:intro-setup}. For $(c, \mathcal{O}) \in (\Omegamax)^F$, fix an $\Fq$-rational Borel pair $(\mathsf{T}_c, \mathsf{B}_c) \subset G_{c, 0}$ (\cite[Cor.~14.17, Thm.~16.33, Thm.~17.82, Cor.~17.83, \& Prop.~17.99]{M}, with $\mathsf{B}_c = \mathsf{T}_c \ltimes \mathsf{U}_c$). Form $\langle F \rangle \ltimes \bWeyl{G_c}$ ($\bWeyl{G_c} := N_{G_c}(\mathsf{T}_c)/\mathsf{T}_c$ and $F w F^{-1} = F(w)$) with sign character and $1$-dimensional module $\varepsilon_{\bWeyl{G_c}}^{\trivF}(F^k w) := \det(w|_{X_*(\mathsf{T}_c) \otimes_{\ZZ} \QQ}) \in \{\pm 1\}$ ($\varepsilon_{\bWeyl{G_c}}(w) := \varepsilon_{\bWeyl{G_c}}^{\trivF}(w)$), and put $w_T := g_c^{-1} F(g_c) \mathsf{T}_c \in \bWeyl{G_c}$ for $T = g_c \mathsf{T}_c g_c^{-1}$ ($g_c \in G_c(\algk)$).

Writing $\Unip_J \subset J$ for the reduced unipotent variety of a connected reductive group~$J$ (with $\Fq$-model $\Unip_{J_0}$), for a smooth closed coset $c \subset T$ and $\mathcal{O}' \in \pi_0(\Xvar^c)$ let $\mathcal{V}_{\open} \subset \mathcal{O}'$ be the open orbit of a Borel subgroup $B_c = T' \ltimes U_c \subset G_c$ (\cref{prop:centralizer-sphericity}(2), with $\redquot{B_c} : B_c \Surj T'$) and fix $y_{\gen} \in \mathcal{V}_{\open}(\algk)$. For $y \in \mathcal{O}'(\algk)$, set $R_y^c := (B_c \cap M_y)_{\red}$ and $U_y^c := (U_c \cap M_y)_{\red}$ (so $U_{y_{\gen}}^c = (U_c \cap M_{y_{\gen}})_{\red}$), put $m_c := \dim G_c - \dim c$ and $\Unip_{\mathcal{M}_{\mathcal{O}'}} := \{(u, y) \in \Unip_{G_c} \times \mathcal{O}' : u \in M_y\}_{\red}$, and form
\[
\Wgp{\mathcal{O}'} := \Bigl\{(u, y, \tilde{B}_c) \in \Unip_{G_c} \times \mathcal{O}' \times \Bflag_{G_c} : u \in \bigl(M_y \cap R_u(\tilde{B}_c)\bigr)_{\red}\Bigr\}_{\red},
\]
carrying the pullback $\Lsheaf{\psi^{-1}, \mathcal{O}'}$ of the base change $\Lsheaf{\psi^{-1}, \algk}$ of $\Lsheaf{\psi^{-1}}$ to $\Ga$ over $\algk$ along $\Wgp{\mathcal{O}'} \to \Unip_{\mathcal{M}_{\mathcal{O}'}} \xrightarrow{\tilde{\tau}_{1, \mathcal{O}'}} \Ga$ ($(u, y, \tilde{B}_c) \mapsto (u, y)$, descending canonically to $\Fq$ via $\Lsheaf{\psi^{-1}}$ for $F$-stable $(c, \mathcal{O}')$). For $(c, \mathcal{O}) \in \Omegamax$, set
\[
\Vgptw{c}{\mathcal{O}}{\psi} := \Hc^{2 m_c}\bigl(\Wgp{\mathcal{O}}, \, \Lsheaf{\psi^{-1}, \mathcal{O}}\bigr)(m_c).
\]
On $(\Omegamax)^F$, for the Grothendieck--Springer map $\pi_{G_c} : \widetilde{G}_c := \{(g, \tilde{B}_c) \in G_c \times \Bflag_{G_c} : g \in \tilde{B}_c\} \to G_c$ ($(g, \tilde{B}_c) \mapsto g$), $(\mathsf{T}_c, \mathsf{B}_c)$-canonical $\IC$-extension from the strongly regular finite \'etale $\bWeyl{G_c}$-Galois cover $G_c \times^{\mathsf{T}_c} \mathsf{T}_{c, \sreg} \Surj G_{c, \sreg} \subset G_c$ ($[x, t] \mapsto x t x^{-1}$ on the open dense locus $\mathsf{T}_{c, \sreg} \subset \mathsf{T}_c$ where $C_{G_c}(t) = \mathsf{T}_c$, with $L_w([x, t]) := [x\dot{w}^{-1}, \Int(\dot{w})t]$ for $\dot{w} \in N_{G_c}(\mathsf{T}_c)(\algk)$ and $\Fq$-geometric Frobenius $F_{\mathsf{T}_c}$) endows $\Qsheaf{\mathsf{T}_c}{G_c} := (R\pi_{G_c, !}\Qlb)|_{\Unip_{G_c}}$ with pullbacks $L_w^*$ and $F_{\mathsf{T}_c}^*$. Transporting them along $\Hc^{2 m_c}(\Unip_{\mathcal{M}_{\mathcal{O}}}, \ev_{\gp}^*\Qsheaf{\mathsf{T}_c}{G_c} \otimes_{\Qlb} \tilde{\tau}_{1, \mathcal{O}}^*\Lsheaf{\psi^{-1}})(m_c) \isomto \Vgptw{c}{\mathcal{O}}{\psi}$ ($\ev_{\gp}(u, y) := u$, where $(m_c)$ scales $F_{\mathsf{T}_c}^*$ on $\Hc^{2 m_c}$ by $q^{-m_c}$) defines the left $\langle F \rangle \ltimes \bWeyl{G_c}$-action $\rho^{\gp}(w) := L_{w^{-1}}^*$ and $\rho^{\gp}(F) := (F_{\mathsf{T}_c}^*)^{-1}$ (\cref{lem:strong-reg-small}).

Put $\wp_p(x) := x^p - x$. On a smooth connected unipotent $\algk$-group $U^\circ$, call $\eta \in \Hom_{\algk\text{-}\gp}(U^\circ, \Ga)$ \emph{$\wp_p$-reduced} if $c_0 \eta = g^p - g$ ($c_0 \in \algk^\times$ and $g \in \Hom_{\algk\text{-}\gp}(U^\circ, \Ga)$) forces $\eta = 0$. Writing $\Gamma /_{\!\Int} \Pi$ for $\Int(\Pi)$-orbits, for $(c, \mathcal{O}) \in \Omegamax$ and a Borel subgroup $B_c = T \ltimes U_c \subset G_c$ ($T' = T$) put $\Bmaxgp{\mathcal{O}} := \{\mathcal{V} = B_c \cdot y \in B_c \backslash \mathcal{O} : \dim \redquot{B_c}(R_y^c) = \dim c\}$, $\Bmaxgptw{\mathcal{O}}{\tau_1, \psi} := \{\mathcal{V} = B_c \cdot y \in \Bmaxgp{\mathcal{O}} : (\tau_{1, y}|_{(U_y^c)^\circ})^*\Lsheaf{\psi^{-1}, \algk} \cong \Qlb\}$, and $\Bmaxgptw{\mathcal{O}}{\tau_1} := \{\mathcal{V} = B_c \cdot y \in \Bmaxgp{\mathcal{O}} : \tau_{1, y}|_{(U_y^c)^\circ} = 0\}$ (with all orbitwise conditions and invariants below independent of $y \in \mathcal{V}(\algk)$ by $B_c(\algk)$-conjugacy and \cref{prop:collapse-transporter-tw}(1)). Say that \emph{Twisted Assumption~$\star_{\tau_1, \psi}$} holds across $\Omegamax$ if $U_{y_{\gen}}^c = \{1\}$ on $\mathcal{V}_{\open}$ and $\Bmaxgptw{\mathcal{O}}{\tau_1, \psi} = \{\mathcal{V}_{\open}\}$ for all $(c, \mathcal{O}) \in \Omegamax$ (independent of $y_{\gen}$ and $B_c$ by $G_c(\algk)$-conjugacy).

\begin{theorem}[Twisted group-side module, $\ZZ$-integrality, and $\star_{\tau_1, \psi}$]\label{thm:group-side-twisted}
In arbitrary characteristic $p > 0$:
\begin{enumerate}
\item For $(c, \mathcal{O}) \in \Omegamax$, we have $\dim \Wgp{\mathcal{O}} = m_c$. For $(c, \mathcal{O}) \in (\Omegamax)^F$, the space $\Vgptw{c}{\mathcal{O}}{\psi}$ is a pure weight-$0$ left $\langle F \rangle \ltimes \bWeyl{G_c}$-module \textup{(}$(\mathsf{T}_c, \mathsf{B}_c)$-canonical\textup{)} with $\dim_{\Qlb} \Vgptw{c}{\mathcal{O}}{\psi} \ge 1$ and a $(\mathsf{T}_c, \mathsf{B}_c, g_c)$-independent integer trace $\Tr(w_T F, \Vgptw{c}{\mathcal{O}}{\psi}) \in \ZZ$; moreover, we have
\begin{equation}\label{eq:group-twisted-trace}
\ip{\DLchar{T}{\chi}{G}}{\phi}{H^F} = \sum_{(c, \mathcal{O}) \in (\Omegamax)^F} \Tr\bigl(w_T F, \, \Vgptw{c}{\mathcal{O}}{\psi}\bigr) \, t_{c, \mathcal{O}, \chi, \theta}.
\end{equation}
\item For $(c, \mathcal{O}) \in \Omegamax$ and any Borel subgroup $B_c = T \ltimes U_c \subset G_c$, we have $\mathcal{V}_{\open} \in \Bmaxgptw{\mathcal{O}}{\tau_1} \subset \Bmaxgptw{\mathcal{O}}{\tau_1, \psi}$ \textup{(}with equality if $\tau_1 = 0$, or if $\psi \neq 1$ and $\tau_{1, y}|_{(U_y^c)^\circ}$ is $\wp_p$-reduced for every $\mathcal{V} = B_c \cdot y \in \Bmaxgp{\mathcal{O}}$\textup{)}; whenever $\Bmaxgptw{\mathcal{O}}{\tau_1, \psi} = \Bmaxgptw{\mathcal{O}}{\tau_1}$, we have
\begin{equation}\label{eq:vgp-tw-dim}
\dim_{\Qlb} \Vgptw{c}{\mathcal{O}}{\psi} = \sum_{\mathcal{V} = B_c \cdot y \in \Bmaxgptw{\mathcal{O}}{\tau_1}} \bigl|\pi_0(U_y^c)(\algk) \, \big/_{\!\Int} \, \pi_0(R_y^c)(\algk)\bigr| \ge 1.
\end{equation}
Furthermore, Twisted Assumption~$\star_{\tau_1, \psi}$ holds across $\Omegamax$ if and only if $\dim_{\Qlb} \Vgptw{c}{\mathcal{O}}{\psi} = 1$ across $\Omegamax$; when $\star_{\tau_1, \psi}$ holds, there is a $(\mathsf{T}_c, \mathsf{B}_c)$-canonical $\langle F \rangle \ltimes \bWeyl{G_c}$-isomorphism $\Vgptw{c}{\mathcal{O}}{\psi} \isomto \varepsilon_{\bWeyl{G_c}}^{\trivF}$ on $(\Omegamax)^F$, and it yields
\begin{equation}\label{eq:star-tw-collapse}
\ip{\DLchar{T}{\chi}{G}}{\phi}{H^F} = \sum_{(c, \mathcal{O}) \in (\Omegamax)^F} (-1)^{\fqrank{T} + \fqrank{G_c}} \, t_{c, \mathcal{O}, \chi, \theta}.
\end{equation}
\end{enumerate}
\end{theorem}

Writing $\Nilp_{\mathfrak{j}} \subset \mathfrak{j}$ for the reduced nilpotent variety of $\mathfrak{j} := \Lie(J)$ (with $\Fq$-model $\Nilp_{\mathfrak{j}_0}$, and $\mathfrak{g}_{c, 0} := \Lie(G_{c, 0})$ for $F$-stable $c \subset T$), let $\pi_c : \widetilde{\mathfrak{g}}_c := \{(\tilde{B}_c, X) \in \Bflag_{G_c} \times \mathfrak{g}_c : X \in \Lie(\tilde{B}_c)\} \to \mathfrak{g}_c$ ($(\tilde{B}_c, X) \mapsto X$) be the Lie-algebra Grothendieck--Springer map and, when $p \nmid |\Weyl{G_c}(T)|$, write $\Rsheaf{\mathsf{T}_c}{1}{\mathfrak{g}_c} \isomto R\pi_{c, !}\Qlb$ on $\mathfrak{g}_{c, 0}$ for its $(\mathsf{T}_c, \mathsf{B}_c)$-canonical $\bWeyl{G_c}$-Springer complex over $\Fq$ (\cref{subsec:splitting-quasilog}). Impose on $\Omegamax$ (or on a single pair $(c, \mathcal{O})$, restricting the quantifiers below to that pair):
\begin{itemize}[leftmargin=*, itemsep=2pt]
\item[\textbf{(}$\Honep$\textbf{)}] Every $(c, \mathcal{O}) \in \Omegamax$ satisfies $p \nmid |\Weyl{G_c}(T)|$.
\item[\textbf{(}$\Htwoptau$\textbf{)}] Every $(c, \mathcal{O}) \in (\Omegamax)^F$ admits a $G_{c, 0}$-equivariant $\Fq$-isomorphism $\phi_c : \Nilp_{\mathfrak{g}_{c, 0}} \isomto \Unip_{G_{c, 0}}$ (with base change over $\algk$ still denoted $\phi_c$) such that: (i)~over $\algk$, the map $\phi_c$ restricts to $(\Nilp_{\mathfrak{g}_c} \cap \mathfrak{m}_y)_{\red} \isomto (\Unip_{G_c} \cap M_y)_{\red}$ for all $y \in \mathcal{O}(\algk)$; (ii)~under \textup{($\Honep$)}, there exists an isomorphism $\phi_c^*(\Qsheaf{\mathsf{T}_c}{G_c}) \cong_{\Fq} \Rsheaf{\mathsf{T}_c}{1}{\mathfrak{g}_c}|_{\Nilp_{\mathfrak{g}_{c, 0}}}$ in $\Derived(\Nilp_{\mathfrak{g}_{c, 0}}, \Qlb)$ intertwining $L_w^*$ over $\algk$ ($w \in \bWeyl{G_c}$, independent of $(\mathsf{T}_c, \mathsf{B}_c)$ by $G_{c, 0}(\Fq)$-conjugacy; \cref{lem:central-isogeny-crs,lem:quasilog-linearization}); and (iii)~we have $\tau_{1, y}(\phi_c(X)) = d\tau_{1, y}(X)$ for all $y \in \mathcal{O}(\algk)$ and $X \in (\Nilp_{\mathfrak{g}_c} \cap \mathfrak{m}_y)_{\red}(\algk)$.
\item[\textbf{(H3)}] For every $(c, \mathcal{O}) \in \Omegamax$ and Borel subgroup $B' \subset G_c$, the group scheme $B' \cap M_y$ is smooth for all $y \in \mathcal{O}(\algk)$.
\end{itemize}
Write untwisted~\textup{($\Htwop$)} for~(i)--(ii) of \textup{($\Htwoptau$)} ($\tau_1 = 0$); in \cref{thm:almost-all-p-twisted}, conditions~\textup{($\Honep$)}, \textup{($\Htwoptau$)}, and~\textup{(H3)} hold for all $p > C_{(\mathcal{G}, \mathcal{H}, \tilde{\tau}_1)}$ (\cref{thm:spreading-out-tw}).

For $(c, \mathcal{O}) \in \Omegamax$, set $\afaktortw{\mathcal{O}}{d\tau_1} := \Spec A(\mathcal{O}, d\tau_1) \to \gitquot{\mathfrak{g}_c^*}{G_c}$ (via $\mu_{\mathcal{O}, d\tau_1}^*$), where $A(\mathcal{O}, d\tau_1)$ is the integral closure of $\mu_{\mathcal{O}, d\tau_1}^*(\algk[\mathfrak{g}_c^*]^{G_c})$ in $\algk(\Ttw{d\tau_1}{\mathcal{O}})^{G_c}$. For any maximal torus $T' = g T g^{-1} \subset G_c$ ($g \in G_c(\algk)$, with $\mathfrak{t}_c \subset \Lie(Z(G_c)^\circ) \subset \mathfrak{t}' = \Lie(T')$ by \cref{prop:centralizer-sphericity}(1), defining $(\mathfrak{t}')_{\crs}^* \subset (\mathfrak{t}')^*$ as in \eqref{eq:t-crs-def}), put $\Ann_{(\mathfrak{t}')^*}(\mathfrak{t}_c)_{\crs} := \Ann_{(\mathfrak{t}')^*}(\mathfrak{t}_c) \cap (\mathfrak{t}')_{\crs}^*$, $\Qbase_{c, \crs} := \gitquot{\Ann_{\mathfrak{t}^*}(\mathfrak{t}_c)_{\crs}}{\Weyl{G_c}(T)} \to \gitquot{\mathfrak{t}^*}{\Weyl{G_c}(T)} \to \gitquot{\mathfrak{g}_c^*}{G_c}$ (a locally closed immersion under \textup{($\Honep$)} by Reynolds projection and \cref{lem:central-isogeny-crs}(2), with $\Ad^*(g)$ inducing a $g$-independent isomorphism $\Qbase_{c, \crs} \isomto \gitquot{\Ann_{(\mathfrak{t}')^*}(\mathfrak{t}_c)_{\crs}}{\Weyl{G_c}(T')}$ over $\gitquot{\mathfrak{g}_c^*}{G_c}$), and $(\afaktortw{\mathcal{O}}{d\tau_1})_{\crs} := \afaktortw{\mathcal{O}}{d\tau_1} \times_{\gitquot{\mathfrak{g}_c^*}{G_c}} \Qbase_{c, \crs}$, and define (along $\Ann_{(\mathfrak{t}')^*}(\mathfrak{t}_c)_{\crs} \to \Qbase_{c, \crs} \to \gitquot{\mathfrak{g}_c^*}{G_c}$)
\begin{equation}\label{eq:pi-tw-def}
\Pisett{T'}{c}{\mathcal{O}}{d\tau_1} := \Hom_{\gitquot{\mathfrak{g}_c^*}{G_c}}\Bigl(\Ann_{(\mathfrak{t}')^*}(\mathfrak{t}_c)_{\crs}, \, (\afaktortw{\mathcal{O}}{d\tau_1})_{\crs}\Bigr),
\end{equation}
where for $F$-stable $(c, \mathcal{O})$ and $T'$, $\Fq$-descent of $\Ttw{d\tau_1}{\mathcal{O}}$ (\cref{prop:collapse-transporter-tw}(1)) gives canonical $\Fq$-models of $\afaktortw{\mathcal{O}}{d\tau_1}$ and $\Qbase_{c, \crs}$, and the $F$-action sends $f$ to its $\Frob_q$-twist $F \cdot f$ ($\Frob_q(z) := z^q$ on $\algk$), uniquely characterized when $\Ann_{(\mathfrak{t}')^*}(\mathfrak{t}_c)_{\crs} \neq \emptyset$ (e.g., under \textup{($\Honep$)} by \cref{lem:shifted-conormal-strata}(2)) by $(F \cdot f) \circ F_{\Ann_{(\mathfrak{t}')^*}(\mathfrak{t}_c)_{\crs}} = F_{(\afaktortw{\mathcal{O}}{d\tau_1})_{\crs}} \circ f$.

For $\mathcal{O}' \in \pi_0(\Xvar^c)$, any Borel subgroup $B' = T' \ltimes U' \subset G_c$ ($\mathfrak{b}' := \Lie(B') = \mathfrak{t}' \oplus \mathfrak{u}'$ for $\mathfrak{u}' = \Lie(U')$, with $\redquot{\mathfrak{b}'} := d\redquot{B'} : \mathfrak{b}' \Surj \mathfrak{t}'$), and $p_{12} : \Ztw{\mathcal{O}'}{d\tau_1} \to \mathcal{O}' \times \Bflag_{G_c}$ ($((y, \xi), (\tilde{B}_c, \xi)) \mapsto (y, \tilde{B}_c)$), set $\Ztw{\mathcal{V}}{d\tau_1} := p_{12}^{-1}(G_c \cdot (\mathcal{V} \times \{B'\}))$ ($\mathcal{V} \in B' \backslash \mathcal{O}'$), and on $\Omegamax$ put $\Bmax{\mathcal{O}} := \{\mathcal{V} = B' \cdot y \in B' \backslash \mathcal{O} : \dim \redquot{\mathfrak{b}'}(\mathfrak{b}' \cap \mathfrak{m}_y) = \dim c\}$ and $\Bmaxtw{\mathcal{O}}{d\tau_1} := \{\mathcal{V} = B' \cdot y \in \Bmax{\mathcal{O}} : d\tau_{1, y}|_{\mathfrak{m}_y \cap \mathfrak{u}'} = 0\}$ (independent of $y \in \mathcal{V}(\algk)$; \cref{lem:shifted-conormal-strata}(1)). On $(\Omegamax)^F$, set
\[
\Vcottw{c}{\mathcal{O}}{d\tau_1} := \varepsilon_{\bWeyl{G_c}}^{\trivF} \otimes_{\Qlb} \Hc^{4\dim \mathcal{O}}\bigl(\Ztw{\mathcal{O}}{d\tau_1}, \, \Qlb\bigr)(2\dim \mathcal{O}),
\]
equipped under \textup{($\Honep$)} with the $(\mathsf{T}_c, \mathsf{B}_c)$-canonical left $\langle F \rangle \ltimes \bWeyl{G_c}$-action induced by the dual Springer complex $\Rsheaf{\mathsf{T}_c}{1}{\mathfrak{g}_c^*} \isomto R(\pi_c^*)_!\Qlb$ (see \cref{subsec:splitting-quasilog,subsec:shifted-laumon}). Under \textup{($\Honep$)} and \textup{(H3)}, write $f_{\base, d\tau_1} \in \Pisett{\mathsf{T}_c}{c}{\mathcal{O}}{d\tau_1}^F$ for the base section induced from $\Sigma_{d\tau_1}$ at $(\mathsf{T}_c, \mathsf{B}_c)$ via $(\Ttw{d\tau_1}{\mathcal{O}})_{\crs} \to (\afaktortw{\mathcal{O}}{d\tau_1})_{\crs}$ below (\cref{prop:extended-twisted-module}(1)), $\bWeyl{G_c, \mathcal{O}, d\tau_1} := \Stab_{\bWeyl{G_c}}(f_{\base, d\tau_1})$ under $w \cdot f_0 := f_0 \circ \Ad^*(\dot{w})^{-1}$ ($\dot{w} \in N_{G_c}(\mathsf{T}_c)(\algk)$ lifting $w \in \bWeyl{G_c}$), $\Qlb[S] := \bigoplus_{s \in S} \Qlb \cdot e_s$ for permutation modules, and $\trivrep$ for the trivial module.

\begin{theorem}[Shifted conormal LCI structure and Laumon bridge]\label{thm:shifted-conormal-lci}
\leavevmode
\begin{enumerate}
\item Under \textup{($\Honep$)} and \textup{(H3)} on $(c, \mathcal{O}) \in \Omegamax$, the scheme $\Ztw{\mathcal{O}}{d\tau_1}$ is a pure $2\dim \mathcal{O}$-dimensional reduced Gorenstein local complete intersection; for any Borel subgroup $B' = T' \ltimes U' \subset G_c$, we have $\mathcal{V}_{\open} \in \Bmaxtw{\mathcal{O}}{d\tau_1}$ and $\Irr(\Ztw{\mathcal{O}}{d\tau_1}) = \{\algclos{\Ztw{\mathcal{V}}{d\tau_1}} : \mathcal{V} \in \Bmaxtw{\mathcal{O}}{d\tau_1}\}$.
\item Suppose $\psi \neq 1$. Under \textup{($\Honep$)} and \textup{($\Htwoptau$)} on $(c, \mathcal{O}) \in (\Omegamax)^F$ \textup{(}without \textup{(H3)} or $\Ad(G)$-invariant forms\textup{)}, we have $\dim \Ztw{\mathcal{O}}{d\tau_1} = 2\dim \mathcal{O}$ and a $\langle F \rangle \ltimes \bWeyl{G_c}$-isomorphism \textup{(}canonical relative to $(\psi, \phi_c, \mathsf{T}_c, \mathsf{B}_c)$ and \textup{($\Htwoptau$)}(ii)\textup{)}
\begin{equation}\label{eq:vgp-to-vcot-tw}
\Vgptw{c}{\mathcal{O}}{\psi} \isomto \Vcottw{c}{\mathcal{O}}{d\tau_1} = \varepsilon_{\bWeyl{G_c}}^{\trivF} \otimes_{\Qlb} \Hc^{4\dim \mathcal{O}}\bigl(\Ztw{\mathcal{O}}{d\tau_1}, \, \Qlb\bigr)(2\dim \mathcal{O}),
\end{equation}
and when \textup{($\Honep$)} and \textup{($\Htwoptau$)} hold across $(\Omegamax)^F$, we have
\begin{equation}\label{eq:cot-twisted-trace}
\ip{\DLchar{T}{\chi}{G}}{\phi}{H^F} = \sum_{(c, \mathcal{O}) \in (\Omegamax)^F} \Tr\bigl(w_T F, \, \Vcottw{c}{\mathcal{O}}{d\tau_1}\bigr) \, t_{c, \mathcal{O}, \chi, \theta}.
\end{equation}
Under \textup{($\Honep$)} and \textup{(H3)} on $(c, \mathcal{O}) \in (\Omegamax)^F$ \textup{(}without $\psi \neq 1$ or \textup{($\Htwoptau$)}\textup{)}, the subgroup $\bWeyl{G_c, \mathcal{O}, d\tau_1} = W_{(\mathsf{T}_c, \mathsf{B}_c)}(\mathcal{O}, d\tau_1)$ is $F$-stable and there are $(\mathsf{T}_c, \mathsf{B}_c)$-canonical $\langle F \rangle \ltimes \bWeyl{G_c}$-isomorphisms $\Vcottw{c}{\mathcal{O}}{d\tau_1} \isomto \varepsilon_{\bWeyl{G_c}}^{\trivF} \otimes_{\Qlb} \Qlb[\Pisett{\mathsf{T}_c}{c}{\mathcal{O}}{d\tau_1}] \isomto \varepsilon_{\bWeyl{G_c}}^{\trivF} \otimes_{\Qlb} \Ind_{\langle F \rangle \ltimes \bWeyl{G_c, \mathcal{O}, d\tau_1}}^{\langle F \rangle \ltimes \bWeyl{G_c}} \trivrep$.
\end{enumerate}
\end{theorem}

For $(c, \mathcal{O}) \in \Omegamax$ satisfying \textup{($\Honep$)} and \textup{(H3)}, since $\mathfrak{t}_c \subset \Lie(Z(G_c)^\circ) \cap \mathfrak{m}_y$ (\cref{prop:centralizer-sphericity}(1)) and $d\tau_{1, y}|_{\mathfrak{t}_c} = 0$ (\cref{lem:jordan-kummer}(1)), the composite $(\Ttw{d\tau_1}{\mathcal{O}})_{\crs} \xrightarrow{\mu_{\mathcal{O}, d\tau_1}} \mathfrak{g}_{c, \rssub}^* \to \gitquot{\mathfrak{g}_c^*}{G_c}$ lands in $\Qbase_{c, \crs} \Inj \gitquot{\mathfrak{g}_c^*}{G_c}$ (\cref{lem:central-isogeny-crs}(1)--(2)) and factors canonically through $(\afaktortw{\mathcal{O}}{d\tau_1})_{\crs}$ (\cref{prop:stein-twisted-weyl}(3)); as $\Ann_{\mathfrak{t}^*}(\mathfrak{t}_c)_{\crs} = \Qbase_{c, \crs} \times_{\gitquot{\mathfrak{g}_c^*}{G_c}} \mathfrak{t}_{\crs}^*$ gives $\Mfibtw{T}{\mathcal{O}}{d\tau_1} = (\Ttw{d\tau_1}{\mathcal{O}})_{\crs} \times_{\Qbase_{c, \crs}} \Ann_{\mathfrak{t}^*}(\mathfrak{t}_c)_{\crs}$, each $f \in \Pisett{T}{c}{\mathcal{O}}{d\tau_1}$ yields $\mathcal{C}_f := (\Ttw{d\tau_1}{\mathcal{O}})_{\crs} \times_{(\afaktortw{\mathcal{O}}{d\tau_1})_{\crs}, f} \Ann_{\mathfrak{t}^*}(\mathfrak{t}_c)_{\crs} \subset \Mfibtw{T}{\mathcal{O}}{d\tau_1}$.

\begin{theorem}[Twisted little Weyl group formula and $\star_{\tau_1, \psi}$]\label{thm:twisted-little-weyl}
Assume $\psi \neq 1$, \textup{($\Honep$)}, and \textup{(H3)}, and for each smooth closed coset $c \subset T$ fix a Borel subgroup $B' = B_c = T \ltimes U_c \subset G_c$ \textup{(}$\mathfrak{u}_c := \Lie(U_c)$\textup{)}.
\begin{enumerate}
\item For $(c, \mathcal{O}) \in \Omegamax$, we have $W(\mathcal{O}) \subset W(\mathcal{O}, d\tau_1) \subset \Weyl{G_c}(T)$, and the assignment $f \mapsto \mathcal{C}_f$ induces a canonical bijection $\Pisett{T}{c}{\mathcal{O}}{d\tau_1} \isomto \Irr(\Mfibtw{T}{\mathcal{O}}{d\tau_1})$ \textup{(}satisfying $F(\mathcal{C}_f) = \mathcal{C}_{F \cdot f}$ on $(\Omegamax)^F$\textup{)} with
\begin{equation}\label{eq:pi-tw-card}
\bigl|\Irr\bigl(\Mfibtw{T}{\mathcal{O}}{d\tau_1}\bigr)\bigr| = \bigl|\Pisett{T}{c}{\mathcal{O}}{d\tau_1}\bigr| = \bigl|\Weyl{G_c}(T) / W(\mathcal{O}, d\tau_1)\bigr| = \bigl|\Bmaxtw{\mathcal{O}}{d\tau_1}\bigr|.
\end{equation}
Under \textup{($\Htwoptau$)}, formula~\eqref{eq:omega-tw-mult} holds and coincides with
\begin{equation}\label{eq:pi-tw-mult}
\ip{\DLchar{T}{\chi}{G}}{\phi}{H^F} = \sum_{(c, \mathcal{O}) \in (\Omegamax)^F} (-1)^{\fqrank{T} + \fqrank{G_c}} \, \bigl|\Pisett{T}{c}{\mathcal{O}}{d\tau_1}^F\bigr| \, t_{c, \mathcal{O}, \chi, \theta}.
\end{equation}
\item If across $(c, \mathcal{O}) \in \Omegamax$ the restriction $\tau_{1, y}|_{(U_y^c)^\circ}$ is $\wp_p$-reduced and $d\tau_{1, y}|_{\mathfrak{m}_y \cap \mathfrak{u}_c} = 0 \iff \tau_{1, y}|_{(U_y^c)^\circ} = 0$ holds for all $\mathcal{V} = B_c \cdot y \in \Bmaxgp{\mathcal{O}}$, and $U_y^c$ is connected for all $\mathcal{V} = B_c \cdot y \in \Bmaxgptw{\mathcal{O}}{\tau_1}$, then Twisted Assumption~$\star_{\tau_1, \psi}$ holds if and only if $W(\mathcal{O}, d\tau_1) = \Weyl{G_c}(T)$ for all $(c, \mathcal{O}) \in \Omegamax$, in which case $(c, \mathcal{O}, \mathcal{C}) \mapsto (c, \mathcal{O})$ induces a canonical bijection $\Omegatildetw{d\tau_1} \isomto \Omegamax$.
\end{enumerate}
\end{theorem}

The hypotheses in \cref{thm:twisted-little-weyl}(2) hold automatically for $p > C_{(\mathcal{G}, \mathcal{H}, \tilde{\tau}_1)}$ in \cref{thm:almost-all-p-twisted} (\cref{thm:spreading-out-tw}(1)). Finally, fix a nontrivial character $\psi_0 : \Fp \to \Qlb^\times$, and for $\psi \neq 1$ and $a \in \Fq^\times$ define the scaled additive character $\psi_a(z) := \psi(a z)$ ($z \in \Fq$) and the scaled twist $\phi_a(h) := \psi_a(\tau_1(h)) \, \theta^1(\tau_2(h))$ ($h \in H^F$). In $\SL_2$ over $\Fq$, let $B_0 = T_{\spl} \ltimes U_0$ be the upper-triangular Borel subgroup with diagonal split torus $T_{\spl}$ and unipotent radical $U_0 := U_2 = \{u(x)\}$, let $T_{\ns} \subset \SL_2$ be an $\Fq$-anisotropic maximal torus, and denote the Artin--Schreier homomorphism on $U_0$ by $\tau_{1, \textup{AS}}(u(x)) := x^p - x$.

\begin{theorem}[Trichotomy under $\psi \mapsto \psi_a$]\label{thm:psi-scaling-dichotomy}
Assume $\psi \neq 1$.
\begin{enumerate}
\item Without assuming \textup{($\Honep$)}, \textup{($\Htwoptau$)}, or \textup{(H3)}, the period $\ip{\DLchar{T}{\chi}{G}}{\phi_a}{H^F}$ depends on $a \in \Fq^\times$ at most through the coset $a \Fp^\times \in \Fq^\times / \Fp^\times$.
\item Under \textup{($\Honep$)} and \textup{($\Htwoptau$)} on $(\Omegamax)^F$, the period $\ip{\DLchar{T}{\chi}{G}}{\phi_a}{H^F}$ is constant across all $a \in \Fq^\times$.
\item Suppose $[\Fq : \Fp] \ge 2$ \textup{(}$p \ge 2$\textup{)} and $\psi = \psi_0 \circ \Tr_{\Fq/\Fp}$, and consider the $\Fq$-triple $(G_0, H_0, \tau_1) = (\SL_2, U_0, \tau_{1, \textup{AS}})$ with $\tau_2 = 1$; this triple satisfies \textup{(H3)} for all $p \ge 2$, and satisfies \textup{($\Honep$)} and untwisted~\textup{($\Htwop$)} for $p > 2$, while violating \textup{($\Htwoptau$)}(iii). For all characters $\chi : T_{\spl}^F \to \Qlb^\times$ and $\chi' : T_{\ns}^F \to \Qlb^\times$, the pair $(\ip{\DLchar{T_{\spl}}{\chi}{\SL_2}}{\phi_a}{U_0^F}, \, \ip{\DLchar{T_{\ns}}{\chi'}{\SL_2}}{\phi_a}{U_0^F})$ equals $(2, 0)$ when $a \in \Fp^\times$ and equals $(1, -1)$ when $a \in \Fq^\times \setminus \Fp^\times$.
\end{enumerate}
\end{theorem}

\subsection{Conventions}\label{subsec:conventions}

\begin{itemize}[leftmargin=*, itemsep=2pt]
\item \emph{General and Frobenius conventions.} Reserve $=$ for equality while $\isomto$ (or $\xleftarrow{\sim}$), $\cong$, and $\cong_{\Fq}$ record canonical, choice-dependent, and choice-dependent $\Fq$-isomorphisms, attach explicit subscript dependencies to existential constants, and set $\NN := \ZZ_{\ge 0}$ and $\ZZpos := \ZZ_{\ge 1}$. For finite-type $\Fq$-schemes $X_0$ and $\Fq$-morphisms $f_0$, write $X := X_0 \times_{\Spec \Fq} \Spec \algk$ and $f = f_{\algk} := f_0 \times_{\Spec \Fq} \id_{\Spec \algk}$ with $\algk$-linear geometric $q$-Frobenius $F = F_X := F_{X_0/\Fq} \times_{\Spec \Fq} \id_{\Spec \algk}$ (retaining subscript~$0$ or $(-)_{\algk}$ whenever distinguishing $\Fq$- and $\algk$-objects, e.g., in $\Derived(-, \Qlb)$ or $\mathscr{L}_{\algk}$), and for $\nu \in \ZZpos$ set $S^{F^\nu} := \{s \in S : F^\nu(s) = s\}$ ($S^F := S^{F^1}$) on any set~$S$ with endomorphism~$F$, and set $Z^{F^\nu} := Z(\algk)^{F^\nu}$ on any $F^\nu$-stable subscheme $Z \subset X$ (so $X^{F^\nu} = X(\algk)^{F^\nu} = X_0(\Fqn{\nu})$ for $\Fqn{\nu} \subset \algk$).
\item \emph{Group actions, quotients, pairings, and sheaves.} Set $\Int(x)(g) := x g x^{-1}$, $J \backslash Y := J(\algk) \backslash Y(\algk)$ for a left action of an algebraic $\algk$-group $J$ on a $\algk$-scheme~$Y$, $\gitquot{Y}{\Gamma} := \Spec \algk[Y]^\Gamma$ for an affine $\algk$-scheme~$Y$ with $\Gamma$-action (with $\Fq$-model $\Spec \Fq[Y_0]^{\Gamma_0}$ over $\Fq$), and $J \times^P Z := (J \times Z)/P$ for the fppf quotient by a closed subgroup scheme $P \subset J$ acting on the left on a quasi-projective scheme~$Z$ (writing $[j, z]$ under $(jp, z) \sim (j, p \cdot z)$). Write $\dot{w} \in N_J(T')(\algk)$ for normalizer lifts of $w \in \Weyl{J}(T')$, $\redquot{\mathfrak{b}} := d\redquot{B}$ ($\mathfrak{b} := \Lie(B)$) for differentials of Borel reductive quotients, $\Omega_{T'}^{\max}$ when varying $T'$, $1 = 1_J$ for the trivial character of~$J$, and $\ip{f_1}{f_2}{\Gamma} := |\Gamma|^{-1} \sum_{\gamma \in \Gamma} f_1(\gamma) f_2(\gamma)^{-1}$ for $f_1 : \Gamma \to \Qlb$ and $f_2 : \Gamma \to \Qlb^\times$ on any finite group~$\Gamma$. Using $\Derived(-, \Qlb)$ and $\Derivedm(\Spec \Fq, \Qlb)$ (\cite[Rapport]{SGA45}, \cite[\S 1.1]{D}, and \cite{BBD}), left Weyl operators $L_w$ ($w \in \bWeyl{G_c}$) satisfy $L_{w_1 w_2}^* = L_{w_2}^* \circ L_{w_1}^*$ and $L_w^* \circ F_{\mathsf{T}_c}^* = F_{\mathsf{T}_c}^* \circ L_{F(w)}^*$, giving left $\langle F \rangle \ltimes \bWeyl{G_c}$-modules via $(w, F) \mapsto (L_{w^{-1}}^*, (F_{\mathsf{T}_c}^*)^{-1})$.
\item \emph{Algebraic, matrix, and cotangent notations.} Fix $\iota_{\CC} : \Qlb \isomto \CC$ (solely for weight bounds and archimedean limits), set $\dim \emptyset := -\infty$, $\Xvar_0 := G_0/H_0$, $\mathfrak{g}_0 := \Lie(G_0)$, $\mathfrak{g} := \Lie(G)$, $\mathfrak{h} := \Lie(H)$, $\Ft := \Fp$ at $p = 2$, $\mun{n} := \ker(x \mapsto x^n : \Gm \to \Gm)$, $\indf_A(x) := \indf(x \in A)$, $\Irr_d(Y) := \{Z \in \Irr(Y) : \dim Z = d\}$, and $\Pprog{d} := \{1 + k d : k \in \NN\}$, write $I_r$ and $E_{ij}$ for the $r \times r$ identity and elementary matrices and $\ResW_{L/E}$ for Weil restriction, and identify the cotangent bundle $T^*\mathcal{O}' \isomto \Ttw{0}{\mathcal{O}'}$ for any smooth closed coset $c \subset T$ and $\mathcal{O}' \in \pi_0(\Xvar^c)$ (via $\mathfrak{g}_c / \mathfrak{m}_y \isomto T_y\mathcal{O}'$ from smoothness of $M_y$ in \cref{prop:centralizer-sphericity}(1), with $\mu_{\mathcal{O}'} := \mu_{\mathcal{O}', 0}$).
\item \emph{Additive characters and transporters.} Relative to the nontrivial character $\psi_0 : \Fp \to \Qlb^\times$ fixed in \cref{subsec:main-results} (with rigidified Artin--Schreier local system $\Lsheaf{\psi_0}$ on $\Ga$ over $\Fp$), separability of $\Fq/\Fp$ writes $\psi(z) = \psi_0(\Tr_{\Fq/\Fp}(a_\psi z))$ for a unique $\psi_0$-dependent $a_\psi \in \Fq$ ($a_\psi \in \Fq^\times$ if $\psi \neq 1$, and $a_\psi = 0$ if $\psi = 1$), giving a canonical rigidified $\Fq$-isomorphism $\Lsheaf{\psi} \isomto (z \mapsto a_\psi z)^*\Lsheaf{\psi_0, \Fq}$ \cite[Sommes trig., \S\S 1.4--1.8]{SGA45}. For any closed subgroup scheme $J' \subset G$ and $g \in G(\algk)$ (over $\Fqn{\nu}$ when $J'$ is $F^\nu$-stable and $g \in G^{F^\nu}$), set $\transpcirc{g}{J'}(R) := \{x \in G(R) : x^{-1} g x \in J'(R)\}$ on $\algk$-algebras~$R$, $\transp{g}{J'} := \transpcirc{g}{J'}_{\red}$, and $\Xvar_g := \transpcirc{g}{H}/H \isomto \Xvar^g \subset \Xvar$ for the fppf quotient along the smooth $H$-torsor $G \Surj \Xvar$.
\item \emph{Frobenius norms, Green functions, and $\nu$-th periods.} For $\nu \in \ZZpos$, define the $\Fq$-endomorphism $\Norm^\nu(z) := z F(z) \cdots F^{\nu - 1}(z)$ on any multiplicatively written commutative $\Fq$-group scheme (mapping $F^\nu$-fixed points into $F$-fixed points and inducing $\Norm_{\Fqn{\nu}/\Fq}$ on $\Gm^{F^\nu} \to \Gm^F$), write $\theta^\nu : \Ator^{F^\nu} \to \Qlb^\times$ for the $\Fqn{\nu}$-trace of $\Lsheaf{\theta}$ (so $\theta^\nu = \theta^1 \circ \Norm^\nu$ by \cref{lem:jordan-kummer}(2)), and set $\psi_{[\nu]} := \psi \circ \Tr_{\Fqn{\nu}/\Fq}$ and $\phi_{[\nu]}(h) := \psi_{[\nu]}(\tau_1(h)) \, \theta^\nu(\tau_2(h))$ ($h \in H^{F^\nu}$); for any $F$-stable connected reductive subgroup $J \subset G$ containing~$T$, write $\DLnu{T}{\chi}{J}{\nu}$ for the $(J, F^\nu)$-Deligne--Lusztig virtual character of $J^{F^\nu}$ attached to $(T, \chi \circ \Norm^\nu)$ over $\Fqn{\nu}$, set $\Green{T}{J}{\nu} := \DLnu{T}{1_T}{J}{\nu}|_{\Unip_J^{F^\nu}}$ (and write $\Green{T'}{J}{\nu}$ for the $(J, F^\nu)$-Green function on $\Unip_J^{F^\nu}$ attached to $(T', 1_{(T')^{F^\nu}})$ for any $F^\nu$-stable maximal torus $T' \subset J$), and put $\Perfn(\nu, T, \chi, \phi) := \ip{\DLnu{T}{\chi}{G}{\nu}}{\phi_{[\nu]}}{H^{F^\nu}}$.
\end{itemize}

\subsection*{Acknowledgements}
The author was supported by a fellowship from the China Postdoctoral Science Foundation (Certificate Number: 2026T190824).

\subsection*{Declaration of AI tool usage}
Google Gemini~4 was used to assist in the preparation of this paper; in particular, it suggested the proof of \cref{prop:stein-twisted-weyl}(2) and assisted in filling in the details of \cref{thm:spreading-out-tw}. All mathematical arguments, proofs, and references were independently verified and edited by the author, who takes full responsibility for the content of this paper.

\section{Jordan Decoupling and the Characteristic-Free Group-Side Backbone}\label{sec:group-backbone}

Throughout \cref{sec:group-backbone}, retain the setup of \cref{sec:intro} without assuming $\star_{\tau_1, \psi}$ or \textup{($\Honep$)}--\textup{(H3)}, and fix a common multiple $d_T \in \ZZpos$ of the $F$-orbit lengths on the finite $F$-sets $\Jset(T)$, $I(T)$, $\bigsqcup_{T_{\jmath, \iota} \neq \emptyset} \Irr(T_{\jmath, \iota})$, and $\bigsqcup_{\jmath \neq \emptyset, \, T_{\jmath, \iota} \neq \emptyset} \pi_0(\Xvar_{\jmath, \iota})$ below (cf.\ \cite[Def.~3.10]{Per}). We collapse the period over $\Iset_0$ (\cref{prop:collapse-transporter-tw}), eliminate sub-maximal orbits (\cref{lem:demazure-rank-equality}) via $(\Phimax)^F \isomto (\Omegamax)^F$ (\cref{thm:incarnation-omega-max}), and study $\Vgptw{c}{\mathcal{O}}{\psi}$ (\cref{subsec:twisted-vgp}).

\subsection{Jordan decoupling, Vandermonde rigidity, and Borel-independence}\label{subsec:jordan-collapse}

Form the locally closed partition $T = \bigsqcup_{(\jmath, \iota) \in 2^{\Jset(T)} \times I(T)} T_{\jmath, \iota}$ (cf.\ \cite[\S\S 2.3, 3.5]{Per}, which do not assume~$\star$). Here $\Jset(T)$ is the finite set of $G(\algk)$-conjugates $S' \subset T$ of a maximal torus $S \subset H$ (independent of $S$ and of size $\le |\Weyl{G}(T)|$ by maximal-torus conjugacy in $H$, $C_G(S)^\circ$, and $G$; \cite[Thm.~13.9 \& Thm.~17.10]{M} and \cite[Cor.~3.2.9]{Spr98}), with $T_\emptyset := (T \setminus \bigcup_{S' \in \Jset(T)} S')_{\red}$, $\dot{T}_\jmath := (\bigcap_{S' \in \jmath} S')_{\red}$, and $T_\jmath := (\dot{T}_\jmath \setminus \bigcup_{S'' \in \Jset(T) \setminus \jmath} S'')_{\red}$ ($\jmath \neq \emptyset$). The finite $F$-set $I(T)$ indexes $\{G_t := C_G(t)^\circ : t \in T(\algk)\}$ (writing $G_\iota$ for the subgroup indexed by $\iota \in I(T)$ and $F(\iota)$ for the index of $F(G_\iota)$), with $\dot{T}_\iota := (Z(G_\iota) \cap T)_{\red}$, nonempty $T_\iota := (\dot{T}_\iota \setminus \bigcup_{G_{\iota'} \supsetneq G_\iota} \dot{T}_{\iota'})_{\red}$ (containing every $t \in T(\algk)$ with $G_t = G_\iota$), $\dot{T}_{\jmath, \iota} := (\dot{T}_\jmath \cap \dot{T}_\iota)_{\red}$ ($\jmath \neq \emptyset$), and $T_{\jmath, \iota} := (T_\jmath \cap T_\iota)_{\red}$; for $\jmath \neq \emptyset$ with $T_{\jmath, \iota} \neq \emptyset$, put $\Xvar_{\jmath, \iota} := \Xvar^{\dot{T}_{\jmath, \iota}} = (\Xvar_s)_{\red}$ (independent of $s \in T_{\jmath, \iota}(\algk)$ by \cref{prop:centralizer-sphericity}(1)).

For any smooth affine $\Fq$-group $H_0$, $\Fq$-torus $\Atorz$, and $\Fq$-group homomorphism $\tau = (\tau_1, \tau_2) : H_0 \to \Ga \times \Atorz$, write $h = s_H u_H = u_H s_H \in H(\algk)$ ($s_H$ semisimple and $u_H$ unipotent \cite[Thm.~9.18]{M}) for the multiplicative Jordan decomposition. A $\Qlb$-local system $\mathcal{L}$ of rank~$1$ on a group scheme $J$ with multiplication $m_J : J \times J \to J$ is called \emph{multiplicative} if $m_J^*\mathcal{L} \cong \mathcal{L} \boxtimes \mathcal{L}$. On $\Atorz$ with multiplication $m_{\Ator} : \Ator \times \Ator \to \Ator$ and Lang isogeny $L_{\Ator} : \Ator \to \Ator$ ($z \mapsto z^{-1} F(z)$), any $\Fq$-Weil $\Qlb$-local system $(\mathscr{L}, \Phi_F)$ of rank~$1$ ($\Phi_F : F^*\mathscr{L}_{\algk} \isomto \mathscr{L}_{\algk}$, with iterate $\Phi_F^{(n)} := \Phi_F \circ F^*\Phi_F \circ \cdots \circ (F^{n-1})^*\Phi_F : (F^n)^*\mathscr{L}_{\algk} \isomto \mathscr{L}_{\algk}$) has trace functions $t_{\mathscr{L}, n}(x) := \Tr(\Phi_{F, x}^{(n)}, \mathscr{L}_x)$ for $x \in \Ator^{F^n}$ and $n \in \ZZpos$.

\begin{lemma}[Jordan decoupling and Lang--Kummer rigidification]\label{lem:jordan-kummer}
In the setup above:
\begin{enumerate}
\item Both components $\tau_i$ satisfy $\tau_i \circ \Int(x) = \tau_i$ for all $x \in H(\algk)$, and every diagonalizable closed subgroup scheme $D \subset H$ satisfies $\tau_1|_D = 0$ and $d\tau_1|_{\Lie(D)} = 0$ \textup{(}likewise over any algebraically closed field~$E$\textup{)}. Moreover, $s_H$ and $u_H$ lie in $H^{F^\nu}$ whenever $h \in H^{F^\nu}$, with $\tau_1(s_H) = 0$, $\tau_1(h) = \tau_1(u_H)$, $\tau_2(u_H) = 1$, and $\tau_2(h) = \tau_2(s_H)$.
\item For any $\Fq$-Weil $\Qlb$-local system $(\mathscr{L}, \Phi_F)$ of rank~$1$ on $\Atorz$ with $m_{\Ator}^*\mathscr{L}_{\algk} \cong \mathscr{L}_{\algk} \boxtimes \mathscr{L}_{\algk}$, we have $L_{\Ator}^*\mathscr{L}_{\algk} \cong \Qlb$ and $\mathscr{L}_{\algk}^{\otimes |\Ator^F|} \cong \Qlb$; moreover, $t_{\mathscr{L}, n}$ is a group homomorphism across all $n \in \ZZpos$ if and only if $\Phi_{F, 1} = \id_{\mathscr{L}_1}$, in which case $t_{\mathscr{L}, n} = t_{\mathscr{L}, 1} \circ \Norm^n$, and every character $\theta^1 : \Ator^F \to \Qlb^\times$ arises as $t_{\Lsheaf{\theta}, 1}$ for a rigidified multiplicative $\Lsheaf{\theta}$ \textup{(}unique up to unique rigidified isomorphism, obeying $\theta^n = \theta^1 \circ \Norm^n$\textup{)}. Consequently, $\Lsheaf{\phi}$ is weight-$0$ multiplicative with $\phi_{[\nu]}(h)^{-1} = \psi_{[\nu]}(-\tau_1(u_H)) \, \theta^1(\Norm^\nu(\tau_2(s_H)))^{-1}$ on $H^{F^\nu}$.
\end{enumerate}
\end{lemma}

\begin{proof}
(1) Commutativity of $\Ga$ and $\Ator$ gives $\tau_i \circ \Int(x) = \tau_i$ by Yoneda's lemma (over $\algk$, or any algebraically closed field~$E$). For diagonalizable $D \subset H$ ($\algk[D] = \bigoplus_{\lambda \in X^*(D)} \algk \cdot \lambda$), writing $(\tau_1|_D)^*(t) = \sum_\lambda c_\lambda \lambda$ forces $\sum_\lambda c_\lambda(\lambda \otimes \lambda) = \sum_\lambda c_\lambda(\lambda \otimes 1 + 1 \otimes \lambda)$. Linear independence of characters \cite[Prop.~4.23, Cor.~4.24, Ex.~12.2, Lem.~12.4, \& Thm.~12.8]{M} gives $c_\lambda = 0$ for $\lambda \neq 1$ and $c_1 = c_1 + c_1$, so $c_1 = 0$, $\tau_1|_D = 0$, and $d\tau_1|_{\Lie(D)} = 0$, while $D = \algclos{\langle s_H \rangle}$ \cite[Thm.~1.45, Cor.~4.10, Thm.~9.18, \& Thm.~12.9(c)]{M} gives $\tau_1(s_H) = 0$. Embedding $H \Inj \GL_N$ \cite[Cor.~4.10]{M} gives $u_H^{p^e} = 1$ ($p^e \ge N$), hence $\tau_2(u_H)^{p^e} = 1$ and $\tau_2(u_H) = 1$ since $\Ator(\algk)$ is $p$-torsion-free \cite[Rem.~12.5]{M}, with $F^\nu$-rationality by \cite[Thm.~9.18]{M}.

(2) By Lang's theorem (\cite[Prop.~1.16]{DL}, \cite[Sommes trig., \S\S 1.4--1.8]{SGA45}, and \cite[Thm.~4.4.17]{Spr98}), the homomorphism $L_{\Ator}$ ($d L_{\Ator}|_1 = -\id_{\Lie(\Ator)}$) is a finite \'etale $\Ator^F$-Galois cover. Fixing a trivialization $\epsilon : \mathscr{L}_1 \isomto \Qlb$ specifies $\mu_{\mathscr{L}} : m_{\Ator}^*\mathscr{L}_{\algk} \isomto \mathscr{L}_{\algk} \boxtimes \mathscr{L}_{\algk}$ at $(1, 1) \in \Ator^2$. Pulling $\mu_{\mathscr{L}}$ back along $(\id_{\Ator}, L_{\Ator})$ ($m_{\Ator} \circ (\id_{\Ator}, L_{\Ator}) = F$) gives $\epsilon$-dependent isomorphisms $F^*\mathscr{L}_{\algk} \cong \mathscr{L}_{\algk} \otimes_{\Qlb} L_{\Ator}^*\mathscr{L}_{\algk}$ and, via $\Phi_F$, $\tau_{\mathscr{L}} : L_{\Ator}^*\mathscr{L}_{\algk} \isomto \Qlb$, whence $\mathscr{L}_{\algk}^{\otimes |\Ator^F|} \cong \Qlb$. For $\alpha := t_{\mathscr{L}, 1}(1) \in \Qlb^\times$, comparing at $(1, 1)$ on the connected variety $\Ator^2$ shows that $\mu_{\mathscr{L}}$ intertwines $m_{\Ator}^*(\Phi_F)$ with $\alpha^{-1}(\Phi_F \boxtimes \Phi_F)$, so $t_{\mathscr{L}, n}(1) = \alpha^n$ and $t_{\mathscr{L}, n}(xy) = \alpha^{-n} t_{\mathscr{L}, n}(x) t_{\mathscr{L}, n}(y)$, which is a group homomorphism across $n \in \ZZpos$ if and only if $\alpha = 1$. At $\alpha = 1$, agreement at $1 \in \Ator^F$ shows that $\tau_{\mathscr{L}}$ intertwines $L_{\Ator}^*(\Phi_F)$ with $\id_{\Qlb}$ (so $\tau_{\mathscr{L}, z} \circ \Phi_{F, L_{\Ator}(z)} = \tau_{\mathscr{L}, F(z)}$ on $\Ator(\algk)$), and evaluating at $L_{\Ator}(z) = a \in \Ator^F$ gives $\tau_{\mathscr{L}, z a} = t_{\mathscr{L}, 1}(a)\tau_{\mathscr{L}, z}$ across the connected torus $\Ator$. For $x = L_{\Ator}(z) \in \Ator^{F^n}$, the identity $F^n(z) = z \cdot \Norm^n(x)$ ($\Norm^n(x) \in \Ator^F$) then yields $t_{\mathscr{L}, n}(x) = t_{\mathscr{L}, 1}(\Norm^n(x))$. Conversely, pushing $L_{\Ator}$ out along $(\theta^1)^{-1}$ for any character $\theta^1 : \Ator^F \to \Qlb^\times$ constructs $(\Lsheaf{\theta}, \Phi_F)$ uniquely up to unique rigidified isomorphism \cite[Sommes trig., 1.2, Def.~1.7, \& 1.8]{SGA45}, yielding $\theta^n = \theta^1 \circ \Norm^n$, weight-$0$ purity (as $\theta^n(\Ator^{F^n}) \subset \mun{|\Ator^F|}(\Qlb)$ and $\psi_{[\nu]}(\Fqn{\nu}) \subset \mun{p}(\Qlb)$), and the formula for $\phi_{[\nu]}(h)^{-1}$ via~(1).
\end{proof}

For $d \in \ZZpos$, consider a sequence $P : \Pprog{d} \to \ZZ$, a \emph{rational-exponential quotient} $A(k)/B(k) := (\sum_{i=1}^r a_i \alpha_i^k)/(\sum_{j=1}^s b_j \beta_j^k)$ ($k \in \NN$, $r, s \in \ZZpos$, $a_i, b_j \in \Qlb$, $\alpha_i, \beta_j \in \Qlb^\times$, and $B(k) \neq 0$), and $L \in \CC$.

\begin{lemma}[Vandermonde rigidity]\label{lem:vandermonde-rigidity}
In the setup above, if $P(1 + kd) = A(k)/B(k)$ for all $k \in \NN$ and $L = \lim_{k \to \infty} \iota_{\CC}(P(1 + kd)) \in \CC$ exists, then $L \in \ZZ$ and $P(1 + kd) = L$ for all $k \in \NN$ \textup{(}in particular, $P(1) = L$\textup{)}.
\end{lemma}

\begin{proof}
Discreteness of $\ZZ \subset \CC$ forces $L \in \ZZ$ and yields $k_0 \in \NN$ with $P(1 + kd) = L$ for all $k \ge k_0$. Grouping $A(k) - L B(k) = \sum_{m=1}^M c_m \mu_m^k$ by pairwise distinct bases $\mu_m \in \Qlb^\times$, the homogeneous system $\sum_{m=1}^M (c_m \mu_m^{k_0}) \mu_m^n = 0$ ($0 \le n < M$) has Vandermonde determinant $\prod_{m < m'} (\mu_{m'} - \mu_m) \neq 0$, forcing $c_m = 0$ for all $m$ and $P(1 + kd) = L$ for all $k \in \NN$.
\end{proof}

Over an algebraically closed field $E$ ($\charf E \ge 0$), consider an exact sequence $1 \to M_u \to M \xrightarrow{q} D \to 1$ of smooth affine group schemes of finite type with unipotent $M_u$ and diagonalizable $D$, together with homomorphic splittings $s : D \to M$ ($q \circ s = \id_D$).

\begin{lemma}[Characteristic-free section existence and conjugacy]\label{lem:diag-unip-conjugacy}
In the setting above, $q : M \Surj D$ admits a splitting homomorphism $s : D \to M$, unique up to $\Int(M_u(E))$-conjugacy.
\end{lemma}

\begin{proof}
By \cite[Prop.~1.34, Prop.~1.52, Prop.~1.90, Prop.~2.37, Prop.~5.58, Prop.~14.14, Cor.~14.15, Cor.~14.55, \& 14.63]{M} and \cite[Exp.~XVII, Cor.~4.1.3]{SGA3}, the identity component $M_u^\circ$ is smooth, connected, split, and characteristic in $M_u$ (hence normal in $M$), while $P := M_u / M_u^\circ$ is finite \'etale ($P(E) = \{1\}$ if $\charf E = 0$, and a finite group of order $(\charf E)^r$ ($r \in \NN$) if $\charf E > 0$). Put $p_0 : M \Surj \overline{M} := M / M_u^\circ$ with $\bar{q} : \overline{M} \Surj D$, $\Delta := D / D^\circ$, and component projections $\pi_{\overline{M}} : \overline{M} \Surj \overline{M} / \overline{M}^\circ$ and $\pi_D : D \Surj \Delta$ \cite[Prop.~1.34, Thm.~5.13, Thm.~5.14, Cor.~5.26, Thm.~5.39, \& Prop.~5.58]{M}. Openness of $\overline{M}^\circ \subset \overline{M}$ \cite[Prop.~1.31(a), Prop.~1.34, \& Prop.~1.52]{M} makes $P_0 := P \cap \overline{M}^\circ$ finite \'etale with $\bar{q}(\overline{M}^\circ) = D^\circ$ \cite[Cor.~1.35, Prop.~5.23, \& Thm.~5.39]{M}. Since $D^\circ$ is commutative, connectedness of $\overline{M}^\circ \times \overline{M}^\circ$ kills the commutator map into $P_0$, so $\overline{M}^\circ$ is commutative with $R_u(\overline{M}^\circ) \subset P_0^\circ = \{1\}$ \cite[Cor.~14.7, Cor.~14.17, \& Thm.~16.33]{M} and is therefore a torus. Because $P(E) = \{1\}$ when $\charf E = 0$ and $\overline{M}^\circ(E)$ has no $(\charf E)$-torsion when $\charf E > 0$ \cite[Prop.~12.3 \& Rem.~12.5]{M}, we obtain $P_0 = \{1\}$ \cite[Prop.~1.26 \& Cor.~1.44]{M}, together with canonical isomorphisms $\bar{q}|_{\overline{M}^\circ} : \overline{M}^\circ \isomto D^\circ$ and $(\bar{q}, \pi_{\overline{M}}) : \overline{M} \isomto D \times_\Delta (\overline{M} / \overline{M}^\circ)$ \cite[Prop.~5.25 \& Thm.~5.39]{M}. Thus splittings of $\bar{q}$ up to $\Int(P(E))$-conjugacy match those of $1 \to P(E) \to (\overline{M} / \overline{M}^\circ)(E) \to \Delta(E) \to 1$; as smoothness of $D$ gives $\gcd(|P(E)|, |\Delta(E)|) = 1$ \cite[Rem.~12.5 \& Thm.~12.9(c)]{M}, averaging over $\Delta(E)$ along the upper central series of $P(E)$ kills $H^2$ and $H^1$, splitting $\bar{q}$ uniquely up to $\Int(P(E))$-conjugacy. Pulling $p_0$ back along a splitting $\bar{s} : D \to \overline{M}$ yields $1 \to M_u^\circ \to M' \to D \to 1$, which splits uniquely up to $\Int(M_u^\circ(E))$-conjugacy by \cite[Exp.~XVII, Thm.~5.1.1]{SGA3}. For any two splittings $s_1, s_2 : D \to M$, lifting an $\Int(P(E))$-conjugation between $p_0 \circ s_1$ and $p_0 \circ s_2$ along $M_u(E) \Surj P(E)$ to $u_1 \in M_u(E)$ places $s_1$ and $\Int(u_1) \circ s_2$ in $M'$ and gives $\Int(M_u(E))$-conjugacy.
\end{proof}

For a smooth closed subgroup scheme $D \subset T \subset G$, put $G_D := C_G(D)^\circ$ and $\mathfrak{g}_D := \Lie(G_D) = \mathfrak{g}^{\Ad(D)}$, write $\Xvar^D \subset \Xvar$ for the $D$-fixed subscheme, and for $\bar{x} = xH \in \Xvar^D(\algk)$ ($\mathfrak{h}_x := \Lie(H_x)$) set $M_x := G_D \cap H_x$ and $\mathfrak{m}_x := \Lie(M_x)$ with orbit map $G_D / M_x \to \Xvar^D$ ($g M_x \mapsto g \cdot \bar{x}$). Fix Borel subgroups $B_D \subset G_D$ and $B_T = T \ltimes U_T \subset G$, a maximal torus $S_g \subset R_g^\circ$ ($g \in G(\algk)$), and $B_c := B_T \cap G_c = T \ltimes (U_T \cap G_c)$ for a smooth closed coset $c = s_0 \cdot T_c \subset T$ (so $\redquot{B_c} = \redquot{T}|_{B_c} : B_c \Surj T$ once $B_c$ is a Borel subgroup of $G_c$, with $R_y^c = (B_c \cap M_y)_{\red}$ for $y \in \Xvar^c(\algk)$).

\begin{proposition}[Centralizer sphericity and torus sandwich]\label{prop:centralizer-sphericity}
In the setup above:
\begin{enumerate}
\item The centralizer $G_D$ is connected and reductive; for $\bar{x} = xH \in \Xvar^D(\algk)$, the stabilizer $M_x$ is smooth with $\mathfrak{m}_x = \mathfrak{g}_D \cap \mathfrak{h}_x$, and the orbit map $G_D / M_x \Inj \Xvar^D$ is open and closed, giving $\Xvar^D = \bigsqcup_{\mathcal{O}' \in \pi_0(\Xvar^D)} \mathcal{O}'$. For $(\jmath, \iota) \in (2^{\Jset(T)} \setminus \{\emptyset\}) \times I(T)$ with $T_{\jmath, \iota} \neq \emptyset$, any $C \in \Irr(T_{\jmath, \iota})$, and any $s_0 \in C(\algk)$, the closure $c = \algclos{C} = s_0 \cdot T_c$ \textup{(}$T_c = \dot{T}_{\jmath, \iota}^\circ = \Stab_T(c)^\circ$\textup{)} is a connected component of the smooth diagonalizable group $\dot{T}_{\jmath, \iota}$ containing $C = c \cap T_{\jmath, \iota}$ densely, with $G_c = G_\iota$, $\Xvar^c = \Xvar_{\jmath, \iota}$, and $T_c \subset Z(G_\iota)^\circ \cap M_y^\circ$ for $y \in \Xvar^c(\algk)$.
\item Every Borel subgroup $B_D \subset G_D$ extends to a Borel subgroup $B \subset G$; for any Borel subgroup $B \supset B_D$, we have $B \cap C_G(D) = B \cap G_D = B_D$ scheme-theoretically and an injection $B_D(\algk) \backslash \Xvar^D(\algk) \Inj B(\algk) \backslash \Xvar(\algk)$, so every $\mathcal{O}' \in \pi_0(\Xvar^D)$ is $G_D$-spherical.
\item For $g \in G(\algk)$, the groups $R_g$, $D_{T, g}$, and $U_g$ are smooth with an exact sequence $1 \to U_g \to R_g \to D_{T, g} \to 1$, a canonical isomorphism $R_g / U_g \isomto D_{T, g}$, a decomposition $R_g^\circ = S_g \ltimes U_g^\circ$ \textup{(}with $S_g$-dependent isomorphism $\redquot{T}|_{S_g} : S_g \isomto D_{T, g}^\circ$ and $U_g^\circ = R_u(R_g^\circ)$\textup{)}, the invariance $D_{T, b g h} = D_{T, g}$ for $b \in B_T(\algk)$ and $h \in H(\algk)$, and $|\bigcup_{w = B_T(\algk) g H(\algk)} \Irr(D_{T, g})| < \infty$. For any smooth closed coset $c \subset T$ and $y = gH \in \Xvar^c(\algk)$, the intersection $B_c = B_T \cap G_c$ is a Borel subgroup of $G_c$ obeying
\begin{equation}\label{eq:torus-sandwich-tw}
T_c \subset D_{T, g}^\circ = \redquot{T}\bigl(C_{R_g^\circ}(D_c)^\circ\bigr) \subset \redquot{B_c}(R_y^c)^\circ.
\end{equation}
\end{enumerate}
Assertions~\textup{(1)}--\textup{(3)} hold likewise over any algebraically closed field $E$ of characteristic $\ge 0$ \textup{(}for any connected reductive $E$-group $G$, smooth connected spherical $H \subset G$, and maximal torus $T \subset G$\textup{)}.
\end{proposition}

\begin{proof}
(1) By \cite[Prop.~10.34, Thm.~12.9(c), Thm.~12.12, Thm.~13.1, \& Thm.~13.9]{M}, the schemes $G_D$ and $\Xvar^D$ are smooth with $\mathfrak{g}_D = \mathfrak{t} \oplus \bigoplus_{\alpha|_D = 1} \mathfrak{g}_\alpha$; a nontrivial $R_u(G_D)$ would contain some root group $U_\alpha$ while $U_{-\alpha} \subset G_D$ \cite[Thm.~21.11 \& Thm.~21.68]{M}, so $G_D$ is reductive. Openness of $M_x \subset C_{H_x}(D)$ gives a canonical isomorphism $\mathfrak{g}_D / \mathfrak{m}_x \isomto T_{\bar{x}}(\Xvar^D)$, making $G_D / M_x \Inj \Xvar^D$ \cite[Prop.~7.17]{M} \'etale and open \cite[Thm.~17.9.1 \& Cor.~17.11.2]{EGA4}; since the connected group $G_D$ partitions $\Xvar^D$ into pairwise disjoint open connected orbits, each orbit is also closed, giving $\Xvar^D = \bigsqcup_{\mathcal{O}' \in \pi_0(\Xvar^D)} \mathcal{O}'$. Finally, for $s \in T_{\jmath, \iota}(\algk)$ and $xH \in \Xvar_s(\algk)$, placing the semisimple element $x^{-1} s x \in H(\algk)$ in a maximal torus $h S h^{-1} \subset H$ and conjugating $(xh) S (xh)^{-1} \subset G_s = G_\iota$ into $T$ inside $G_\iota(\algk)$ \cite[Thm.~17.10 \& Cor.~17.36]{M} yields $s \in S' \in \jmath$, so $\dot{T}_{\jmath, \iota} \subset S' \cap Z(G_\iota)$ lies in $(xh) S (xh)^{-1} \subset H_x$ and $(\Xvar_s)_{\red} = \Xvar^{\dot{T}_{\jmath, \iota}} = \Xvar_{\jmath, \iota}$. Since $T_{\jmath, \iota}$ is open in the smooth diagonalizable group $\dot{T}_{\jmath, \iota}$ \cite[Cor.~1.35, Cor.~1.39, \& Thm.~12.9(c)]{M}, the closure $c := \algclos{C} = s_0 \cdot T_c$ is a connected component of $\dot{T}_{\jmath, \iota}$ containing $C = c \cap T_{\jmath, \iota}$ as an open dense subscheme, and $\Xvar^{\dot{T}_{\jmath, \iota}} \subset \Xvar^c \subset (\Xvar_s)_{\red} = \Xvar^{\dot{T}_{\jmath, \iota}}$ ($s \in C(\algk)$) gives $G_c = G_\iota$, $\Xvar^c = \Xvar_{\jmath, \iota}$, and $T_c \subset Z(G_\iota)^\circ \cap M_y^\circ$.

(2) Choosing a maximal torus $T'_1 \subset B_D$ ($D \subset T'_1$ \cite[Thm.~17.10 \& Cor.~17.84]{M}), a $\Phi(B_D, T'_1)$-positive cocharacter $\lambda_0 \in X_*(T'_1)$, a $\Phi(G, T'_1)$-regular cocharacter $\mu \in X_*(T'_1)$, and $m \in \ZZpos$ sufficiently large (so $m\pair{\beta}{\lambda_0} + \pair{\beta}{\mu} \neq 0$ on $\Phi(G, T'_1)$ and $> 0$ on $\Phi(B_D, T'_1)$) produces a Borel subgroup $B'_0 := P_G(m\lambda_0 + \mu) \supset B_D$ \cite[Thm.~13.33 \& Prop.~21.29]{M}. For any Borel subgroup $B \supset B_D$ (choosing $T'_1 \subset B_D \subset B$), taking scheme-theoretic $D$-centralizers on $B = T'_1 \ltimes \prod_{\beta \in \Phi(B, T'_1)} U_\beta$ \cite[Thm.~13.1, Thm.~21.11, \& Thm.~21.68]{M} retains $T'_1$ and those root groups with $\beta \in \Phi(B, T'_1) \cap \Phi(G_D, T'_1) = \Phi(B_D, T'_1)$, proving $B \cap C_G(D) = B \cap G_D = B_D$ \cite[Thm.~21.32]{M}. For $y_0 = z_0 H$ and $y_1 = b \cdot y_0 \in \Xvar^D(\algk)$ ($b \in B(\algk)$), the reduced group $M := ((B \cap H_{z_0}) \cap \redquot{B}^{-1}(D))_{\red}$ is split over~$D$ by $\id_D : D \Inj M$, so its direct-factor kernel $M \cap R_u(B)$ is smooth; applying \cref{lem:diag-unip-conjugacy} to $\id_D$ and $\Int(b^{-1})|_D$ in $M$ gives $u_0 \in (B \cap H_{z_0} \cap R_u(B))(\algk)$ with $b u_0^{-1} \in B_D(\algk)$, $y_1 = (b u_0^{-1}) \cdot y_0$, and $|B_D(\algk) \backslash \mathcal{O}'(\algk)| \le |B(\algk) \backslash \Xvar(\algk)| < \infty$ \cite[Cor.~2.6]{K}.

(3) Borel's theorem \cite[Cor.~1.39, Thm.~16.26(a), \& Thm.~16.33]{M} gives $R_g^\circ = S_g \ltimes U_g^\circ$. Conjugating $S_g$ into $T$ by an element of $U_T(\algk)$ \cite[Thm.~16.27(b)]{M} shows that $\redquot{T}|_{S_g} : S_g \isomto D_{T, g}^\circ$ is an isomorphism with injective differential, so $R_g \cap U_T = \ker(\redquot{T}|_{R_g})$ has $\Lie(R_g \cap U_T) = \Lie(U_g^\circ)$ and is smooth (hence equals $U_g$) \cite[Prop.~1.28, 10.14, \& Prop.~10.15]{M}, yielding the canonical isomorphism $R_g / U_g \isomto D_{T, g}$ \cite[Cor.~5.26 \& Thm.~5.39]{M}, $D_{T, b g h} = D_{T, g}$, and finiteness \cite[Cor.~2.6]{K}. Intersecting $\Phi(B_T, T) \cap \Phi(G_c, T)$ shows that $B_c = B_T \cap G_c$ is a Borel subgroup of $G_c$ \cite[Thm.~21.32 \& Thm.~21.68]{M}, and exact $D_c$-invariants \cite[Prop.~10.15, Prop.~10.34, Thm.~12.12, \& Thm.~13.9]{M} on $0 \to \Lie(U_g^\circ) \to \Lie(R_g^\circ) \to \Lie(D_{T, g}^\circ) \to 0$ give $\redquot{T}(C_{R_g^\circ}(D_c)^\circ) = D_{T, g}^\circ$ and \eqref{eq:torus-sandwich-tw}.
\end{proof}

Write $\pi_H : G \Surj \Xvar = G/H$, and for smooth closed diagonalizable $D \subset T$ and $\mathcal{O}' \in \pi_0(\Xvar^D)$ (such as $D = D_c$ for a smooth closed coset $c \subset T$), set $\mathcal{G}_{\mathcal{M}_{\mathcal{O}'}} := \{(g, y) \in G_D \times \mathcal{O}' : g \in M_y\}$ and $\mathcal{M}_{\mathcal{O}'} := \{(X, y) \in \mathfrak{g}_D \times \mathcal{O}' : X \in \mathfrak{m}_y\}$ with $d\tilde{\tau}_{1, \mathcal{O}'} : \mathcal{M}_{\mathcal{O}'} \to \Aff^1$ acting on $\mathfrak{m}_y$ via $d\tau_{1, y}$. Writing $2^{\Jset(T), F} := (2^{\Jset(T)})^F$ for the set of $F$-stable subsets of $\Jset(T)$, put $\Iset_0 := \{(\jmath, \iota) \in (2^{\Jset(T), F} \setminus \{\emptyset\}) \times I(T)^F : T_{\jmath, \iota} \neq \emptyset\}$; for $(\jmath, \iota) \in \Iset_0$, the smooth diagonalizable closure $D_{\jmath, \iota} := \algclos{\langle T_{\jmath, \iota} \rangle} \subset \dot{T}_{\jmath, \iota}$ \cite[Thm.~1.45, Def.~1.48, \& Thm.~12.9(c)]{M} satisfies $G_{D_{\jmath, \iota}} = G_\iota$ and $\Xvar^{D_{\jmath, \iota}} = \Xvar_{\jmath, \iota} = \Xvar^c$ for any $C \in \Irr(T_{\jmath, \iota})$ with $c = \algclos{C}$ (\cref{prop:centralizer-sphericity}(1)). For $\mathcal{O}' \in \pi_0(\Xvar_{\jmath, \iota})^F$ and $\nu \in \Pprog{d_T}$, set
\[
\begin{aligned}
T_{\jmath, \iota, \mathcal{O}'}(\nu) &:= \sum_{s \in T_{\jmath, \iota}^{F^\nu}} (\chi \circ \Norm^\nu)(s) \, \theta^\nu\bigl(\tau_{2, \mathcal{O}'}(s)\bigr)^{-1}, \\
S_{\mathcal{O}', T, \psi}(\nu) &:= \frac{1}{|G_\iota^{F^\nu}|} \sum_{y \in (\mathcal{O}')^{F^\nu}} \sum_{u \in (\Unip_{G_\iota} \cap M_y)^{F^\nu}} \Green{T}{G_\iota}{\nu}(u) \, \psi_{[\nu]}\bigl(-\tau_{1, y}(u)\bigr)
\end{aligned}
\]
(with $S_{\mathcal{O}', T, \psi}(\nu)$ likewise defined for any $F$-stable $(c, \mathcal{O}')$ with $G_c = G_\iota$).

\begin{proposition}[Twisted transporter collapse and $\Fq$-descent]\label{prop:collapse-transporter-tw}
\leavevmode
\begin{enumerate}
\item For smooth closed diagonalizable $D \subset T$ and $\mathcal{O}' \in \pi_0(\Xvar^D)$, the homomorphism $\tau_{2, \mathcal{O}'} : D \to \Ator$ of \cref{def:omega-twisted}(2) is independent of $x_0 H \in \mathcal{O}'(\algk)$ \textup{(}descending canonically to $\Fq$ when $(D, \mathcal{O}')$ is $F$-stable\textup{)}. Likewise, the map $(m, x) \mapsto \tau_1(x^{-1} m x)$ descends along $\pi_H^{-1}(\mathcal{O}') \to \mathcal{O}'$ to a canonical $G_D$-invariant morphism $\tilde{\tau}_{1, \mathcal{O}'} : \mathcal{G}_{\mathcal{M}_{\mathcal{O}'}} \to \Ga$ \textup{(}specializing to $D = D_c$ in \cref{def:omega-twisted}(3)\textup{)}, whose differential $d\tilde{\tau}_{1, \mathcal{O}'}$ obeys $d\tau_{1, g \cdot y}(\Ad(g)X) = d\tau_{1, y}(X)$ \textup{(}$g \in G_D(\algk)$, $y \in \mathcal{O}'(\algk)$, and $X \in \mathfrak{m}_y$\textup{)}, $d\tau_{1, y}([\mathfrak{m}_y, \mathfrak{m}_y]) = 0$, and $d\tau_{1, y}|_{\Lie(D')} = 0$ for diagonalizable $D' \subset M_y$, descending canonically to $\Fq$ when $(D, \mathcal{O}')$ is $F$-stable---and endowing $\bigsqcup_{(c, \mathcal{O}') \in \mathscr{C}} \Ttw{d\tau_1}{\mathcal{O}'}$ \textup{(}and $\bigsqcup_{(c, \mathcal{O}) \in \mathscr{C}} \Mfibtw{T}{\mathcal{O}}{d\tau_1}$ when $\mathscr{C} \subset \Omegamax$\textup{)} with canonical $\Fq$-structures across any finite $F$-stable set $\mathscr{C}$ of smooth closed coset pairs $(c, \mathcal{O}')$ \textup{(}$\mathcal{O}' \in \pi_0(\Xvar^c)$, with the geometric assertions holding over any algebraically closed field~$E$\textup{)}.
\item We have $\Perfn(\nu, T, \chi, \phi) \in \ZZ$ for all $\nu \in \ZZpos$, and for all $\nu \in \Pprog{d_T}$,
\begin{equation}\label{eq:collapsed-period-tw}
\Perfn(\nu, T, \chi, \phi) = \sum_{(\jmath, \iota) \in \Iset_0} \sum_{\mathcal{O}' \in \pi_0(\Xvar_{\jmath, \iota})^F} T_{\jmath, \iota, \mathcal{O}'}(\nu) \, S_{\mathcal{O}', T, \psi}(\nu).
\end{equation}
For every multiple $d \in \ZZpos$ of $d_T |T^F|$, $(\jmath, \iota) \in \Iset_0$, and $\mathcal{O}' \in \pi_0(\Xvar_{\jmath, \iota})^F$, we have
\[
\lim_{\Pprog{d} \ni \nu \to \infty} q^{-\nu \dim T_{\jmath, \iota}} T_{\jmath, \iota, \mathcal{O}'}(\nu) = \sum_{C \in \Irr(T_{\jmath, \iota})^F} t_{\algclos{C}, \mathcal{O}', \chi, \theta}
\]
\textup{(}with $T_{\jmath, \iota, \mathcal{O}'}(1 + kd) = 0$ for all $k \in \NN$ if $\Irr(T_{\jmath, \iota})^F = \emptyset$\textup{)}, and $k \mapsto \Perfn(1 + kd, T, \chi, \phi)$ \textup{(}$k \in \NN$\textup{)} is a rational-exponential quotient as in \cref{lem:vandermonde-rigidity}.
\end{enumerate}
\end{proposition}

\begin{proof}
(1) By \cref{prop:centralizer-sphericity}(1), the group $M_y$ is smooth and the connected group $G_D$ acts transitively on $\mathcal{O}' \in \pi_0(\Xvar^D)$; for $x = g x_0 h_0$ ($g \in G_D(\algk)$ and $h_0 \in H(\algk)$), the group $G_D$ centralizes $D$ and \cref{lem:jordan-kummer}(1) gives $\tau_2(x^{-1} s x) = \tau_2(x_0^{-1} s x_0)$ (when $(D, \mathcal{O}')$ is $F$-stable, Lang's theorem \cite[Thm.~4.4.17]{Spr98} on $G_D$ and $H$ lifts $(\mathcal{O}')^F \neq \emptyset$ to $x_0 \in G^F$, descending $\tau_{2, \mathcal{O}'}$ to $\Fq$), while flat descent (\cite[Prop.~5.22, Prop.~5.25, \& Prop.~7.15]{M} and \cite[Cor.~2.2.8 \& Cor.~17.16.3(ii)]{EGA4}) along $\pi_H^{-1}(\mathcal{O}') \to \mathcal{O}'$ on $\mathcal{O}' \in \pi_0(\Xvar^D)$ produces $\tilde{\tau}_{1, \mathcal{O}'} : \mathcal{G}_{\mathcal{M}_{\mathcal{O}'}} \to \Ga$ and $d\tilde{\tau}_{1, \mathcal{O}'} : \mathcal{M}_{\mathcal{O}'} \to \Aff^1$ (with $d\tau_{1, y}([\mathfrak{m}_y, \mathfrak{m}_y]) = 0$ by $\Ad(M_y)$-invariance and $d\tau_{1, y}|_{\Lie(D')} = 0$ by \cref{lem:jordan-kummer}(1)); moreover, $\Gal(\algk/\Fq)$-equivariance and geometric reducedness over perfect $\Fq$ (\cite[Prop.~11.2.8 \& Cor.~11.2.9]{Spr98} and \cite[Prop.~4.6.1]{EGA4}) descend $\tilde{\tau}_{1, \mathcal{O}'}$ and $d\tilde{\tau}_{1, \mathcal{O}'}$ to $\Fq$ for $F$-stable $(D, \mathcal{O}')$ and descend $\bigsqcup_{(c, \mathcal{O}') \in \mathscr{C}} \Ttw{d\tau_1}{\mathcal{O}'}$ (and $\bigsqcup_{(c, \mathcal{O}) \in \mathscr{C}} \Mfibtw{T}{\mathcal{O}}{d\tau_1}$ when $\mathscr{C} \subset \Omegamax$, mapping $\Mfibtw{T}{\mathcal{O}}{d\tau_1} \to \Mfibtw{T}{F(\mathcal{O})}{d\tau_1}$ under~$F$) to $\Fq$ across any finite $F$-stable set~$\mathscr{C}$.

(2) \emph{Step 1: Direct character unfolding.} By \cite[0.3, 1.20, \& Cor.~4.3]{DL} and \cref{lem:jordan-kummer}(2), we have $\Perfn(\nu, T, \chi, \phi) \in \ZZ$ for all $\nu \in \ZZpos$. Substituting \cite[Thm.~4.2 \& (4.2.1)]{DL} over $\Fqn{\nu}$ (with $x := g^{-1} \in G^{F^\nu}$, so $x^{-1} s u x \in H^{F^\nu}$ means $x \in \transp{su}{H}^{F^\nu}$, where $s = (su)_s$ and $u = (su)_u$ by \cite[Thm.~9.18 \& 9.21]{M}) gives
\[
\begin{aligned}
\Perfn(\nu, T, \chi, \phi) &= \frac{1}{|H^{F^\nu}|} \sum_{s \in T^{F^\nu}} \frac{(\chi \circ \Norm^\nu)(s)}{|G_s^{F^\nu}|} \\
&\quad \times \sum_{u \in \Unip_{G_s}^{F^\nu}} \Green{T}{G_s}{\nu}(u) \sum_{x \in \transp{su}{H}^{F^\nu}} \phi_{[\nu]}(x^{-1} s u x)^{-1}.
\end{aligned}
\]
If $\transp{su}{H}^{F^\nu} \neq \emptyset$ ($x \in \transp{su}{H}^{F^\nu}$), placing semisimple $x^{-1} s x \in H(\algk)$ in a maximal torus $h S h^{-1} \subset H$ and conjugating $(xh) S (xh)^{-1} \subset G_s$ into $T$ inside $G_s(\algk)$ \cite[Thm.~17.10 \& Cor.~17.36]{M} yields $s \in S' \in \Jset(T)$, so $T_\emptyset^{F^\nu}$ contributes~$0$. For $\nu \in \Pprog{d_T}$, divisibility of all $F$-orbit lengths on $\Jset(T)$, $I(T)$, and $\pi_0(\Xvar_{\jmath, \iota})$ by $d_T$ gives $F^\nu(\jmath, \iota) = F(\jmath, \iota)$ and $F^\nu(\mathcal{O}') = F(\mathcal{O}')$, so $T_{\jmath, \iota}^{F^\nu} = \emptyset$ unless $(\jmath, \iota) \in \Iset_0$ and $(\mathcal{O}')^{F^\nu} = \emptyset$ unless $\mathcal{O}' \in \pi_0(\Xvar_{\jmath, \iota})^F$. On $(\jmath, \iota) \in \Iset_0$, \cref{lem:jordan-kummer}(1) gives $\phi_{[\nu]}(x^{-1} s u x)^{-1} = \theta^\nu(\tau_{2, \mathcal{O}'}(s))^{-1} \psi_{[\nu]}(-\tau_{1, y}(u))$ at $y := xH \in (\mathcal{O}' \cap \Xvar_u)^{F^\nu}$ ($u \in (\Unip_{G_\iota} \cap M_y)^{F^\nu}$), and Lang's theorem \cite[Thm.~4.4.17]{Spr98} on the smooth $H$-torsor $\transp{su}{H} \to (\Xvar_{\jmath, \iota} \cap \Xvar_u)_{\red}$ cancels $|H^{F^\nu}|$, proving \eqref{eq:collapsed-period-tw}.

\emph{Step 2: Uniform period $d$ and rational-exponential form.} Let $d \in \ZZpos$ be any multiple of $d_T |T^F|$, so the inclusion $\Pprog{d} \subset \Pprog{d_T}$ keeps the finite index sets $\Iset_0$ and $\pi_0(\Xvar_{\jmath, \iota})^F$ in \eqref{eq:collapsed-period-tw} independent of $k \in \NN$. For $(\jmath, \iota) \in \Iset_0$ and $\mathcal{O}' \in \pi_0(\Xvar_{\jmath, \iota})^F$, if $\Irr(T_{\jmath, \iota})^F = \emptyset$, then $F^{1 + kd}$ permutes $\Irr(T_{\jmath, \iota}) = \pi_0(T_{\jmath, \iota})$ without fixed components, giving $T_{\jmath, \iota}^{F^{1 + kd}} = \emptyset$ and $T_{\jmath, \iota, \mathcal{O}'}(1 + kd) = 0$ for all $k \in \NN$. Assume now that $\Irr(T_{\jmath, \iota})^F \neq \emptyset$, and pick $C_0 \in \Irr(T_{\jmath, \iota})^F$ with closure $c = \algclos{C_0}$. Then $(c, \mathcal{O}')$ and $D_{\jmath, \iota}$ are $F$-stable with $G_c = G_\iota$ and $\Xvar^{D_{\jmath, \iota}} = \Xvar^c = \Xvar_{\jmath, \iota}$, so part~(1), Galois descent \cite[Prop.~11.2.8 \& Cor.~11.2.9]{Spr98}, and geometric reducedness over perfect $\Fq$ \cite[Prop.~4.6.1]{EGA4} descend $\tau_{2, \mathcal{O}'}|_{T_{\jmath, \iota}}$ and $\tilde{\tau}_{1, \mathcal{O}'} : \Unip_{\mathcal{M}_{\mathcal{O}'}} \to \Ga$ (with first projection $\pr_1 : \Unip_{\mathcal{M}_{\mathcal{O}'}} \to \Unip_{G_\iota}$) to $\Fq$. Let $\Qsheaf{T}{G_\iota} \in \Derived(\Unip_{G_\iota}, \Qlb)$ be Lusztig's $\Fq$-Green complex attached to $F$-stable $T \subset G_\iota$ via its regular semisimple finite \'etale $\Weyl{G_\iota}(T)$-cover over $\Fq$, equipped with geometric Frobenius pullback $F_T^*$ (\cite[1.8--1.9, Thm.~1.14, \& Prop.~8.15]{Lu2} and \cite[\S\S 1.1, 2.1, \& Thm.~2.3.1]{Lau89}). By \cite[Thm.~1.14 \& Prop.~8.15]{Lu2}, \cite[1.7, (1.7.1), 1.9, (1.9.1), 2.17, 2.18, Thm.~2.2, \& Thm.~7.4]{Sho1}, \cite[5.4 \& Thm.~5.5]{Sho2}, and \cite[\S\S 2.1, 2.3]{Geck20}, it satisfies $\Green{T}{G_\iota}{\nu}(u) = \Tr((F_T^*)^\nu, (\Qsheaf{T}{G_\iota})_u)$ for all $\nu \in \ZZpos$ and $u \in \Unip_{G_\iota}^{F^\nu}$. Let $\Lsheaf{\chi}$ on $T$ over $\Fq$ be the Lang--Kummer rank-$1$ local system of trace $\chi \circ \Norm^\nu$ \cite[Sommes trig., \S\S 1.4--1.8]{SGA45}. Applying Grothendieck's trace formula \cite[Rapport, Thm.~3.2]{SGA45} with geometric Frobenius pullback $(F^*)^{1 + kd} = F^* \circ ((F^*)^d)^k$ to $\RGaC(T_{\jmath, \iota}, \Lsheaf{\chi}|_{T_{\jmath, \iota}} \otimes_{\Qlb} \tau_{2, \mathcal{O}'}^*\Lsheaf{\theta^{-1}})$, $\RGaC(G_\iota, \Qlb)$, and $\RGaC(\Unip_{\mathcal{M}_{\mathcal{O}'}}, \pr_1^*\Qsheaf{T}{G_\iota} \otimes_{\Qlb} \tilde{\tau}_{1, \mathcal{O}'}^*\Lsheaf{\psi^{-1}})$ expresses $T_{\jmath, \iota, \mathcal{O}'}(1 + kd)$, $|G_\iota^{F^{1 + kd}}|$, and $|G_\iota^{F^{1 + kd}}| \, S_{\mathcal{O}', T, \psi}(1 + kd)$ across all $k \in \NN$ as finite $\Qlb$-linear combinations of $k$-th powers of nonzero eigenvalues of $(F^*)^d$ (since $0^{1 + kd} = 0$ for $1 + kd \ge 1$, only nonzero eigenvalues $\lambda$ of $F^*$ contribute $\lambda (\lambda^d)^k$). Because $1 \in G_\iota^{F^{1 + kd}}$, the product $B(k) := \prod_{\iota \in I(T)^F} |G_\iota^{F^{1 + kd}}|$ is a finite $\Qlb$-linear combination of $k$-th powers of elements of $\Qlb^\times$ satisfying $B(k) \ge 1$ for all $k \in \NN$; clearing denominators across \eqref{eq:collapsed-period-tw} then expresses $k \mapsto \Perfn(1 + kd, T, \chi, \phi)$ as a rational-exponential quotient $A(k)/B(k)$ for all $k \in \NN$.

\emph{Step 3: Toral asymptotic limit.} For each $C \in \Irr(T_{\jmath, \iota})^F$, set $c := \algclos{C} = s_0 \cdot T_c$ with $s_0 \in c^F \subset T^F$ and open dense $C \subset c$ (\cref{prop:centralizer-sphericity}(1)). Since $|T^F| \mid d$, every $\nu = 1 + kd \in \Pprog{d}$ satisfies $s_0^\nu = s_0$ and hence $\Norm^\nu(s_0 t) = s_0 \Norm^\nu(t)$ for $t \in T_c^{F^\nu}$. Combining $\dim(c \setminus C)_{\red} < \dim c = \dim T_{\jmath, \iota}$ \cite[Chap.~0, Prop.~14.2.2(ii)]{EGA4}, the identity $\theta^\nu \circ \tau_{2, \mathcal{O}'} = \theta^1 \circ \tau_{2, \mathcal{O}'} \circ \Norm^\nu$ (\cref{lem:jordan-kummer}(2)), and surjectivity of $\Norm^\nu : T_c^{F^\nu} \Surj T_c^F$ \cite[Thm.~4.4.17]{Spr98} yields the displayed toral limit.
\end{proof}

Writing $\dim B_\iota := \dim G_\iota - \dim \Bflag_{G_\iota}$ for $\iota \in I(T)$ (equal to $\dim B_c$ when $G_c = G_\iota$), for a smooth closed coset $c \subset T$, an orbit $\mathcal{O}' \in \pi_0(\Xvar^c)$, and a Borel subgroup $B_c = T' \ltimes U_c \subset G_c$, define $r(\mathcal{O}') := \min_{y \in \mathcal{O}'(\algk)} \dim \redquot{B_c}(R_y^c)$.

\begin{lemma}[Rank bound, sub-maximal vanishing, and Demazure identity]\label{lem:demazure-rank-equality}
In the setup above, for $y_{\gen} \in \mathcal{V}_{\open}(\algk)$, we have $r(\mathcal{O}') = \dim \redquot{B_c}(R_{y_{\gen}}^c) \ge \dim c$, $\dim \mathcal{O}' = \dim B_c - r(\mathcal{O}') - \dim U_{y_{\gen}}^c \le \dim B_c - r(\mathcal{O}') \le \dim B_c - \dim c$, $\dim \Wgp{\mathcal{O}'} = \dim G_c - r(\mathcal{O}')$, and $r(\mathcal{O}') = \dim c \iff \dim \mathcal{O}' = \dim B_c - \dim c$ \textup{(}over any algebraically closed field~$E$\textup{)}. If $(\jmath, \iota) \in \Iset_0$ and $\mathcal{O}' \in \pi_0(\Xvar_{\jmath, \iota})^F$ satisfy $\dim \mathcal{O}' < \dim B_\iota - \dim T_{\jmath, \iota}$, then $\lim_{\Pprog{d_T} \ni \nu \to \infty} q^{\nu \dim T_{\jmath, \iota}} S_{\mathcal{O}', T, \psi}(\nu) = 0$.
\end{lemma}

\begin{proof}
Since $T_c = D_c^\circ \subset Z(G_c)^\circ \cap M_y^\circ \subset T' \cap R_y^c$ for all $y \in \mathcal{O}'(\algk)$, we have $r(\mathcal{O}') \ge \dim c$. Because $B_c / R_y^c \to B_c \cdot y$ is a finite purely inseparable universal homeomorphism \cite[Rem.~7.16(c)]{M} (scaling $B_c$-eigencharacters by $p$-powers without altering their $\ZZ$-rank $\dim T' - \dim \redquot{B_c}(R_y^c)$), the minimum $r(\mathcal{O}')$ is attained on $\mathcal{V}_{\open}$ (\cite[Cor.~2.4]{K} and \cref{prop:centralizer-sphericity}(2)), quotient dimension \cite[Prop.~5.23, Thm.~5.39, Prop.~7.12, \& Prop.~7.17]{M} gives $\dim \mathcal{O}' = \dim B_c - r(\mathcal{O}') - \dim U_{y_{\gen}}^c$, and stratifying $\Wgp{\mathcal{O}'} \to \mathcal{O}' \times \Bflag_{G_c}$ over the finitely many $G_c$-orbits $G_c \cdot (\mathcal{V} \times \{B_c\})$ ($\mathcal{V} = B_c \cdot y$, of fiberwise sum $(\dim G_c - \dim R_y^c) + \dim U_y^c = \dim G_c - \dim \redquot{B_c}(R_y^c)$) gives $\dim \Wgp{\mathcal{O}'} = \dim G_c - r(\mathcal{O}')$ (\cite[9.21, Cor.~14.17, \& Thm.~16.33(c)]{M} and \cite[Cor.~5.6.6, Cor.~5.6.7, \& Thm.~13.1.3]{EGA4}).

If $\dim \mathcal{O}' = \dim B_c - \dim c$, then $r(\mathcal{O}') = \dim c$. Conversely, assume $r(\mathcal{O}') = \dim c$, and put $\overline{G} := G_c / T_c$, $\overline{B} := B_c / T_c$, and $J := (M_{y_{\gen}} / T_c)^\circ$ \cite[Cor.~5.26, Thm.~5.39, Prop.~17.20, \& Prop.~21.61]{M}; openness of $B_c \cdot y_{\gen} \subset \mathcal{O}'$ and finiteness of $\pi_0(M_{y_{\gen}})$ make $\mathcal{U}_{\open} := J \cdot \overline{B} \subset \Bflag_{\overline{G}}$ open dense, while $\dim \redquot{B_c}(R_{y_{\gen}}^c) = \dim T_c$ places $U_{B'} := (J \cap B')_{\red}^\circ \subset R_u(B')$ for all $B' \in \mathcal{U}_{\open}(\algk)$. If $\Phi(\overline{G}, T'/T_c) = \emptyset$, then $R_u(\overline{B}) = \{1\}$ and $\dim U_{y_{\gen}}^c = 0$. Otherwise, for any $B' \in \mathcal{U}_{\open}(\algk)$ and minimal parabolic $P \supset B'$ ($\pi_P : P \Surj L_P$ and $\overline{B}_P := \pi_P(B')$), openness of $J \cdot B' = \mathcal{U}_{\open}$ gives $\dim Q_P - \dim U_{B'} = \dim(P/B') = 1$ for $Q_P := (J \cap P)_{\red}^\circ$ and, as $(Q_P \cap R_u(P))_{\red}^\circ = (U_{B'} \cap R_u(P))_{\red}^\circ$, also $\dim \pi_P(Q_P) - \dim \pi_P(U_{B'}) = 1$ \cite[Prop.~5.23 \& Thm.~5.39]{M}. If $\dim \pi_P(U_{B'}) = 1$, then $\pi_P(Q_P)$ is $2$-dimensional connected (hence solvable) containing $R_u(\overline{B}_P)$ in the connected reductive group $L_P$ of semisimple rank~$1$ \cite[Cor.~17.27, Thm.~21.11, Prop.~21.90, \& Thm.~21.91]{M}, forcing $\pi_P(Q_P) \subset \overline{B}_P$ \cite[Cor.~17.3, Thm.~17.9, \& Thm.~21.73]{M} and $Q_P \subset B'$, a contradiction. Thus $\pi_P(U_{B'}) = \{1\}$, making $U_{B'} = (Q_P \cap R_u(P))_{\red}^\circ \trianglelefteq Q_P$ and $Q_P \cdot B' \subset P/B' \cong \Proj^1$ open dense. Along a reduced word $w_0 = s_{\alpha_1} \cdots s_{\alpha_N}$ in $\Weyl{\overline{G}}(T'/T_c)$ ($v_0 := 1$, $v_k := s_{\alpha_1} \cdots s_{\alpha_k}$, and standard minimal parabolics $P_{\alpha_{k+1}} \supset \overline{B}$), set $B^{(0)} := \overline{B}$ ($b_0 := 1$) and inductively, given $B^{(k)} = (b_k \dot{v}_k)\overline{B}(b_k \dot{v}_k)^{-1} \in \mathcal{U}_{\open}(\algk)$ ($b_k \in \overline{B}(\algk)$) with $U_{B^{(k)}} = U_{\overline{B}}$, put $P_{k+1} := (b_k \dot{v}_k)P_{\alpha_{k+1}}(b_k \dot{v}_k)^{-1} \supset B^{(k)}$ and pick $B^{(k+1)} = q_{k+1} B^{(k)} q_{k+1}^{-1}$ ($q_{k+1} \in Q_{P_{k+1}}(\algk)$) in the nonempty intersection $((Q_{P_{k+1}} \cdot B^{(k)}) \setminus \{B^{(k)}\}) \cap \mathcal{U}_{\open}(\algk)$ inside $P_{k+1}/B^{(k)} \cong \Proj^1$; then $v_k(\alpha_{k+1}) > 0$ places $B^{(k+1)}$ in $\overline{B}\dot{v}_{k+1}\overline{B}/\overline{B}$ \cite[Thm.~21.73]{M} (giving $b_{k+1} \in \overline{B}(\algk)$) while $U_{B^{(k)}} \trianglelefteq Q_{P_{k+1}}$ gives $U_{B^{(k+1)}} = U_{B^{(k)}} = U_{\overline{B}}$. At $k = N$, we obtain $b_N^{-1} U_{\overline{B}} b_N \subset R_u(\overline{B}) \cap \dot{w}_0 R_u(\overline{B}) \dot{w}_0^{-1} = \{1\}$ \cite[Thm.~21.84]{M}, so $(U_{y_{\gen}}^c)^\circ \Inj U_{\overline{B}} = \{1\}$ gives $\dim U_{y_{\gen}}^c = 0$.

Finally, for $(\jmath, \iota) \in \Iset_0$ and $\mathcal{O}' \in \pi_0(\Xvar_{\jmath, \iota})^F$ with $\dim \mathcal{O}' < \dim B_\iota - \dim T_{\jmath, \iota}$, picking $C \in \Irr(T_{\jmath, \iota})$ with $c := \algclos{C}$ gives $G_c = G_\iota$, $\dim B_c = \dim B_\iota$, $\Xvar^c = \Xvar_{\jmath, \iota}$, and $\dim c = \dim T_{\jmath, \iota}$ (\cref{prop:centralizer-sphericity}(1)), hence $r(\mathcal{O}') \ge \dim c + 1$ and $\dim \Wgp{\mathcal{O}'} = \dim G_\iota - r(\mathcal{O}')$. Since $(D_{\jmath, \iota}, \mathcal{O}')$ and $G_\iota = G_{D_{\jmath, \iota}}$ are $F$-stable, Galois descent and geometric reducedness (\cite[Prop.~11.2.8 \& Cor.~11.2.9]{Spr98} and \cite[Prop.~4.6.1]{EGA4}) together with \cref{prop:collapse-transporter-tw}(1) descend $G_\iota$, $\mathcal{O}'$, $\Unip_{\mathcal{M}_{\mathcal{O}'}}$, $\Wgp{\mathcal{O}'}$, and $\tilde{\tau}_{1, \mathcal{O}'} : \Unip_{\mathcal{M}_{\mathcal{O}'}} \to \Ga$ over $\Fq$. Fix an $\Fq$-rational Borel pair $(\mathsf{T}_\iota, \mathsf{B}_\iota) \subset G_{\iota, 0}$ and $g_\iota \in G_\iota(\algk)$ with $T = g_\iota \mathsf{T}_\iota g_\iota^{-1}$ \cite[Thm.~17.10, Thm.~17.82, Cor.~17.83, \& Prop.~17.99]{M}, and put $\pi_{G_\iota} : \widetilde{G}_\iota := \{(g, \tilde{B}) \in G_\iota \times \Bflag_{G_\iota} : g \in \tilde{B}\} \to G_\iota$. Over the open dense strongly regular locus where $C_{G_\iota}(t) = \mathsf{T}_\iota$ (\cite[Thm.~13.9 \& Thm.~17.48]{M} and \cite[Thm.~2.4.6, Thm.~17.9.1, Cor.~17.11.2, \& Cor.~18.12.4]{EGA4}), smallness of $\pi_{G_\iota}$ (\cite[Prop.~1.2(c) \& Prop.~4.5]{LuIC}, \cite[\S\S 1.1--1.2, Lem.~1.2.1, \& Thm.~1.2.2]{Lau89}, and \cite[Cor.~1.4.25, Prop.~2.1.9, \& 4.2.4]{BBD}) equips $\Qsheaf{\mathsf{T}_\iota}{G_\iota} := (R\pi_{G_\iota, !}\Qlb)|_{\Unip_{G_\iota}}$ with $\bWeyl{G_\iota}$-operators $L_w^*$ obeying $L_{w_1 w_2}^* = L_{w_2}^* \circ L_{w_1}^*$ and $L_w^* \circ F_{\mathsf{T}_\iota}^* = F_{\mathsf{T}_\iota}^* \circ L_{F(w)}^*$. Setting $w_T := g_\iota^{-1} F(g_\iota) \mathsf{T}_\iota \in \bWeyl{G_\iota}$, $d_0 := |\bWeyl{G_\iota}| \cdot |\langle F|_{\bWeyl{G_\iota}} \rangle|$, and $M_\iota := F_{\mathsf{T}_\iota}^* \circ L_{w_T}^*$, conjugation by $g_\iota$ intertwines $F_T^*$ on $\Qsheaf{T}{G_\iota}$ with $M_\iota$ on $\Qsheaf{\mathsf{T}_\iota}{G_\iota}$, giving $\Green{T}{G_\iota}{\nu}(u) = \Tr(M_\iota^\nu, (\Qsheaf{\mathsf{T}_\iota}{G_\iota})_u)$ for all $\nu \in \ZZpos$ and $u \in \Unip_{G_\iota}^{F^\nu}$ (\cite[Thm.~1.14 \& Prop.~8.15]{Lu2}, \cite[Thm.~2.3.1]{Lau89}, \cite[1.7, (1.7.1), 1.9, (1.9.1), 2.17, 2.18, Thm.~2.2, \& Thm.~7.4]{Sho1}, \cite[Thm.~5.5]{Sho2}, and \cite[\S\S 2.1, 2.3]{Geck20}). Proper base change and Grothendieck's trace formula \cite[Arcata~IV, Thm.~5.4 \& Rapport, Thm.~3.2]{SGA45}, the projection formula, and topological invariance \cite[Exp.~VIII, Thm.~1.1 \& Exp.~XVII, Prop.~5.2.9]{SGA4} along $(u, y) \mapsto u : \Unip_{\mathcal{M}_{\mathcal{O}'}} \to \Unip_{G_\iota}$ and $\Wgp{\mathcal{O}'} \Inj \Unip_{\mathcal{M}_{\mathcal{O}'}} \times_{G_\iota} \widetilde{G}_\iota$ \cite[9.21, Cor.~14.17, \& Thm.~16.33(c)]{M} give $|G_\iota^{F^\nu}| \, S_{\mathcal{O}', T, \psi}(\nu) = \Tr(M_\iota^\nu, \RGaC(\Unip_{\mathcal{M}_{\mathcal{O}'}}, \pr_1^*\Qsheaf{\mathsf{T}_\iota}{G_\iota} \otimes_{\Qlb} \tilde{\tau}_{1, \mathcal{O}'}^*\Lsheaf{\psi^{-1}})) = \Tr(M_\iota^\nu, \RGaC(\Wgp{\mathcal{O}'}, \Lsheaf{\psi^{-1}, \mathcal{O}'}))$, while $\Hc^i(\Wgp{\mathcal{O}'}, \Lsheaf{\psi^{-1}, \mathcal{O}'}) = 0$ for $i > 2(\dim G_\iota - r(\mathcal{O}'))$ \cite[Exp.~XVII, 5.2.8.1]{SGA4}. Since $L_w^* \circ F_{\mathsf{T}_\iota}^* = F_{\mathsf{T}_\iota}^* \circ L_{F(w)}^*$ yields $M_\iota^{d_0} = (F_{\mathsf{T}_\iota}^*)^{d_0}$ (the $\Fqn{d_0}$-geometric Frobenius pullback) and $\Lsheaf{\psi^{-1}, \mathcal{O}'}$ is punctually $\iota_{\CC}$-pure of weight~$0$, Deligne's weight bound \cite[Thm.~3.3.1]{D} over $\Fqn{d_0}$ gives $|\iota_{\CC}(\mu)|^{d_0} \le q^{d_0 i/2}$ and hence $|\iota_{\CC}(\mu)| \le q^{i/2} \le q^{\dim G_\iota - r(\mathcal{O}')}$ for every eigenvalue $\mu$ of $M_\iota$ on $\Hc^i(\Wgp{\mathcal{O}'}, \Lsheaf{\psi^{-1}, \mathcal{O}'})$. Setting
\[
B_{(G_\iota, \mathcal{O}', \psi)} := \sum_{i = 0}^{2(\dim G_\iota - r(\mathcal{O}'))} \dim_{\Qlb} \Hc^i\bigl(\Wgp{\mathcal{O}'}, \, \Lsheaf{\psi^{-1}, \mathcal{O}'}\bigr)
\]
and using $|G_\iota^{F^\nu}| / q^{\nu \dim G_\iota} \to 1$ (\cite[Exp.~XVII, 5.2.8.1 \& Exp.~XVIII, Thm.~2.9, Rem.~2.10.1, \& Thm.~3.2.5]{SGA4}, \cite[Rapport, Thm.~3.2]{SGA45}, and \cite[Thm.~3.3.1]{D}), we obtain $|\iota_{\CC}(q^{\nu \dim T_{\jmath, \iota}} S_{\mathcal{O}', T, \psi}(\nu))| \le (q^{\nu \dim G_\iota} / |G_\iota^{F^\nu}|) \cdot B_{(G_\iota, \mathcal{O}', \psi)} \cdot q^{\nu(\dim c - r(\mathcal{O}'))} \to 0$ as $\Pprog{d_T} \ni \nu \to \infty$.
\end{proof}

Fix a Borel subgroup $B_T = T \ltimes U_T \subset G$ and a point $z_{\gen} \in \Xvar(\algk)$ in the open $B_T$-orbit on $\Xvar$.

\begin{proposition}[Stabilizer component-group control]\label{prop:knop-connectedness}
In the setup above:
\begin{enumerate}
\item For every $z \in \Xvar(\algk)$, the component group $\pi_0(R_z)(\algk)$ is isomorphic \textup{(}via orbit and parabolic choices\textup{)} to a subquotient of $\pi_0(R_{z_{\gen}})(\algk)$.
\item If $R_{z_{\gen}}$ is connected, then $R_g$ and $D_{T, g}$ are smooth and connected for all $g \in G(\algk)$, and for each $(c, \mathcal{O}) \in \Omegamax$ and $y \in \mathcal{O}(\algk)$, we have subtorus $c = T_c = D_c \subset T$, centralizer $G_c = C_G(c)$, and smooth connected groups $M_y = C_{H_y}(c)$ and $M_y/c \subset G_c/c$.
\end{enumerate}
\end{proposition}

\begin{proof}
(1) Assertion~(1) refines \cite[Cor.~3.3]{K}: for any parabolic subgroup $P \supset B_T$ and an open orbit $B_T \cdot z_0 \subset P \cdot z_0$ ($Q_{P, z_0} := (P \cap \Stab_G(z_0))_{\red}$), the equality $\dim Q_{P, z_0} - \dim R_{z_0} = \dim(P / B_T)$ makes $Q_{P, z_0}^\circ \cdot (1 B_T) \subset P / B_T$ open dense \cite[Prop.~5.23, Cor.~7.13, \& Prop.~7.17]{M}; since any two open dense translates in the irreducible variety $P / B_T$ intersect, we obtain $Q_{P, z_0}(\algk) = Q_{P, z_0}^\circ(\algk) R_{z_0}(\algk)$ and a canonical surjection $\pi_0(R_{z_0})(\algk) \Surj \pi_0(Q_{P, z_0})(\algk)$. Inducting on $k := \dim \Xvar - \dim(B_T \cdot z) \ge 0$ (where $k = 0$ forces $B_T \cdot z = B_T \cdot z_{\gen}$ and $\pi_0(R_z)(\algk) \cong \pi_0(R_{z_{\gen}})(\algk)$ via $B_T(\algk)$-conjugation), for $k \ge 1$ we have $\algclos{B_T \cdot z} \neq \Xvar$; since minimal parabolic subgroups containing $B_T$ generate $G$ \cite[Thm.~21.11, Prop.~21.90, \& Thm.~21.91]{M}, some minimal parabolic $P_\alpha \supset B_T$ obeys $P_\alpha \cdot z \not\subset \algclos{B_T \cdot z}$, giving $\dim(P_\alpha \cdot z) = \dim(B_T \cdot z) + 1$ (as $\dim(P_\alpha / B_T) = 1$) and an open orbit $B_T \cdot z' \subset P_\alpha \cdot z$ \cite[Cor.~2.6]{K} ($z = p_0 \cdot z'$ with $p_0 \in P_\alpha(\algk)$). Then $\dim Q_{P_\alpha, z'} = (\dim B_T + 1) - (\dim(B_T \cdot z) + 1) = \dim R_z = \dim \Int(p_0^{-1})(R_z)$ forces $\Int(p_0^{-1})(R_z)^\circ = Q_{P_\alpha, z'}^\circ$, yielding a $p_0$-dependent chain $\pi_0(R_z)(\algk) \Inj \pi_0(Q_{P_\alpha, z'})(\algk) \twoheadleftarrow \pi_0(R_{z'})(\algk)$ and completing the induction.

(2) When $R_{z_{\gen}}$ is connected, part~(1) and \cref{prop:centralizer-sphericity}(3) make $R_g$ and $D_{T, g} = \redquot{T}(R_g)$ smooth and connected for all $g \in G(\algk)$, so every $(c, \mathcal{O}) \in \Omegamax$ ($c \in \Irr(D_{T, g})$) is a connected subtorus $c = T_c = D_c \subset T$; torus-centralizer connectedness \cite[Prop.~5.59, Thm.~13.9, \& Thm.~17.38]{M} (applied to the torus $c$ in the smooth connected groups $G$ and $H_y$) then gives smooth connected centralizers $C_G(c) = G_c$ and $M_y = G_c \cap H_y = C_{H_y}(c)$ and quotient $M_y / c \subset G_c / c$.
\end{proof}

Define $\Phimax := \{(\jmath, \iota, C, \mathcal{O}) : (\jmath, \iota) \in (2^{\Jset(T)} \setminus \{\emptyset\}) \times I(T), \, T_{\jmath, \iota} \neq \emptyset, \, C \in \Irr(T_{\jmath, \iota}), \, \mathcal{O} \in \pi_0(\Xvar_{\jmath, \iota}), \, \dim \mathcal{O} = \dim B_\iota - \dim T_{\jmath, \iota}\}$ and $\MapMT : (\jmath, \iota, C, \mathcal{O}) \mapsto (\algclos{C}, \mathcal{O})$. For $B_T = T \ltimes U_T \subset G$ and $v = B_T \cdot gH \in B_T \backslash \Xvar$, set $\mathcal{O}_v := B_T \cdot gH \subset \Xvar$ and $D_{T, v} := D_{T, g} \subset T$; for $c \in \Irr(D_{T, v})$ ($B_c = B_T \cap G_c$), whenever $\mathcal{O}_v \cap \Xvar^c$ is a nonempty $B_c$-orbit contained in a unique $\mathcal{O} \in \pi_0(\Xvar^c)$, put $\Xi_{B_T}(v, c) := ((c, \mathcal{O}), \mathcal{O}_v \cap \Xvar^c)$. For $y = gH \in \Xvar(\algk)$, write $\bar{\redquot{T}} : \pi_0(R_y)(\algk) \Surj \Irr(D_{T, y})$ for the canonical surjection induced by $\redquot{T}|_{R_y}$ (\cref{prop:centralizer-sphericity}(3)); when $y \in \Xvar^c(\algk)$ satisfies $D_{T, y}^\circ = T_c$ (so $c \in \Irr(D_{T, y})$, e.g., on $\mathcal{V} \in \Bmaxgp{\mathcal{O}}$ for $(c, \mathcal{O}) \in \Omegamax$), the inclusion $c \subset D_c \subset T \cap H_g \subset R_y$ singles out the component $[c] \in \bar{\redquot{T}}^{-1}(c)$ of $R_y$ containing~$c$, and left multiplication defines $\iota_{y, c} : \pi_0(U_y^c)(\algk) \to \bar{\redquot{T}}^{-1}(c)$ by $\iota_{y, c}(u (U_y^c)^\circ) := u \cdot [c]$ ($u \in U_y^c(\algk)$).

\begin{theorem}[Equivalence $\MapMT : \Phimax \isomto \Omegamax$ and global stratum bijection]\label{thm:incarnation-omega-max}
Let $B_T = T \ltimes U_T \subset G$ be any Borel subgroup containing~$T$.
\begin{enumerate}
\item The map $\MapMT : \Phimax \isomto \Omegamax(B_T)$ is a canonical bijection, so $\Omegamax = \Omegamax(B_T)$ and $\Omegatildetw{d\tau_1}$ are canonically independent of $B_T \supset T$ and $F$-stable \textup{(}making $\MapMT$ equivariant under~$F$\textup{)}, and every $c \in \Irr(D_{T, g})$ \textup{(}$g \in G(\algk)$\textup{)} satisfies $\dim \Xvar^c = \dim B_c - \dim c$.
\item For every $v \in B_T \backslash \Xvar$ and $c \in \Irr(D_{T, v})$, the intersection $\mathcal{O}_v \cap \Xvar^c$ is a single $B_c$-orbit in $\Bmaxgp{\mathcal{O}}$ for a unique $\mathcal{O} \in \pi_0(\Xvar^c)$, and $\Xi_{B_T}$ defines a canonical bijection \textup{(}$F$-equivariant when $B_T$ is $F$-stable\textup{)}
\begin{equation}\label{eq:global-orbit-bij-tw}
\begin{aligned}
&\Xi_{B_T} : \Bigl\{(v, c) : v \in B_T \backslash \Xvar, \; c \in \Irr(D_{T, v})\Bigr\} \\
&\qquad \isomto \Bigl\{\bigl((c, \mathcal{O}), \, \mathcal{V}\bigr) : (c, \mathcal{O}) \in \Omegamax, \; \mathcal{V} \in \Bmaxgp{\mathcal{O}}\Bigr\}.
\end{aligned}
\end{equation}
For every smooth closed coset $c \subset T$ and $y \in \Xvar^c(\algk)$, the group $(U_y^\circ)^{D_c} = (U_y^c)^\circ$ is connected; moreover, for $(c, \mathcal{O}) \in \Omegamax$, $\mathcal{V} \in \Bmaxgp{\mathcal{O}}$, and any $y \in \mathcal{V}(\algk)$, the map $\iota_{y, c}$ induces a canonical bijection \textup{(}$F$-equivariant when $B_T$, $c$, and $y$ are $F$-stable\textup{)}
\begin{equation}\label{eq:coset-conj-bij-tw}
\pi_0(U_y^c)(\algk) \, \big/_{\!\Int} \, \pi_0(R_y^c)(\algk) \isomto \bar{\redquot{T}}^{-1}(c) \, \big/_{\!\Int} \, \pi_0(R_y)(\algk).
\end{equation}
\end{enumerate}
The geometric assertions of~\textup{(1)}--\textup{(2)} \textup{(}omitting $F$-stability and $F$-equivariance\textup{)} hold likewise over any algebraically closed field $E$ of characteristic $\ge 0$.
\end{theorem}

\begin{proof}
(1) For $(\jmath, \iota, C, \mathcal{O}) \in \Phimax$ ($c := \algclos{C}$) and $y = gH \in \mathcal{V}_{\open}(\algk) \subset \mathcal{O}(\algk)$, \cref{prop:centralizer-sphericity}(1)--(3) and \cref{lem:demazure-rank-equality} give $G_c = G_\iota$, $\Xvar^c = \Xvar_{\jmath, \iota}$, $\dim U_y^c = 0$, and $\dim R_y^c = \dim B_c - \dim \mathcal{O} = \dim T_c$; since $c \subset T \cap H_g \subset R_g$, the sandwich \eqref{eq:torus-sandwich-tw} forces $D_{T, g}^\circ = T_c$, $c \in \Irr(D_{T, g})$, and $(c, \mathcal{O}) \in \Omegamax(B_T)$, and $\MapMT$ is injective by disjointness of the strata $\{T_{\jmath, \iota}\}$. Conversely, for $(c, \mathcal{O}) \in \Omegamax(B_T)$ and $xH \in \mathcal{O}(\algk)$, pick $s_0 \in c(\algk)$: then $x^{-1} s_0 x$ is a semisimple element of the smooth connected centralizer $C_H(x^{-1} T_c x)$ \cite[Thm.~13.9 \& Thm.~17.38]{M}, hence lies in a maximal torus $S_1 \subset C_H(x^{-1} T_c x)$ (maximal in $H$ by \cite[Cor.~17.36]{M}) containing $x^{-1} T_c x$ \cite[Thm.~17.10]{M}, so $c \subset x S_1 x^{-1} \subset G_c$; conjugating $x S_1 x^{-1}$ into $T$ by an element of $G_c(\algk)$ \cite[Thm.~17.10]{M} fixes $c$ pointwise and gives $c \subset S' \in \Jset(T)$. For the unique $(\jmath, \iota)$ with $c \cap T_{\jmath, \iota}$ dense in~$c$ ($\jmath \neq \emptyset$ as $c \subset S'$) and contained in $C_1 \in \Irr(T_{\jmath, \iota})$, picking $s \in (c \cap T_{\jmath, \iota})(\algk)$ and closing $c \cap T_{\jmath, \iota} \subset \dot{T}_{\jmath, \iota} \subset Z(G_\iota)$ yield $G_\iota \subset G_c \subset G_s = G_\iota = G_{\algclos{C_1}}$ ($\dim B_c = \dim B_{\algclos{C_1}}$) and $\Xvar^{\algclos{C_1}} = \Xvar_{\jmath, \iota} \subset \Xvar^c \subset (\Xvar_s)_{\red} = \Xvar_{\jmath, \iota}$ (\cref{prop:centralizer-sphericity}(1)); applying \cref{lem:demazure-rank-equality} to $(\algclos{C_1}, \mathcal{O})$ then gives $\dim B_c - \dim c = \dim \mathcal{O} \le \dim B_c - \dim \algclos{C_1}$, forcing $c = \algclos{C_1}$, $(\jmath, \iota, C_1, \mathcal{O}) \in \Phimax$, and $B_T$-independence and $F$-stability of $\Omegamax$ and $\Omegatildetw{d\tau_1}$ via $F$-equivariant $\MapMT$ (with $\dim \Xvar^c = \dim B_c - \dim c$ proved in~(2) below).

(2) Given $v = B_T \cdot g_0 H$ and $c \in \Irr(D_{T, g_0})$, \cref{lem:diag-unip-conjugacy} splits $1 \to U_{g_0} \to R_{g_0} \to D_{T, g_0} \to 1$ (\cref{prop:centralizer-sphericity}(3)) and conjugates that splitting to $\id_{D_{T, g_0}}$ inside $U_T \rtimes D_{T, g_0}$ by some $u_0 \in U_T(\algk)$, producing $y_0 := u_0 g_0 H \in \mathcal{O}_v(\algk)$ with $D_{T, g_0} = D_{T, y_0} \subset R_{y_0}$ and hence $y_0 \in (\mathcal{O}_v \cap \Xvar^c)(\algk)$. Since $\mathcal{O}_v$ and $B_c \cdot y_0$ are smooth locally closed orbits, smoothness of $(\mathcal{O}_v)^{D_c} = \mathcal{O}_v \cap \Xvar^c$ \cite[Cor.~1.18, Prop.~7.17, \& Thm.~13.1]{M} and \cref{prop:centralizer-sphericity}(2) give the scheme-theoretic equality $\mathcal{O}_v \cap \Xvar^c = B_c \cdot y_0 =: \mathcal{V} \subset \mathcal{O} \in \pi_0(\Xvar^c)$; the sandwich~\eqref{eq:torus-sandwich-tw} with $\redquot{B_c}(R_{y_0}^c) \subset D_{T, g_0}$ gives $\dim \redquot{B_c}(R_{y_0}^c) = \dim c$, $(c, \mathcal{O}) \in \Omegamax$ (\cref{lem:demazure-rank-equality}, so $\dim \Xvar^c = \max_{\mathcal{O}'} \dim \mathcal{O}' = \dim B_c - \dim c$), and $\mathcal{V} \in \Bmaxgp{\mathcal{O}}$, with inverse $((c, \mathcal{O}), \mathcal{V}) \mapsto (B_T \cdot y, c)$ ($y \in \mathcal{V}(\algk)$, where $c \in \Irr(D_{T, y})$ by \eqref{eq:torus-sandwich-tw}).

For $y \in \Xvar^c(\algk)$, \cref{prop:centralizer-sphericity}(2) gives $R_y^c = C_{R_y}(D_c)$ and $U_y^c = C_{U_y}(D_c)$. Along the characteristic central $\Ga^{r_i}$-filtration of the smooth connected group $U_1 := C_{U_y^\circ}(T_c)$ (\cite[Thm.~13.9, Cor.~14.55, Thm.~17.38, \& Rem.~17.40(a)]{M} and \cite[Exp.~XVII, Prop.~4.1.1(iii), Cor.~4.1.3, \& Lem.~4.1.5]{SGA3}), prime-to-$p$ averaging over $\Delta_c := (D_c / T_c)(\algk)$ ($p \nmid |\Delta_c|$) projects each $\Ga^{r_i}$-quotient onto its connected $\Delta_c$-fixed subspace while \cref{lem:diag-unip-conjugacy} lifts $\Delta_c$-fixed $\algk$-points across each step, making $(U_y^\circ)^{D_c} = U_1^{\Delta_c} = (U_y^c)^\circ$ connected \cite[Prop.~5.59]{M}. For $y \in \mathcal{V}(\algk)$ ($\mathcal{V} \in \Bmaxgp{\mathcal{O}}$), we have $T_c \subset R_y^c$ and $\redquot{T}(R_y^\circ) = T_c$, so $(R_y^\circ)^{D_c} = T_c \ltimes (U_y^c)^\circ = (R_y^c)^\circ$ is connected; put $\overline{R}_y := R_y / U_y^\circ$ and $P_y := (U_y / U_y^\circ)(\algk)$, with canonical isomorphism $\redquot{T}|_{\overline{R}_y^\circ} : \overline{R}_y^\circ \isomto T_c$ and $p'$-order component $\bar{s}_0 := [c] \in \bar{\redquot{T}}^{-1}(c)$. For any $r \in R_y(\algk)$ whose class in $\pi_0(R_y)(\algk) = (\overline{R}_y / \overline{R}_y^\circ)(\algk)$ centralizes $\bar{s}_0$ (hence $\langle \bar{s}_0 \rangle$) and any $d \in D_c(\algk)$, the image of $r d r^{-1} d^{-1}$ in $\overline{R}_y(\algk)$ lies in $\overline{R}_y^\circ(\algk) \cap \ker(\redquot{T}|_{\overline{R}_y})(\algk) = \overline{R}_y^\circ(\algk) \cap P_y = \{1\}$, giving $r d r^{-1} d^{-1} \in U_y^\circ(\algk)$; \cref{lem:diag-unip-conjugacy} on $U_y^\circ \rtimes D_c$ then shifts $r$ by $U_y^\circ(\algk)$ into $R_y^c(\algk)$, inducing canonical bijections $\pi_0(R_y^c)(\algk) \isomto C_{\pi_0(R_y)(\algk)}(\bar{s}_0)$ and $\pi_0(U_y^c)(\algk) \isomto C_{P_y}(\bar{s}_0)$. Every element of $\bar{\redquot{T}}^{-1}(c) = P_y \bar{s}_0 \subset P_y \rtimes \langle \bar{s}_0 \rangle$ decomposes uniquely into commuting $p$- and $p'$-parts $x_p \in P_y$ and $x_{p'} \in P_y \bar{s}_0$ (with $P_y \rtimes \langle \bar{s}_0 \rangle \Surj \langle \bar{s}_0 \rangle$ mapping $x_{p'} \mapsto \bar{s}_0$ and $\langle x_{p'} \rangle \cap P_y = \{1\}$ giving $|\langle x_{p'} \rangle| = |\langle \bar{s}_0 \rangle|$), and \cref{lem:diag-unip-conjugacy} on the constant finite group scheme $P_y \rtimes \langle \bar{s}_0 \rangle$ conjugates $x_{p'}$ to $\bar{s}_0$ up to $C_{P_y}(\bar{s}_0)$, yielding \eqref{eq:coset-conj-bij-tw} (over any algebraically closed field $E$ of characteristic~$0$, $|\Delta_c| \in E^\times$ and $P_y = \{1\}$ \cite[Cor.~14.15]{M}, so the same proof applies).
\end{proof}

\subsection{Twisted incidence cohomology and \texorpdfstring{$\ZZ$}{Z}-integrality}\label{subsec:twisted-vgp}

Recall that a connected reductive $\Fq$-group $G_{c, 0}$ is \emph{quasi-split} if it admits an $\Fq$-rational Borel subgroup (hence an $\Fq$-rational Borel pair $(\mathsf{T}_c, \mathsf{B}_c)$; \cite[Thm.~17.82 \& Cor.~17.83]{M}); for any $F$-stable maximal torus $T = g_c \mathsf{T}_c g_c^{-1} \subset G_c$ ($g_c \in G_c(\algk)$), recall $w_T = g_c^{-1} F(g_c) \mathsf{T}_c \in \bWeyl{G_c} = N_{G_c}(\mathsf{T}_c)/\mathsf{T}_c$.

\begin{lemma}[Unconditional cocharacter Weyl sign]\label{lem:weyl-sign}
For a quasi-split connected reductive $\Fq$-group $G_{c, 0}$ with $\Fq$-rational Borel pair $(\mathsf{T}_c, \mathsf{B}_c)$ and $F$-stable maximal torus $T = g_c \mathsf{T}_c g_c^{-1} \subset G_c$, we have $\varepsilon_{\bWeyl{G_c}}(w_T) = (-1)^{\fqrank{G_c} - \fqrank{T}} = (-1)^{\fqrank{T} + \fqrank{G_c}}$ for all $p > 0$.
\end{lemma}

\begin{proof}
On $V_{\QQ} := X_*(\mathsf{T}_c) \otimes_{\ZZ} \QQ$ ($r_c := \dim_{\QQ} V_{\QQ}$), we have $F_{\mathsf{T}_c, *} = q \cdot \varphi_0$ and $(\Int(g_c^{-1}) \circ F_T \circ \Int(g_c))_* = q \cdot (w_T \circ \varphi_0)$ for finite-order automorphisms $\varphi_0$ and $w_T \circ \varphi_0 \in \GL(V_{\QQ})$ \cite[1.8, 1.18, \& 5.2]{DL}. Every finite-order operator $A \in \GL(V_{\QQ})$ has conjugate non-real eigenvalues ($\zeta \algclos{\zeta} = 1$) and satisfies $\det(A) = (-1)^{r_c - \dim_{\QQ} V_{\QQ}^A}$. Since $\Fq$-rational cocharacters span the maximal $\Fq$-split subtorus of any $\Fq$-torus while $\mathsf{B}_c \Surj \mathsf{T}_c$ embeds a maximal $\Fq$-split torus of $G_{c, 0}$ into $\mathsf{T}_c$, we have $\dim_{\QQ} V_{\QQ}^{\varphi_0} = \fqrank{\mathsf{T}_c} = \fqrank{G_c}$ \cite[Thm.~5.39, Thm.~12.23, Cor.~14.17, Prop.~17.19, 17.68, Def.~19.20, Thm.~25.8, Thm.~25.10, \& 25.22]{M} and $\dim_{\QQ} V_{\QQ}^{w_T \circ \varphi_0} = \fqrank{T}$ (\cite[Thm.~7.1]{DL} and \cite[Thm.~12.23, Def.~19.20, \& Thm.~25.10]{M}), yielding $\varepsilon_{\bWeyl{G_c}}(w_T) = \det(w_T \circ \varphi_0)/\det(\varphi_0) = (-1)^{\fqrank{T} + \fqrank{G_c}}$.
\end{proof}

Writing $f_! := Rf_!$ for finite \'etale pushforwards, recall that a proper surjective morphism $f : \widetilde{Y} \to Y$ onto an irreducible variety~$Y$, finite \'etale over a dense open subvariety of~$Y$, is \emph{small} if $\dim\{y \in Y : \dim f^{-1}(y) \ge r\} < \dim Y - 2r$ for every $r \in \ZZpos$ (\cite[Lem.~1.2.1(ii) \& Thm.~1.2.2]{Lau89}; cf.\ \cite[(0.1) \& proof of Prop.~4.5]{LuIC}). For an $F$-stable pair $(c, \mathcal{O}')$ ($\mathcal{O}' \in \pi_0(\Xvar^c)^F$) and an $\Fq$-rational Borel pair $(\mathsf{T}_c, \mathsf{B}_c) \subset G_{c, 0}$ ($\mathsf{B}_c = \mathsf{T}_c \ltimes \mathsf{U}_c$, geometric Frobenius $F_{\mathsf{T}_c}$, and normalizer lifts $\dot{w} \in N_{G_c}(\mathsf{T}_c)(\algk)$), put $\mathsf{T}_c^w := \ker(t \mapsto \dot{w} t \dot{w}^{-1} t^{-1} : \mathsf{T}_c \to \mathsf{T}_c)$ for $1 \neq w \in \bWeyl{G_c}$, $\mathsf{T}_{c, \sreg} := \mathsf{T}_c \setminus \bigl(\bigcup_{\alpha \in \Phi(G_c, \mathsf{T}_c)} \ker(\alpha)_{\red} \cup \bigcup_{1 \neq w \in \bWeyl{G_c}} (\mathsf{T}_c^w)_{\red}\bigr)$, $G_{c, \sreg} := \Int(G_c) \cdot \mathsf{T}_{c, \sreg}$, and $\pi_{G_c} : \widetilde{G}_c \to G_c$. Define $\pi_{\mathsf{T}_c, G_c}^{\sreg} : G_c \times^{\mathsf{T}_c} \mathsf{T}_{c, \sreg} \to G_{c, \sreg}$ by $[x, t] \mapsto x t x^{-1}$ with left $\bWeyl{G_c}$-action $L_w([x, t]) := [x \dot{w}^{-1}, \Int(\dot{w})t]$, and put $\widetilde{\Unip}_{G_c} := G_c \times^{\mathsf{B}_c} \mathsf{U}_c \xrightarrow{\pi_{\Unip_{G_c}}} \Unip_{G_c}$ ($[x, u] \mapsto x u x^{-1}$) and $\ev_{\gp} : \Unip_{\mathcal{M}_{\mathcal{O}'}} \to \Unip_{G_c}$ ($(u, y) \mapsto u$).

\begin{lemma}[Strongly regular Galois cover and smallness]\label{lem:strong-reg-small}
In the setup above \textup{(}$p > 0$\textup{)}:
\begin{enumerate}
\item The locus $\mathsf{T}_{c, \sreg} \subset \mathsf{T}_c$ is open dense and $F$- and $\bWeyl{G_c}$-stable with $C_{G_c}(t) = \mathsf{T}_c$ for all $t \in \mathsf{T}_{c, \sreg}(\algk)$, and the factorization $[x, t] \mapsto (x t x^{-1}, x \mathsf{B}_c x^{-1}) \mapsto x t x^{-1}$ identifies $G_c \times^{\mathsf{T}_c} \mathsf{T}_{c, \sreg} \isomto \pi_{G_c}^{-1}(G_{c, \sreg})$ and exhibits $\pi_{\mathsf{T}_c, G_c}^{\sreg}$ as a $(\mathsf{T}_c, \mathsf{B}_c)$-canonical finite \'etale $\bWeyl{G_c}$-Galois cover onto the open dense subscheme $G_{c, \sreg} \subset G_c$ via $L_w$.
\item The morphism $\pi_{G_c}$ is proper and small over $\Fq$, yielding a $(\mathsf{T}_c, \mathsf{B}_c)$-canonical isomorphism $\IC(G_c, (\pi_{\mathsf{T}_c, G_c}^{\sreg})_!\Qlb[\dim G_c]) \isomto R\pi_{G_c, !}\Qlb[\dim G_c]$ and operators $L_w^*$ on $\Qsheaf{\mathsf{T}_c}{G_c} = (R\pi_{G_c, !}\Qlb)|_{\Unip_{G_c}}$ obeying $L_{w_1 w_2}^* = L_{w_2}^* \circ L_{w_1}^*$ and $L_w^* \circ F_{\mathsf{T}_c}^* = F_{\mathsf{T}_c}^* \circ L_{F(w)}^*$.
\item We have a canonical isomorphism $\Qsheaf{\mathsf{T}_c}{G_c} \isomto R\pi_{\Unip_{G_c}, !}\Qlb$ and an $\Fq$-Weil canonical isomorphism (transporting $L_w^*$ for $w \in \bWeyl{G_c}$)
\[
\RGaC\bigl(\Unip_{\mathcal{M}_{\mathcal{O}'}}, \, \ev_{\gp}^*\Qsheaf{\mathsf{T}_c}{G_c} \otimes_{\Qlb} \tilde{\tau}_{1, \mathcal{O}'}^*\Lsheaf{\psi^{-1}}\bigr) \isomto \RGaC\bigl(\Wgp{\mathcal{O}'}, \, \Lsheaf{\psi^{-1}, \mathcal{O}'}\bigr),
\]
with $\dim \Wgp{\mathcal{O}} = m_c$ and a canonical isomorphism $\Hc^{2 m_c}(\Unip_{\mathcal{M}_{\mathcal{O}}}, \ev_{\gp}^*\Qsheaf{\mathsf{T}_c}{G_c} \otimes_{\Qlb} \tilde{\tau}_{1, \mathcal{O}}^*\Lsheaf{\psi^{-1}})(m_c) \isomto \Vgptw{c}{\mathcal{O}}{\psi}$ on $(\Omegamax)^F$.
\end{enumerate}
\end{lemma}

\begin{proof}
(1) By \cite[Cor.~1.35, Thm.~12.9, Cor.~17.84, \& Thm.~21.11]{M}, both $\dim \mathsf{T}_c^w$ and $\dim \ker(\alpha)_{\red}$ are at most $\rk(G_c) - 1$ for $1 \neq w \in \bWeyl{G_c}$ (acting non-identically on $X^*(\mathsf{T}_c)$) and nontrivial $\alpha \in \Phi(G_c, \mathsf{T}_c)$, making $\mathsf{T}_{c, \sreg} \subset \mathsf{T}_c$ open dense and $F$- and $\bWeyl{G_c}$-stable. For $t \in \mathsf{T}_{c, \sreg}(\algk)$, smoothness of $C_{G_c}(t)$ \cite[Thm.~13.9]{M} and $\alpha(t) \neq 1$ for all $\alpha$ give $\Lie(C_{G_c}(t)) = \Lie(\mathsf{T}_c)$, $C_{G_c}(t)^\circ = \mathsf{T}_c$, and $C_{G_c}(t) \subset N_{G_c}(\mathsf{T}_c)$ \cite[Prop.~10.15, Prop.~10.34, \& Thm.~13.7]{M}, while $t \notin \mathsf{T}_c^w$ ($w \neq 1$) forces $C_{G_c}(t) = \mathsf{T}_c$ scheme-theoretically. Any Borel subgroup $\tilde{B}_c \ni t$ contains a maximal torus centralizing $t$, hence contains $\mathsf{T}_c$, while $\id - \Ad(t)^{-1}$ is invertible on $\mathfrak{g}_c / \Lie(\mathsf{T}_c)$ ($1 - \alpha(t)^{-1} \in \algk^\times$); thus $G_c \times^{\mathsf{T}_c} \mathsf{T}_{c, \sreg} \to \pi_{G_c}^{-1}(G_{c, \sreg}) \to G_{c, \sreg}$ factors an \'etale bijective monomorphism $G_c \times^{\mathsf{T}_c} \mathsf{T}_{c, \sreg} \isomto \pi_{G_c}^{-1}(G_{c, \sreg})$ followed by the proper \'etale base change of $\pi_{G_c}$, making $G_{c, \sreg} \subset G_c$ open dense and $\pi_{\mathsf{T}_c, G_c}^{\sreg}$ a finite \'etale $\bWeyl{G_c}$-Galois cover via $L_w$ (\cite[Thm.~2.4.6, Thm.~17.9.1, Cor.~17.11.2, \& Cor.~18.12.4]{EGA4} and \cite[Thm.~17.9, Thm.~17.10, Cor.~17.36, \& Thm.~17.48]{M}).

(2) Write $\pr_1 : \widetilde{G}_c \times_{G_c} \widetilde{G}_c \to G_c$ ($(g, B_1, B_2) \mapsto g$) and $\pr_{23} : \widetilde{G}_c \times_{G_c} \widetilde{G}_c \to \Bflag_{G_c} \times \Bflag_{G_c}$ ($(g, B_1, B_2) \mapsto (B_1, B_2)$). Over the Bruhat $G_c$-orbits $\mathcal{O}_w := G_c \cdot (\mathsf{B}_c, \dot{w}\mathsf{B}_c\dot{w}^{-1})$ ($w \in \bWeyl{G_c}$) stratifying $\Bflag_{G_c} \times \Bflag_{G_c}$, smoothness and connectedness of $\mathsf{B}_{c, w} := \mathsf{B}_c \cap \dot{w}\mathsf{B}_c\dot{w}^{-1} = \mathsf{T}_c \ltimes (\mathsf{U}_c \cap \dot{w}\mathsf{U}_c\dot{w}^{-1})$ and self-normalizing $\mathsf{B}_c$ \cite[Thm.~17.9, Prop.~21.77, Prop.~21.79(a), Thm.~21.80, \& Ex.~21.83]{M} make $Z_w := (\pr_{23}^{-1}(\mathcal{O}_w))_{\red}$ the image of $(x, b) \mapsto (x b x^{-1}, x\mathsf{B}_c x^{-1}, x\dot{w}\mathsf{B}_c\dot{w}^{-1}x^{-1}) : G_c \times \mathsf{B}_{c, w} \Surj Z_w$ (whose reduced fiber over the image of $(x_0, b_0)$ is isomorphic to $\mathsf{B}_{c, w}$ via $(x_0, b_0, \dot{w})$-dependent translation $h \mapsto (x_0 h, h^{-1} b_0 h)$), so each $Z_w$ is irreducible of dimension $\dim G_c$ (\cite[Prop.~1.2(c) \& Prop.~4.5]{LuIC} and \cite[Cor.~5.6.6, Cor.~5.6.7, \& Thm.~13.1.3]{EGA4}). Since $\mathsf{T}_{c, \sreg} \neq \emptyset$ places $(t, \mathsf{B}_c, \dot{w}\mathsf{B}_c\dot{w}^{-1}) \in Z_w(\algk) \cap \pr_1^{-1}(G_{c, \sreg})(\algk)$ for $t \in \mathsf{T}_{c, \sreg}(\algk)$, each closed complement $Z_w \setminus \pr_1^{-1}(G_{c, \sreg}) \subsetneq Z_w$ has dimension $< \dim G_c$; stratifying $(\widetilde{G}_c \times_{G_c} \widetilde{G}_c)_{\red} \setminus \pr_1^{-1}(G_{c, \sreg})$ by $\{Z_w \setminus \pr_1^{-1}(G_{c, \sreg})\}_{w \in \bWeyl{G_c}}$ forces every nonempty $S_r := \{g \in G_c : \dim \pi_{G_c}^{-1}(g) \ge r\}$ ($r \in \ZZpos$, disjoint from $G_{c, \sreg}$) to satisfy $\dim S_r + 2r \le \dim \pr_1^{-1}(S_r) \le \dim\bigl((\widetilde{G}_c \times_{G_c} \widetilde{G}_c)_{\red} \setminus \pr_1^{-1}(G_{c, \sreg})\bigr) \le \dim G_c - 1$ \cite[Cor.~5.6.7 \& Thm.~13.1.3]{EGA4}. With Verdier self-duality on smooth $\widetilde{G}_c$ \cite[Exp.~XVIII, Thm.~3.2.5]{SGA4}, this bound establishes smallness (\cite[Prop.~4.5]{LuIC} and \cite[\S 1.2, Lem.~1.2.1 \& Thm.~1.2.2]{Lau89}) and the $(\mathsf{T}_c, \mathsf{B}_c)$-canonical $\IC$ isomorphism over $\Fq$ \cite[Cor.~1.4.25, Prop.~2.1.9, \& 4.2.4]{BBD}. Since $L_w$ on $G_c \times^{\mathsf{T}_c} \mathsf{T}_{c, \sreg}$ is independent of the lift $\dot{w}$ and obeys $L_{w_1} \circ L_{w_2} = L_{w_1 w_2}$ and $F \circ L_w = L_{F(w)} \circ F$, full faithfulness of $\IC(G_c, -)$ extends $L_w^*$ uniquely to $R\pi_{G_c, !}\Qlb$ and $\Qsheaf{\mathsf{T}_c}{G_c}$ with $L_{w_1 w_2}^* = L_{w_2}^* \circ L_{w_1}^*$ and $L_w^* \circ F_{\mathsf{T}_c}^* = F_{\mathsf{T}_c}^* \circ L_{F(w)}^*$.

(3) Proper base change \cite[Arcata~IV, Thm.~5.4]{SGA45}, the projection formula \cite[Exp.~XVII, Prop.~5.2.9]{SGA4} (\cref{prop:collapse-transporter-tw}(1)), and topological invariance \cite[Exp.~VIII, Thm.~1.1]{SGA4} along the nilpotent thickenings $\widetilde{\Unip}_{G_c} \Inj \Unip_{G_c} \times_{G_c} \widetilde{G}_c$ and $\Wgp{\mathcal{O}'} \Inj \Unip_{\mathcal{M}_{\mathcal{O}'}} \times_{\Unip_{G_c}} \widetilde{\Unip}_{G_c}$ yield~(3), with $\dim \Wgp{\mathcal{O}} = m_c$ by \cref{lem:demazure-rank-equality}.
\end{proof}

For $(c, \mathcal{O}) \in \Omegamax$, $B_c = T \ltimes U_c \subset G_c$, and $y \in \mathcal{O}(\algk)$ satisfying $\tau_{1, y}|_{(U_y^c)^\circ} = 0$, write $\bar{\tau}_{1, y} : \pi_0(U_y^c)(\algk) \to \Ga(\algk)$ for the induced $\Int(\pi_0(R_y^c)(\algk))$-invariant homomorphism.

\begin{lemma}[Artin--Schreier dichotomy and identity-fiber surjection]\label{lem:as-dichotomy-surj}
Fix $(c, \mathcal{O}) \in \Omegamax$ and a Borel subgroup $B_c = T \ltimes U_c \subset G_c$.
\begin{enumerate}
\item For any connected $\algk$-group $U^\circ$, every multiplicative $\Qlb$-local system $\mathcal{L} \not\cong \Qlb$ of rank~$1$ on $U^\circ$ satisfies $\RGaC(U^\circ, \mathcal{L}) = 0$. For every $y \in \mathcal{O}(\algk)$, on $(U_y^c)^\circ$ we have $(\tau_{1, y}|_{(U_y^c)^\circ})^*\Lsheaf{\psi^{-1}, \algk} \cong \Qlb$ if and only if $a_\psi \tau_{1, y}|_{(U_y^c)^\circ} = g^p - g$ for some $g \in \Hom_{\algk\text{-}\gp}((U_y^c)^\circ, \Ga)$; if $\psi \neq 1$ and $\tau_{1, y}|_{(U_y^c)^\circ}$ is $\wp_p$-reduced, then $(\tau_{1, y}|_{(U_y^c)^\circ})^*\Lsheaf{\psi^{-1}, \algk} \cong \Qlb \iff \tau_{1, y}|_{(U_y^c)^\circ} = 0$, descending $\tau_{1, y}|_{U_y^c}$ to $\bar{\tau}_{1, y}$.
\item Extending $B_c$ to $B_T = T \ltimes U_T \subset G$ and $\tau_{1, y}$ to $H_y \to \Ga$ ($h' \mapsto \tau_1(g^{-1} h' g)$ for $y = gH \in \mathcal{O}(\algk)$), we have $\tau_{1, y}(U_y^\circ) = \tau_{1, y}((U_y^c)^\circ)$.
\item We have $\mathcal{V}_{\open} \in \Bmaxgptw{\mathcal{O}}{\tau_1} \subset \Bmaxgptw{\mathcal{O}}{\tau_1, \psi}$, $\dim_{\Qlb} \Vgptw{c}{\mathcal{O}}{\psi} \ge 1$ \textup{(}pure of weight~$0$ on $(\Omegamax)^F$\textup{)}, formula~\eqref{eq:vgp-tw-dim} whenever $\Bmaxgptw{\mathcal{O}}{\tau_1, \psi} = \Bmaxgptw{\mathcal{O}}{\tau_1}$, and $\dim_{\Qlb} \Vgptw{c}{\mathcal{O}}{\psi} = 1 \iff U_{y_{\gen}}^c = \{1\}$ on $\mathcal{V}_{\open}$ and $\Bmaxgptw{\mathcal{O}}{\tau_1, \psi} = \{\mathcal{V}_{\open}\}$.
\item For $(c, \mathcal{O}) \in (\Omegamax)^F$, excising $\Wgp{\mathcal{O}} \setminus (\{1\} \times \mathcal{O} \times \Bflag_{G_c})$ yields a $(\mathsf{T}_c, \mathsf{B}_c)$-canonical surjection $\Vgptw{c}{\mathcal{O}}{\psi} \Surj \varepsilon_{\bWeyl{G_c}}^{\trivF}$, which is an isomorphism if and only if $\dim_{\Qlb} \Vgptw{c}{\mathcal{O}}{\psi} = 1$.
\end{enumerate}
\end{lemma}

\begin{proof}
(1) Pushing a rigidified isomorphism $m_{U^\circ}^*\mathcal{L} \cong \mathcal{L} \boxtimes \mathcal{L}$ forward along $\pr_1 : U^\circ \times U^\circ \to U^\circ$ via $(x, u) \mapsto (x, xu)$ \cite[Exp.~XVII, Prop.~5.2.9]{SGA4} gives a rigidification-dependent isomorphism $\underline{\Hc^i(U^\circ, \mathcal{L})}_{U^\circ} \cong \mathcal{L} \otimes_{\Qlb} \underline{\Hc^i(U^\circ, \mathcal{L})}_{U^\circ}$, forcing $\Hc^i(U^\circ, \mathcal{L}) = 0$ if $\mathcal{L} \not\cong \Qlb$ by $\pi_1^{\et}(U^\circ, 1)$-Jordan--H\"older uniqueness. On connected $(U_y^c)^\circ$, we have $(\tau_{1, y}|_{(U_y^c)^\circ})^*\Lsheaf{\psi^{-1}, \algk} \cong \Qlb \iff a_\psi \tau_{1, y}|_{(U_y^c)^\circ} = g^p - g$ for some $g \in \algk[(U_y^c)^\circ]$ with $g(1) = 0$ \cite[Arcata~I, 6.5, Arcata~II, 2.1, \& Sommes trig., \S\S 1.3--1.4, 1.6--1.8, Exemple~3.5]{SGA45}. Since $\wp_p(g(xz) - g(x) - g(z)) = 0$, the morphism $(x, z) \mapsto g(xz) - g(x) - g(z)$ maps connected $((U_y^c)^\circ)^2$ to $\Fp$ via $0$ at $(1, 1)$, so $g \in \Hom_{\algk\text{-}\gp}((U_y^c)^\circ, \Ga)$.

(2) Set $U := U_y^\circ$, so $(U^{D_c})^\circ = (U_y^c)^\circ$ by \cref{thm:incarnation-omega-max}(2), and put $\eta := \tau_{1, y}|_U : U \to \Ga$ (independent of $g$ by \cref{lem:jordan-kummer}(1)). If $\eta = 0$, then $\eta(U) = \{0\} = \eta((U^{D_c})^\circ)$; if $\eta \neq 0$, then $\eta(U) = \Ga$. The smooth normal $D_c$-stable subgroup $N_y := \ker(\eta)_{\red} \trianglelefteq U$ \cite[Cor.~1.39 \& Cor.~1.87]{M} gives a smooth quotient $\pi_Q : U \Surj Q_y := U / N_y$ \cite[Cor.~5.26, Thm.~5.39, \& Prop.~5.59]{M} onto the connected $1$-dimensional group $Q_y$ with an exact sequence $0 \to \Lie(N_y) \to \Lie(U) \xrightarrow{d\pi_Q} \Lie(Q_y) \to 0$ \cite[Prop.~1.28, Prop.~1.37, Prop.~5.23, \& 10.14]{M}. Factoring $\eta = \bar{\eta} \circ \pi_Q$ ($\ker(\bar{\eta})(\algk) = \{1\}$), the $\Int(D_c)$-invariance of $\eta$ makes $D_c$ act as the identity on $Q_y(\algk)$ and hence on the smooth group $Q_y$, so $\Lie(Q_y)^{D_c} = \Lie(Q_y) \neq \{0\}$. Thus exactness of $D_c$-invariants \cite[Prop.~10.15, Prop.~10.34, Thm.~12.12, \& Thm.~13.1]{M} gives surjective $d\pi_Q : \Lie((U^{D_c})^\circ) = \Lie(U)^{D_c} \Surj \Lie(Q_y)$, $\pi_Q((U^{D_c})^\circ) = Q_y$, and $\eta((U^{D_c})^\circ) = \bar{\eta}(Q_y) = \Ga = \eta(U)$.

(3) By \cref{lem:demazure-rank-equality}, we have $\dim U_{y_{\gen}}^c = 0$, giving $(U_{y_{\gen}}^c)^\circ = \{1\}$ and $\mathcal{V}_{\open} \in \Bmaxgptw{\mathcal{O}}{\tau_1}$. Over $G_c \cdot (\mathcal{V} \times \{B_c\})$ for $\mathcal{V} = B_c \cdot y \in B_c \backslash \mathcal{O}$ (\cref{prop:centralizer-sphericity}(2)), factoring $\widetilde{S}_{\mathcal{V}} := G_c \times^{R_y^c} U_y^c \Inj (G_c / R_y^c) \times \Unip_{G_c} \to G_c \cdot (\mathcal{V} \times \{B_c\}) \times \Unip_{G_c}$ along the finite purely inseparable orbit map $G_c / R_y^c \to G_c \cdot (\mathcal{V} \times \{B_c\})$ makes $\widetilde{S}_{\mathcal{V}} \to W_{\mathcal{V}} := \pr_{23}^{-1}(G_c \cdot (\mathcal{V} \times \{B_c\}))_{\red}$ a finite universal homeomorphism (\cite[Prop.~5.23, Prop.~5.25, Cor.~5.26, Thm.~5.28, Thm.~5.39, Prop.~7.15, Rem.~7.16(c), \& Prop.~7.17]{M} and \cite[Prop.~2.4.5 \& Prop.~2.7.1]{EGA4}) of pure dimension $\dim G_c - \dim \redquot{B_c}(R_y^c)$. On $\Bmaxgp{\mathcal{O}}$, it decomposes into smooth $m_c$-dimensional varieties $Y_{\mathfrak{o}} := G_c \times^{R_{y, [\gamma]}^c} (\gamma (U_y^c)^\circ)$ indexed by $\mathfrak{o} = [\gamma] \in \pi_0(U_y^c)(\algk) /_{\!\Int} \pi_0(R_y^c)(\algk)$, where $R_{y, [\gamma]}^c := \Stab_{R_y^c}(\gamma (U_y^c)^\circ)$. Excising the closed locus $Z := \bigcup_{\mathcal{V} \notin \Bmaxgp{\mathcal{O}}} \algclos{W_{\mathcal{V}}} \cup \bigcup_{\mathcal{V} \in \Bmaxgp{\mathcal{O}}} (\algclos{W_{\mathcal{V}}} \setminus W_{\mathcal{V}}) \subset \Wgp{\mathcal{O}}$ ($\dim Z \le m_c - 1$, leaving dense open subvarieties $Y_{\mathfrak{o}}^\circ \subset Y_{\mathfrak{o}}$ of pure dimension $m_c$) \cite[Exp.~VIII, Thm.~1.1 \& Exp.~XVII, (5.1.16.2) \& 5.2.8.1]{SGA4} yields an isomorphism
\[
\Vgptw{c}{\mathcal{O}}{\psi} \isomto \bigoplus_{\mathcal{V} \in \Bmaxgp{\mathcal{O}}, \, \mathfrak{o}} \Hc^{2 m_c}\bigl(Y_{\mathfrak{o}}, \, \Lsheaf{\psi^{-1}, \mathcal{O}}\bigr)(m_c)
\]
(depending on $B_c$ and the orbit and component representatives). On $(\Omegamax)^F$ (where $F_{\mathsf{T}_c}^*$ agrees with $F^*$ on $\Wgp{\mathcal{O}}$ by \cref{lem:strong-reg-small}(3)), choosing a finite extension $\Fqn{m_0}/\Fq$ over which $B_c$, these representatives, $Z$, and each $Y_{\mathfrak{o}}$ descend with $Y_{\mathfrak{o}}^\circ(\Fqn{m_0}) \neq \emptyset$, this excision is $F^{m_0}$-equivariant and Poincar\'e duality on smooth $Y_{\mathfrak{o}}^\circ$ \cite[Exp.~XVIII, Thm.~3.2.5]{SGA4} embeds each dual $F^{m_0}$-equivariantly into a weight-$0$ stalk of $\Lsheaf{\psi, \mathcal{O}}$, proving pure weight~$0$.

By~(1) and the Leray spectral sequence along $\widetilde{S}_{\mathcal{V}} \to G_c / R_y^c$ \cite[Exp.~XVII, (5.1.8.2) \& Prop.~5.2.8]{SGA4}, we have $\Hc^{2 m_c}(Y_{\mathfrak{o}}, \Lsheaf{\psi^{-1}, \mathcal{O}}) = 0$ if $\mathcal{V} \notin \Bmaxgptw{\mathcal{O}}{\tau_1, \psi}$. When $\tau_{1, y}|_{(U_y^c)^\circ} = 0$, the constant value $\tilde{\tau}_{1, \mathcal{O}}|_{Y_{\mathfrak{o}}} = \tau_{1, y}(\gamma)$ gives $\dim_{\Qlb} \Hc^{2 m_c}(Y_{\mathfrak{o}}, \Lsheaf{\psi^{-1}, \mathcal{O}}) = 1$ \cite[Exp.~XVIII, Thm.~2.9, Rem.~2.10.1, \& Thm.~3.2.5]{SGA4} and \eqref{eq:vgp-tw-dim} (contributing $1$ on $\mathfrak{o}_1 = \{[1]\}$ of $\mathcal{V}_{\open}$, plus at least $1$ more if $U_{y_{\gen}}^c \neq \{1\}$). For any $\mathcal{V} \in \Bmaxgptw{\mathcal{O}}{\tau_1, \psi}$ ($a_\psi \tau_{1, y}|_{(U_y^c)^\circ} = g_0^p - g_0$ with $g_0 \in \Hom_{\algk\text{-}\gp}((U_y^c)^\circ, \Ga)$), the relation $\wp_p(g_0(r u_0 r^{-1}) - g_0(u_0)) = 0$ on connected $(U_y^c)^\circ$ forces $g_0(r u_0 r^{-1}) = g_0(u_0)$ for all $r \in R_y^c(\algk)$, descending $g_0$ to $Y_{\mathfrak{o}_1}$ with $\dim_{\Qlb} \Hc^{2 m_c}(Y_{\mathfrak{o}_1}, \Lsheaf{\psi^{-1}, \mathcal{O}}) = 1$.

(4) Put $N_c := \dim \Bflag_{G_c}$ and $i_1 : \{1\} \Inj \Unip_{G_c}$. The closed subvariety $Z_1 := \{1\} \times \mathcal{O} \times \Bflag_{G_c} \Inj \Wgp{\mathcal{O}}$ satisfies $\dim Z_1 = \dim \mathcal{O} + N_c = m_c$, $\Lsheaf{\psi^{-1}, \mathcal{O}}|_{Z_1} \isomto \Qlb$, and $\dim(\Wgp{\mathcal{O}} \setminus Z_1) \le m_c$, and under \cref{lem:strong-reg-small}(3) the excision map on $\Hc^{2 m_c}$ is induced by the $\langle F \rangle \ltimes \bWeyl{G_c}$-equivariant adjunction $\Qsheaf{\mathsf{T}_c}{G_c} \to i_{1, *} i_1^* \Qsheaf{\mathsf{T}_c}{G_c}$ pulled back along $\ev_{\gp}$. At $u = 1$, we have $(\Qsheaf{\mathsf{T}_c}{G_c})_1 \isomto \RGamma(\Bflag_{G_c}, \Qlb)$ canonically (\cref{lem:strong-reg-small}(3)); comparing $q^{-k d_0 N_c}\Tr((F_{\mathsf{T}_c}^*)^{k d_0} \circ L_w^*, (\Qsheaf{\mathsf{T}_c}{G_c})_1)$ (where $i < 2 N_c$ degrees decay as $O(q^{-k d_0 / 2})$ by \cite[Thm.~3.3.1]{D}) with $q^{-k d_0 N_c}\Green{T_w}{G_c}{k d_0}(1) \to \varepsilon_{\bWeyl{G_c}}(w)$ (for an $F^{k d_0}$-stable maximal torus $T_w = g_w \mathsf{T}_c g_w^{-1} \subset G_c$ obeying $g_w^{-1} F^{k d_0}(g_w) \mathsf{T}_c = w$) over $\Fqn{k d_0}$ as $k \to \infty$ ($d_0 := |\bWeyl{G_c}| \cdot |\langle F|_{\bWeyl{G_c}} \rangle|$, via \cref{lem:weyl-sign}, \cite[Thm.~7.1]{DL}, \cite[Thm.~1.14]{Lu2}, \cite[1.7, 1.9, \& 2.17]{Sho1}, \cite[Thm.~5.5]{Sho2}, and \cite[\S\S 2.1, 2.3]{Geck20}) yields a $(\mathsf{T}_c, \mathsf{B}_c)$-canonical isomorphism $H^{2 N_c}((\Qsheaf{\mathsf{T}_c}{G_c})_1)(N_c) \isomto \varepsilon_{\bWeyl{G_c}}^{\trivF}$; excision and the K\"unneth formula \cite[Exp.~XVII, (5.1.16.2), 5.2.8.1, \& Thm.~5.4.3, \& Exp.~XVIII, Thm.~2.9, Rem.~2.10.1, \& Thm.~3.2.5]{SGA4} then yield the $(\mathsf{T}_c, \mathsf{B}_c)$-canonical $\langle F \rangle \ltimes \bWeyl{G_c}$-surjection $\Vgptw{c}{\mathcal{O}}{\psi} \Surj \varepsilon_{\bWeyl{G_c}}^{\trivF}$.
\end{proof}

\begin{proof}[Proof of \cref{thm:group-side-twisted}]
(1) By \cref{lem:demazure-rank-equality}, we have $\dim \Wgp{\mathcal{O}} = m_c$ on $\Omegamax$. Fix $(c, \mathcal{O}) \in (\Omegamax)^F$. By \cref{lem:strong-reg-small}(3) and \cref{lem:as-dichotomy-surj}(3), the space $\Vgptw{c}{\mathcal{O}}{\psi}$ is pure of weight~$0$ with $\dim_{\Qlb} \Vgptw{c}{\mathcal{O}}{\psi} \ge 1$; set $M := \rho^{\gp}(w_T F)^{-1} \in \GL(\Vgptw{c}{\mathcal{O}}{\psi})$ (the $(m_c)$-twisted operator induced by $M_0 := F_{\mathsf{T}_c}^* \circ L_{w_T}^*$ on $\Qsheaf{\mathsf{T}_c}{G_c}$ and $\RGaC(\Wgp{\mathcal{O}}, \Lsheaf{\psi^{-1}, \mathcal{O}})$).

\emph{Step 1: Rationality of $S_{\mathcal{O}, T, \psi}(\nu)$.} Let $\sigma \in \Aut(\Qlb/\QQ)$ and set $N := \dim G_c$, so $u^{p^N} = 1$ for all $u \in \Unip_{G_c}(\algk)$ \cite[Cor.~14.17, Cor.~14.55, Thm.~16.33, \& Cor.~17.34]{M}. Choose $k, k^* \in \ZZpos$ with $\gcd(k, p) = 1$, $k k^* \equiv 1 \pmod{p^N}$, and $\sigma(\zeta) = \zeta^k$ for all $\zeta \in \mun{p^N}(\Qlb)$. For each $y \in \mathcal{O}^{F^\nu}$, the bijection $u \mapsto u^k$ permutes $(\Unip_{G_c} \cap M_y)^{F^\nu}$ and satisfies $\sigma(\psi_{[\nu]}(-\tau_{1, y}(u))) = \psi_{[\nu]}(-\tau_{1, y}(u^k))$ together with $\sigma(\Green{T}{G_c}{\nu}(u)) = \Green{T}{G_c}{\nu}(u) = \Green{T}{G_c}{\nu}(u^k)$ (by restricting the $\ZZ$-virtual character $\DLnu{T}{1}{G_c}{\nu}$ of \cite[1.20, Prop.~3.3, \& Def.~4.1]{DL} to the $p$-group $\langle u \rangle$). Re-indexing $u' := u^k$ shows that $\sigma(S_{\mathcal{O}, T, \psi}(\nu)) = S_{\mathcal{O}, T, \psi}(\nu)$, hence $S_{\mathcal{O}, T, \psi}(\nu) \in \QQ$ for all $\nu \in \ZZpos$.

\emph{Step 2: Finite order of $M$.} Set $d_0 := |\bWeyl{G_c}| \cdot |\langle F|_{\bWeyl{G_c}} \rangle|$ and $m_0 := d_0 \cdot \max(1, |\Irr_{m_c}(\Wgp{\mathcal{O}})|!)$, and choose $d \in \ZZpos$ as in \cref{prop:collapse-transporter-tw}(2) divisible also by $p m_0$ across all $(c, \mathcal{O}) \in (\Omegamax)^F$. Then $M_0^{m_0} = (F_{\mathsf{T}_c}^*)^{m_0}$ (with $F_{\mathsf{T}_c}^{m_0}$ stabilizing every $Y \in \Irr_{m_c}(\Wgp{\mathcal{O}})$) induces $M^{m_0} = q^{-m_0 m_c}(F_{\mathsf{T}_c}^*|_{\Hc^{2 m_c}})^{m_0}$ on $\Vgptw{c}{\mathcal{O}}{\psi}$. Excising $\Wgp{\mathcal{O}} \setminus \bigsqcup_{Y \in \Irr_{m_c}(\Wgp{\mathcal{O}})} U_Y$ for $U_Y := Y^{\sm} \setminus \bigcup_{Y' \in \Irr(\Wgp{\mathcal{O}}) \setminus \{Y\}} Y'$ \cite[Exp.~XVII, (5.1.16.2) \& 5.2.8.1]{SGA4}, any $U_Y$ with $\Hc^{2 m_c}(U_Y, \Lsheaf{\psi^{-1}, \mathcal{O}}) \neq 0$ has $\Lsheaf{\psi^{-1}, \mathcal{O}}|_{U_{Y, \algk}} \cong \Qlb$ by Poincar\'e duality \cite[Exp.~XVIII, Thm.~3.2.5]{SGA4}; over $\Fqn{m_0}$, the geometrically trivial Artin--Schreier $\Fp$-torsor $t^p - t = a_\psi \tilde{\tau}_{1, \mathcal{O}}$ on $U_Y$ has $F^{m_0}$ permuting its $p$ components by an $\Fp$-translation, so $M^{p m_0} = M^d = \id_{\Vgptw{c}{\mathcal{O}}{\psi}}$.

\emph{Step 3: Weil~II limit, $\ZZ$-integrality, and specialization to $\nu = 1$.} Conjugation by $g_c$ intertwines $F_T^*$ on $\Qsheaf{T}{G_c}$ with $M_0$ on $\Qsheaf{\mathsf{T}_c}{G_c}$. By \cite[Thm.~1.14 \& Prop.~8.15]{Lu2}, \cite[Thm.~2.3.1]{Lau89}, \cite[1.7, (1.7.1), 1.9, (1.9.1), 2.17, 2.18, Thm.~2.2, \& Thm.~7.4]{Sho1}, \cite[Thm.~5.5]{Sho2}, \cite[\S\S 2.1, 2.3]{Geck20}, \cite[Rapport, Thm.~3.2]{SGA45}, and \cref{lem:strong-reg-small}(3), for all $\nu \in \Pprog{d}$ we have
\[
r_\nu := \frac{|G_c^{F^\nu}|}{q^{\nu \dim G_c}} \, q^{\nu \dim c} S_{\mathcal{O}, T, \psi}(\nu)
= q^{-\nu m_c} \Tr\Bigl(M_0^\nu, \, \RGaC\bigl(\Wgp{\mathcal{O}}, \, \Lsheaf{\psi^{-1}, \mathcal{O}}\bigr)\Bigr) \in \QQ.
\]
For every $\sigma \in \Aut(\Qlb/\QQ)$ and $\nu \in \Pprog{d}$, since $M^d = \id_{\Vgptw{c}{\mathcal{O}}{\psi}}$ gives $q^{-\nu m_c}\Tr(M_0^\nu, \Hc^{2 m_c}(\Wgp{\mathcal{O}}, \Lsheaf{\psi^{-1}, \mathcal{O}})) = \Tr(M^\nu, \Vgptw{c}{\mathcal{O}}{\psi}) = \Tr(M, \Vgptw{c}{\mathcal{O}}{\psi})$ and $\Lsheaf{\psi^{-1}, \mathcal{O}}$ is $(\iota_{\CC} \circ \sigma)$-pure of weight~$0$, Deligne's weight bound \cite[Thm.~3.3.1]{D} over $\Fqn{d_0}$ yields $|\iota_{\CC}(\sigma(r_\nu - \Tr(M, \Vgptw{c}{\mathcal{O}}{\psi})))| \le B'_{(G_c, \mathcal{O}, \psi)} q^{-\nu/2}$, where $B'_{(G_c, \mathcal{O}, \psi)} := \sum_{i < 2 m_c} \dim_{\Qlb} \Hc^i(\Wgp{\mathcal{O}}, \Lsheaf{\psi^{-1}, \mathcal{O}})$. Since $|G_c^{F^\nu}| / q^{\nu \dim G_c} \to 1$ (\cite[Exp.~XVII, 5.2.8.1 \& Exp.~XVIII, Thm.~2.9, Rem.~2.10.1, \& Thm.~3.2.5]{SGA4}, \cite[Rapport, Thm.~3.2]{SGA45}, and \cite[Thm.~3.3.1]{D}), $\sigma(r_\nu) = r_\nu$, and $M^d = \id_{\Vgptw{c}{\mathcal{O}}{\psi}}$, letting $\Pprog{d} \ni \nu \to \infty$ gives
\[
\sigma\bigl(\Tr(M, \Vgptw{c}{\mathcal{O}}{\psi})\bigr) = \lim_{\Pprog{d} \ni \nu \to \infty} q^{\nu \dim c} S_{\mathcal{O}, T, \psi}(\nu) = \Tr(M, \Vgptw{c}{\mathcal{O}}{\psi}) \in \QQ \cap \algclos{\ZZ} = \ZZ.
\]
Applying $\zeta_d \mapsto \zeta_d^{-1}$ yields $\Tr(w_T F, \Vgptw{c}{\mathcal{O}}{\psi}) = \Tr(M^{-1}, \Vgptw{c}{\mathcal{O}}{\psi}) = \Tr(M, \Vgptw{c}{\mathcal{O}}{\psi}) \in \ZZ$, independent of $(\mathsf{T}_c, \mathsf{B}_c, g_c)$. In \eqref{eq:collapsed-period-tw} (\cref{prop:collapse-transporter-tw}(2)), terms with $\Irr(T_{\jmath, \iota})^F = \emptyset$ vanish identically on $\Pprog{d}$, sub-maximal orbits $\dim \mathcal{O}' < \dim B_\iota - \dim T_{\jmath, \iota}$ contribute $\lim_{\Pprog{d} \ni \nu \to \infty} T_{\jmath, \iota, \mathcal{O}'}(\nu) S_{\mathcal{O}', T, \psi}(\nu) = 0$ (\cref{lem:demazure-rank-equality}), and on maximal-rank orbits the limit $\Tr(w_T F, \Vgptw{\algclos{C}}{\mathcal{O}}{\psi})$ (depending on $C \in \Irr(T_{\jmath, \iota})^F$ only through $G_{\algclos{C}} = G_\iota$ and $\mathcal{O}$) distributes across $\sum_{C \in \Irr(T_{\jmath, \iota})^F} t_{\algclos{C}, \mathcal{O}, \chi, \theta}$; re-indexing via $\MapMT : (\Phimax)^F \isomto (\Omegamax)^F$ (\cref{thm:incarnation-omega-max}(1)) and applying \cref{lem:vandermonde-rigidity} via $\iota_{\CC}$ to $k \mapsto \Perfn(1 + kd, T, \chi, \phi)$ at $k = 0$ ($\nu = 1$) prove \eqref{eq:group-twisted-trace}.

(2) Part~(2) follows from \cref{lem:as-dichotomy-surj}(1),(3),(4) and \cref{lem:weyl-sign}, with formula~\eqref{eq:group-twisted-trace} supplying identity~\eqref{eq:star-tw-collapse}.
\end{proof}

\section{Prime-to-\texorpdfstring{$p$}{p} Splitting, Shifted Cotangent Bundles, and the Relative Laumon Bridge}\label{sec:fourier-bridge}

From \eqref{eq:group-twisted-trace} on $(\Omegamax)^F$, we pass in $\Derivedm(\Spec \Fq, \Qlb)$ from $\Vgptw{c}{\mathcal{O}}{\psi}$ to $\Vcottw{c}{\mathcal{O}}{d\tau_1}$ via prime-to-$p$ central splitting (\cref{lem:central-isogeny-crs}), a section-free shifted subbundle Fourier--Deligne transform (\cref{prop:shifted-subbundle-ft}), and relative Parseval duality (\cref{thm:shifted-fourier-bridge}), avoiding nondegenerate $\Ad(G_0)$-invariant symmetric bilinear forms $\kappa$ on $\mathfrak{g}_0 = \Lie(G_0)$, \textup{(H3)}, and Plancherel sums.

\subsection{Prime-to-\texorpdfstring{$p$}{p} central isogeny splitting, quasi-logarithms, and linearization in \texorpdfstring{\textup{($\Htwoptau$)}}{(H2'-tau)}}\label{subsec:splitting-quasilog}

Let $c = s_0 \cdot T_c \subset T$ be a smooth closed coset ($G_{c, 0} \subset G_0$ and $\mathfrak{g}_{c, 0} = \Lie(G_{c, 0})$ over $\Fq$ when $c$ is $F$-stable). Write $\mathfrak{z}(\mathfrak{j})$ for the center of a Lie algebra~$\mathfrak{j}$. When $c$ is $F$-stable, write $G_{c, \der, 0} := [G_{c, 0}, G_{c, 0}]$ for the derived subgroup, $\pi_{\scform} : G_{c, \scform, 0} \to G_{c, \der, 0}$ for its simply connected cover \cite[Def.~18.7, Thm.~18.25, Rem.~18.27, Prop.~19.21(c), \& Cor.~21.50]{M} ($\mathfrak{g}_{c, \scform, 0} := \Lie(G_{c, \scform, 0})$), and $\pi_{\centTag} : Z(G_{c, 0})^\circ \times G_{c, \scform, 0} \to G_{c, 0}$ for $(z, g) \mapsto z \pi_{\scform}(g)$. For any maximal torus $T' \subset G_c$ ($\mathfrak{t}' = \Lie(T')$), put $(\mathfrak{t}')_{\crs} := \{X \in \mathfrak{t}' : d\alpha(X) \neq 0 \text{ for all } \alpha \in \Phi(G_c, T')\} \subset \mathfrak{t}'$; at $T' = T$ we write $\mathfrak{t}_{\crs}$, with canonical restriction morphisms $\gitquot{\mathfrak{t}}{\Weyl{G_c}(T)} \to \gitquot{\mathfrak{g}_c}{G_c} = \Spec \algk[\mathfrak{g}_c]^{G_c}$ and $\gitquot{\mathfrak{t}^*}{\Weyl{G_c}(T)} \to \gitquot{\mathfrak{g}_c^*}{G_c}$. Alongside $\mathfrak{t}_{\crs}^*$ and $\mathfrak{g}_{c, \rssub}^*$ in \eqref{eq:t-crs-def} and the dual Grothendieck--Springer resolutions $\pi_c : \widetilde{\mathfrak{g}}_c \to \mathfrak{g}_c$ and $\pi_c^* : \widetilde{\mathfrak{g}}_c^* \to \mathfrak{g}_c^*$ (\cref{def:omega-twisted}(3), \cref{subsec:main-results}, and \cite[\S 5.1]{Let05}), put $\mathfrak{g}_{c, \rssub} := \Ad(G_c) \cdot \mathfrak{t}_{\crs} \subset \mathfrak{g}_c$, $\widetilde{\mathfrak{g}}_{c, \rssub} := \pi_c^{-1}(\mathfrak{g}_{c, \rssub})$, and $\widetilde{\mathfrak{g}}_{c, \rssub}^* := (\pi_c^*)^{-1}(\mathfrak{g}_{c, \rssub}^*)$, with action morphisms $\pi_{T, \mathfrak{g}_c}^{\rssub} : G_c \times^T \mathfrak{t}_{\crs} \to \mathfrak{g}_{c, \rssub}$ ($[g, X] \mapsto \Ad(g)X$) and $\pi_{T, \mathfrak{g}_c^*}^{\rssub} : G_c \times^T \mathfrak{t}_{\crs}^* \to \mathfrak{g}_{c, \rssub}^*$ ($[g, \xi] \mapsto \Ad^*(g)\xi$). For any Borel pair $(T', B')$ of $G_c$, the Weyl group $\Weyl{G_c}(T')$ acts on $G_c \times^{T'} (\mathfrak{t}')_{\crs}$ and $G_c \times^{T'} (\mathfrak{t}')_{\crs}^*$ via $L_w([x, X]) := [x\dot{w}^{-1}, \Ad(\dot{w})X]$ and $L_w([x, \xi]) := [x\dot{w}^{-1}, \Ad^*(\dot{w})\xi]$, independently of the lift $\dot{w} \in N_{G_c}(T')(\algk)$ of $w \in \Weyl{G_c}(T')$. When $c$ is $F$-stable and $p \nmid |\Weyl{G_c}(T)|$, both $\pi_{T, \mathfrak{g}_c}^{\rssub}$ and $\pi_{T, \mathfrak{g}_c^*}^{\rssub}$ are finite \'etale $\Weyl{G_c}(T)$-Galois covers over $\Fq$ (\cref{lem:central-isogeny-crs}(2)), giving canonically over $\Fq$:
\begin{align*}
\Rsheaf{T}{1}{\mathfrak{g}_c} &:= \IC\Bigl(\mathfrak{g}_c, \, \bigl(\pi_{T, \mathfrak{g}_c}^{\rssub}\bigr)_!\Qlb[\dim G_c]\Bigr)[-\dim G_c], \\
\Rsheaf{T}{1}{\mathfrak{g}_c^*} &:= \IC\Bigl(\mathfrak{g}_c^*, \, \bigl(\pi_{T, \mathfrak{g}_c^*}^{\rssub}\bigr)_!\Qlb[\dim G_c]\Bigr)[-\dim G_c].
\end{align*}

For $(\mathsf{T}_c, \mathsf{B}_c) \subset G_{c, 0}$ over $\Fq$ ($\mathfrak{t}_{\mathsf{T}_c} := \Lie(\mathsf{T}_c)$, $\mathfrak{u}_{\mathsf{U}_c} := \Lie(\mathsf{U}_c)$, and $\mathfrak{b}_{\mathsf{B}_c} := \Lie(\mathsf{B}_c) = \mathfrak{t}_{\mathsf{T}_c} \oplus \mathfrak{u}_{\mathsf{U}_c}$), conjugation and $(\Ad, \Ad^*)$ give $\mathsf{B}_c$-canonical $\Fq$-isomorphisms $G_c / \mathsf{B}_c \isomto \Bflag_{G_c}$, $G_c \times^{\mathsf{B}_c} \mathfrak{b}_{\mathsf{B}_c} \isomto \widetilde{\mathfrak{g}}_c$, and $G_c \times^{\mathsf{B}_c} \Ann_{\mathfrak{g}_c^*}(\mathfrak{u}_{\mathsf{U}_c}) \isomto \widetilde{\mathfrak{g}}_c^*$, while smallness (\cref{lem:central-isogeny-crs}(3), writing $R\pi_{c, !}^* := R(\pi_c^*)_!$) gives $(\mathsf{T}_c, \mathsf{B}_c)$-canonical $\Fq$-Weil isomorphisms $\Rsheaf{\mathsf{T}_c}{1}{\mathfrak{g}_c} \isomto R\pi_{c, !}\Qlb$ and $\Rsheaf{\mathsf{T}_c}{1}{\mathfrak{g}_c^*} \isomto R\pi_{c, !}^*\Qlb$ obeying $L_{w_1 w_2}^* = L_{w_2}^* \circ L_{w_1}^*$ and $L_w^* \circ F_{\mathsf{T}_c}^* = F_{\mathsf{T}_c}^* \circ L_{F(w)}^*$ ($w, w_1, w_2 \in \bWeyl{G_c}$). For $\mathcal{O}' \in \pi_0(\Xvar^c)$ and Borel $B_c \subset G_c$, set
\begin{equation}\label{eq:E-O-tw-def}
E(\mathcal{O}') := \dim G_c - \dim \Bflag_{G_c} + \dim \mathcal{O}' - \dim c = \dim B_c + \dim \mathcal{O}' - \dim c,
\end{equation}
so $E(\mathcal{O}) = 2\dim \mathcal{O}$ on $\Omegamax$ by \eqref{eq:max-rank-dim}. Note that \textup{($\Honep$)}, \textup{($\Htwoptau$)}, and \textup{(H3)} constrain only the centralizers $G_c$ and stabilizers $M_y$ attached to $(c, \mathcal{O}) \in \Omegamax$ (\cref{thm:group-side-twisted}), rather than $G$ and $H$ globally.

\begin{lemma}[Prime-to-$p$ central isogeny splitting, Chevalley quotients, and smallness under \textup{($\Honep$)}]\label{lem:central-isogeny-crs}
For a connected reductive $\Fq$-group $G_{c, 0}$ with $F$-stable $T \subset G_c$, $(\mathsf{T}_c, \mathsf{B}_c) \subset G_{c, 0}$ over $\Fq$, and $p \nmid |\Weyl{G_c}(T)|$:
\begin{enumerate}
\item The homomorphism $\pi_{\centTag} : Z(G_{c, 0})^\circ \times G_{c, \scform, 0} \Surj G_{c, 0}$ is a prime-to-$p$ finite \'etale central $\Fq$-isogeny inducing canonical $\Ad(G_{c, 0})$-splittings $\mathfrak{z}(\mathfrak{g}_{c, 0}) \oplus \mathfrak{g}_{c, \scform, 0} \isomto \mathfrak{g}_{c, 0}$ and $\mathfrak{g}_{c, 0}^* \isomto \mathfrak{z}(\mathfrak{g}_{c, 0})^* \oplus \mathfrak{g}_{c, \scform, 0}^*$ over $\Fq$.
\item Restriction gives canonical $\Fq$-isomorphisms $\gitquot{\mathfrak{t}}{\Weyl{G_c}(T)} \isomto \gitquot{\mathfrak{g}_c}{G_c}$ and $\gitquot{\mathfrak{t}^*}{\Weyl{G_c}(T)} \isomto \gitquot{\mathfrak{g}_c^*}{G_c}$; the loci $\mathfrak{t}_{\crs} \subset \mathfrak{t}$ and $\mathfrak{t}_{\crs}^* \subset \mathfrak{t}^*$ are nonempty open dense over $\Fq$ with scheme-theoretic stabilizers $\Stab_{G_c}(X) = T = \Stab_{G_c}(\xi)$ for $X \in \mathfrak{t}_{\crs}(\algk)$ and $\xi \in \mathfrak{t}_{\crs}^*(\algk)$; and $\pi_{T, \mathfrak{g}_c}^{\rssub}$ and $\pi_{T, \mathfrak{g}_c^*}^{\rssub}$ are finite \'etale $\Weyl{G_c}(T)$-Galois covers over $\Fq$ onto the open dense subschemes $\mathfrak{g}_{c, \rssub}$ and $\mathfrak{g}_{c, \rssub}^*$ \textup{(}via $L_w$ for $w \in \bWeyl{G_c}$ at $T = \mathsf{T}_c$\textup{)}.
\item For any Borel pair $(T', B')$ of $G_c$, the maps $[g, Y] \mapsto (g B' g^{-1}, \Ad(g)Y)$ and $[g, \lambda] \mapsto (g B' g^{-1}, \Ad^*(g)\lambda)$ induce $(T', B')$-canonical isomorphisms $G_c \times^{T'} (\mathfrak{t}')_{\crs} \isomto \widetilde{\mathfrak{g}}_{c, \rssub}$ and $G_c \times^{T'} (\mathfrak{t}')_{\crs}^* \isomto \widetilde{\mathfrak{g}}_{c, \rssub}^*$ \textup{(}making $\pi_c|_{\widetilde{\mathfrak{g}}_{c, \rssub}}$ and $\pi_c^*|_{\widetilde{\mathfrak{g}}_{c, \rssub}^*}$ finite \'etale, and descending over $\Fq$ at $(\mathsf{T}_c, \mathsf{B}_c)$\textup{)}. Both $\pi_c$ and $\pi_c^*$ are proper and small over $\Fq$, giving $(\mathsf{T}_c, \mathsf{B}_c)$-canonical $\Fq$-Weil isomorphisms $\Rsheaf{\mathsf{T}_c}{1}{\mathfrak{g}_c}[\dim G_c] \isomto R\pi_{c, !}\Qlb[\dim G_c]$ and $\Rsheaf{\mathsf{T}_c}{1}{\mathfrak{g}_c^*}[\dim G_c] \isomto R\pi_{c, !}^*\Qlb[\dim G_c]$.
\end{enumerate}
The geometric assertions of~\textup{(1)}--\textup{(3)} \textup{(}omitting $\Fq$-structures, reading ``prime-to-$p$'' in~\textup{(1)} as ``of degree invertible in~$E$,'' and assuming $\charf E \neq \ell$ for the $\Qlb$-sheaf isomorphisms in~\textup{(3)}\textup{)} hold likewise over any algebraically closed field $E$ with $\charf E \nmid |\Weyl{G_c}(T)|$.
\end{lemma}

\begin{proof}
(1) For the central $\Fq$-torus $Z_0 := (Z(G_{c, 0})^\circ)_{\red}$, surjectivity of $Z_{0, \algk} \times G_{c, \der} \to G_c$ and $\pi_{\scform}$ (\cite[Cor.~1.39, Prop.~5.25, Cor.~5.26, Def.~18.7, Thm.~18.25, Rem.~18.27, Prop.~19.21(c), Cor.~21.50, Prop.~21.60, Prop.~21.61, \& A.80]{M} and \cite[Exp.~XXII, Prop.~6.2.4]{SGA3}) makes $\pi_0 := \pi_{\centTag}|_{Z_0 \times G_{c, \scform, 0}} : Z_0 \times G_{c, \scform, 0} \Surj G_{c, 0}$ faithfully flat between equal-dimensional smooth connected $\Fq$-groups. On each simple factor $G_{\scform, i}$ of $G_{c, \scform}$, every prime dividing $|X^*(Z(G_{\scform, i}))|$ ($n$ in $A_{n-1}$, and $\le 4$ otherwise) divides $|\Weyl{G_{\scform, i}}|$, so $p \nmid |\bWeyl{G_c}|$ makes $Z(G_{c, \scform})$ and $\ker(\pi_{\scform})$ prime-to-$p$ finite \'etale \cite[Rem.~12.5]{M} with $\mathfrak{z}(\mathfrak{g}_{c, \scform, 0}) = \Lie(Z(G_{c, \scform, 0})) = \{0\}$ (since $\pair{d\alpha}{d\alpha^\vee(1)} = 2 \neq 0$ forces $\mathfrak{z}(\mathfrak{g}_{c, \scform}) \subset \bigcap_\alpha \ker(d\alpha) = \Lie(Z(G_{c, \scform}))$ when $\Phi \neq \emptyset$). For any $\Fq$-algebra $R$ and $(z, g) \in (Z_0 \times G_{c, \scform, 0})(R)$ with $z \pi_{\scform}(g) \in Z(G_{c, 0})(R)$, the relation $\pi_{\scform}(g) \in Z(G_{c, \der, 0})(R)$ forces the commutator map $G_{c, \scform, 0, R} \ni x \mapsto x g x^{-1} g^{-1} \in \ker(\pi_{\scform})_R$ on fiberwise connected $G_{c, \scform, 0, R}$ to equal~$1$, placing $g \in Z(G_{c, \scform, 0})(R)$. Consequently, $\pi_0^{-1}(Z(G_{c, 0})) = Z_0 \times Z(G_{c, \scform, 0})$ is smooth, its faithfully flat quotient $Z(G_{c, 0})$ is smooth ($Z(G_{c, 0})^\circ = Z_0$ and $\pi_{\centTag} = \pi_0$), and $(z, g) \mapsto g$ embeds $\ker(\pi_{\centTag}) \Inj Z(G_{c, \scform, 0})$. Thus $\pi_{\centTag}$ is prime-to-$p$ finite \'etale \cite[Prop.~1.63 \& Thm.~12.9(c)]{M}, giving $\Lie(Z(G_{c, 0})^\circ) = \mathfrak{z}(\mathfrak{g}_{c, 0})$ and the canonical $\Fq$-splittings (\cite[10.14 \& Prop.~10.33]{M} and \cite[Cor.~17.11.2]{EGA4}).

(2) Put $W := \Weyl{G_c}(T)$. If $\Phi(G_c, T) = \emptyset$, then $G_c = T$ \cite[Cor.~17.84 \& Thm.~21.11]{M}, $\mathfrak{g}_c = \mathfrak{t}$, $W = \{1\}$, $\mathfrak{t}_{\crs} = \mathfrak{t} = \mathfrak{g}_{c, \rssub}$, and $\mathfrak{t}_{\crs}^* = \mathfrak{t}^* = \mathfrak{g}_{c, \rssub}^*$, so all assertions of~(2) are identities. Assume henceforth that $\Phi(G_c, T) \neq \emptyset$; then $2 \mid |W|$ gives $p > 2$ and $\pair{d\alpha}{d\alpha^\vee(1)} = 2 \neq 0$, making $\mathfrak{t}_{\crs} \subset \mathfrak{t}$ and $\mathfrak{t}_{\crs}^* \subset \mathfrak{t}^*$ nonempty open dense $\Fq$-subschemes. By~(1) and very good $p \nmid |W|$ for $G_{c, \scform}$ \cite[Def.~2.5.3, Def.~2.5.4, Def.~2.5.5, Prop.~2.5.12, \& Lem.~2.5.14]{Let05}, combining a $G_{c, \scform}$-invariant nondegenerate symmetric bilinear form on $\mathfrak{g}_{c, \scform}$ with a nondegenerate symmetric form on $\mathfrak{z}(\mathfrak{g}_c)$ over $\algk$ yields a non-canonical $G_c$-equivariant linear isomorphism $\kappa_c : \mathfrak{g}_c \isomto \mathfrak{g}_c^*$ mapping $\mathfrak{t}$ onto $\mathfrak{t}^*$, $\Lie(B')$ onto $\Ann_{\mathfrak{g}_c^*}(\Lie(R_u(B')))$ ($B' \subset G_c$), and $\mathfrak{t}_{\crs}$ onto $\mathfrak{t}_{\crs}^*$ (since $[X_\alpha, X_{-\alpha}] = d\alpha^\vee(1)$ gives $\pair{\kappa_c(X)}{d\alpha^\vee(1)} = d\alpha(X)\pair{\kappa_c(X_\alpha)}{X_{-\alpha}}$ with $\pair{\kappa_c(X_\alpha)}{X_{-\alpha}} \in \algk^\times$). Since group-scheme invariants commute with flat base change along $\Spec \algk \to \Spec \Fq$ (\cite[Prop.~4.31 \& Cor.~4.34]{M} and \cite[Prop.~2.7.1]{EGA4}), proving~(2) over $\Fq$ reduces via $\kappa_c$ and faithful flatness to the $\mathfrak{g}_c$-assertions over $\algk$.

Because $p \nmid |W|$ excludes torsion primes and $2 \in \algk^\times$, Demazure's theorem \cite[\S 2, \S 4, Prop.~3(b), \S 5, \& \S 6, Thm.~2 \& Cor., \& Thm.~3]{Dem73} shows that $\algk[\mathfrak{t}]^W = \algk[f_1, \dots, f_r]$ ($r := \dim T$) is a graded polynomial algebra over which $\algk[\mathfrak{t}]$ has a homogeneous free basis $(u_w)_{w \in W}$ of degrees $\wlen(w)$, so comparing Poincar\'e series gives $\sum_{i=1}^r (\deg f_i - 1) = |\Phi_+|$. Rank-$|W|$ freeness gives $[\algk(\mathfrak{t}) : \algk(f_1, \dots, f_r)] = |W|$, forcing $W \Inj \GL(\mathfrak{t})$ to be faithful and $\algk(\mathfrak{t})/\algk(f_1, \dots, f_r)$ to be separable ($p \nmid |W|$) $W$-Galois with $\Omega^1_{\algk(\mathfrak{t})/\algk(f_1, \dots, f_r)} = 0$, so the $W$-anti-invariant Jacobian $J_f := \det(\partial f_i/\partial x_j)$ is nonzero; as $J_f$ vanishes on each $\ker(d\alpha)$ ($\alpha \in \Phi_+$), where distinct $d\alpha, d\beta$ are non-proportional over $\algk$ (since $d\beta \in \algk^\times d\alpha$ would give $\pair{\alpha^\vee}{\beta}\pair{\beta^\vee}{\alpha} \equiv 4 \pmod{p}$, whereas $\pair{\alpha^\vee}{\beta}\pair{\beta^\vee}{\alpha} \in \{0, 1, 2, 3\}$ with $1$ embedding $S_3 \Inj W$), we have $J_f \in \algk^\times \cdot \prod_{\alpha \in \Phi_+} d\alpha$. Consequently, $\mathfrak{t}_{\crs}$ is a rank-$|W|$ finite \'etale cover of $\{(\prod_{\alpha \in \Phi_+} d\alpha)^2 \neq 0\} \subset \gitquot{\mathfrak{t}}{W}$ \cite[Cor.~17.11.2]{EGA4}; since $|W|^{-1}\sum_{w \in W} w^*(-)$ separates $W$-orbits, each degree-$|W|$ \'etale fiber is a single $W$-orbit of size~$|W|$, so $W$ acts freely and the cover is $W$-Galois. For $X \in \mathfrak{t}_{\crs}(\algk)$ and $X_\alpha \in \mathfrak{g}_{c, \alpha} \setminus \{0\}$, the bracket $[\sum_\alpha c_\alpha X_\alpha, X] = -\sum_\alpha c_\alpha d\alpha(X) X_\alpha$ gives $\Lie(\Stab_{G_c}(X)) = \mathfrak{t}$, $\Stab_{G_c}(X)^\circ = T \subset \Stab_{G_c}(X) \subset N_{G_c}(T)$, and $\Stab_{G_c}(X) = T$ \cite[Cor.~1.17, Prop.~1.28, Prop.~1.37, \& Prop.~10.15]{M}. Invertibility of $\ad(X)$ on $\mathfrak{g}_c / \mathfrak{t}$ makes $G_c \times^T \mathfrak{t}_{\crs} \to \mathfrak{g}_c$ \'etale \cite[Cor.~17.11.2]{EGA4}, so $\mathfrak{g}_{c, \rssub} \subset \mathfrak{g}_c$ is open dense \cite[Thm.~2.4.6]{EGA4} and restriction $\res_{\mathfrak{t}} : \algk[\mathfrak{g}_c]^{G_c} \to \algk[\mathfrak{t}]^W$ is injective. For any Borel pair $(T', B')$ of $G_c$ ($B' = T' \ltimes U'$ and $\mathfrak{b}' := \Lie(B') = \mathfrak{t}' \oplus \mathfrak{u}'$), the proper morphism $\pi_c : \widetilde{\mathfrak{g}}_c \xleftarrow{\sim} G_c \times^{B'} \mathfrak{b}' \to \mathfrak{g}_c$ \cite[Rem.~5.1.16]{Let05} has closed image containing $\Ad(G_c) \cdot (\mathfrak{t}')_{\crs} = \mathfrak{g}_{c, \rssub}$ \cite[Thm.~17.10]{M} and is therefore surjective. For $(\tilde{B}_c, X) \in \widetilde{\mathfrak{g}}_{c, \rssub}(\algk)$ with $\tilde{B}_c = g_1 B' g_1^{-1}$ and $\Ad(g_1^{-1})X = z + Y' \in \mathfrak{t}' \oplus \mathfrak{u}'$, contracting via a $B'$-dominant regular cocharacter of $T'$ \cite[Prop.~21.29]{M} gives $\det(t \cdot \id_{\mathfrak{g}_c} - \ad(z)) = \det(t \cdot \id_{\mathfrak{g}_c} - \ad(X))$ and hence $z \in (\mathfrak{t}')_{\crs}(\algk)$ (comparing $t^r$-coefficients in $t^r\prod_\alpha(t - d\alpha(-))$), so Borel conjugation \cite[Lem.~2.6.6]{Let05} gives $\Ad(g_1^{-1})X = \Ad(u')z$ ($u' \in U'(\algk)$). Since $N_{G_c}(B') = B'$ \cite[Thm.~17.48]{M} and $\Ad(t' u')Y_1 = Y_2 \in \mathfrak{t}'_R$ kills $u'$ along the root-height filtration of $U'_R$ for every $\algk$-algebra $R$, the morphism $\psi_{B'} : G_c \times^{T'} (\mathfrak{t}')_{\crs} \to \widetilde{\mathfrak{g}}_{c, \rssub}$ between smooth $\dim G_c$-dimensional $\algk$-varieties is a surjective monomorphism and \'etale (since bijectivity of $d(\pi_c|_{\widetilde{\mathfrak{g}}_{c, \rssub}} \circ \psi_{B'})$ between $\dim G_c$-dimensional tangent spaces forces $d\psi_{B'}$ to be injective and hence bijective), hence an isomorphism \cite[Thm.~17.9.1 \& Cor.~17.11.2]{EGA4}. Base-change properness of $\pi_c|_{\widetilde{\mathfrak{g}}_{c, \rssub}}$ thus makes $\pi_{T', \mathfrak{g}_c}^{\rssub} = \pi_c|_{\widetilde{\mathfrak{g}}_{c, \rssub}} \circ \psi_{B'}$ proper and \'etale, hence a finite \'etale $\Weyl{G_c}(T')$-Galois cover \cite[Cor.~18.12.4]{EGA4} (over any algebraically closed field inverting $|W|$). Taking $B' = T \ltimes U' \supset T$, any $f \in \algk[\mathfrak{t}]^W$ pulls back along $\mathfrak{b}' \Surj \mathfrak{t}$ to $\tilde{f} \in \algk[\widetilde{\mathfrak{g}}_c]^{G_c}$ \cite[Prop.~5.22, Prop.~5.25, \& Prop.~7.15]{M}, whose $W$-invariant restriction $\psi_{B'}^*(\tilde{f})$ descends along $\pi_{T, \mathfrak{g}_c}^{\rssub}$ \cite[Cor.~2.2.8]{EGA4} to $F_0 \in \mathcal{O}_{\mathfrak{g}_c}(\mathfrak{g}_{c, \rssub})^{G_c} \subset \algk(\mathfrak{g}_c)$ obeying $\pi_c^*(F_0) = \tilde{f}$. Over each height-$1$ prime $\mathfrak{p} \subset \algk[\mathfrak{g}_c]$, surjectivity of $\pi_c$ furnishes $\tilde{\eta} \in \widetilde{\mathfrak{g}}_c$, and the local injection $\mathcal{O}_{\mathfrak{g}_c, \mathfrak{p}} \Inj \mathcal{O}_{\widetilde{\mathfrak{g}}_c, \tilde{\eta}}$ out of the discrete valuation ring $\mathcal{O}_{\mathfrak{g}_c, \mathfrak{p}}$ forces $F_0 \in \mathcal{O}_{\mathfrak{g}_c, \mathfrak{p}}$ (since $F_0^{-1} \in \mathfrak{p}\mathcal{O}_{\mathfrak{g}_c, \mathfrak{p}}$ would give $1 = \tilde{f}_{\tilde{\eta}} \pi_c^*(F_0^{-1}) \in \mathfrak{m}_{\tilde{\eta}}$); thus $F_0 \in \bigcap_{\mathfrak{p}} \mathcal{O}_{\mathfrak{g}_c, \mathfrak{p}} = \algk[\mathfrak{g}_c]$ \cite[Thm.~11.5(ii) \& Cor.]{Mat89} lies in $\algk[\mathfrak{g}_c]^{G_c}$ with $F_0|_{\mathfrak{t}} = f$, proving surjectivity of $\res_{\mathfrak{t}}$.

(3) For any Borel pair $(T', B')$ of $G_c$, both $\psi_{B'}$ and $\psi_{B'}^*$ are identities when $\Phi(G_c, T') = \emptyset$, while for $\Phi(G_c, T') \neq \emptyset$ part~(2) gives the $(T', B')$-canonical isomorphism $\psi_{B'} : G_c \times^{T'} (\mathfrak{t}')_{\crs} \isomto \widetilde{\mathfrak{g}}_{c, \rssub}$ and $\kappa_c$ intertwines $\psi_{B'}$ with the $(T', B')$-canonical isomorphism $\psi_{B'}^* : G_c \times^{T'} (\mathfrak{t}')_{\crs}^* \isomto \widetilde{\mathfrak{g}}_{c, \rssub}^*$, descending over $\Fq$ at $(\mathsf{T}_c, \mathsf{B}_c)$ by \cite[Prop.~2.7.1]{EGA4}. Under~(1), we have canonical $\Fq$-splittings $\widetilde{\mathfrak{g}}_c \isomto \mathfrak{z}(\mathfrak{g}_c) \times \widetilde{\mathfrak{g}}_{c, \scform}$ and $\widetilde{\mathfrak{g}}_c^* \isomto \mathfrak{z}(\mathfrak{g}_c)^* \times \widetilde{\mathfrak{g}}_{c, \scform}^*$; since $p \nmid |\bWeyl{G_c}|$ is very good for $G_{c, \scform}$, a $G_{c, \scform}$-invariant nondegenerate form over $\algk$ \cite[Def.~2.5.5 \& Prop.~2.5.12]{Let05} identifies $\pi_{c, \scform}$ with $\pi_{c, \scform}^*$, both proper and small \cite[Lem.~5.0.16(ii), Prop.~5.1.15(2), Rem.~5.1.16, \& Prop.~5.1.33]{Let05}, giving the $(\mathsf{T}_c, \mathsf{B}_c)$-canonical $\IC$ isomorphisms over $\Fq$ (\cite[Cor.~1.4.25, Prop.~2.1.9, \& 4.2.4]{BBD} and \cite[Prop.~4.5]{LuIC}; over any algebraically closed field $E$ with $\charf E = 0$, every finite group order is invertible in~$E$, the Killing form on $\mathfrak{g}_{c, \scform}$ is nondegenerate \cite[Chap.~22, \S c, pp.~476--477]{M}, and the same proof---with $\charf E \neq \ell$ for $\IC$ in~(3)---applies verbatim).
\end{proof}

To verify \textup{($\Htwoptau$)} (writing $\mathfrak{u}_c = \Lie(U_c)$ for $B_c = T' \ltimes U_c \subset G_c$), following \cite[Def.~1.8.1]{KV06} (see also \cite[Lem.~1.8.3(a) \& App.~A]{KV06}), an $\Fq$-rational \emph{quasi-logarithm} on $G_{c, 0}$ is a global $\Ad(G_{c, 0})$-equivariant $\Fq$-morphism $\Phi_c : G_{c, 0} \to \mathfrak{g}_{c, 0}$ satisfying $\Phi_c(1) = 0$ and $d\Phi_c|_1 = \id_{\mathfrak{g}_{c, 0}}$. For $\mathcal{O}' \in \pi_0(\Xvar^c)$, $y \in \mathcal{O}'(\algk)$, $\phi_c : (\Nilp_{\mathfrak{g}_c} \cap \mathfrak{m}_y)_{\red} \to M_y$, and $X \in (\Nilp_{\mathfrak{g}_c} \cap \mathfrak{m}_y)_{\red}(\algk)$, define $\gamma_X : \Ga \to M_y$ by $\gamma_X(t) := \phi_c(t X)$, and write $\deg_t f$ for the polynomial degree of $f \in \algk[t] = \algk[\Ga]$ ($\deg_t 0 := -\infty$). In any unital $\ZZ[1/(r-1)!]$-algebra ($r \in \ZZpos$, so $r \le p$ over $\Fq$ or $\algk$), put $\exp_{< r}(A) := \sum_{k=0}^{r-1} A^k / k!$; write $q_{\adform} : G_0 \Surj G_{\adform, 0} := G_0 / Z(G_0)$, $\mathfrak{g}_{\adform, 0} := \Lie(G_{\adform, 0})$, $d_{\adform} := \max(1, \dim \mathfrak{g}_{\adform, 0})$, and $\uAutLie(\mathfrak{g}_{\adform, 0})^\circ$ and $\uAut(G)$ for the identity-component Lie-algebra and group automorphism schemes. Whenever $d_{\adform} \le p$ and the maps $q_{\adform}|_{\Unip_G} : \Unip_G \isomto \Unip_{G_{\adform}}$, $dq_{\adform}|_{\Nilp_{\mathfrak{g}}} : \Nilp_{\mathfrak{g}} \isomto \Nilp_{\mathfrak{g}_{\adform}}$, and $\Ad : G_{\adform, 0} \isomto \uAutLie(\mathfrak{g}_{\adform, 0})^\circ$ are isomorphisms with $\exp_{< d_{\adform}}(\ad(\Nilp_{\mathfrak{g}_{\adform}})) \subset \Ad(\Unip_{G_{\adform}})$, set (over $\Fq$ or $\algk$)
\begin{equation}\label{eq:intrinsic-exp-tw}
\ExpG_G := \bigl(q_{\adform}|_{\Unip_G}\bigr)^{-1} \circ \Ad^{-1} \circ \exp_{< d_{\adform}} \circ \ad \circ \bigl(dq_{\adform}|_{\Nilp_{\mathfrak{g}}}\bigr) : \Nilp_{\mathfrak{g}} \to \Unip_G,
\end{equation}
writing $\Phi_c := \Phi_G|_{G_{c, 0}}$ and $\phi_c := \ExpG_G|_{\Nilp_{\mathfrak{g}_c}}$ for any $\Phi_G : G_0 \to \mathfrak{g}_0$. Over $\mathcal{S} = \Spec \Oint[1/N]$ (\cref{thm:almost-all-p-twisted}), for any finite extension $L/\basefield$ (ring of integers $\mathcal{O}_L$), multiple $M \in \ZZpos$ of~$N$, and morphism $T_1 \to \mathcal{S}$ (such as $\mathcal{S}_{L, M} := \Spec \mathcal{O}_L[1/M] \to \mathcal{S}$ or $\bar{s} : \Spec \algk \to \mathcal{S}$), write $\mathcal{Y}_{T_1} := \mathcal{Y} \times_{\mathcal{S}} T_1$ and $f_{T_1} := f \times_{\mathcal{S}} \id_{T_1}$ for base changes of $\mathcal{S}$-schemes and $\mathcal{S}$-morphisms (with $\GL_{m, T_1} := \GL_m \times_{\Spec \ZZ} T_1$ and $df_{\bar{s}} := \Lie(f_{\bar{s}})$).

\begin{lemma}[Quasi-logarithms, additive-polynomial linearization, and intrinsic exponentials]\label{lem:quasilog-linearization}
\leavevmode
\begin{enumerate}
\item For an $F$-stable smooth closed coset $c \subset T$ with $p \nmid |\Weyl{G_c}(T)|$, an $\Fq$-rational pair $(\mathsf{T}_c, \mathsf{B}_c) \subset G_{c, 0}$, and an $\Fq$-rational quasi-logarithm $\Phi_c : G_{c, 0} \to \mathfrak{g}_{c, 0}$ whose restriction $\Phi_c|_{\Unip_{G_{c, 0}}} : \Unip_{G_{c, 0}} \isomto \Nilp_{\mathfrak{g}_{c, 0}}$ is an $\Fq$-isomorphism with inverse $\phi_c$, the triple $(\Phi_c, \mathsf{T}_c, \mathsf{B}_c)$ induces a canonical isomorphism $\phi_c^*(\Qsheaf{\mathsf{T}_c}{G_c}) \isomto \Rsheaf{\mathsf{T}_c}{1}{\mathfrak{g}_c}|_{\Nilp_{\mathfrak{g}_{c, 0}}}$ in $\Derived(\Nilp_{\mathfrak{g}_{c, 0}}, \Qlb)$ over $\Fq$ intertwining $L_w^*$ over $\algk$ for all $w \in \bWeyl{G_c}$.
\item For $\mathcal{O}' \in \pi_0(\Xvar^c)$, $y \in \mathcal{O}'(\algk)$, and $X \in (\Nilp_{\mathfrak{g}_c} \cap \mathfrak{m}_y)_{\red}(\algk)$, if a morphism $\phi_c : (\Nilp_{\mathfrak{g}_c} \cap \mathfrak{m}_y)_{\red} \to M_y$ makes $\gamma_X : \Ga \to M_y$ an $\algk$-group homomorphism with $d\gamma_X|_0(1) = X$, then there exist unique scalars $c_k(X) \in \algk$ \textup{(}$k \ge 1$, almost all zero\textup{)} such that $(\tau_{1, y} \circ \gamma_X)(t) = d\tau_{1, y}(X) t + \sum_{k \ge 1} c_k(X) t^{p^k}$, so $\tau_{1, y}(\phi_c(X)) = d\tau_{1, y}(X)$ whenever $\deg_t(\tau_{1, y}(\phi_c(t X))) < p$.
\item For $(\basefield, \Oint, N, \mathcal{S}, \mathcal{G})$ as in \cref{thm:almost-all-p-twisted}, there exist a finite extension $\basefield'/\basefield$, a multiple $N_{\ExpG, \mathcal{G}} \in \ZZpos$ of $N$, an integer $m \in \ZZpos$, a split maximal torus and Borel subgroup $\mathcal{T} \subset \mathscr{B} \subset \mathcal{G}_{\mathcal{S}_{\basefield', N_{\ExpG, \mathcal{G}}}}$, a closed group-scheme immersion $\rho : \mathcal{G}_{\mathcal{S}_{\basefield', N_{\ExpG, \mathcal{G}}}} \Inj \GL_{m, \mathcal{S}_{\basefield', N_{\ExpG, \mathcal{G}}}}$, and a constant $C_{1, (\mathcal{G})} \ge 1$ such that for all primes $p > C_{1, (\mathcal{G})}$, all $\Fq$ of characteristic~$p$, and all $\Fq$-groups $G_0$ with $G \cong \mathcal{G}_{\bar{s}}$ over some $\bar{s} : \Spec \algk \to \mathcal{S}_{\basefield', N_{\ExpG, \mathcal{G}}}$:
\begin{enumerate}[label=\textup{(\alph*)}, ref=\textup{\alph*}]
\item We have $\max(d_{\adform}, m) < p/2$, and $p \nmid |\Weyl{G_c}(T)|$ holds for all maximal tori $T \subset G$ and all smooth closed cosets $c \subset T$.
\item Formula~\eqref{eq:intrinsic-exp-tw} yields a canonical $\uAut(G)$- and $F$-equivariant $\Fq$-isomorphism $\ExpG_G : \Nilp_{\mathfrak{g}_0} \isomto \Unip_{G_0}$ satisfying $\rho_{\bar{s}} \circ \ExpG_{\mathcal{G}_{\bar{s}}} = \exp_{< m} \circ d\rho_{\bar{s}}$ on $\Nilp_{\Lie(\mathcal{G}_{\bar{s}})}$.
\item The group $G_0$ admits an $\Fq$-rational quasi-logarithm $\Phi_G : G_0 \to \mathfrak{g}_0$ satisfying $\Phi_G|_{\Unip_{G_0}} = \ExpG_G^{-1}$, whose restrictions $\Phi_c = \Phi_G|_{G_{c, 0}}$ and $\phi_c = \ExpG_G|_{\Nilp_{\mathfrak{g}_{c, 0}}}$ map $\mathfrak{u}_c \isomto U_c$ for every Borel subgroup $B_c = T' \ltimes U_c \subset G_c$ and satisfy~\textup{(1)} for every $F$-stable maximal torus $T \subset G$, every $F$-stable smooth closed coset $c \subset T$, and every $\Fq$-rational Borel pair $(\mathsf{T}_c, \mathsf{B}_c) \subset G_{c, 0}$.
\end{enumerate}
\end{enumerate}
\end{lemma}

Hereafter, for each $(\basefield, \Oint, N, \mathcal{S}, \mathcal{G})$, fix a tuple $(\basefield', N_{\ExpG, \mathcal{G}}, m, \mathcal{T}, \mathscr{B}, \rho, C_{1, (\mathcal{G})})$ over $\mathcal{S}' := \mathcal{S}_{\basefield', N_{\ExpG, \mathcal{G}}}$ satisfying \cref{lem:quasilog-linearization}(3).

\begin{proof}[Proof of \cref{lem:quasilog-linearization}]
(1) Let $U_c^{\open} \subset G_{c, 0}$ be the \'etale locus of $\Phi_c$ over $\Fq$ \cite[Def.~17.3.7 \& Cor.~17.11.2]{EGA4}; since $d\Phi_c|_1 = \id_{\mathfrak{g}_{c, 0}}$ and $\Phi_c$ is $\Ad(G_{c, 0})$-equivariant, the open subscheme $U_c^{\open}$ is $\Ad(G_{c, 0})$-stable and contains~$1$. Cocharacter contraction \cite[Thm.~13.33, Cor.~14.17, Thm.~16.33, Cor.~17.34, \& Prop.~21.29]{M} then gives $\Unip_{G_{c, 0}} \subset U_c^{\open}$, and openness \cite[Thm.~2.4.6]{EGA4} makes $U_{\sreg, 0} := U_c^{\open} \cap G_{c, \sreg, 0} \cap \Phi_c^{-1}(\mathfrak{g}_{c, \rssub, 0}) \subset U_c^{\open}$ nonempty open dense (\cref{lem:central-isogeny-crs}(2) and \cref{lem:strong-reg-small}(1)). For $t \in (\mathsf{T}_{c, \sreg} \cap U_{\sreg})(\algk)$, writing $\Phi_c(t) = \Ad(g)Y$ ($Y \in (\mathfrak{t}_{\mathsf{T}_c})_{\crs}(\algk)$) forces $\mathsf{T}_c \subset \Stab_{G_c}(\Phi_c(t)) = g\mathsf{T}_c g^{-1}$ (\cref{lem:central-isogeny-crs}(2)) and $\Phi_c(t) \in (\mathfrak{t}_{\mathsf{T}_c})_{\crs}$. Hence $[x, t] \mapsto (\Int(x)t, [x, \Phi_c(t)])$ defines a $(\Phi_c, \mathsf{T}_c, \mathsf{B}_c)$-canonical $\Fq$-isomorphism $G_{c, 0} \times^{\mathsf{T}_c} (\mathsf{T}_{c, \sreg, 0} \cap U_{\sreg, 0}) \isomto U_{\sreg, 0} \times_{\mathfrak{g}_{c, \rssub, 0}} (G_{c, 0} \times^{\mathsf{T}_c} (\mathfrak{t}_{\mathsf{T}_c, 0})_{\crs})$ intertwining $L_w$, and \'etale $\IC$-pullback over $\Fq$ (\cite[Cor.~1.4.25, Prop.~2.1.9, \& 4.2.4]{BBD}, \cite[Exp.~XVIII, Thm.~3.2.5]{SGA4}, \cref{lem:central-isogeny-crs}(3), and \cref{lem:strong-reg-small}(2)) yields $(\Phi_c|_{U_c^{\open}})^*(\Rsheaf{\mathsf{T}_c}{1}{\mathfrak{g}_c}) \isomto (R\pi_{G_c, !}\Qlb)|_{U_c^{\open}}$ in $\Derived(U_c^{\open}, \Qlb)$ and~(1).

(2) By \cref{prop:collapse-transporter-tw}(1), the homomorphism $\tau_{1, y} : M_y \to \Ga$ has differential $d\tau_{1, y}$. Any $f(t) = \sum_{n \ge 0} a_n t^n \in \End_{\algk\text{-}\gp}(\Ga)$ obeys $f(t + s) = f(t) + f(s)$ in $\algk[t, s]$, giving $a_0 = 0$ and killing $a_n$ for $n = p^r m$ ($r \in \NN$, $m > 1$, and $p \nmid m$) since $\binom{n}{p^r} \equiv m \not\equiv 0 \pmod{p}$. Thus $(\tau_{1, y} \circ \gamma_X)(t) = c_0 t + \sum_{k \ge 1} c_k(X) t^{p^k}$ with $c_0 = d(\tau_{1, y} \circ \gamma_X)|_0(1) = d\tau_{1, y}(X)$; when $\deg_t(\tau_{1, y}(\phi_c(t X))) < p$, we have $c_k(X) = 0$ for all $k \ge 1$, giving $\tau_{1, y}(\phi_c(X)) = d\tau_{1, y}(X)$ at $t = 1$.

(3) \emph{Step 1: Integral splitting and $C_{1, (\mathcal{G})}$.} Choose $\basefield'/\basefield$ and $N_1 \in \ZZpos$ ($N \mid N_1$) so that $\mathcal{O}_{\basefield'}[1/N_1]$ is a principal ideal domain (by finiteness of the class group of $\mathcal{O}_{\basefield'}$, making finite locally free modules globally free) and $\mathcal{T} \subset \mathscr{B} \subset \mathcal{G}_{\mathcal{S}_1}$ splits along with the simply connected cover $\mathcal{G}_{\scform} \to \mathcal{G}_{\der} := [\mathcal{G}_{\mathcal{S}_1}, \mathcal{G}_{\mathcal{S}_1}]$ and $\rho_{\mathcal{S}_1} : \mathcal{G}_{\mathcal{S}_1} \Inj \GL_{m, \mathcal{S}_1}$ over $\mathcal{S}_1 := \Spec \mathcal{O}_{\basefield'}[1/N_1]$ (\cite[Thm.~18.25 \& Rem.~18.27]{M}, \cite[Exp.~VIB, Prop.~11.11 \& Rem.~11.11.1, \& Exp.~XXII, Cor.~2.4]{SGA3}, and \cite[\S\S 8.8, 8.10]{EGA4}). Put $d_{\gp} := \dim_{\mathcal{S}_1} \mathcal{G}_{\mathcal{S}_1}$, let $W_{\mathcal{G}}$ be the Weyl group, let $r_{\der}$ and $r_{\scform}$ be the locally free $\mathcal{S}_1$-ranks of $Z(\mathcal{G}_{\der})$ and $Z(\mathcal{G}_{\scform})$ \cite[Exp.~XXII, Cor.~4.1.6, Rem.~4.1.8, \S 4.3, Thm.~6.2.1, Prop.~6.2.4, \& Prop.~6.2.7]{SGA3}, and choose $N_{\Kill} \in \ZZpos$ ($N_1 \mid N_{\Kill}$) inverting $\det\kappa_{\Kill}$ for $\kappa_{\Kill}(X, Y) := \Tr(\ad(X) \circ \ad(Y))$ on the free $\mathcal{O}_{\basefield'}[1/N_1]$-module $\Lie(\mathcal{G}_{\der})$. Setting $N_{\ExpG, \mathcal{G}} := N_{\Kill}(2 d_{\gp})!(2 m)! r_{\der} r_{\scform}$ and $C_{1, (\mathcal{G})} := \max(2, 2 d_{\gp}, 2 m, |W_{\mathcal{G}}|, N_{\Kill}, r_{\der}, r_{\scform})$ proves~\textup{(a)}. Prime-to-$p$ \'etale $q_{\adform}|_{G_{\der, 0}}$ and \cref{lem:central-isogeny-crs}(1) give canonical $\Fq$-isomorphisms $dq_{\adform} : \mathfrak{g}_{\der, 0} \isomto \mathfrak{g}_{\adform, 0}$, $\Nilp_{\mathfrak{g}_0} = \Nilp_{\mathfrak{g}_{\der, 0}} \isomto \Nilp_{\mathfrak{g}_{\adform, 0}}$ (\cite[Prop.~17.74 \& Ex.~17.75]{M} and \cite[Cor.~2.3.9]{Let05}), and $q_{\adform}|_{\Unip_{G_0}} : \Unip_{G_0} \isomto \Unip_{G_{\adform, 0}}$ (\cite[Prop.~2.7.3]{Let05}, \cite[Thm.~9.18 \& 9.21]{M}, and \cite[Prop.~2.7.1 \& Prop.~4.6.1]{EGA4}), while nondegenerate $\kappa_{\Kill}$ identifies derivations $\delta = \ad(X_\delta)$ via $\kappa_{\Kill}(X_\delta, Y) = \Tr(\delta \circ \ad(Y))$, giving canonical $\Ad : G_{\adform, 0} \isomto \uAutLie(\mathfrak{g}_{\adform, 0})^\circ$ (since $\ker(d\Ad) = \{0\}$ forces \'etale normal $\ker(\Ad) \subset Z(G_{\adform, 0}) = \{1\}$ and $\dim \uAutLie(\mathfrak{g}_{\adform, 0}) = \dim \mathfrak{g}_{\adform, 0}$ \cite[Prop.~1.28, Prop.~1.37, Cor.~5.26, Prop.~10.15, Rem.~12.39(a), \& Prop.~21.60]{M}).

\emph{Step 2: Intrinsic $\ExpG_G$ via interpolation.} Put $\log_{< d_{\adform}}(\id + V) := \sum_{k=1}^{d_{\adform}-1} \frac{(-1)^{k-1}}{k} V^k$ ($= 0$ when $d_{\adform} = 1$, where $\Nilp_{\mathfrak{g}_{\adform, 0}} = \{0\}$ and $\Unip_{G_{\adform, 0}} = \{1\}$). For $X \in \Nilp_{\mathfrak{g}_{\adform}}(\algk)$ and $u \in \Unip_{G_{\adform}}(\algk)$ ($V := \Ad(u) - \id$), nilpotency on $\mathfrak{g}_{\adform}$ gives $\ad(X)^{d_{\adform}} = 0 = V^{d_{\adform}}$; as $2 d_{\adform} - 2 < p$, Leibniz's rule $\ad(X)^k([Y, Z]) = \sum_{i + j = k} \binom{k}{i} [\ad(X)^i Y, \ad(X)^j Z]$ ($k! \in \Fp^\times$ for $k \le 2 d_{\adform} - 2$) and the binomial identity make $t \mapsto \exp_{< d_{\adform}}(t\ad(X))$ a $\Ga$-homomorphism into $\uAutLie(\mathfrak{g}_{\adform})^\circ = \Ad(G_{\adform})$, hence into $\Ad(\Unip_{G_{\adform}})$, matching $\sum_{k=0}^{d_{\adform}-1} \binom{t}{k}(\exp_{< d_{\adform}}(\ad(X)) - \id)^k$ of degree $< d_{\adform}$ across $t \in \{0, \dots, d_{\adform} - 1\}$ (so differentiating at $t = 0$ gives $\log_{< d_{\adform}}(\exp_{< d_{\adform}}(\ad(X))) = \ad(X)$). Conversely, $\gamma_u(t) := \sum_{k=0}^{d_{\adform}-1} \binom{t}{k} V^k$ matches $\Ad(u)^n$ across all $t = n \in \NN$ (so vanishing of the degree-$\le (2 d_{\adform} - 2)$ bracket defect across $n \in \{0, \dots, 2 d_{\adform} - 2\}$ and Vandermonde's identity $\binom{t + s}{k} = \sum_{i + j = k} \binom{t}{i}\binom{s}{j}$ make $\gamma_u : \Ga \to \Ad(\Unip_{G_{\adform}})$ a homomorphism with $\gamma_u'(0) = \log_{< d_{\adform}}(\Ad(u)) \in \Lie(\Ad(\Unip_{G_{\adform}})) \subset \ad(\Nilp_{\mathfrak{g}_{\adform}})$), and solving $\gamma_u'(t) = \gamma_u(t)\gamma_u'(0)$ ($\gamma_u(0) = \id$) coefficient-by-coefficient gives $\gamma_u(t) = \exp_{< d_{\adform}}(t\gamma_u'(0))$ and $\exp_{< d_{\adform}}(\log_{< d_{\adform}}(\Ad(u))) = \Ad(u)$; geometric reducedness of $\Nilp_{\mathfrak{g}_0}$ and $\Unip_{G_0}$ (Step~1 and \cite[Cor.~1.18]{M}) upgrades this bijection to the $\uAut(G)$- and $F$-equivariant $\Fq$-isomorphism $\ExpG_G$ of \eqref{eq:intrinsic-exp-tw}.

\emph{Step 3: Compatibility with $\rho_{\bar{s}}$.} Over $\mathcal{S}'$, the adjoint quotient $q_{\adform} : \mathcal{G}_{\mathcal{S}'} \Surj \mathcal{G}_{\adform, \mathcal{S}'} := \mathcal{G}_{\mathcal{S}'}/Z(\mathcal{G}_{\mathcal{S}'})$ (writing $\mathscr{B}$ over $\mathcal{S}'$, $\mathfrak{g}_{\adform, \mathcal{S}'} := \Lie(\mathcal{G}_{\adform, \mathcal{S}'})$, and $\mathscr{B}_{\adform} := \mathscr{B}/Z(\mathcal{G}_{\mathcal{S}'})$) restricts to an isomorphism $q_{\adform}|_{R_u(\mathscr{B})} : R_u(\mathscr{B}) \isomto R_u(\mathscr{B}_{\adform})$ and a finite \'etale central isogeny $\mathcal{G}_{\der, \mathcal{S}'} \Surj \mathcal{G}_{\adform, \mathcal{S}'}$ \cite[Exp.~XXII, \S\S 4.3, 5.6, \& Prop.~6.2.4]{SGA3} (as $r_{\der} \in \mathcal{O}(\mathcal{S}')^\times$), so $\det\kappa_{\Kill} \in \mathcal{O}(\mathcal{S}')^\times$ makes the Killing form on $\mathfrak{g}_{\adform, \mathcal{S}'}$ fiberwise nondegenerate; hence $\ker(\Ad_{\mathcal{S}'})$ has trivial fibers (forcing $\ker(\Ad_{\mathcal{S}'}) = \{1\}$ via unramifiedness \cite[Thm.~17.4.1 \& Cor.~17.4.2]{EGA4}) and $\Ad_{\mathcal{S}'} : \mathcal{G}_{\adform, \mathcal{S}'} \Inj \GL(\mathfrak{g}_{\adform, \mathcal{S}'})$ is a closed immersion \cite[Exp.~XVI, Cor.~1.4(b) \& Cor.~1.5(a)]{SGA3}. Because $\Lie(R_u(\mathscr{B}))$ is flat over $\mathcal{S}'$ and $\exp_{< d_{\adform}} \circ \ad \circ dq_{\adform}|_{\Lie(R_u(\mathscr{B}))}$ lands in the closed subscheme $\Ad_{\mathcal{S}'}(R_u(\mathscr{B}_{\adform}))$ over $\basefield'$, where both $\rho_{\basefield'} \circ \ExpG_{\mathcal{G}_{\basefield'}}$ and $\exp_{< m} \circ d\rho_{\basefield'}$ match the characteristic-$0$ exponential \cite[Prop.~14.32]{M}, scheme-theoretic density of $\Lie(R_u(\mathscr{B}_{\basefield'}))$ in $\Lie(R_u(\mathscr{B}))$ extends $\ExpG_{\mathcal{G}}|_{\Lie(R_u(\mathscr{B}))}$ to an $\mathcal{S}'$-morphism $\Lie(R_u(\mathscr{B})) \to R_u(\mathscr{B})$ matching $\exp_{< m} \circ d\rho$ over $\basefield'$ and hence on $\Lie(R_u(\mathscr{B}_{\bar{s}}))$, and $\mathcal{G}_{\bar{s}}$-equivariance extends $\rho_{\bar{s}} \circ \ExpG_{\mathcal{G}_{\bar{s}}} = \exp_{< m} \circ d\rho_{\bar{s}}$ to $\Nilp_{\Lie(\mathcal{G}_{\bar{s}})} = \Ad(\mathcal{G}_{\bar{s}}) \cdot \Lie(R_u(\mathscr{B}_{\bar{s}}))$ (\cite[Lem.~2.7.6]{Let05} via $\ExpG_{\mathcal{G}_{\bar{s}}}^{-1}$ and \cite[Cor.~14.17, Thm.~16.33, \& Cor.~17.34]{M}), proving~\textup{(b)}.

\emph{Step 4: Global $\Phi_G$ and $D_c$-invariants.} Since $|Z(G_0)^\circ \cap G_{\der, 0}| \mid r_{\der} < p$, we have $\mathfrak{g}_0 = \mathfrak{z}(\mathfrak{g}_0) \oplus \mathfrak{g}_{\der, 0}$ and $dq_A|_{\mathfrak{z}(\mathfrak{g}_0)} : \mathfrak{z}(\mathfrak{g}_0) \isomto \Lie(A_0)$ ($q_A : G_0 \Surj A_0 := G_0/G_{\der, 0}$). Choose an $\Fq$-immersion $\iota_A : A_0 \Inj \GL_{r, \Fq}$ \cite[Cor.~4.10]{M} and an $\Fq$-linear retraction $\pr_A$ of $d\iota_A$, and define $\kappa_{\Kill}(\Phi_{\der}(g), Y) = \Tr_{\mathfrak{g}_{\adform, 0}}(\log_{< d_{\adform}}(\Ad(q_{\adform}(g))) \circ \ad(dq_{\adform}(Y)))$ ($Y \in \mathfrak{g}_{\der, 0}$) and $\Phi_{\mathfrak{z}}(g) := (dq_A|_{\mathfrak{z}(\mathfrak{g}_0)})^{-1}(\pr_A(\iota_A(q_A(g)) - I_r))$. Relative to $(\iota_A, \pr_A)$, central invariance of $q_A$ and $\Ad(G_0)$-invariance of $\kappa_{\Kill}$ make $\Phi_G := \Phi_{\mathfrak{z}} + \Phi_{\der}$ an $\Ad(G_0)$-equivariant $\Fq$-morphism with $\Phi_G(1) = 0$; since $dq_{\adform}|_{\mathfrak{z}(\mathfrak{g}_0)} = 0$, $dq_A|_{\mathfrak{g}_{\der, 0}} = 0$, $\pr_A \circ d\iota_A = \id_{\Lie(A_0)}$, and $d(\log_{< d_{\adform}} \circ \Ad)|_1 = \ad$ on $\mathfrak{g}_{\adform, 0}$, we have $d\Phi_G|_1 = \id_{\mathfrak{g}_0}$, while $\Unip_{G_0} \subset G_{\der, 0} = \ker q_A$ kills $\Phi_{\mathfrak{z}}|_{\Unip_{G_0}}$ and gives $\Phi_G|_{\Unip_{G_0}} = \ExpG_G^{-1}$ by Step~2. By $\uAut(G)$-equivariance of $\ExpG_G$ and $\Ad(D_c)$-equivariance of $\Phi_G$, taking reduced $D_c$-invariants \cite[Prop.~1.34, 9.19, Prop.~10.34, Thm.~13.1, Thm.~13.9, \& Prop.~17.74]{M} maps $G_{c, 0}$ into $\mathfrak{g}_0^{D_c} = \mathfrak{g}_{c, 0}$ and $\Nilp_{\mathfrak{g}_{c, 0}} = (\Nilp_{\mathfrak{g}_0}^{D_c})_{\red}$ isomorphically onto $(\Unip_{G_0}^{D_c})_{\red} \cap G_{c, 0} = \Unip_{G_{c, 0}}$ (connected to~$1$ via $\Aff^1 \times \Nilp_{\mathfrak{g}_{c, 0}} \ni (t, X) \mapsto \ExpG_G(t X)$), yielding $\Phi_c$ and $\phi_c$; equivariance under a $B_c$-dominant regular cocharacter $\lambda : \Gm \to G_c$ matches the $t \to 0$ attractors $\mathfrak{u}_c \subset \Nilp_{\mathfrak{g}_c}$ and $U_c \subset \Unip_{G_c}$ \cite[Thm.~13.33 \& Prop.~21.29]{M}, giving $\phi_c(\mathfrak{u}_c) = U_c$, and~\textup{(1)} yields~\textup{(c)}.
\end{proof}

\subsection{Shifted cotangent bundles and the \texorpdfstring{$\kappa$}{kappa}-free relative Laumon bridge}\label{subsec:shifted-laumon}

For dual rank-$r$ vector bundles $E$ and $E^\vee$ over $S$ ($S/\Fq$ separated of finite type, paired by $\pair{\cdot}{\cdot}_S : E \times_S E^\vee \to \Aff^1$ over $\Fq$ with projections $\pr_1$ and $\pr_2$) and $\psi \neq 1$, put $\Four{\psi^{-1}, S}(\mathscr{K}) := R\pr_{2, !}(\pr_1^*\mathscr{K} \otimes_{\Qlb} \pair{\cdot}{\cdot}_S^*\Lsheaf{\psi^{-1}})$ and $\Four{\psi^{-1}, S}^\vee(\mathscr{G}) := R\pr_{1, !}(\pr_2^*\mathscr{G} \otimes_{\Qlb} \pair{\cdot}{\cdot}_S^*\Lsheaf{\psi^{-1}})$ between $\Derived(E, \Qlb)$ and $\Derived(E^\vee, \Qlb)$ (writing $\Four{\psi^{-1}}$ over $\Spec \Fq$; \cite[\S 1.2]{Lau87} includes $[r]$). For a smooth closed coset $c \subset T$ and $\mathcal{O}' \in \pi_0(\Xvar^c)$, define $p_{\mathfrak{g}_c} : E := \mathfrak{g}_c \times \mathcal{O}' \to \mathfrak{g}_c$ by $(X, y) \mapsto X$ and $\ev_{\LieTag} := p_{\mathfrak{g}_c}|_{\mathcal{M}_{\mathcal{O}'}} : \mathcal{M}_{\mathcal{O}'} \to \mathfrak{g}_c$ on the rank-$(\dim G_c - \dim \mathcal{O}')$ subbundle $\mathcal{M}_{\mathcal{O}'} \subset E$ (\cref{prop:centralizer-sphericity}(1) and \cref{prop:collapse-transporter-tw}(1)). Inside the dual bundle $E^\vee := \mathcal{O}' \times \mathfrak{g}_c^*$ (paired over $\mathcal{O}'$ via $\pair{(X, y)}{(y, \xi)}_{\mathcal{O}'} := \xi(X)$), being the fiber of $E^\vee \Surj \mathcal{M}_{\mathcal{O}'}^\vee$ ($(y, \xi) \mapsto (y, \xi|_{\mathfrak{m}_y})$) over $+d\tilde{\tau}_{1, \mathcal{O}'}$, the scheme $\Ttw{d\tau_1}{\mathcal{O}'}$ (\cref{def:omega-twisted}(3)) is a smooth $2\dim \mathcal{O}'$-dimensional torsor (under $T^*\mathcal{O}' = \mathcal{M}_{\mathcal{O}'}^\perp$ over~$\mathcal{O}'$). When $(c, \mathcal{O}')$ is $F$-stable, write $\mathcal{O}'_0 \subset \Xvar_0$, $E_0 := \mathfrak{g}_{c, 0} \times \mathcal{O}'_0$, $E_0^\vee := \mathcal{O}'_0 \times \mathfrak{g}_{c, 0}^*$, $\mathcal{M}_{\mathcal{O}', 0}$, and $\Ttw{d\tau_1}{\mathcal{O}'_0}$ for the canonical $\Fq$-models, and set $\Four{\psi^{-1}, \mathcal{O}'}^\vee := \Four{\psi^{-1}, \mathcal{O}'_0}^\vee$. Put $\iota_{\mathcal{M}_{\mathcal{O}'}} : \mathcal{M}_{\mathcal{O}'} \Inj E$, $\iota_{\Ttw{d\tau_1}{\mathcal{O}'}} : \Ttw{d\tau_1}{\mathcal{O}'} \Inj E^\vee$, and $\Lsheaf{-d\tilde{\tau}_1} := (d\tilde{\tau}_{1, \mathcal{O}'})^*\Lsheaf{\psi^{-1}}$ on $\mathcal{M}_{\mathcal{O}', 0}$.

\begin{proposition}[Global section-free shifted subbundle Fourier--Deligne transform]\label{prop:shifted-subbundle-ft}
For an $F$-stable smooth closed coset $c \subset T$, $\mathcal{O}' \in \pi_0(\Xvar^c)^F$, and $\psi \neq 1$, relative to $\psi$ alone, there is a canonical $\Fq$-isomorphism in $\Derived(E_0, \Qlb)$:
\begin{equation}\label{eq:shifted-subbundle-ft}
\Four{\psi^{-1}, \mathcal{O}'}^\vee\bigl(\iota_{\Ttw{d\tau_1}{\mathcal{O}'}, !}\Qlb\bigr)[2\dim \mathcal{O}'](\dim \mathcal{O}') \isomto \iota_{\mathcal{M}_{\mathcal{O}'}, !}\Lsheaf{-d\tilde{\tau}_1}.
\end{equation}
\end{proposition}

\begin{proof}
Put $U_{\open} := E_0 \setminus \mathcal{M}_{\mathcal{O}', 0}$. Over an affine cover $\{V_i\}$ of $\mathcal{O}'_0$ with sections $s_i : V_i \to \Ttw{d\tau_1}{\mathcal{O}'_0}|_{V_i}$, translation by $s_i$ gives $\Four{\psi^{-1}, V_i}^\vee(\iota_{\Ttw{d\tau_1}{\mathcal{O}'}, !}\Qlb)|_{E_0|_{V_i}} \isomto \pair{\cdot}{s_i \circ \pr_{V_i}}_{V_i}^*\Lsheaf{\psi^{-1}} \otimes_{\Qlb} \Four{\psi^{-1}, V_i}^\vee(\iota_{T^*\mathcal{O}', !}\Qlb)|_{E_0|_{V_i}}$ (relative to $s_i$), vanishing on $U_{\open} \cap E_0|_{V_i}$ as $\mathcal{M}_{\mathcal{O}'} = (T^*\mathcal{O}')^\perp$ \cite[Prop.~1.2.2.2 \& Prop.~1.2.3.1]{Lau87}. Hence $\Four{\psi^{-1}, \mathcal{O}'}^\vee(\iota_{\Ttw{d\tau_1}{\mathcal{O}'}, !}\Qlb)|_{U_{\open}} = 0$, giving the canonical unit isomorphism $\Four{\psi^{-1}, \mathcal{O}'}^\vee(\iota_{\Ttw{d\tau_1}{\mathcal{O}'}, !}\Qlb) \isomto \iota_{\mathcal{M}_{\mathcal{O}'}, !}\iota_{\mathcal{M}_{\mathcal{O}'}}^*\Four{\psi^{-1}, \mathcal{O}'}^\vee(\iota_{\Ttw{d\tau_1}{\mathcal{O}'}, !}\Qlb)$ \cite[Exp.~XVII, 5.1.16]{SGA4}. Along the smooth rank-$\dim \mathcal{O}'$ affine bundle $q_1 : \mathcal{M}_{\mathcal{O}', 0} \times_{\mathcal{O}'_0} \Ttw{d\tau_1}{\mathcal{O}'_0} \to \mathcal{M}_{\mathcal{O}', 0}$, the relation $\xi|_{\mathfrak{m}_y} = d\tau_{1, y}$ gives $\pair{\cdot}{\cdot}_{\mathcal{O}'}|_{\mathcal{M}_{\mathcal{O}', 0} \times_{\mathcal{O}'_0} \Ttw{d\tau_1}{\mathcal{O}'_0}} = d\tilde{\tau}_{1, \mathcal{O}'} \circ q_1$ globally, so proper base change and the projection formula (\cite[Arcata~IV, Thm.~5.4]{SGA45} and \cite[Exp.~XVII, 5.2.8.1 \& Prop.~5.2.9, \& Exp.~XVIII, Thm.~2.9, (2.13.2), \& Thm.~3.2.5]{SGA4}), together with the canonical trace isomorphism $Rq_{1, !}\Qlb \isomto \Qlb[-2\dim \mathcal{O}'](-\dim \mathcal{O}')$, yield isomorphism~\eqref{eq:shifted-subbundle-ft}.
\end{proof}

For $(c, \mathcal{O}) \in (\Omegamax)^F$ ($m_c = \dim G_c - \dim c$) obeying \textup{($\Honep$)} and $(\mathsf{T}_c, \mathsf{B}_c) \subset G_{c, 0}$ over $\Fq$, proper base change along $\pi_c^*$ and $\Rsheaf{\mathsf{T}_c}{1}{\mathfrak{g}_c^*} \isomto R\pi_{c, !}^*\Qlb$ (\cref{lem:central-isogeny-crs}(3)) identify $\RGaC(\Ttw{d\tau_1}{\mathcal{O}}, \mu_{\mathcal{O}, d\tau_1}^*\Rsheaf{\mathsf{T}_c}{1}{\mathfrak{g}_c^*}) \isomto \RGaC(\Ztw{\mathcal{O}}{d\tau_1}, \Qlb)$, transporting $F_{\mathsf{T}_c}^*$ and $L_w^*$ ($w \in \bWeyl{G_c}$) to $\RGaC(\Ztw{\mathcal{O}}{d\tau_1}, \Qlb)$ and endowing $\Vcottw{c}{\mathcal{O}}{d\tau_1}$ with its $(\mathsf{T}_c, \mathsf{B}_c)$-canonical left $\langle F \rangle \ltimes \bWeyl{G_c}$-action. For $a \in \Fq^\times$ ($\psi_a(z) = \psi(a z)$), put $(a\tau_1)(h) := a\tau_1(h)$ ($h \in H_0$) with differential $a \cdot d\tau_1 := d(a\tau_1)$, and define the fiberwise $\Fq$-dilation $\tilde{\delta}_a : \Ztw{\mathcal{O}}{d\tau_1} \isomto \Ztw{\mathcal{O}}{a \cdot d\tau_1}$ by $((y, \xi), (\tilde{B}_c, \xi)) \mapsto ((y, a\xi), (\tilde{B}_c, a\xi))$.

\begin{theorem}[$\kappa$-free and \textup{(H3)}-free shifted Fourier--Deligne bridge]\label{thm:shifted-fourier-bridge}
Let $(c, \mathcal{O}) \in (\Omegamax)^F$ obey \textup{($\Honep$)} and \textup{($\Htwoptau$)} \textup{(}without \textup{(H3)} or $\kappa$\textup{)}, and fix $(\mathsf{T}_c, \mathsf{B}_c) \subset G_{c, 0}$ over $\Fq$ with $\psi \neq 1$.
\begin{enumerate}
\item Relative to $(\psi, \phi_c, \mathsf{T}_c, \mathsf{B}_c)$ and the sheaf isomorphism in \textup{($\Htwoptau$)}(ii), there is a canonical isomorphism in $\Derivedm(\Spec \Fq, \Qlb)$:
\begin{equation}\label{eq:shifted-fourier-bridge}
\begin{aligned}
&\RGaC\bigl(\Wgp{\mathcal{O}}, \, \Lsheaf{\psi^{-1}, \mathcal{O}}\bigr)[2 m_c](m_c) \\
&\qquad \isomto \varepsilon_{\bWeyl{G_c}}^{\trivF} \otimes_{\Qlb} \RGaC\bigl(\Ztw{\mathcal{O}}{d\tau_1}, \, \Qlb\bigr)[4\dim \mathcal{O}](2\dim \mathcal{O})
\end{aligned}
\end{equation}
commuting with $F_{\mathsf{T}_c}^*$ and intertwining $L_w^*$ with $\varepsilon_{\bWeyl{G_c}}(w) \otimes L_w^*$ \textup{(}$w \in \bWeyl{G_c}$\textup{)}; the scheme $\Ztw{\mathcal{O}}{d\tau_1}$ is nonempty of dimension $2\dim \mathcal{O}$, and taking $H^0$ yields the canonical $\langle F \rangle \ltimes \bWeyl{G_c}$-isomorphism $\Vgptw{c}{\mathcal{O}}{\psi} \isomto \Vcottw{c}{\mathcal{O}}{d\tau_1}$ of \eqref{eq:vgp-to-vcot-tw}.
\item For $a \in \Fq^\times$, the pullback $\tilde{\delta}_a^* : \RGaC(\Ztw{\mathcal{O}}{a \cdot d\tau_1}, \Qlb) \isomto \RGaC(\Ztw{\mathcal{O}}{d\tau_1}, \Qlb)$ commutes with $F_{\mathsf{T}_c}^*$ and $L_w^*$ \textup{(}$w \in \bWeyl{G_c}$\textup{)}, inducing a $(\mathsf{T}_c, \mathsf{B}_c)$-canonical isomorphism $\tilde{\delta}_a^* : \Vcottw{c}{\mathcal{O}}{a \cdot d\tau_1} \isomto \Vcottw{c}{\mathcal{O}}{d\tau_1}$ and hence $\Vgptw{c}{\mathcal{O}}{\psi_a} \isomto \Vgptw{c}{\mathcal{O}}{\psi}$.
\end{enumerate}
\end{theorem}

\begin{proof}
(1) Put $\mathscr{A} := j_{\Nilp_{\mathfrak{g}_{c, 0}}, !}(\Rsheaf{\mathsf{T}_c}{1}{\mathfrak{g}_c}|_{\Nilp_{\mathfrak{g}_{c, 0}}})$ for $j_{\Nilp_{\mathfrak{g}_{c, 0}}} : \Nilp_{\mathfrak{g}_{c, 0}} \Inj \mathfrak{g}_{c, 0}$, and form the reduced $\Fq$-schemes $(\Nilp_{\mathcal{M}_{\mathcal{O}}})_0 := (\mathcal{M}_{\mathcal{O}, 0} \times_{\mathfrak{g}_{c, 0}} \Nilp_{\mathfrak{g}_{c, 0}})_{\red}$ and $(\Unip_{\mathcal{M}_{\mathcal{O}}})_0 := \{(u, y) \in \Unip_{G_{c, 0}} \times \mathcal{O}_0 : u \in M_y\}_{\red}$.

\emph{Step 1: Springer transfer to $\mathcal{M}_{\mathcal{O}}$ and relative Parseval duality.} Under \textup{($\Htwoptau$)}, the $\Fq$-isomorphism $\phi_c \times \id_{\mathcal{O}_0} : \Nilp_{\mathfrak{g}_{c, 0}} \times \mathcal{O}_0 \isomto \Unip_{G_{c, 0}} \times \mathcal{O}_0$ maps $(\Nilp_{\mathcal{M}_{\mathcal{O}}})_0(\algk)$ bijectively onto $(\Unip_{\mathcal{M}_{\mathcal{O}}})_0(\algk)$; since $\Fq$ is perfect, both reduced schemes are geometrically reduced \cite[Prop.~4.6.1]{EGA4}, giving $(\Nilp_{\mathcal{M}_{\mathcal{O}}})_0 \isomto (\Unip_{\mathcal{M}_{\mathcal{O}}})_0$ over $\Fq$ pulling $\tilde{\tau}_{1, \mathcal{O}}^*\Lsheaf{\psi^{-1}}$ back to $\Lsheaf{-d\tilde{\tau}_1}|_{(\Nilp_{\mathcal{M}_{\mathcal{O}}})_0}$ and $\ev_{\gp}^*\Qsheaf{\mathsf{T}_c}{G_c}$ back to $\ev_{\LieTag}^*\mathscr{A}|_{(\Nilp_{\mathcal{M}_{\mathcal{O}}})_0}$. Topological invariance \cite[Exp.~VIII, Thm.~1.1]{SGA4} along $(\Nilp_{\mathcal{M}_{\mathcal{O}}})_0 \Inj \mathcal{M}_{\mathcal{O}, 0} \times_{\mathfrak{g}_{c, 0}} \Nilp_{\mathfrak{g}_{c, 0}}$ (containing $\supp(\ev_{\LieTag}^*\mathscr{A})$) and \cref{lem:strong-reg-small}(3) yield an $\Fq$-Weil $\bWeyl{G_c}$-isomorphism
\[
\RGaC\bigl(\Wgp{\mathcal{O}}, \, \Lsheaf{\psi^{-1}, \mathcal{O}}\bigr)[2 m_c](m_c)
\isomto \RGaC\bigl(\mathcal{M}_{\mathcal{O}}, \, \ev_{\LieTag}^*\mathscr{A} \otimes_{\Qlb} \Lsheaf{-d\tilde{\tau}_1}\bigr)[2 m_c](m_c).
\]
Pushing $\pr_1^*(p_{\mathfrak{g}_c}^*\mathscr{A}) \otimes_{\Qlb} \pr_2^*(\iota_{\Ttw{d\tau_1}{\mathcal{O}}, !}\Qlb) \otimes_{\Qlb} \pair{\cdot}{\cdot}_{\mathcal{O}}^*\Lsheaf{\psi^{-1}}$ forward along $\pr_1$ via \cref{prop:shifted-subbundle-ft} ($\iota_{\mathcal{M}_{\mathcal{O}}}^* p_{\mathfrak{g}_c}^*\mathscr{A} = \ev_{\LieTag}^*\mathscr{A}$) and along $\pr_2$ via Laumon's relative Parseval projection (\cite[Exp.~XVII, Prop.~5.2.9]{SGA4} and \cite[Prop.~1.2.2.2 \& Prop.~1.2.2.9]{Lau87}) gives
\[
\RGaC\bigl(\mathcal{M}_{\mathcal{O}}, \, \ev_{\LieTag}^*\mathscr{A} \otimes_{\Qlb} \Lsheaf{-d\tilde{\tau}_1}\bigr)
\isomto \RGaC\Bigl(\Ttw{d\tau_1}{\mathcal{O}}, \, \mu_{\mathcal{O}, d\tau_1}^*\Four{\psi^{-1}}(\mathscr{A})\Bigr)[2\dim \mathcal{O}](\dim \mathcal{O}).
\]

\emph{Step 2a: Subbundle Fourier transform $\Phi_{\FT}$ of $\mathscr{A}$.} Put $N_c := \dim \Bflag_{G_c}$ and $\widetilde{\Nilp}_{\mathfrak{g}_c} := G_c \times^{\mathsf{B}_c} \mathfrak{u}_{\mathsf{U}_c}$. Since $\Lie(\tilde{B}_c) \cap \Nilp_{\mathfrak{g}_c} = \Lie(R_u(\tilde{B}_c))$ \cite[Prop.~2.7.1(ii) \& Cor.~2.7.2]{Let05}, proper base change and topological invariance (\cite[Arcata~IV, Thm.~5.4]{SGA45} and \cite[Exp.~VIII, Thm.~1.1]{SGA4}) along $(\pi_c^{-1}(\Nilp_{\mathfrak{g}_c}))_{\red} = \widetilde{\Nilp}_{\mathfrak{g}_c}$ give $\mathscr{A} \isomto R\pi_{\Nilp_{\mathfrak{g}_c}, !}\Qlb$ ($\pi_{\Nilp_{\mathfrak{g}_c}} := \pi_c|_{\widetilde{\Nilp}_{\mathfrak{g}_c}}$). As $\widetilde{\Nilp}_{\mathfrak{g}_c}$ has rank $N_c$ over $\Bflag_{G_c}$ with $(\widetilde{\Nilp}_{\mathfrak{g}_c})^\perp = \widetilde{\mathfrak{g}}_c^*$, Laumon's subbundle Fourier transform \cite[Prop.~1.2.2.2, Thm.~1.2.2.4, Prop.~1.2.2.9, Prop.~1.2.3.1, \& Prop.~1.2.3.5]{Lau87} and \cref{lem:central-isogeny-crs}(3) give a $(\mathsf{T}_c, \mathsf{B}_c)$-canonical $\Fq$-isomorphism $\Phi_{\FT} : \Four{\psi^{-1}}(\mathscr{A})[2 N_c](N_c) \isomto R\pi_{c, !}^*\Qlb \isomto \Rsheaf{\mathsf{T}_c}{1}{\mathfrak{g}_c^*}$ commuting with $F_{\mathsf{T}_c}^*$ over $\algk$.

\emph{Step 2b: Parabolic factorization for a simple reflection.} To verify $\Phi_{\FT} \circ \Four{\psi^{-1}}(L_w^*)[2 N_c](N_c) = \varepsilon_{\bWeyl{G_c}}(w) L_w^* \circ \Phi_{\FT}$ in $\Derived(\mathfrak{g}_c^*, \Qlb)$ over $\algk$ (cf.\ \cite[Thm.~5]{Lu87} and \cite[Prop.~5.1.8, Thm.~5.2.8, \& 6.2.11]{Let05}), note $w = 1$ if $\Phi(G_c, \mathsf{T}_c) = \emptyset$, while otherwise $2 \mid |\bWeyl{G_c}|$ gives $p > 2$. Since simple reflections generate $\bWeyl{G_c}$ \cite[Thm.~21.11 \& Cor.~21.39]{M} and $L_{w_1 w_2}^* = L_{w_2}^* \circ L_{w_1}^*$, take $w = s_\alpha$ for a simple root $\alpha$ of $(G_c, \mathsf{T}_c, \mathsf{B}_c)$, with minimal parabolic $P_\alpha = L_\alpha \ltimes U_\alpha \supset \mathsf{B}_c$, opposite $P_\alpha^- = L_\alpha \ltimes U_\alpha^- \supset \mathsf{T}_c$, $\mathfrak{p}_\alpha := \Lie(P_\alpha) = \mathfrak{l}_\alpha \oplus \mathfrak{u}_\alpha$, lift $\dot{s}_\alpha \in N_{L_\alpha}(\mathsf{T}_c)(\algk)$, and $(L_\alpha, \mathsf{B}_c \cap L_\alpha)$-resolutions $\pi_{L_\alpha}$, $\pi_{\Nilp_{\mathfrak{l}_\alpha}}$ ($\mathscr{A}_{L_\alpha} := R\pi_{\Nilp_{\mathfrak{l}_\alpha}, !}\Qlb$), and $\pi_{L_\alpha}^*$ \cite[Prop.~21.90 \& Thm.~21.91]{M}. Over $G_c / P_\alpha$, put $\mathcal{E}_1 := G_c \times^{P_\alpha} \mathfrak{u}_\alpha \subset \mathcal{E}_2 := G_c \times^{P_\alpha} \mathfrak{p}_\alpha \Inj \mathfrak{g}_c \times (G_c / P_\alpha)$ ($q_\alpha : \mathcal{E}_2 \Surj \mathcal{E}_\alpha := G_c \times^{P_\alpha} \mathfrak{l}_\alpha$) and $\mathcal{E}_2^\perp \subset \mathcal{E}_1^\perp \Inj \mathfrak{g}_c^* \times (G_c / P_\alpha)$ ($q_\alpha^\vee : \mathcal{E}_1^\perp \Surj \mathcal{E}_\alpha^\vee = G_c \times^{P_\alpha} \mathfrak{l}_\alpha^*$), set $\mathscr{R}_{\mathcal{E}_\alpha} := R(\id \times^{P_\alpha} \pi_{L_\alpha})_!\Qlb$, $\mathscr{A}_{\mathcal{E}_\alpha} := R(\id \times^{P_\alpha} \pi_{\Nilp_{\mathfrak{l}_\alpha}})_!\Qlb$, and $\mathscr{R}_{\mathcal{E}_\alpha}^* := R(\id \times^{P_\alpha} \pi_{L_\alpha}^*)_!\Qlb$, and write $\Four{\psi^{-1}, G_c/P_\alpha}$ on both $(\mathfrak{g}_c, \mathfrak{g}_c^*) \times (G_c / P_\alpha)$ and $(\mathcal{E}_\alpha, \mathcal{E}_\alpha^\vee)$ over $\algk$. Via the Cartesian squares $\widetilde{\mathfrak{g}}_c \isomto \mathcal{E}_2 \times_{\mathcal{E}_\alpha} (G_c \times^{P_\alpha} \widetilde{\mathfrak{l}}_\alpha)$ (restricting over $\Nilp_{\mathfrak{g}_c} \cap \mathfrak{p}_\alpha = \Nilp_{\mathfrak{l}_\alpha} \oplus \mathfrak{u}_\alpha$ \cite[Prop.~2.7.1(ii)]{Let05} to $\widetilde{\Nilp}_{\mathfrak{g}_c} \isomto \mathcal{E}_2 \times_{\mathcal{E}_\alpha} (G_c \times^{P_\alpha} \widetilde{\Nilp}_{\mathfrak{l}_\alpha})$) and $\widetilde{\mathfrak{g}}_c^* \isomto \mathcal{E}_1^\perp \times_{\mathcal{E}_\alpha^\vee} (G_c \times^{P_\alpha} \widetilde{\mathfrak{l}}_\alpha^*)$, vanishing outside $\mathcal{E}_1^\perp$, rank-$(N_c - 1)$ fiber trace $[-2(N_c - 1)](-(N_c - 1))$ along $q_\alpha$ cancelling $[2 N_c](N_c)$ to $[2](1)$, and trace transitivity along $0 \subset G_c \times^{\mathsf{B}_c} \mathfrak{u}_\alpha \subset \widetilde{\Nilp}_{\mathfrak{g}_c}$ (\cite[Thm.~1.2.2.4, Prop.~1.2.2.9, Prop.~1.2.3.1, \& Prop.~1.2.3.5]{Lau87}, \cite[Arcata~IV, Thm.~5.4]{SGA45}, and \cite[Exp.~XVII, 5.1.16, 5.2.8.1, \& Prop.~5.2.9, \& Exp.~XVIII, Thm.~2.9, (2.13.2), \& Thm.~3.2.5]{SGA4}) induce $\Phi_{\FT}$ by proper pushforward to $\mathfrak{g}_c^*$ from $\Phi_{\FT, \mathcal{E}_\alpha} : \Four{\psi^{-1}, G_c/P_\alpha}(\mathscr{A}_{\mathcal{E}_\alpha})[2](1) \isomto \mathscr{R}_{\mathcal{E}_\alpha}^*$.

\emph{Step 2c: Compatibility of $L_{s_\alpha}^*$ and Levi reduction.} Under $\widetilde{\mathfrak{g}}_{c, \rssub} \xleftarrow{\sim} G_c \times^{\mathsf{T}_c} (\mathfrak{t}_{\mathsf{T}_c})_{\crs} \to G_c \times^{P_\alpha} (L_\alpha \times^{\mathsf{T}_c} (\mathfrak{t}_{\mathsf{T}_c})_{\crs}) \Inj G_c \times^{P_\alpha} \widetilde{\mathfrak{l}}_{\alpha, \rssub}$ sending $[g, Y] \mapsto [g, [1, Y]]$ (and dually on $\widetilde{\mathfrak{g}}_{c, \rssub}^* \to G_c \times^{P_\alpha} \widetilde{\mathfrak{l}}_{\alpha, \rssub}^*$), the identity $[g, [\dot{s}_\alpha^{-1}, \Ad(\dot{s}_\alpha)Y]] = [g\dot{s}_\alpha^{-1}, [1, \Ad(\dot{s}_\alpha)Y]]$ ($\dot{s}_\alpha \in L_\alpha(\algk) \subset P_\alpha(\algk)$) and perverse continuation from $\mathfrak{g}_{c, \rssub}$ to $\mathfrak{g}_c$ (and from $\mathfrak{g}_{c, \rssub}^*$ to $\mathfrak{g}_c^*$; \cref{lem:central-isogeny-crs}(3) and \cite[Cor.~1.4.25]{BBD}), followed by restriction from $\mathfrak{g}_c$ to $\Nilp_{\mathfrak{g}_c}$, identify $L_{s_\alpha}^*$ on $\mathscr{A}$ and $\Rsheaf{\mathsf{T}_c}{1}{\mathfrak{g}_c^*}$ with the pushforwards of the involutions induced by $L_{s_\alpha}^{L_\alpha, *}$ on $\mathscr{A}_{\mathcal{E}_\alpha}$ and $\mathscr{R}_{\mathcal{E}_\alpha}^*$. Since $\mathscr{R}_{\mathcal{E}_\alpha}^*[\dim \mathcal{E}_\alpha]$ is an $\IC$-extension from the regular semisimple locus of $\mathcal{E}_\alpha^\vee$ (\cref{lem:central-isogeny-crs}(3)), restricting to the open dense Bruhat cell $U_\alpha^- P_\alpha / P_\alpha \subset G_c / P_\alpha$ is faithful on endomorphisms (\cite[Thm.~13.33(d), Thm.~21.73, \& Thm.~25.1]{M} and \cite[Cor.~1.4.25, Prop.~2.1.9, \& 4.2.4]{BBD}); K\"unneth and base-change compatibility (\cite[Thm.~1.2.2.4, proof of Prop.~1.2.2.7, \& Prop.~1.2.2.9]{Lau87} and \cite[Exp.~XVII, Thm.~5.4.3]{SGA4}) under $\mathfrak{z}(\mathfrak{l}_\alpha) \oplus \mathfrak{l}_{\alpha, \scform} \isomto \mathfrak{l}_\alpha$ (\cref{lem:central-isogeny-crs}(1) as $p > 2$, with $\Ad(\dot{s}_\alpha)|_{\mathfrak{z}(\mathfrak{l}_\alpha)} = \id$ and $\pi_{\scform, L_\alpha} : L_{\alpha, \scform} \Surj L_{\alpha, \der}$) and a pinning $(L_{\alpha, \scform}, \pi_{\scform, L_\alpha}^{-1}(\mathsf{T}_c \cap L_{\alpha, \der}), \pi_{\scform, L_\alpha}^{-1}(\mathsf{B}_c \cap L_{\alpha, \der})) \cong (\SL_2, T_{\spl}, B_0)$ \cite[Prop.~18.8, Prop.~20.31, Prop.~20.32, Thm.~21.11, \& 21.24--21.25]{M} (cancelling in the sign) reduce the sign check to $\SL_2$.

\emph{Step 2d: Rank-$1$ sign on $\slLie_2$.} On $\slLie_2$ (writing $i_0 : \{0\} \Inj \slLie_2$ and $(-)^\pm$ for the $\pm 1$-eigenspaces of $L_{s_\alpha}^{\SL_2, *}$), since $\pi_{\Nilp_{\slLie_2}}$ has singleton $\algk$-fibers on $\Nilp_{\slLie_2} \setminus \{0\}$ and $\pi_{\Nilp_{\slLie_2}}^{-1}(0) \cong \Proj^1$ while $(\Rsheaf{T_{\spl}}{1}{\slLie_2})^+ \isomto (\Qlb)_{\slLie_2}$, proper base change and topological invariance (\cite[Arcata~IV, Thm.~5.4]{SGA45} and \cite[Exp.~VIII, Thm.~1.1 \& Exp.~XVII, 5.1.16]{SGA4}) give $\mathscr{A}_{\SL_2}^- \isomto i_{0, !}\Qlb[-2](-1)$ and $\Four{\psi^{-1}}(\mathscr{A}_{\SL_2}^-)[2](1) \isomto (\Qlb)_{\slLie_2^*} \isomto (\Rsheaf{T_{\spl}}{1}{\slLie_2^*})^+$. Because $\SL_2 \times^{T_{\spl}} (\mathfrak{t}_{\spl}^*)_{\crs}$ is connected ($(\mathfrak{t}_{\spl}^*)_{\crs} \cong \Gm$ at $p > 2$), its nontrivial $S_2$-eigensheaf on $\slLie_{2, \rssub}^*$ is a rank-$1$ local system $\mathcal{L}_- \not\cong \Qlb$, so full faithfulness of $\IC(\slLie_2^*, -)$ \cite[Cor.~1.4.25 \& Thm.~4.3.1(ii)]{BBD} kills $\Hom$ in both directions between $(\Rsheaf{T_{\spl}}{1}{\slLie_2^*}[3])^+$ and $(\Rsheaf{T_{\spl}}{1}{\slLie_2^*}[3])^-$; thus $\Phi_{\FT, \SL_2}$ swaps $(-)^\pm$ and intertwines $L_{s_\alpha}^{\SL_2, *}$ with $-L_{s_\alpha}^{\SL_2, *}$.

\emph{Step 3: Base change and dimension deduction.} Base change \cite[Arcata~IV, Thm.~5.4]{SGA45} along $\pi_c^*$ and $m_c + \dim \mathcal{O} - N_c = E(\mathcal{O}) = 2\dim \mathcal{O}$ yield \eqref{eq:shifted-fourier-bridge}. Since $\Lsheaf{\psi^{-1}, \mathcal{O}}$ has rank~$1$, $\dim \Wgp{\mathcal{O}} = m_c$, and $\dim_{\Qlb} \Vgptw{c}{\mathcal{O}}{\psi} \ge 1$ (\cref{lem:as-dichotomy-surj}(3) and \cref{thm:group-side-twisted}(1)), the left side of \eqref{eq:shifted-fourier-bridge} lies in degrees $\le 0$ and is nonzero in degree~$0$, so cohomological dimension \cite[Exp.~VIII, Thm.~1.1, Exp.~XVII, (5.1.16.3) \& 5.2.8.1, \& Exp.~XVIII, Thm.~2.9, Rem.~2.10.1, \& Thm.~3.2.5]{SGA4} forces $\Ztw{\mathcal{O}}{d\tau_1} \neq \emptyset$ of dimension $2\dim \mathcal{O}$ and gives $\Vgptw{c}{\mathcal{O}}{\psi} \isomto \Vcottw{c}{\mathcal{O}}{d\tau_1}$ in $H^0$ (while any sub-maximal $\mathcal{O}' \in \pi_0(\Xvar^c)^F$ obeying \textup{($\Honep$)} and \textup{($\Htwoptau$)} for $\mathcal{O}'$ has $\dim \Wgp{\mathcal{O}'} < m_c$ by \cref{lem:demazure-rank-equality}, hence $\dim \Ztw{\mathcal{O}'}{d\tau_1} < E(\mathcal{O}')$).

(2) Since $F(a) = a$, we have a canonical isomorphism $\tau_1^*\Lsheaf{\psi_a^{-1}} \isomto (a\tau_1)^*\Lsheaf{\psi^{-1}}$, and $(a\tau_{1, y})(\phi_c(X)) = d(a\tau_1)_y(X)$ preserves \textup{($\Htwoptau$)} for $\phi_c$. Rescaling $\xi \mapsto a\xi$ lifts on $G_c \times^{\mathsf{T}_c} (\mathfrak{t}_{\mathsf{T}_c}^*)_{\crs} \isomto \widetilde{\mathfrak{g}}_{c, \rssub}^*$ (\cref{lem:central-isogeny-crs}(3)) to $[x, \xi] \mapsto [x, a\xi]$ commuting with $F_{\mathsf{T}_c}$ and $L_w$, so intermediate-extension functoriality \cite[Cor.~1.4.25, Prop.~2.1.9, \& Prop.~4.2.5]{BBD} and proper base change make $\tilde{\delta}_a^*$ an $\langle F \rangle \ltimes \bWeyl{G_c}$-isomorphism, giving $\Vgptw{c}{\mathcal{O}}{\psi_a} \isomto \Vgptw{c}{\mathcal{O}}{\psi}$ via~(1).
\end{proof}

\section{Shifted Conormal Complete Intersections and the Twisted Little Weyl Group}\label{sec:shifted-conormal}

Under \textup{($\Honep$)} and \textup{(H3)}, Krull's height theorem and Macaulay's unmixedness theorem show that $\Ztw{\mathcal{O}}{d\tau_1}$ is a pure $2\dim \mathcal{O}$-dimensional reduced Gorenstein local complete intersection (\cref{prop:shifted-lci}); we construct $\Sigma_{d\tau_1}$ and $W(\mathcal{O}) \subset W(\mathcal{O}, d\tau_1) \subset \Weyl{G_c}(T)$ at $\nu = 1$ (\cref{prop:stein-twisted-weyl,prop:extended-twisted-module}), spread out integrally (\cref{thm:spreading-out-tw}), and prove \cref{thm:shifted-conormal-lci,thm:twisted-little-weyl,thm:almost-all-p-twisted,thm:psi-scaling-dichotomy}.

\subsection{Shifted conormal strata, unshifted Cartan projection, and Gorenstein LCI structure}\label{subsec:shifted-lci}

Fix a smooth closed coset $c = s_0 \cdot T_c \subset T$, an orbit $\mathcal{O}' \in \pi_0(\Xvar^c)$, and a Borel subgroup $B' = T' \ltimes U' \subset G_c$ over $\algk$ with reductive quotient $\redquot{B'} : B' \Surj T'$, open orbit $\mathcal{V}_{\open} = B' \cdot y_{\gen} \subset \mathcal{O}'$, Lie algebra $\mathfrak{b}' = \mathfrak{t}' \oplus \mathfrak{u}'$ ($\mathfrak{t}' = \Lie(T')$, $\mathfrak{u}' = \Lie(U')$, and $\redquot{\mathfrak{b}'} = d\redquot{B'} : \mathfrak{b}' \Surj \mathfrak{t}'$), and $\mathfrak{t}'' := \Lie(T'')$ for any maximal torus $T'' \subset G_c$. Define $p_1 : \Ztw{\mathcal{O}'}{d\tau_1} \to \Ttw{d\tau_1}{\mathcal{O}'}$ by $((y, \xi), (\tilde{B}_c, \xi)) \mapsto (y, \xi)$ alongside $p_{12} : \Ztw{\mathcal{O}'}{d\tau_1} \to \mathcal{O}' \times \Bflag_{G_c}$; under the diagonal action $g \cdot (z, \tilde{B}_c) := (g \cdot z, g \tilde{B}_c g^{-1})$ on $\mathcal{O}' \times \Bflag_{G_c}$, for $\mathcal{V} = B' \cdot y \subset \mathcal{O}'$ set $\mathcal{S}_{\mathcal{V}} := G_c \cdot (\mathcal{V} \times \{B'\}) \subset \mathcal{O}' \times \Bflag_{G_c}$ (so $\Ztw{\mathcal{V}}{d\tau_1} = p_{12}^{-1}(\mathcal{S}_{\mathcal{V}})$) and $F_{(y, B'), d\tau_1} := \{\xi \in \mathfrak{g}_c^* : \xi|_{\mathfrak{m}_y} = d\tau_{1, y}, \, \xi|_{\mathfrak{u}'} = 0\}$, with $\res_{\mathfrak{b}'} : \Ann_{\mathfrak{g}_c^*}(\mathfrak{u}') \Surj (\mathfrak{t}')^*$ ($\xi \mapsto \xi|_{\mathfrak{t}'}$).

\begin{lemma}[Shifted conormal strata, unshifted Cartan projection, and $\Ann_{(\mathfrak{t}'')^*}(\mathfrak{t}_c)_{\crs} \neq \emptyset$]\label{lem:shifted-conormal-strata}
\leavevmode
\begin{enumerate}
\item Assume that the group scheme $B' \cap M_y$ is smooth for all $y \in \mathcal{O}'(\algk)$. Then the group scheme $U' \cap M_y$ is smooth with $\dim \redquot{\mathfrak{b}'}(\mathfrak{b}' \cap \mathfrak{m}_y) = \dim \redquot{B'}(B' \cap M_y)$ for all $y \in \mathcal{O}'(\algk)$. On each $\mathcal{V} = B' \cdot y \subset \mathcal{O}'$, the condition $d\tau_{1, y}|_{\mathfrak{m}_y \cap \mathfrak{u}'} = 0$ is independent of $y \in \mathcal{V}(\algk)$, with $\Ztw{\mathcal{V}}{d\tau_1} \neq \emptyset \iff d\tau_{1, y}|_{\mathfrak{m}_y \cap \mathfrak{u}'} = 0$; when it holds, the restriction $d\tau_{1, y}|_{\mathfrak{b}' \cap \mathfrak{m}_y}$ vanishes, the projection $p_{12}|_{\Ztw{\mathcal{V}}{d\tau_1}} : \Ztw{\mathcal{V}}{d\tau_1} \to \mathcal{S}_{\mathcal{V}}$ is a Zariski-locally trivial smooth irreducible affine-space bundle obeying
\begin{equation}\label{eq:Z-V-tw-dim}
\dim \Ztw{\mathcal{V}}{d\tau_1} = \dim B' + \dim \mathcal{O}' - \dim \redquot{\mathfrak{b}'}(\mathfrak{b}' \cap \mathfrak{m}_y) \le E(\mathcal{O}'),
\end{equation}
with equality if and only if $\redquot{\mathfrak{b}'}(\mathfrak{b}' \cap \mathfrak{m}_y) = \mathfrak{t}_c$, and
\begin{equation}\label{eq:unshifted-cartan-res}
\res_{\mathfrak{b}'}\bigl(F_{(y, B'), d\tau_1}\bigr) = \Ann_{(\mathfrak{t}')^*}\bigl(\redquot{\mathfrak{b}'}(\mathfrak{b}' \cap \mathfrak{m}_y)\bigr) \subset (\mathfrak{t}')^*.
\end{equation}
\item If $p \nmid |\Weyl{G_c}(T)|$, then for every maximal torus $T'' \subset G_c$, the locus $\Ann_{(\mathfrak{t}'')^*}(\mathfrak{t}_c)_{\crs}$ is nonempty, open, and dense in $\Ann_{(\mathfrak{t}'')^*}(\mathfrak{t}_c)$.
\end{enumerate}
Assertions~\textup{(1)}--\textup{(2)} hold likewise over any algebraically closed field $E$ \textup{(}with $\charf E \nmid |\Weyl{G_c}(T)|$ in~\textup{(2)}\textup{)}.
\end{lemma}

\begin{proof}
(1) By \cref{prop:centralizer-sphericity}(1)--(2), we have $|B'(\algk) \backslash \mathcal{O}'(\algk)| < \infty$ and $T_c \subset Z(G_c)^\circ \cap M_y^\circ \subset R := B' \cap M_y$. Smoothness of $R$ gives $R^\circ = S_y \ltimes U_{0, y}$ (with maximal torus $S_y \subset R^\circ$ and smooth connected $U_{0, y} = R_u(R^\circ) \subset U' \cap M_y$; \cite[Cor.~14.7, Cor.~14.17, Thm.~16.26(a), \& Thm.~16.33]{M}). Conjugating $S'_y := u S_y u^{-1} \subset T'$ ($u \in U'(\algk)$; \cite[Thm.~16.27(b)]{M}) gives an $S'_y$-dependent isomorphism $\redquot{B'}|_{S_y} : S_y \isomto S'_y = \redquot{B'}(R^\circ)$ and injective $\redquot{\mathfrak{b}'}|_{\Lie(S_y)}$, so $\mathfrak{b}' \cap \mathfrak{m}_y = \Lie(S_y) \oplus \Lie(U_{0, y})$ has $\mathfrak{m}_y \cap \mathfrak{u}' = \Lie(U_{0, y}) = \Lie(U' \cap M_y)$ ($U' \cap M_y$ smooth by \cite[Prop.~1.28, 10.14, \& Prop.~10.15]{M}) and $\dim \redquot{\mathfrak{b}'}(\mathfrak{b}' \cap \mathfrak{m}_y) = \dim S'_y = \dim \redquot{B'}(R)$.

For $b \in B'(\algk)$, the isomorphism $\Ad(b) : \mathfrak{m}_y \cap \mathfrak{u}' \isomto \mathfrak{m}_{b \cdot y} \cap \mathfrak{u}'$ intertwines $d\tau_{1, y}$ and $d\tau_{1, b \cdot y}$ (\cref{prop:collapse-transporter-tw}(1)), and $G_c$-transitivity on $\mathcal{S}_{\mathcal{V}}$ gives $\Ztw{\mathcal{V}}{d\tau_1} \neq \emptyset \iff F_{(y, B'), d\tau_1} \neq \emptyset \iff d\tau_{1, y}|_{\mathfrak{m}_y \cap \mathfrak{u}'} = 0$. When this vanishing holds, \cref{lem:jordan-kummer}(1) gives $d\tau_{1, y}|_{\Lie(S_y)} = 0$ and $d\tau_{1, y}|_{\mathfrak{b}' \cap \mathfrak{m}_y} = 0$. Smoothness of $N_{G_c}(B') \cap M_y = B' \cap M_y$ \cite[Thm.~17.48]{M} gives a $y$-dependent isomorphism $G_c / (B' \cap M_y) \isomto \mathcal{S}_{\mathcal{V}}$ \cite[Prop.~5.23 \& Prop.~7.17]{M} of dimension $\dim G_c - \dim(\mathfrak{b}' \cap \mathfrak{m}_y)$. Over homogeneous $\mathcal{S}_{\mathcal{V}} \xleftarrow{\sim} G_c / (B' \cap M_y)$, the $G_c$-equivariant subbundles $\mathcal{M}_{\mathcal{O}'}|_{\mathcal{S}_{\mathcal{V}}}$ and $\mathcal{U}_{\Bflag}|_{\mathcal{S}_{\mathcal{V}}} := \{((z, \tilde{B}_c), X) \in \mathcal{S}_{\mathcal{V}} \times \mathfrak{g}_c : X \in \Lie(R_u(\tilde{B}_c))\}$ meet in a constant-rank subbundle ($G_c \times^{B' \cap M_y} (\mathfrak{m}_y \cap \mathfrak{u}')$), so their sum $\mathcal{K}_{\mathcal{V}} := \{((z, \tilde{B}_c), X) \in \mathcal{S}_{\mathcal{V}} \times \mathfrak{g}_c : X \in \mathfrak{m}_z + \Lie(R_u(\tilde{B}_c))\} \xleftarrow{\sim} G_c \times^{B' \cap M_y} (\mathfrak{m}_y + \mathfrak{u}')$ is a locally direct-summand subbundle of $\mathcal{S}_{\mathcal{V}} \times \mathfrak{g}_c$ of rank $\dim \mathfrak{m}_y + \dim \mathfrak{u}' - \dim(\mathfrak{m}_y \cap \mathfrak{u}')$. Since $d\tau_{1, z}|_{\mathfrak{m}_z \cap \Lie(R_u(\tilde{B}_c))} = 0$ across reduced $\mathcal{S}_{\mathcal{V}}$, the functional $(d\tilde{\tau}_{1, \mathcal{O}'}, 0)$ descends to a section $\sigma_{\mathcal{V}} : \mathcal{S}_{\mathcal{V}} \to \mathcal{K}_{\mathcal{V}}^\vee \Inj (\mathcal{M}_{\mathcal{O}'}^\vee \oplus \mathcal{U}_{\Bflag}^\vee)|_{\mathcal{S}_{\mathcal{V}}}$ ($X_1 + X_2 \mapsto d\tau_{1, z}(X_1)$ for $X_1 \in \mathfrak{m}_z$ and $X_2 \in \Lie(R_u(\tilde{B}_c))$), identifying $\Ztw{\mathcal{V}}{d\tau_1}$ scheme-theoretically with the fiber of $\mathcal{S}_{\mathcal{V}} \times \mathfrak{g}_c^* \Surj \mathcal{K}_{\mathcal{V}}^\vee$ over $\sigma_{\mathcal{V}}$: a Zariski-locally trivial smooth irreducible affine-space bundle of rank $\dim \mathcal{O}' - \dim \Bflag_{G_c} + \dim(\mathfrak{m}_y \cap \mathfrak{u}')$; adding $\dim \mathcal{S}_{\mathcal{V}}$ and applying rank-nullity to $\redquot{\mathfrak{b}'}|_{\mathfrak{b}' \cap \mathfrak{m}_y}$ ($\mathfrak{t}_c \subset \redquot{\mathfrak{b}'}(\mathfrak{b}' \cap \mathfrak{m}_y)$) yield \eqref{eq:Z-V-tw-dim}.

Any $\xi \in F_{(y, B'), d\tau_1}$ obeys $\xi(\redquot{\mathfrak{b}'}(X)) = \xi(X) = d\tau_{1, y}(X) = 0$ on $\mathfrak{b}' \cap \mathfrak{m}_y$; conversely, any $\lambda \in \Ann_{(\mathfrak{t}')^*}(\redquot{\mathfrak{b}'}(\mathfrak{b}' \cap \mathfrak{m}_y))$ defines $X_1 + X_2 \mapsto \lambda(\redquot{\mathfrak{b}'}(X_1)) + d\tau_{1, y}(X_2)$ on $\mathfrak{b}' + \mathfrak{m}_y$ and extends across a linear complement in $\mathfrak{g}_c$ to $\xi \in F_{(y, B'), d\tau_1}$ with $\res_{\mathfrak{b}'}(\xi) = \lambda$, giving \eqref{eq:unshifted-cartan-res}.

(2) When $\Phi(G_c, T'') = \emptyset$, we have $(\mathfrak{t}'')_{\crs}^* = (\mathfrak{t}'')^* \ni 0$. Otherwise, the divisibility $2 \mid |\Weyl{G_c}(T'')| = |\Weyl{G_c}(T)|$ makes $2$ invertible in the base field; for $\alpha \in \Phi(G_c, T'')$, the inclusion $T_c \subset Z(G_c)^\circ \subset \ker(\alpha)$ gives $\mathfrak{t}_c \subset \ker(d\alpha)$ while $\pair{d\alpha}{d\alpha^\vee(1)} = 2 \neq 0$, so $d\alpha^\vee(1) \notin \mathfrak{t}_c$ cuts out a proper hyperplane in $\Ann_{(\mathfrak{t}'')^*}(\mathfrak{t}_c)$.
\end{proof}

Put $U_{\rssub, d\tau_1} := (\Ttw{d\tau_1}{\mathcal{O}'})_{\crs}$, $Z_{\sing, d\tau_1} := (\Ttw{d\tau_1}{\mathcal{O}'} \setminus U_{\rssub, d\tau_1})_{\red}$, $(\Ztw{\mathcal{O}'}{d\tau_1})_{\crs} := p_1^{-1}(U_{\rssub, d\tau_1})$, and $(\Ztw{\mathcal{O}'}{d\tau_1})_{\sing} := p_1^{-1}(Z_{\sing, d\tau_1})$, writing $\mathcal{O}$ for $\mathcal{O}'$ when $\dim \mathcal{O}' = \dim B' - \dim c$ (for $B' = B_c$ with the group scheme $B_c \cap M_y$ smooth for all $y \in \mathcal{O}(\algk)$, \cref{lem:shifted-conormal-strata}(1) gives $\Bmax{\mathcal{O}} = \Bmaxgp{\mathcal{O}}$) and $\Tor_i^{\mathcal{O}_{\mathfrak{g}_c^*}}(\mathcal{O}_{\Ttw{d\tau_1}{\mathcal{O}'}}, \mathcal{O}_{\widetilde{\mathfrak{g}}_c^*})$ ($i \in \ZZpos$) for the $\Tor$-sheaves on $\Ttw{d\tau_1}{\mathcal{O}'} \times \widetilde{\mathfrak{g}}_c^*$ along $\mu_{\mathcal{O}', d\tau_1}$ and $\pi_c^*$.

\begin{proposition}[Spherical rank dichotomy, open-orbit survival, and Gorenstein LCI structure of $\Ztw{\mathcal{O}}{d\tau_1}$]\label{prop:shifted-lci}
Assume that $p \nmid |\Weyl{G_c}(T)|$ and that the group scheme $B' \cap M_y$ is smooth for all $y \in \mathcal{O}'(\algk)$ \textup{(}with~\textup{(1)}--\textup{(2)}, omitting $\Fq$-structures, holding likewise over any algebraically closed field $E$ with $\charf E \nmid |\Weyl{G_c}(T)|$\textup{)}.
\begin{enumerate}
\item \emph{Sub-maximal rank.} If $\dim \mathcal{O}' < \dim B' - \dim c$, then $\dim \redquot{\mathfrak{b}'}(\mathfrak{b}' \cap \mathfrak{m}_y) \ge \dim c + 1$ for all $y \in \mathcal{O}'(\algk)$, and
\begin{equation}\label{eq:submax-tw-dim}
\dim \Ztw{\mathcal{O}'}{d\tau_1} \le E(\mathcal{O}') - 1.
\end{equation}
\item \emph{Maximal rank and Gorenstein LCI structure.} Assume that $\mathcal{O}' = \mathcal{O}$ obeys $\dim \mathcal{O} = \dim B' - \dim c$. On $\mathcal{V}_{\open}$, we have $\mathfrak{b}' \cap \mathfrak{m}_{y_{\gen}} = \mathfrak{t}_c$ and $\mathfrak{m}_{y_{\gen}} \cap \mathfrak{u}' = \{0\}$, so $\mathcal{V}_{\open} \in \Bmaxtw{\mathcal{O}}{d\tau_1}$. Each $\Ztw{\mathcal{V}}{d\tau_1}$ \textup{(}$\mathcal{V} \in \Bmaxtw{\mathcal{O}}{d\tau_1}$\textup{)} meets $(\Ztw{\mathcal{O}}{d\tau_1})_{\crs}$ densely \textup{(}so $U_{\rssub, d\tau_1} \subset \Ttw{d\tau_1}{\mathcal{O}}$ is open dense\textup{)},
\begin{equation}\label{eq:sing-tw-dim}
\dim (\Ztw{\mathcal{O}}{d\tau_1})_{\sing} \le 2\dim \mathcal{O} - 1,
\end{equation}
and $\Ztw{\mathcal{O}}{d\tau_1}$ is a pure $2\dim \mathcal{O}$-dimensional, reduced, Gorenstein LCI scheme over $\algk$ \textup{(}and over $\Fq$ when $(c, \mathcal{O}) \in (\Omegamax)^F$, with $\Tor_i^{\mathcal{O}_{\mathfrak{g}_c^*}}(\mathcal{O}_{\Ttw{d\tau_1}{\mathcal{O}}}, \mathcal{O}_{\widetilde{\mathfrak{g}}_c^*}) = 0$ for all $i \in \ZZpos$\textup{)} having $\Irr(\Ztw{\mathcal{O}}{d\tau_1}) = \{\algclos{\Ztw{\mathcal{V}}{d\tau_1}} : \mathcal{V} \in \Bmaxtw{\mathcal{O}}{d\tau_1}\}$.
\end{enumerate}
\end{proposition}

\begin{proof}
By \cref{lem:central-isogeny-crs}(3), both $\pi_c^*|_{\widetilde{\mathfrak{g}}_{c, \rssub}^*}$ and its base change $p_1|_{(\Ztw{\mathcal{O}'}{d\tau_1})_{\crs}} : (\Ztw{\mathcal{O}'}{d\tau_1})_{\crs} \to U_{\rssub, d\tau_1}$ are finite \'etale.

(1) When $\dim \mathcal{O}' < \dim B' - \dim c$, \cref{lem:shifted-conormal-strata}(1) and \cref{lem:demazure-rank-equality} give $\dim \redquot{\mathfrak{b}'}(\mathfrak{b}' \cap \mathfrak{m}_y) \ge r(\mathcal{O}') \ge \dim c + 1$ for all $y \in \mathcal{O}'(\algk)$, so dimension formula~\eqref{eq:Z-V-tw-dim} (with $\dim \emptyset = -\infty$) yields bound~\eqref{eq:submax-tw-dim}.

(2) For $\dim \mathcal{O} = \dim B' - \dim c$ and $y_{\gen} \in \mathcal{V}_{\open}(\algk)$, openness of $B' / (B' \cap M_{y_{\gen}}) \isomto \mathcal{V}_{\open}$ gives $\dim(\mathfrak{b}' \cap \mathfrak{m}_{y_{\gen}}) = \dim \mathfrak{t}_c$, forcing $\mathfrak{b}' \cap \mathfrak{m}_{y_{\gen}} = \mathfrak{t}_c$, $\mathfrak{m}_{y_{\gen}} \cap \mathfrak{u}' = \{0\}$, $\mathcal{V}_{\open} \in \Bmaxtw{\mathcal{O}}{d\tau_1}$, and $\dim \Ztw{\mathcal{O}}{d\tau_1} = 2\dim \mathcal{O} = E(\mathcal{O})$ (\cref{lem:shifted-conormal-strata}(1)). On each $\mathcal{V} = B' \cdot y \in \Bmaxtw{\mathcal{O}}{d\tau_1}$, \cref{lem:shifted-conormal-strata}(1)--(2) lifts $\lambda \in \Ann_{(\mathfrak{t}')^*}(\mathfrak{t}_c)_{\crs}(\algk)$ to $\xi_0 \in F_{(y, B'), d\tau_1}(\algk)$; under $(\mathfrak{t}')^* \xleftarrow{\sim} \Ann_{\mathfrak{g}_c^*}(\mathfrak{u}'_- \oplus \mathfrak{u}') \Inj \mathfrak{g}_c^*$ (for opposite $\mathfrak{u}'_- := \bigoplus_{\alpha \in \Phi(B', T')} \mathfrak{g}_{c, -\alpha}$), $(\Ad(u^{-1}) - \id)(\mathfrak{b}') \subset \mathfrak{u}'$ makes $U'$ act on the $\dim U'$-dimensional affine space $\lambda + \Ann_{\mathfrak{g}_c^*}(\mathfrak{b}')$ with $\Stab_{U'}(\lambda) = U' \cap T' = \{1\}$ (\cref{lem:central-isogeny-crs}(2)) and closed $\dim U'$-dimensional orbit \cite[Prop.~2.4.14]{Spr98}, giving $\xi_0 \in \lambda + \Ann_{\mathfrak{g}_c^*}(\mathfrak{b}') = \Ad^*(U') \cdot \lambda \subset \mathfrak{g}_{c, \rssub}^*$. Thus $\Ztw{\mathcal{V}}{d\tau_1} \cap (\Ztw{\mathcal{O}}{d\tau_1})_{\crs} \subset \Ztw{\mathcal{V}}{d\tau_1}$ and $U_{\rssub, d\tau_1} \subset \Ttw{d\tau_1}{\mathcal{O}}$ are nonempty open dense; combining \cite[Chap.~0, Prop.~14.2.2(ii)]{EGA4} on $\mathcal{V} \in \Bmaxtw{\mathcal{O}}{d\tau_1}$ with $\dim \Ztw{\mathcal{V}}{d\tau_1} \le 2\dim \mathcal{O} - 1$ for $\mathcal{V} \notin \Bmaxtw{\mathcal{O}}{d\tau_1}$ \eqref{eq:Z-V-tw-dim} across the finite partition $\Ztw{\mathcal{O}}{d\tau_1} = \bigsqcup_{\mathcal{V} \in B' \backslash \mathcal{O}} \Ztw{\mathcal{V}}{d\tau_1}$ proves \eqref{eq:sing-tw-dim} (when $\dim \mathcal{O} = 0$, $\dim B' = \dim c$ forces $G_c = T_c$, $\mathfrak{g}_{c, \rssub}^* = \mathfrak{g}_c^*$, and $Z_{\sing, d\tau_1} = (\Ztw{\mathcal{O}}{d\tau_1})_{\sing} = \emptyset$).

In the smooth product $W := \Ttw{d\tau_1}{\mathcal{O}} \times \widetilde{\mathfrak{g}}_c^*$ of dimension $2\dim \mathcal{O} + \dim G_c$, the scheme $\Ztw{\mathcal{O}}{d\tau_1} = W \times_{\mathfrak{g}_c^* \times \mathfrak{g}_c^*} \mathfrak{g}_c^*$ ($\dim \Ztw{\mathcal{O}}{d\tau_1} = 2\dim \mathcal{O}$) is cut out by the $\dim G_c$ linear coordinate differences of the diagonal $\mathfrak{g}_c^* \Inj \mathfrak{g}_c^* \times \mathfrak{g}_c^*$: at every closed point $z$ of $\Ztw{\mathcal{O}}{d\tau_1}$, every minimal prime $\mathfrak{p}$ over these $\dim G_c$ elements in the regular (hence Cohen--Macaulay) local ring $\mathcal{O}_{W, z}$ has height at most $\dim G_c$ while $\dim(\mathcal{O}_{W, z}/\mathfrak{p}) \le \dim \Ztw{\mathcal{O}}{d\tau_1} = 2\dim \mathcal{O}$, forcing $\mathfrak{p}$ to have height $\dim G_c$ and making them a regular sequence with unmixed pure $2\dim \mathcal{O}$-dimensional quotient by Krull's height theorem and Macaulay's unmixedness theorem \cite[Thm.~13.5, Thm.~17.4, Thm.~17.6, \& Thm.~17.8]{Mat89}. Diagonal Koszul acyclicity \cite[Thm.~16.5]{Mat89} and flatness over the base field give $\Tor_i^{\mathcal{O}_{\mathfrak{g}_c^*}}(\mathcal{O}_{\Ttw{d\tau_1}{\mathcal{O}}}, \mathcal{O}_{\widetilde{\mathfrak{g}}_c^*}) \isomto \Tor_i^{\mathcal{O}_{\mathfrak{g}_c^* \times \mathfrak{g}_c^*}}(\mathcal{O}_W, \mathcal{O}_{\mathfrak{g}_c^*}) = 0$ for all $i \in \ZZpos$, making $\Ztw{\mathcal{O}}{d\tau_1}$ a pure $2\dim \mathcal{O}$-dimensional Gorenstein LCI scheme \cite[Thm.~21.2(ii) \& Thm.~21.3]{Mat89} ($(S_1)$). By pure dimensionality and \eqref{eq:sing-tw-dim}, every irreducible component meets smooth \'etale $(\Ztw{\mathcal{O}}{d\tau_1})_{\crs}$ densely ($(R_0)$), giving reducedness \cite[Prop.~5.8.5]{EGA4} (descending on $(\Omegamax)^F$ to the canonical $\Fq$-model $(\Ztw{\mathcal{O}}{d\tau_1})_0 := \Ttw{d\tau_1}{\mathcal{O}_0} \times_{\mathfrak{g}_{c, 0}^*} \widetilde{\mathfrak{g}}_{c, 0}^*$ by faithful flatness of $\Spec \algk \to \Spec \Fq$ and \cite[Thm.~23.4 \& Thm.~23.9]{Mat89}); since the disjoint locally closed $2\dim \mathcal{O}$-dimensional strata $\Ztw{\mathcal{V}}{d\tau_1}$ are open in their closures, $\{\algclos{\Ztw{\mathcal{V}}{d\tau_1}} : \mathcal{V} \in \Bmaxtw{\mathcal{O}}{d\tau_1}\}$ are pairwise distinct and exhaust $\Irr(\Ztw{\mathcal{O}}{d\tau_1})$.
\end{proof}

\subsection{Zero-shift affine slices, twisted little Weyl groups, and proofs of the main theorems}\label{subsec:twisted-weyl-proofs}

Fix $(c, \mathcal{O}) \in \Omegamax$. For any Borel pair $(T', B')$ of $G_c$ ($B' = T' \ltimes U'$, opposite unipotent subalgebra $\mathfrak{u}'_- = \bigoplus_{\alpha \in \Phi(B', T')} \mathfrak{g}_{c, -\alpha}$, and $(\mathfrak{t}')^* \xleftarrow{\sim} \Ann_{\mathfrak{g}_c^*}(\mathfrak{u}'_- \oplus \mathfrak{u}') \Inj \mathfrak{g}_c^*$) and $y_{\gen} \in \mathcal{V}_{\open}(\algk)$, recall $V = \Ann_{(\mathfrak{t}')^*}(\mathfrak{t}_c)$ (carrying the $\Ad^*$-action of $\Weyl{G_c}(T')$) and $\Sigma_{d\tau_1} = \{y_{\gen}\} \times F_{(y_{\gen}, B'), d\tau_1} \subset \Ttw{d\tau_1}{\mathcal{O}}$, and set $\psi_\Sigma := \res_{\mathfrak{b}'} \circ \mu_{\mathcal{O}, d\tau_1}|_{\Sigma_{d\tau_1}}$; whenever $\psi_\Sigma : \Sigma_{d\tau_1} \isomto V$ is an isomorphism, write $\res_{\Sigma_{d\tau_1}} := (\psi_\Sigma^{-1})^* \circ (-)|_{\Sigma_{d\tau_1}}$ for pullback along $\psi_\Sigma^{-1}$ (cutting out $W_{(T', B')}(\mathcal{O}, d\tau_1) \subset \Weyl{G_c}(T')$ as in \cref{subsec:main-results}). Let $q_{\mathcal{O}, d\tau_1, \crs} : (\afaktortw{\mathcal{O}}{d\tau_1})_{\crs} \to \Qbase_{c, \crs}$ be the second projection; whenever $A(\mathcal{O}, d\tau_1) \subset \algk[\Ttw{d\tau_1}{\mathcal{O}}]^{G_c}$ and $U_{\rssub, d\tau_1}$ maps into $\Qbase_{c, \crs}$ under \textup{($\Honep$)}, write $\tilde{\mu}_{\mathcal{O}, d\tau_1, \rssub} : U_{\rssub, d\tau_1} \to (\afaktortw{\mathcal{O}}{d\tau_1})_{\crs}$ for the induced canonical morphism.

\begin{proposition}[Zero-shift slice $\Sigma_{d\tau_1}$, twisted little Weyl group $W(\mathcal{O}) \subset W(\mathcal{O}, d\tau_1)$, and Stein factorization]\label{prop:stein-twisted-weyl}
Assume \textup{($\Honep$)} and \textup{(H3)} \textup{(}over $\algk$, or any algebraically closed field inverting $|\Weyl{G_c}(T)|$\textup{)} on $(c, \mathcal{O}) \in \Omegamax$.
\begin{enumerate}
\item For any $(T', B') \subset G_c$ and $y_{\gen} \in \mathcal{V}_{\open}(\algk)$, the map $\psi_\Sigma$ sends $\Sigma_{d\tau_1} \isomto V$, and every $P \in \algk[\mathfrak{g}_c^*]^{G_c}$ obeys $P(\mu_{\mathcal{O}, d\tau_1}(\psi_\Sigma^{-1}(\lambda))) = P(\lambda)$ \textup{(}$\lambda \in V$\textup{)} with zero shift.
\item The sweep $G_c \cdot \Sigma_{d\tau_1}$ contains an open dense subset of $\Ttw{d\tau_1}{\mathcal{O}}$, and under $\res_{\Sigma_{d\tau_1}} : \algk(\Ttw{d\tau_1}{\mathcal{O}})^{G_c} \Inj \algk(V)$, we have
\begin{equation}\label{eq:galois-tw-fields}
\algk(V)^{\Weyl{G_c}(T')} \subset \res_{\Sigma_{d\tau_1}}\bigl(\algk(\Ttw{d\tau_1}{\mathcal{O}})^{G_c}\bigr) = \algk(V)^{W(\mathcal{O}, d\tau_1)} \subset \algk(V)
\end{equation}
for a unique $y_{\gen}$-independent $W(\mathcal{O}, d\tau_1) = W_{(T', B')}(\mathcal{O}, d\tau_1) \subset \Weyl{G_c}(T')$ obeying $W(\mathcal{O}) \subset W(\mathcal{O}, d\tau_1) \subset \Weyl{G_c}(T')$, with $A(\mathcal{O}, d\tau_1) = \algk[\Ttw{d\tau_1}{\mathcal{O}}]^{G_c}$ \textup{(}descending canonically to $\Fq[\Ttw{d\tau_1}{\mathcal{O}_0}]^{G_{c, 0}}$ when $\algk = \algclos{\Fq}$, $T$ is $F$-stable, and $(c, \mathcal{O}) \in (\Omegamax)^F$\textup{)} and a $(T', B')$-canonical isomorphism $\res_{\Sigma_{d\tau_1}} : A(\mathcal{O}, d\tau_1) \isomto \algk[V]^{W(\mathcal{O}, d\tau_1)}$ \textup{(}descending over $\Fq$ for $(\mathsf{T}_c, \mathsf{B}_c)$\textup{)}.
\item The quotient $q_{\mathcal{O}, d\tau_1, \crs} : (\afaktortw{\mathcal{O}}{d\tau_1})_{\crs} \to \Qbase_{c, \crs}$ is finite \'etale of degree $|\Weyl{G_c}(T)/W(\mathcal{O}, d\tau_1)|$ \textup{(}for any Borel subgroup $B' \subset G_c$ containing~$T$\textup{)}, the morphism $U_{\rssub, d\tau_1} \to \Qbase_{c, \crs}$ factors canonically through $\tilde{\mu}_{\mathcal{O}, d\tau_1, \rssub}$, and
\begin{equation}\label{eq:pi-tw-irr-bij}
\Pisett{T}{c}{\mathcal{O}}{d\tau_1} \isomto \Irr\bigl(\Mfibtw{T}{\mathcal{O}}{d\tau_1}\bigr), \qquad f \longmapsto \mathcal{C}_f,
\end{equation}
is a canonical bijection \textup{(}with $F(\mathcal{C}_f) = \mathcal{C}_{F \cdot f}$ when $\algk = \algclos{\Fq}$, $T$ is $F$-stable, and $(c, \mathcal{O}) \in (\Omegamax)^F$\textup{)} satisfying $|\Irr(\Mfibtw{T}{\mathcal{O}}{d\tau_1})| = |\Pisett{T}{c}{\mathcal{O}}{d\tau_1}| = |\Weyl{G_c}(T)/W(\mathcal{O}, d\tau_1)| = |\Bmaxtw{\mathcal{O}}{d\tau_1}|$.
\end{enumerate}
\end{proposition}

\begin{proof}
(1) Openness of $B' \cdot y_{\gen} \subset \mathcal{O}$ and \cref{prop:shifted-lci}(2) give $\mathfrak{b}' + \mathfrak{m}_{y_{\gen}} = \mathfrak{g}_c$ and $\mathfrak{b}' \cap \mathfrak{m}_{y_{\gen}} = \mathfrak{t}_c$. Splitting $\mathfrak{t}' = \mathfrak{t}_c \oplus \mathfrak{t}'_\perp$ gives $\mathfrak{g}_c = \mathfrak{m}_{y_{\gen}} \oplus \mathfrak{u}' \oplus \mathfrak{t}'_\perp$, so identity~\eqref{eq:unshifted-cartan-res} yields $\psi_\Sigma : \Sigma_{d\tau_1} \isomto V$ with $\psi_\Sigma^{-1}(\lambda) = (y_{\gen}, \xi_0 + \tilde{\lambda})$, where $\xi_0|_{\mathfrak{m}_{y_{\gen}}} = d\tau_{1, y_{\gen}}$, $\xi_0|_{\mathfrak{u}' \oplus \mathfrak{t}'_\perp} = 0$, and $\tilde{\lambda} \in \Ann_{\mathfrak{g}_c^*}(\mathfrak{m}_{y_{\gen}} \oplus \mathfrak{u}')$ obeys $\tilde{\lambda}|_{\mathfrak{t}'_\perp} = \lambda|_{\mathfrak{t}'_\perp}$. As $d\tau_{1, y_{\gen}}|_{\mathfrak{t}_c} = \lambda|_{\mathfrak{t}_c} = \tilde{\lambda}|_{\mathfrak{t}_c} = 0$, both $\xi_0$ and $\tilde{\lambda} - \lambda$ lie in $\Ann_{\mathfrak{g}_c^*}(\mathfrak{b}') = \bigoplus_{\alpha \in \Phi(B', T')} \mathfrak{g}_{c, -\alpha}^*$. For $\gamma \in X_*(T')$ with $\pair{\alpha}{\gamma} \ge 1$ on $\Phi(B', T')$, the curve $t \mapsto \Ad^*(\gamma(t))(\xi_0 + \tilde{\lambda}) = \lambda + \Ad^*(\gamma(t))(\xi_0 + \tilde{\lambda} - \lambda)$ extends to $\Aff^1 \to \mathfrak{g}_c^*$ with value $\lambda$ at $t = 0$, giving $P(\xi_0 + \tilde{\lambda}) = P(\lambda)$ for all $P \in \algk[\mathfrak{g}_c^*]^{G_c}$.

(2) Openness of $p_1(\Ztw{\mathcal{V}_{\open}}{d\tau_1} \cap (\Ztw{\mathcal{O}}{d\tau_1})_{\crs}) \subset G_c \cdot \Sigma_{d\tau_1}$ in $\Ttw{d\tau_1}{\mathcal{O}}$ (\cref{prop:shifted-lci}(2) and \cite[Thm.~2.4.6]{EGA4}; hence every $h \in \algk(\Ttw{d\tau_1}{\mathcal{O}})^{G_c}$ has $G_c$-stable regularity locus meeting $\Sigma_{d\tau_1}$ densely) embeds $\res_{\Sigma_{d\tau_1}} : \algk(\Ttw{d\tau_1}{\mathcal{O}})^{G_c} \Inj \algk(V)$ independently of $y_{\gen}$ (since $(\Ad(b^{-1}) - \id)(\mathfrak{t}') \subset \mathfrak{u}'$ for $b \in B'(\algk)$). By~(1), \cref{lem:central-isogeny-crs}(2), \cref{lem:shifted-conormal-strata}(2), and Reynolds projection on $\algk[(\mathfrak{t}')^*] \Surj \algk[V]$ ($p \nmid |\Weyl{G_c}(T')|$), the group $\Weyl{G_c}(T')$ acts faithfully on $V$ and $\res_{\Sigma_{d\tau_1}}(\mu_{\mathcal{O}, d\tau_1}^*(\algk[\mathfrak{g}_c^*]^{G_c})) = \algk[V]^{\Weyl{G_c}(T')}$, fixing $W(\mathcal{O}, d\tau_1)$ via \eqref{eq:galois-tw-fields}. Normality of $\Ttw{d\tau_1}{\mathcal{O}}$ gives $A(\mathcal{O}, d\tau_1) \subset \algk[\Ttw{d\tau_1}{\mathcal{O}}]^{G_c}$, while integrality of $\algk[V]$ over $\algk[V]^{\Weyl{G_c}(T')}$ and normality of $\algk[V]$ give $\res_{\Sigma_{d\tau_1}}(A(\mathcal{O}, d\tau_1)) = \algk[V] \cap \algk(V)^{W(\mathcal{O}, d\tau_1)} = \algk[V]^{W(\mathcal{O}, d\tau_1)} \supset \res_{\Sigma_{d\tau_1}}(\algk[\Ttw{d\tau_1}{\mathcal{O}}]^{G_c})$, proving $A(\mathcal{O}, d\tau_1) = \algk[\Ttw{d\tau_1}{\mathcal{O}}]^{G_c} \isomto \algk[V]^{W(\mathcal{O}, d\tau_1)}$. When $\algk = \algclos{\Fq}$, $T$ is $F$-stable, and $(c, \mathcal{O}) \in (\Omegamax)^F$, flat base change on a finite affine cover gives $\algk \otimes_{\Fq} \Fq[\Ttw{d\tau_1}{\mathcal{O}_0}] \isomto \algk[\Ttw{d\tau_1}{\mathcal{O}}]$ and descends $A(\mathcal{O}, d\tau_1)$ canonically to $\Fq[\Ttw{d\tau_1}{\mathcal{O}_0}]^{G_{c, 0}}$ (\cite[Cor.~1.17]{M} and \cite[Prop.~11.1.4]{Spr98}), whereas for $(T', B') = (\mathsf{T}_c, \mathsf{B}_c)$ ($y_{\gen} \in \mathcal{V}_{\open}^F$ by \cite[Thm.~4.4.17]{Spr98}), $\res_{\Sigma_{d\tau_1}}$ is defined over $\Fq$ independently of $y_{\gen} \in \mathcal{V}_{\open}^F$.

To prove $W(\mathcal{O}) \subset W(\mathcal{O}, d\tau_1)$ (both equal to $\{1\}$ when $V = \{0\}$), assume $V \neq \{0\}$ and degenerate $a \cdot d\tau_1$ to $a = 0$: lift any homogeneous $0 \neq P \in \algk[V]^{W(\mathcal{O}, d\tau_1)}$ ($\deg P = d \ge 1$) to $f \in \algk[\Ttw{d\tau_1}{\mathcal{O}}]^{G_c}$. On the smooth irreducible variety $\mathcal{T}_{\Aff^1}^*\mathcal{O} := \{(a, y, \xi) \in \Aff^1 \times \mathcal{O} \times \mathfrak{g}_c^* : \xi|_{\mathfrak{m}_y} = a \cdot d\tau_{1, y}\}$ with irreducible divisor $\{a = 0\} \isomto T^*\mathcal{O}$, setting $F_0(a, y, \xi) := f(y, a^{-1}\xi)$ on $\{a \neq 0\}$ and $m := -v_{\{a = 0\}}(F_0) \in \ZZ$ gives $v_{\{a = 0\}}(a^m F_0) = 0$ and $v_D(a^m F_0) = v_D(F_0) \ge 0$ at every height-$1$ prime $D \neq \{a = 0\}$ on each affine open chart of $\mathcal{T}_{\Aff^1}^*\mathcal{O}$, so $\widetilde{F} := a^m F_0 \in \algk[\mathcal{T}_{\Aff^1}^*\mathcal{O}]^{G_c}$ \cite[Thm.~11.5(ii)]{Mat89} with $0 \neq \widetilde{F}|_{a = 0} \in \algk[T^*\mathcal{O}]^{G_c}$. For all $a \in \algk^\times$ and $\lambda \in V$, homogeneity of $P$ gives
\[
\widetilde{F}(a, y_{\gen}, a\xi_0 + \tilde{\lambda}) = a^m f(y_{\gen}, \xi_0 + a^{-1}\tilde{\lambda}) = a^{m - d} P(\lambda);
\]
regularity of $\widetilde{F}$ on $\Aff^1 \times V$ and $P \neq 0$ force $m \ge d$, and specializing to $a = 0$ (where $\res_{\Sigma_0}(\widetilde{F}|_{a = 0}) \neq 0$ by injectivity of $\res_{\Sigma_0}$) forces $m = d$ and $P = \res_{\Sigma_0}(\widetilde{F}|_{a = 0}) \in \algk[V]^{W(\mathcal{O})}$. Thus $\algk[V]^{W(\mathcal{O}, d\tau_1)} \subset \algk[V]^{W(\mathcal{O})}$; clearing denominators of $u/v \in \algk(V)^W$ by $\prod_{w \in W} w(v) \in \algk[V]^W$ gives $\algk(V)^{W(\mathcal{O}, d\tau_1)} \subset \algk(V)^{W(\mathcal{O})}$ and hence $W(\mathcal{O}) \subset W(\mathcal{O}, d\tau_1)$ by Galois theory of $\algk(V)/\algk(V)^{\Weyl{G_c}(T')}$.

(3) Since $\mathfrak{t}_c \subset \mathfrak{z}(\mathfrak{g}_c) \cap \mathfrak{m}_y$ and $d\tau_{1, y}|_{\mathfrak{t}_c} = 0$ (\cref{lem:jordan-kummer}(1)), the torsor $\Ttw{d\tau_1}{\mathcal{O}}$ maps into $\gitquot{\Ann_{\mathfrak{t}^*}(\mathfrak{t}_c)}{\Weyl{G_c}(T)}$ (\cref{lem:central-isogeny-crs}(1)--(2)) and $U_{\rssub, d\tau_1}$ factors through $\tilde{\mu}_{\mathcal{O}, d\tau_1, \rssub} : U_{\rssub, d\tau_1} \to (\afaktortw{\mathcal{O}}{d\tau_1})_{\crs}$ over $\Qbase_{c, \crs}$. By~(2) ($T' = T$), the cover $\Ann_{\mathfrak{t}^*}(\mathfrak{t}_c)_{\crs} \to \Qbase_{c, \crs}$ factors through $W(\mathcal{O}, d\tau_1)$-Galois $\Ann_{\mathfrak{t}^*}(\mathfrak{t}_c)_{\crs} \to (\afaktortw{\mathcal{O}}{d\tau_1})_{\crs}$, making $q_{\mathcal{O}, d\tau_1, \crs}$ finite \'etale of degree $|\Weyl{G_c}(T)/W(\mathcal{O}, d\tau_1)|$ \cite[Cor.~17.7.3(ii) \& Prop.~17.7.7]{EGA4} and giving $\Mfibtw{T}{\mathcal{O}}{d\tau_1} = \bigsqcup_{f \in \Pisett{T}{c}{\mathcal{O}}{d\tau_1}} \mathcal{C}_f$. For any $\alpha \in F_{\cotTag} := \algk(\Ttw{d\tau_1}{\mathcal{O}})$ algebraic over $E_0 := F_{\cotTag}^{G_c}$, let $\alpha_1 = \alpha, \dots, \alpha_r \in F_{\cotTag}$ be the distinct roots in $F_{\cotTag}$ of its minimal polynomial over $E_0$, all regular on a nonempty open $U \subset \Ttw{d\tau_1}{\mathcal{O}}$; taking the closure $\algclos{Z_i^0} \subset G_c \times U$ of $Z_i^0 := \{(g, x) \in G_c \times U : g \cdot x \in U, \, \alpha(g \cdot x) = \alpha_i(x)\}$ gives Zariski-closed sets $S_i := \{g \in G_c(\algk) : g^*(\alpha) = \alpha_i\} = \bigcap_{x \in U(\algk)} \{g \in G_c(\algk) : (g, x) \in \algclos{Z_i^0}(\algk)\}$ (by density of $U \cap g^{-1} U \subset U$) partitioning connected $G_c(\algk) = \bigsqcup_{i=1}^r S_i$ with $1 \in S_1$, forcing $S_1 = G_c(\algk)$ and $\alpha \in E_0$. Hence $E_0$ is algebraically closed in $F_{\cotTag}$ and linearly disjoint over $E_0$ (via $f^*$) from finite separable Galois $\algk(V)/f^*(E_0)$, making $F_{\cotTag} \otimes_{E_0, f^*} \algk(V)$ a field (a single generic point over irreducible $U_{\rssub, d\tau_1}$) and each finite \'etale cover $\mathcal{C}_f \to U_{\rssub, d\tau_1}$ irreducible, proving \eqref{eq:pi-tw-irr-bij}. When $\algk = \algclos{\Fq}$, $T$ is $F$-stable, and $(c, \mathcal{O}) \in (\Omegamax)^F$, $\Fq$-rationality of $\tilde{\mu}_{\mathcal{O}, d\tau_1, \rssub}$ from~(2) ($\tilde{\mu}_{\mathcal{O}, d\tau_1, \rssub} \circ F_{U_{\rssub, d\tau_1}} = F_{(\afaktortw{\mathcal{O}}{d\tau_1})_{\crs}} \circ \tilde{\mu}_{\mathcal{O}, d\tau_1, \rssub}$) and $(F \cdot f) \circ F_{\Ann_{\mathfrak{t}^*}(\mathfrak{t}_c)_{\crs}} = F_{(\afaktortw{\mathcal{O}}{d\tau_1})_{\crs}} \circ f$ (\cref{lem:shifted-conormal-strata}(2)) map $\mathcal{C}_f(\algk)$ onto $\mathcal{C}_{F \cdot f}(\algk)$, giving $F(\mathcal{C}_f) = \mathcal{C}_{F \cdot f}$. Finally, for $B' \supset T$, the $\Weyl{G_c}(T)$-map $G_c \times^T \mathfrak{t}_{\crs}^* \to \mathfrak{g}_{c, \rssub}^* \times_{\gitquot{\mathfrak{g}_c^*}{G_c}} \mathfrak{t}_{\crs}^*$, $[x, \lambda] \mapsto (\Ad^*(x)\lambda, \lambda)$, between finite \'etale $\Weyl{G_c}(T)$-torsors over $\mathfrak{g}_{c, \rssub}^*$ (\cref{lem:central-isogeny-crs}(2)) is an isomorphism; with \cref{lem:central-isogeny-crs}(3) and \cref{prop:shifted-lci}(2), it gives $(T, B')$-canonical $(\Ztw{\mathcal{O}}{d\tau_1})_{\crs} \isomto \Mfibtw{T}{\mathcal{O}}{d\tau_1}$ and $|\Bmaxtw{\mathcal{O}}{d\tau_1}| = |\Irr(\Ztw{\mathcal{O}}{d\tau_1})| = |\Irr((\Ztw{\mathcal{O}}{d\tau_1})_{\crs})| = |\Pisett{T}{c}{\mathcal{O}}{d\tau_1}|$.
\end{proof}

\begin{remark}[Zero-shift slice $\Sigma_{d\tau_1}$ on $(\SL_2, U_0)$]\label{rem:slice-sl2}
For $(\SL_2, U_0, \tau_1(u(x)) = x)$ at $p > 2$ ($c = \{I_2\}$, $B_0 = T_{\spl} \ltimes U_0$ as in \cref{subsec:main-results}, and $\slLie_2 := \Lie(\SL_2) \isomto \slLie_2^*$ via $M \mapsto (X \mapsto \Tr(M X))$), the fiber $F_{1 \cdot U_0} := \{M'_\xi \in \slLie_2 : \Tr(M'_\xi X) = d\tau_1(X) \text{ on } \Lie(U_0)\} = \bigl\{\begin{psmallmatrix} a_0/2 & c_0 \\ 1 & -a_0/2 \end{psmallmatrix} : a_0, c_0 \in \algk\bigr\}$ over $1 \cdot U_0$ has inhomogeneous $U_0$-invariant $-4\det M'_\xi = a_0^2 + 4 c_0$ (Kostant's slice \cite{Kos78}). Over $y_{\gen} = \dot{w}_0 U_0$ ($\dot{w}_0 = \begin{psmallmatrix} 0 & -1 \\ 1 & 0 \end{psmallmatrix}$ and $d\tau_{1, y_{\gen}}(E_{21}) = -1$), the slice $\Sigma_{d\tau_1} = \{y_{\gen}\} \times \bigl\{M_\xi = \begin{psmallmatrix} a/2 & -1 \\ 0 & -a/2 \end{psmallmatrix} : a \in \algk\bigr\}$ has $M_\xi$ conjugating via $\dot{w}_0^{-1}$ to $\begin{psmallmatrix} -a/2 & 0 \\ 1 & a/2 \end{psmallmatrix} \in F_{1 \cdot U_0}$ ($c_0 = 0$), giving $-4\det M_\xi|_{\Sigma_{d\tau_1}} = a^2$ with zero shift, $W(\SL_2/U_0, d\tau_1) = \Weyl{\SL_2}(T_{\spl}) \isomto S_2$ (canonical via coordinate permutations), and $W(\SL_2/U_0) = \{1\}$.
\end{remark}

For $(c, \mathcal{O}) \in (\Omegamax)^F$ and $(\mathsf{T}_c, \mathsf{B}_c) \subset G_{c, 0}$ over $\Fq$ under \textup{($\Honep$)} and \textup{(H3)}, define $\Mfibtw{\mathsf{T}_c}{\mathcal{O}}{d\tau_1} := U_{\rssub, d\tau_1} \times_{\gitquot{\mathfrak{g}_c^*}{G_c}} (\mathfrak{t}_{\mathsf{T}_c}^*)_{\crs}$ and $\mathcal{C}_{f_0} := U_{\rssub, d\tau_1} \times_{(\afaktortw{\mathcal{O}}{d\tau_1})_{\crs}, f_0} \Ann_{\mathfrak{t}_{\mathsf{T}_c}^*}(\mathfrak{t}_c)_{\crs}$ ($f_0 \in \Pisett{\mathsf{T}_c}{c}{\mathcal{O}}{d\tau_1}$), and form the $(\mathsf{T}_c, \mathsf{B}_c)$-canonical Chevalley $\Fq$-isomorphism (\cref{lem:central-isogeny-crs}(3), for $x \in G_c(\algk)$ and $\lambda \in (\mathfrak{t}_{\mathsf{T}_c}^*)_{\crs}(\algk)$, with $w(\lambda) := \Ad^*(\dot{w})\lambda$ for $w \in \bWeyl{G_c}$)
\begin{equation}\label{eq:chev-tw-isom}
\begin{aligned}
\Phi_{\Chev} : \widetilde{\mathfrak{g}}_{c, \rssub}^* \xleftarrow{\sim} G_c \times^{\mathsf{T}_c} (\mathfrak{t}_{\mathsf{T}_c}^*)_{\crs}
&\isomto \mathfrak{g}_{c, \rssub}^* \times_{\gitquot{\mathfrak{g}_c^*}{G_c}} (\mathfrak{t}_{\mathsf{T}_c}^*)_{\crs}, \\
[x, \lambda] &\longmapsto \bigl(\Ad^*(x)\lambda, \, \lambda\bigr).
\end{aligned}
\end{equation}
Let $\bWeyl{G_c}$ act on $(\Ztw{\mathcal{O}}{d\tau_1})_{\crs} = U_{\rssub, d\tau_1} \times_{\mathfrak{g}_{c, \rssub}^*} \widetilde{\mathfrak{g}}_{c, \rssub}^*$ via $L_w := \id_{U_{\rssub, d\tau_1}} \times L_w$, write $[\mathcal{C}_{f_0}] \in \Hc^{4\dim \mathcal{O}}(\mathcal{C}_{f_0}, \Qlb)(2\dim \mathcal{O})$ for the fundamental class of $\mathcal{C}_{f_0} \subset \Mfibtw{\mathsf{T}_c}{\mathcal{O}}{d\tau_1}$ \cite[Exp.~XVIII, Thm.~2.9, Rem.~2.10.1, \& Thm.~3.2.5]{SGA4}, and endow $\Qlb[\Pisett{\mathsf{T}_c}{c}{\mathcal{O}}{d\tau_1}]$ with $w \cdot e_{f_0} := e_{f_0 \circ \Ad^*(\dot{w})^{-1}}$ and $F \cdot e_{f_0} := e_{F \cdot f_0}$. Once $\mathcal{V}_{\open}^F \neq \emptyset$, for $y_{\gen} \in \mathcal{V}_{\open}^F$ put $\Sigma_{d\tau_1, \crs} := \Sigma_{d\tau_1} \cap U_{\rssub, d\tau_1}$ and set $f_{\base, d\tau_1} := \tilde{\mu}_{\mathcal{O}, d\tau_1, \rssub}|_{\Sigma_{d\tau_1, \crs}} \circ (\psi_\Sigma|_{\Sigma_{d\tau_1, \crs}})^{-1}$ once $\psi_\Sigma|_{\Sigma_{d\tau_1, \crs}} : \Sigma_{d\tau_1, \crs} \isomto \Ann_{\mathfrak{t}_{\mathsf{T}_c}^*}(\mathfrak{t}_c)_{\crs}$.

\begin{proposition}[Excision at $\nu = 1$, base section $f_{\base, d\tau_1}$, and induced module $\Vcottw{c}{\mathcal{O}}{d\tau_1}$]\label{prop:extended-twisted-module}
Assume \textup{($\Honep$)} and \textup{(H3)} on $(c, \mathcal{O}) \in (\Omegamax)^F$, with $(\mathsf{T}_c, \mathsf{B}_c) \subset G_{c, 0}$ over $\Fq$.
\begin{enumerate}
\item The set $\mathcal{V}_{\open}^F$ is nonempty, the map $\psi_\Sigma|_{\Sigma_{d\tau_1, \crs}} : \Sigma_{d\tau_1, \crs} \isomto \Ann_{\mathfrak{t}_{\mathsf{T}_c}^*}(\mathfrak{t}_c)_{\crs}$ is an $\Fq$-isomorphism, and $f_{\base, d\tau_1} \in \Pisett{\mathsf{T}_c}{c}{\mathcal{O}}{d\tau_1}^F$ is well-defined and independent of $y_{\gen} \in \mathcal{V}_{\open}^F$, with $F$-stable $\bWeyl{G_c, \mathcal{O}, d\tau_1} = \Stab_{\bWeyl{G_c}}(f_{\base, d\tau_1}) = W_{(\mathsf{T}_c, \mathsf{B}_c)}(\mathcal{O}, d\tau_1)$.
\item Over $\Fq$, the isomorphism $\Phi_{\Chev}$ of \eqref{eq:chev-tw-isom} pulls back to $(\Ztw{\mathcal{O}}{d\tau_1})_{\crs} \isomto \Mfibtw{\mathsf{T}_c}{\mathcal{O}}{d\tau_1}$ intertwining $L_w$ \textup{(}$w \in \bWeyl{G_c}$\textup{)} with $(z, \lambda) \mapsto (z, w(\lambda))$, and excising $(\Ztw{\mathcal{O}}{d\tau_1})_{\sing}$ yields $\Hc^{4\dim \mathcal{O}}(\Ztw{\mathcal{O}}{d\tau_1}, \Qlb)(2\dim \mathcal{O}) \isomto \bigoplus_{f_0 \in \Pisett{\mathsf{T}_c}{c}{\mathcal{O}}{d\tau_1}} \Qlb \cdot [\mathcal{C}_{f_0}]$ and $(\mathsf{T}_c, \mathsf{B}_c)$-canonical isomorphisms
\begin{equation}\label{eq:V-cot-tw-ind}
\begin{aligned}
\Vcottw{c}{\mathcal{O}}{d\tau_1} &\isomto \varepsilon_{\bWeyl{G_c}}^{\trivF} \otimes_{\Qlb} \Qlb\bigl[\Pisett{\mathsf{T}_c}{c}{\mathcal{O}}{d\tau_1}\bigr] \\
&\isomto \varepsilon_{\bWeyl{G_c}}^{\trivF} \otimes_{\Qlb} \Ind_{\langle F \rangle \ltimes \bWeyl{G_c, \mathcal{O}, d\tau_1}}^{\langle F \rangle \ltimes \bWeyl{G_c}} \trivrep.
\end{aligned}
\end{equation}
\item For $F$-stable $T = g_c \mathsf{T}_c g_c^{-1} \subset G_c$ \textup{(}$w_T = g_c^{-1} F(g_c) \mathsf{T}_c \in \bWeyl{G_c}$\textup{)}, we have $\Tr(w_T F, \Vcottw{c}{\mathcal{O}}{d\tau_1}) = (-1)^{\fqrank{T} + \fqrank{G_c}} |\Pisett{T}{c}{\mathcal{O}}{d\tau_1}^F| = (-1)^{\fqrank{T} + \fqrank{G_c}} |\Irr(\Mfibtw{T}{\mathcal{O}}{d\tau_1})^F|$, independently of $g_c$ and $(\mathsf{T}_c, \mathsf{B}_c)$.
\end{enumerate}
\end{proposition}

\begin{proof}
(1) Uniqueness makes $\mathcal{V}_{\open}$ stable under~$F$, and Lang's theorem \cite[Thm.~4.4.17]{Spr98} on the connected group $\mathsf{B}_c$ gives $y_{\gen} \in \mathcal{V}_{\open}^F$. For $\psi_\Sigma^{-1}(\lambda) = (y_{\gen}, \xi_0 + \tilde{\lambda})$ (\cref{prop:stein-twisted-weyl}(1)), if $\lambda \in \Ann_{\mathfrak{t}_{\mathsf{T}_c}^*}(\mathfrak{t}_c)_{\crs}$, then $\xi_0 + \tilde{\lambda} \in \Ad^*(\mathsf{U}_c) \cdot \lambda \subset \mathfrak{g}_{c, \rssub}^*$ (\cref{prop:shifted-lci}(2)); conversely, if $\xi_0 + \tilde{\lambda} \in \mathfrak{g}_{c, \rssub}^*$, then $(\mathsf{B}_c, \xi_0 + \tilde{\lambda}) \in \widetilde{\mathfrak{g}}_{c, \rssub}^*$ forces $\lambda \in (\mathfrak{t}_{\mathsf{T}_c}^*)_{\crs}$ (\cref{lem:central-isogeny-crs}(3)). Thus $\psi_\Sigma$ restricts over $\Fq$ to $\Sigma_{d\tau_1, \crs} \isomto \Ann_{\mathfrak{t}_{\mathsf{T}_c}^*}(\mathfrak{t}_c)_{\crs}$, and \cref{prop:stein-twisted-weyl}(2) gives $f_{\base, d\tau_1} \in \Pisett{\mathsf{T}_c}{c}{\mathcal{O}}{d\tau_1}^F$ with $F \cdot (f_{\base, d\tau_1} \circ \Ad^*(\dot{w})) = f_{\base, d\tau_1} \circ \Ad^*(F(\dot{w}))$ ($w \in \bWeyl{G_c}$) and $F(\bWeyl{G_c, \mathcal{O}, d\tau_1}) = \bWeyl{G_c, \mathcal{O}, d\tau_1}$.

(2) By \cref{lem:central-isogeny-crs}(2)--(3) and \cref{prop:stein-twisted-weyl}(3), the isomorphism $\Phi_{\Chev}$ obeys $\Phi_{\Chev}(L_w([x, \lambda])) = (\Ad^*(x)\lambda, w(\lambda))$ and pulls back to $(\Ztw{\mathcal{O}}{d\tau_1})_{\crs} \isomto \Mfibtw{\mathsf{T}_c}{\mathcal{O}}{d\tau_1}$. By \eqref{eq:sing-tw-dim} in \cref{prop:shifted-lci}(2) and \cite[Exp.~XVII, (5.1.16.2)--(5.1.16.3) \& 5.2.8.1, \& Exp.~XVIII, Thm.~2.9, Rem.~2.10.1, \& Thm.~3.2.5]{SGA4} on $\Mfibtw{\mathsf{T}_c}{\mathcal{O}}{d\tau_1} = \bigsqcup_{f_0} \mathcal{C}_{f_0}$ (\cref{prop:stein-twisted-weyl}(3)), we obtain $(\mathsf{T}_c, \mathsf{B}_c)$-canonically $\Hc^{4\dim \mathcal{O}}(\Ztw{\mathcal{O}}{d\tau_1}, \Qlb)(2\dim \mathcal{O}) \isomto \bigoplus_{f_0} \Qlb \cdot [\mathcal{C}_{f_0}]$ with $L_{w^{-1}}^*([\mathcal{C}_{f_0}]) = [\mathcal{C}_{w \cdot f_0}]$ and $(F_{\mathsf{T}_c}^*)^{-1}([\mathcal{C}_{f_0}]) = [\mathcal{C}_{F \cdot f_0}]$, giving \eqref{eq:V-cot-tw-ind} via $1 \otimes [\mathcal{C}_{x \cdot f_{\base, d\tau_1}}] \mapsto 1 \otimes e_{x \bWeyl{G_c, \mathcal{O}, d\tau_1}}$ ($x \in \bWeyl{G_c}$).

(3) For $f_0 \in \Pisett{\mathsf{T}_c}{c}{\mathcal{O}}{d\tau_1}$, we have $w_T F(1 \otimes [\mathcal{C}_{f_0}]) = \varepsilon_{\bWeyl{G_c}}(w_T) \otimes [\mathcal{C}_{w_T \cdot (F \cdot f_0)}]$, so \cref{lem:weyl-sign}, the bijection $f_0 \mapsto f_0 \circ \Ad^*(g_c^{-1}) \in \Pisett{T}{c}{\mathcal{O}}{d\tau_1}$ (with $\Ad^*(g_c^{-1}) \circ F_{\mathfrak{t}^*} \circ \Ad^*(g_c) = w_T \circ F_{\mathfrak{t}_{\mathsf{T}_c}^*}$), and bijection~\eqref{eq:pi-tw-irr-bij} in \cref{prop:stein-twisted-weyl}(3) give~(3).
\end{proof}

Over $\mathcal{S} = \Spec \Oint[1/N]$ (\cref{thm:almost-all-p-twisted}), unwinding $\algclos{\basefield}$-matching of $W(\mathcal{O}, d\tau_1)$ from \cref{subsec:main-results}, the subgroup $W_{(T, B')}(\mathcal{O}, d\tau_1) \subset \Weyl{G_c}(T)$ matches its $\algclos{\basefield}$-counterpart across $(c, \mathcal{O}) \in \Omegamax$ precisely when there exist a finite extension $\basefield''/\basefield$, a multiple $N'' \in \ZZpos$ of~$N$ ($\mathcal{S}'' := \mathcal{S}_{\basefield'', N''}$), a split Borel pair $\mathcal{T} \subset \mathscr{B} \subset \mathcal{G}_{\mathcal{S}''}$, and smooth $\mathcal{S}''$-models $(\mathcal{C}, \widetilde{\mathcal{O}})$ ($\mathcal{G}_{\mathcal{C}} := C_{\mathcal{G}_{\mathcal{S}''}}(\mathcal{C})^\circ$) exhausting $\Omega_{\mathcal{T}_{\bar{s}}}^{\max}$ (for $\bar{s} : \Spec \algk \to \mathcal{S}''$) and $\Omega_{\mathcal{T}_{\algclos{\basefield}}}^{\max}$ on geometric fibers. Under $\alpha : G \isomto \mathcal{G}_{\bar{s}}$ and $\mathcal{G}_{\bar{s}}(\algk)$-conjugation sending $(T, B', c, \mathcal{O})$ to $(\mathcal{T}_{\bar{s}}, (\mathscr{B} \cap \mathcal{G}_{\mathcal{C}})_{\bar{s}}, \mathcal{C}_{\bar{s}}, \widetilde{\mathcal{O}}_{\bar{s}})$, we require that the canonical Weyl identification $\Weyl{\mathcal{G}_{\mathcal{C}, \bar{s}}}(\mathcal{T}_{\bar{s}}) \xleftarrow{\sim} \Weyl{\mathcal{G}_{\mathcal{C}}}(\mathcal{T}) \isomto \Weyl{\mathcal{G}_{\mathcal{C}, \algclos{\basefield}}}(\mathcal{T}_{\algclos{\basefield}})$ carries $W(\widetilde{\mathcal{O}}_{\bar{s}}, a_0 d\tilde{\tau}_{1, \bar{s}})$ onto $W(\widetilde{\mathcal{O}}_{\algclos{\basefield}}, d\tilde{\tau}_{1, \algclos{\basefield}})$ (and carries $W(\widetilde{\mathcal{O}}_{\bar{s}}, 0)$ onto $W(\widetilde{\mathcal{O}}_{\algclos{\basefield}}, 0)$ for $W_{(T, B')}(\mathcal{O})$).

\begin{theorem}[Integral spreading out for large characteristic]\label{thm:spreading-out-tw}
In the integral setup $(\basefield, \Oint, N, \mathcal{S}, \mathcal{G}, \mathcal{H}, \tilde{\tau}_1)$ of \cref{thm:almost-all-p-twisted}, there exists $C_{7, (\mathcal{G}, \mathcal{H}, \tilde{\tau}_1)} \ge 1$ such that for all primes $p > C_{7, (\mathcal{G}, \mathcal{H}, \tilde{\tau}_1)}$, all $\Fq$ of characteristic~$p$, and all $\Fq$-triples $(G_0, H_0, \tau_1)$ with $(G, H, \tau_{1, \algk}) \cong (\mathcal{G}, \mathcal{H}, \tilde{\tau}_1) \times_{\mathcal{S}} \Spec \algk$ over some $\Spec \algk \to \mathcal{S}$:
\begin{enumerate}
\item The group $G_0$ is connected reductive and the pair $(G_0, H_0)$ is smooth, connected, and spherical over $\Fq$, and \textup{($\Honep$)}, \textup{($\Htwoptau$)} \textup{(}via $\phi_c = \ExpG_G|_{\Nilp_{\mathfrak{g}_{c, 0}}}$\textup{)}, and \textup{(H3)} hold across all $F$-stable maximal tori $T \subset G$. Moreover, for all maximal tori $T \subset G$, smooth closed cosets $c \subset T$, Borel subgroups $B'$ and $B_c = T \ltimes U_c$ of $G_c$, Borel subgroups $B_T = T \ltimes U_T \subset G$, elements $g \in G(\algk)$, orbits $\mathcal{O}' \in \pi_0(\Xvar^c)$, and points $y \in \mathcal{O}'(\algk)$, we have $p \nmid |\Weyl{G_c}(T)|$, the intersection $B' \cap M_y$ is smooth, the schemes $(U_c \cap M_y)_{\red}$ and $(R_g \cap U_T)_{\red}$ are connected, the restriction $\tau_{1, y}|_{(U_c \cap M_y)_{\red}^\circ}$ is $\wp_p$-reduced, and $d\tau_{1, y}|_{\mathfrak{m}_y \cap \mathfrak{u}_c} = 0 \iff \tau_{1, y}|_{(U_c \cap M_y)_{\red}^\circ} = 0$.
\item For every maximal torus $T \subset G$, Borel subgroup $B' \supset T$ of $G_c$, and $(c, \mathcal{O}) \in \Omegamax$, both $W_{(T, B')}(\mathcal{O}, d\tau_1)$ and $W_{(T, B')}(\mathcal{O}) = W_{(T, B')}(\mathcal{O}, 0)$ match their $\algclos{\basefield}$-counterparts \textup{(}with $W(\widetilde{\mathcal{O}}_{\algclos{\basefield}}, 0)$ equal to Knop's little Weyl group \cite{Kn90,Kn94}\textup{)}.
\end{enumerate}
\end{theorem}

Hereafter, for each integral spherical triple $(\mathcal{G}, \mathcal{H}, \tilde{\tau}_1)$ over $\mathcal{S}$, fix $C_{7, (\mathcal{G}, \mathcal{H}, \tilde{\tau}_1)} \ge 1$ to be the least integer satisfying \cref{thm:spreading-out-tw}.

\begin{proof}[Proof of \cref{thm:spreading-out-tw}]
\emph{Step 1a: Base spreading out, \textup{($\Honep$)}, and \textup{($\Htwoptau$)}\textup{(ii)}.} Fix $\mathcal{S}'$, $\mathcal{T} \subset \mathscr{B}$, $\rho : \mathcal{G}_{\mathcal{S}'} \Inj \GL_{m, \mathcal{S}'}$, and $C_{1, (\mathcal{G})}$ (\cref{lem:quasilog-linearization}(3)), and enlarge $\basefield'$ and $N_2 \in \ZZpos$ ($N_{\ExpG, \mathcal{G}} \mid N_2$) so that $\mathcal{G}_{\basefield'}/\mathcal{H}_{\basefield'}$ and its open $\mathscr{B}_{\basefield'}$-orbit spread out to smooth separated $\Xvar_{\mathcal{S}_2} := \mathcal{G}_{\mathcal{S}_2}/\mathcal{H}_{\mathcal{S}_2}$ ($\mathcal{S}_2 := \Spec \mathcal{O}_{\basefield'}[1/N_2]$) with connected fibers and fiberwise open $\mathscr{B}_{\mathcal{S}_2}$-orbit (\cite[Thm.~5.28, Prop.~7.15, \& Thm.~7.18]{M} and \cite[\S\S 8.8, 8.10 \& \S 17.7]{EGA4}), while closed affine $\mathcal{H}_{\mathcal{S}_2} \Inj \GL_{m, \mathcal{S}_2}$ lifts $\tilde{\tau}_1^*(t)$ to $\det(X)^{-r_0} P_{\tilde{\tau}_1}(X_{ij}) \in \mathcal{O}(\GL_{m, \mathcal{S}_2})$ ($r_0 \in \NN$ and $\deg P_{\tilde{\tau}_1} \le d_{\tilde{\tau}_1} \in \NN$). For $p > \max(C_{1, (\mathcal{G})}, N_2)$, Lying Over gives $\bar{s} : \Spec \algk \to \mathcal{S}_2$ with $\bar{s}$-dependent $(G, H, \tau_{1, \algk}) \cong (\mathcal{G}_{\bar{s}}, \mathcal{H}_{\bar{s}}, \tilde{\tau}_{1, \bar{s}})$, making $G_0$ finite-type, connected, and reductive and $(G_0, H_0)$ smooth, connected, and spherical over $\Fq$ (\cite[Prop.~2.7.1]{EGA4} and \cite[Prop.~1.26, Prop.~1.34, 6.46, \& A.80]{M}), while \cref{lem:quasilog-linearization}(3) supplies \textup{($\Honep$)}, $\phi_c = \ExpG_G|_{\Nilp_{\mathfrak{g}_{c, 0}}}$, and \textup{($\Htwoptau$)}(ii). Conjugacy of Borel pairs in $\mathcal{G}_{\bar{s}}(\algk)$ \cite[Thm.~17.9, Thm.~17.10, Prop.~17.13, \& Cor.~17.84]{M} (with \cref{prop:centralizer-sphericity}(2)) then transfers geometric stabilizer properties from $(\mathcal{T}_{\bar{s}}, \mathscr{B}_{\bar{s}})$ to all $T \subset G$, $B_T \subset G$, and $B', B_c \subset G_c$.

\emph{Step 1b: Root strata, component groups, \textup{(H3)}, and \textup{($\Htwoptau$)}\textup{(i)}.} Partition $\mathcal{T}_{\mathcal{S}_2}$ into $\mathcal{T}_\Psi := \mathcal{D}_\Psi \setminus \bigcup_{\beta \notin \Psi} \ker(\beta)$ for closed diagonalizable $\mathcal{D}_\Psi := \bigcap_{\alpha \in \Psi} \ker(\alpha) \subset \mathcal{T}_{\mathcal{S}_2}$ ($\Psi \subset \Phi(\mathcal{G}, \mathcal{T})$). Strata $\mathcal{T}_\Psi$ empty over $\basefield'$ vanish for $p > C_{2, (\mathcal{G}, \mathcal{H})}$ \cite[Thm.~1.8.4]{EGA4}, while on the remaining strata $\mathcal{G}_\Psi := C_{\mathcal{G}_{\mathcal{S}_2}}(\mathcal{D}_\Psi)^\circ$ ($\mathscr{B}_\Psi := \mathscr{B}_{\mathcal{S}_2} \cap \mathcal{G}_\Psi$) specializes at $t \in \mathcal{T}_\Psi(\algk)$ to $G_t := C_{\mathcal{G}_{\bar{s}}}(t)^\circ$ (\cite[Exp.~VIB, Thm.~3.10, Exp.~XI, Cor.~5.3, Exp.~XIX, \S\S 1.3, 2.2, \& Exp.~XXII, \S\S 5.3--5.4]{SGA3} and \cite[Prop.~1.34 \& Thm.~13.9]{M}). Each smooth closed coset $c \subset \mathcal{T}_{\bar{s}}$ contains a generic $t \in c(\algk)$ with $G_c = G_t$, placing $(t, x)$ in $\mathcal{P}_\Psi := \{(t, x) \in \mathcal{T}_\Psi \times_{\mathcal{S}_2} \mathcal{G}_{\mathcal{S}_2} : x^{-1} t x \in \mathcal{H}_{\mathcal{S}_2}\}$ for $y = xH \in \Xvar^c(\algk)$ ($M_x := G_t \cap x \mathcal{H}_{\bar{s}} x^{-1}$). Constructibility \cite[Cor.~9.7.9]{EGA4} bounds $|\pi_0(M_x)|$ and $|\pi_0(B_T \cap g H g^{-1})|$ by $C_{3, (\mathcal{G}, \mathcal{H})}$, so $p > C_{3, (\mathcal{G}, \mathcal{H})}$ forces $(\Unip_{G_t} \cap M_x)(\algk) \subset M_x^\circ(\algk)$ and $\pi_0((R_g \cap U_T)_{\red})(\algk) = \{1\}$ (\cref{prop:centralizer-sphericity}(3)). On $\mathcal{P}_\Psi \times_{\mathcal{S}_2} (\mathcal{G}_\Psi \times^{\mathscr{B}_\Psi} \Lie(R_u(\mathscr{B}_\Psi)))$ with coordinates $((t, x), [g, X])$, the closed subschemes $\{\Ad(x^{-1}g)X \in \Lie(\mathcal{H}_{\mathcal{S}_2})\}$ and $\{\rho(x)^{-1}\exp_{< m}(d\rho(\Ad(g)X))\rho(x) \in \rho(\mathcal{H}_{\mathcal{S}_2})\}$ have the same geometric points over $\algclos{\basefield}$ \cite[Prop.~14.32]{M} and thus for $p > C_{4, (\mathcal{G}, \mathcal{H})}$ \cite[Thm.~1.8.4]{EGA4} (so the ambient isomorphism $\phi_c : \Nilp_{\mathfrak{g}_c} \isomto \Unip_{G_c}$ restricts on reduced closed subschemes to \textup{($\Htwoptau$)}(i) and $\phi_c : \mathfrak{u}_c \cap \mathfrak{m}_y \isomto (U_c \cap M_y)_{\red}$ \cite[Cor.~1.18]{M}); meanwhile, constructibility of fiber dimension and relative cotangent corank ensures that $\{\dim \Lie(\tilde{B} \cap M_x) > \dim(\tilde{B} \cap M_x)\} \subset \mathcal{P}_\Psi \times_{\mathcal{S}_2} \Bflag_{\mathcal{G}_\Psi}$ (empty over $\algclos{\basefield}$ by Cartier's theorem) misses $p > C_{5, (\mathcal{G}, \mathcal{H})}$ (\cite[Thm.~1.8.4, Prop.~9.5.5, \& Thm.~13.1.3]{EGA4} and \cite[Prop.~1.28, Prop.~1.37, \& Thm.~3.23]{M}), giving \textup{(H3)}.

\emph{Step 1c: Linearization \textup{($\Htwoptau$)}\textup{(iii)} and $\wp_p$-reducedness.} For $y = x H \in \mathcal{O}'(\algk)$ and $X \in (\Nilp_{\mathfrak{g}_c} \cap \mathfrak{m}_y)_{\red}(\algk)$ ($Y := \Ad(x^{-1})X$), the relations $(d\rho_{\bar{s}}(X))^m = 0$ and $\rho_{\bar{s}} \circ \ExpG_{\mathcal{G}_{\bar{s}}} = \exp_{< m} \circ d\rho_{\bar{s}}$ give a homomorphism $\gamma_X(t) = \phi_c(t X) : \Ga \to M_y$ ($d\gamma_X|_0(1) = X$), and $\det(\exp_{< m}(t \, d\rho_{\bar{s}}(Y))) = 1$ bounds $\deg_t(\tau_{1, y}(\phi_c(t X))) = \deg_t(a_0 P_{\tilde{\tau}_1, \bar{s}}(\exp_{< m}(t \, d\rho_{\bar{s}}(Y)))) \le d_{\tilde{\tau}_1}(m - 1)$. For $p > d_{\tilde{\tau}_1}(m - 1)$, \cref{lem:quasilog-linearization}(2) gives $\tau_{1, y}(\phi_c(X)) = d\tau_{1, y}(X)$ (\textup{($\Htwoptau$)}(iii) and $d\tau_{1, y}|_{\mathfrak{m}_y \cap \mathfrak{u}_c} = 0 \iff \tau_{1, y}|_{(U_c \cap M_y)_{\red}^\circ} = 0$); if $c_0 \tau_{1, y}|_{(U_c \cap M_y)_{\red}} = g^p - g$ ($c_0 \in \algk^\times$ and $g \in \Hom_{\algk\text{-}\gp}((U_c \cap M_y)_{\red}, \Ga)$), then on each $X \in (\mathfrak{u}_c \cap \mathfrak{m}_y)(\algk)$ the $p$-polynomial $g \circ \gamma_X$ (\cref{lem:quasilog-linearization}(2)) vanishes (since otherwise $\deg_t((g \circ \gamma_X)^p - (g \circ \gamma_X)) \ge p > 1 \ge \deg_t(c_0 d\tau_{1, y}(X) t)$), forcing $g = 0$ and $\wp_p$-reducedness.

(2) Over $\mathcal{S}_3 := \Spec \mathcal{O}_{\basefield'_3}[1/N_3]$ ($\basefield'_3/\basefield'$ finite and $N_2 \mid N_3 \in \ZZpos$, depending only on $(\mathcal{G}, \mathcal{H})$), spread out the finitely many $\mathscr{B}$-orbits $\mathscr{B}_{\mathcal{S}_3} \cdot g_w \mathcal{H}_{\mathcal{S}_3} \subset \Xvar_{\mathcal{S}_3}$ ($g_w \in \mathcal{G}(\mathcal{S}_3)$) with flat stabilizers $\mathscr{B}_{\mathcal{S}_3} \cap g_w \mathcal{H}_{\mathcal{S}_3} g_w^{-1}$ and projections $\mathcal{D}_{\mathcal{T}, w} \subset \mathcal{T}_{\mathcal{S}_3}$ (\cite[Cor.~2.6]{K} and \cite[Thm.~6.9.1 \& \S 8.8]{EGA4}). For each $c_0 \in \Irr(D_{\mathcal{T}_{\algclos{\basefield}}, g_w})$ with $D_{c_0} := \algclos{\langle c_0 \rangle}$ and $m_{c_0} := |\pi_0(D_{c_0})| \mid N_3$, choose $s_0 \in c_0(\algclos{\basefield})$ with $s_0^{m_{c_0}} = 1$ (lying in $\mathcal{T}(\mathcal{S}_3)$ after enlarging $\basefield'_3$) and form the smooth diagonalizable scheme $\mathcal{D}_{\mathcal{C}} := \bigcap_{\lambda \in X^*(\mathcal{T}), \, \lambda|_{c_0} = 1} \ker(\lambda) = \bigsqcup_{j=0}^{m_{c_0}-1} s_0^j \mathcal{T}_{\mathcal{C}}$ with split $\mathcal{T}_{\mathcal{C}} := \mathcal{D}_{\mathcal{C}}^\circ$ and coset $\mathcal{C} := s_0 \cdot \mathcal{T}_{\mathcal{C}} \subset \mathcal{D}_{\mathcal{C}}$, so $C_{\mathcal{G}_{\mathcal{S}_3}}(\mathcal{C}) = C_{\mathcal{G}_{\mathcal{S}_3}}(\mathcal{D}_{\mathcal{C}})$ is smooth \cite[Exp.~XI, Cor.~5.3]{SGA3}. Spread out all $\mathcal{G}_{\mathcal{C}, \mathcal{S}_3}$-orbits $\widetilde{\mathcal{O}}' \subset \Xvar_{\mathcal{S}_3}^{\mathcal{D}_{\mathcal{C}}} = \Xvar_{\mathcal{S}_3}^{\mathcal{C}}$ of the connected-fiber reductive group $\mathcal{G}_{\mathcal{C}, \mathcal{S}_3} := C_{\mathcal{G}_{\mathcal{S}_3}}(\mathcal{D}_{\mathcal{C}})^\circ$ ($\mathscr{B}_{\mathcal{C}} := \mathscr{B}_{\mathcal{S}_3} \cap \mathcal{G}_{\mathcal{C}, \mathcal{S}_3} = \mathcal{T}_{\mathcal{S}_3} \ltimes \mathcal{U}_{\mathcal{C}}$ of constant fiber dimension) and, on each maximal-rank orbit $\widetilde{\mathcal{O}}$, all $\mathscr{B}_{\mathcal{C}}$-strata $\widetilde{\mathcal{V}} \subset \widetilde{\mathcal{O}}$ with sections $x_{\widetilde{\mathcal{V}}} \in \mathcal{G}(\mathcal{S}_3)$ mapping to $y_{\widetilde{\mathcal{V}}} := x_{\widetilde{\mathcal{V}}}\mathcal{H}_{\mathcal{S}_3} \in \widetilde{\mathcal{V}}(\mathcal{S}_3)$ ($\mathcal{M}_{y_{\widetilde{\mathcal{V}}}} := \mathcal{G}_{\mathcal{C}, \mathcal{S}_3} \cap x_{\widetilde{\mathcal{V}}}\mathcal{H}_{\mathcal{S}_3} x_{\widetilde{\mathcal{V}}}^{-1}$). By class-group finiteness, generic flatness, and constructibility of fiber dimension and irreducibility \cite[Thm.~1.8.4, Thm.~6.9.1, Cor.~9.5.4, Prop.~9.5.5, Thm.~9.7.7, \& Cor.~9.7.9]{EGA4}, enlarging $N_3 \in \ZZpos$ makes $\mathcal{O}(\mathcal{S}_3)$ a principal ideal domain, makes $\widetilde{\mathcal{V}} \to \mathcal{S}_3$ and $\mathcal{J}_{\widetilde{\mathcal{V}}} := \mathcal{U}_{\mathcal{C}} \cap \mathcal{M}_{y_{\widetilde{\mathcal{V}}}} \to \mathcal{S}_3$ (identity section $e_{\widetilde{\mathcal{V}}}$) flat with globally free $e_{\widetilde{\mathcal{V}}}^*\Omega^1_{\mathcal{J}_{\widetilde{\mathcal{V}}}/\mathcal{S}_3}$ (so $\Lie(\mathcal{J}_{\widetilde{\mathcal{V}}})$ is globally free and commutes canonically with base change), and ensures fiberwise constancy of $\dim \widetilde{\mathcal{O}}'$ across all $\widetilde{\mathcal{O}}' \subset \Xvar_{\mathcal{S}_3}^{\mathcal{C}}$ (preventing sub-maximal orbits from entering $\Omega_{\mathcal{T}_{\bar{s}}}^{\max}$) so that $(\mathcal{C}, \widetilde{\mathcal{O}})$ and $\widetilde{\mathcal{V}}$ exhaust all double cosets, pairs in $\Omega_{\mathcal{T}_{\bar{s}}}^{\max}$, and $\mathscr{B}_{\mathcal{C}, \bar{s}}$-orbits on every geometric fiber over $\mathcal{S}_3$, giving $|\Bmax{\widetilde{\mathcal{O}}_{\bar{s}}}| = |\Bmax{\widetilde{\mathcal{O}}_{\algclos{\basefield}}}|$ (\cref{lem:shifted-conormal-strata}(1)) for $p > \max(C_{1, (\mathcal{G})}, N_3, \max_{2 \le i \le 5} C_{i, (\mathcal{G}, \mathcal{H})})$.

For each $\tilde{\eta} \in \{\tilde{\tau}_1, 0\}$ ($\eta := \tilde{\eta}_{\bar{s}}$, $\tilde{\eta}_{y_{\widetilde{\mathcal{V}}}} := \tilde{\eta} \circ \Int(x_{\widetilde{\mathcal{V}}}^{-1})|_{\mathcal{M}_{y_{\widetilde{\mathcal{V}}}}}$, and $W_{0, \tilde{\eta}} := W(\widetilde{\mathcal{O}}_{\algclos{\basefield}}, d\tilde{\eta}_{\algclos{\basefield}})$) and globally free $V_{\mathcal{S}_3} := \Ann_{\Lie(\mathcal{T}_{\mathcal{S}_3})^*}(\Lie(\mathcal{T}_{\mathcal{C}}))$ ($V_E := V_{\mathcal{S}_3} \times_{\mathcal{S}_3} \Spec E$; if $\rk_{\mathcal{O}(\mathcal{S}_3)} V_{\mathcal{S}_3} = 0$, both $W(\widetilde{\mathcal{O}}_{\bar{s}}, a_0 d\eta)$ and $W_{0, \tilde{\eta}}$ equal $\{1\}$), lift generators $\{P_{i, \tilde{\eta}}\} \subset \mathcal{O}(\mathcal{S}_3)[V_{\mathcal{S}_3}]^{W_{0, \tilde{\eta}}}$ of $\basefield'_3[V_{\basefield'_3}]^{W_{0, \tilde{\eta}}}$ via \cref{prop:stein-twisted-weyl}(2) to $\{f_{i, \tilde{\eta}}\} \subset \algclos{\basefield}[\Ttw{d\tilde{\eta}_{\algclos{\basefield}}}{\widetilde{\mathcal{O}}_{\algclos{\basefield}}}]^{\mathcal{G}_{\mathcal{C}, \algclos{\basefield}}}$. Choose a finite extension $\basefield''_{\tilde{\eta}}/\basefield'_3$ and a multiple $C_{6, (\mathcal{G}, \mathcal{H}, \tilde{\eta})} \in \ZZpos$ of $N_3$ across all $(\mathcal{C}, \widetilde{\mathcal{O}})$ spreading out $\{f_{i, \tilde{\eta}}\}$ and $\Sigma_{d\tilde{\eta}}$ (preserving $f_{i, \tilde{\eta}}|_{\Sigma_{d\tilde{\eta}}} = P_{i, \tilde{\eta}} \circ \psi_\Sigma$ by flatness) over $\Spec \mathcal{O}_{\basefield''_{\tilde{\eta}}}[1/C_{6, (\mathcal{G}, \mathcal{H}, \tilde{\eta})}]$. Enlarging $C_{6, (\mathcal{G}, \mathcal{H}, \tilde{\eta})}$ further, clear $\mathcal{O}(\mathcal{S}_3)$-denominators into $\mathcal{O}_{\basefield'_3} \setminus \{0\}$ and invert $|\Norm_{\basefield'_3/\QQ}(\cdot)| \in \ZZpos$ on nonzero coordinates of $d\tilde{\eta}_{y_{\widetilde{\mathcal{V}}}}|_{\Lie(\mathcal{J}_{\widetilde{\mathcal{V}}})}$ (in an $\mathcal{O}(\mathcal{S}_3)$-basis of $\Lie(\mathcal{J}_{\widetilde{\mathcal{V}}})$) and on a nonzero coefficient $c_{w, \tilde{\eta}}$ of $P_{i_w, \tilde{\eta}} \circ w - P_{i_w, \tilde{\eta}}$ for each $w \in \Weyl{\mathcal{G}_{\mathcal{C}, \mathcal{S}_3}}(\mathcal{T}_{\mathcal{S}_3}) \setminus W_{0, \tilde{\eta}}$. Put $\basefield'' := \basefield''_{\tilde{\tau}_1}\basefield''_0$, $N'' := C_{6, (\mathcal{G}, \mathcal{H}, \tilde{\tau}_1)} C_{6, (\mathcal{G}, \mathcal{H}, 0)} \in \ZZpos$, and
\[
\begin{aligned}
C'_{7, (\mathcal{G}, \mathcal{H}, \tilde{\tau}_1)} := \max\Bigl(&C_{1, (\mathcal{G})}, \, N_2, \, d_{\tilde{\tau}_1}(m - 1), \\
&\max_{2 \le i \le 5} C_{i, (\mathcal{G}, \mathcal{H})}, \, C_{6, (\mathcal{G}, \mathcal{H}, \tilde{\tau}_1)}, \, C_{6, (\mathcal{G}, \mathcal{H}, 0)}\Bigr).
\end{aligned}
\] For $p > C'_{7, (\mathcal{G}, \mathcal{H}, \tilde{\tau}_1)}$ (so $p \nmid N''$), we have $|\Bmaxtw{\widetilde{\mathcal{O}}_{\bar{s}}}{d\eta}| = |\Bmaxtw{\widetilde{\mathcal{O}}_{\algclos{\basefield}}}{d\tilde{\eta}_{\algclos{\basefield}}}|$, and restricting $f_{i, \tilde{\eta}, \bar{s}}$ to $\Sigma_{d\eta}$ over $\mathcal{S}_{\basefield'', N''}$ gives $W(\widetilde{\mathcal{O}}_{\bar{s}}, a_0 d\eta) = W(\widetilde{\mathcal{O}}_{\bar{s}}, d\eta) \subset W_{0, \tilde{\eta}}$ ($a_0 \in \algk^\times$ via $(y, \xi) \mapsto (y, a_0\xi)$) and hence equality by \cref{prop:stein-twisted-weyl}(3); this matching extends to all $(T, B')$ via \cref{prop:centralizer-sphericity}(2) (extending $B' = B \cap G_c$ to a Borel subgroup $B \subset G$) and $\mathcal{G}_{\bar{s}}(\algk)$-conjugacy \cite[Thm.~17.9, Thm.~17.10, Prop.~17.13, \& Cor.~17.84]{M}. Since $V_{\algclos{\basefield}}$ equals Knop's $\mathfrak{a}_{\widetilde{\mathcal{O}}_{\algclos{\basefield}}}^*$, the group $W(\widetilde{\mathcal{O}}_{\algclos{\basefield}}, 0)$ coincides with Knop's little Weyl group (\cite[\S 6--\S 7]{Kn90} and \cite[\S 3, \S 5, \& Cor.~7.5]{Kn94}), proving~\textup{(1)}--\textup{(2)} (with $C_{7, (\mathcal{G}, \mathcal{H}, \tilde{\tau}_1)} \le C'_{7, (\mathcal{G}, \mathcal{H}, \tilde{\tau}_1)}$).
\end{proof}

\begin{proof}[Proof of \cref{thm:shifted-conormal-lci}]
(1) Under \textup{($\Honep$)} and \textup{(H3)} on $(c, \mathcal{O}) \in \Omegamax$, \cref{prop:shifted-lci}(2) yields the pure $2\dim \mathcal{O}$-dimensional, reduced, Gorenstein LCI structure and $\Irr(\Ztw{\mathcal{O}}{d\tau_1}) = \{\algclos{\Ztw{\mathcal{V}}{d\tau_1}} : \mathcal{V} \in \Bmaxtw{\mathcal{O}}{d\tau_1}\}$ with $\mathcal{V}_{\open} \in \Bmaxtw{\mathcal{O}}{d\tau_1}$.

(2) Under \textup{($\Honep$)} and \textup{($\Htwoptau$)} on $(c, \mathcal{O}) \in (\Omegamax)^F$, \cref{thm:shifted-fourier-bridge}(1) gives $\dim \Ztw{\mathcal{O}}{d\tau_1} = 2\dim \mathcal{O}$ and \eqref{eq:vgp-to-vcot-tw} (with $\Tr(w_T F, \Vcottw{c}{\mathcal{O}}{d\tau_1}) = \Tr(w_T F, \Vgptw{c}{\mathcal{O}}{\psi}) \in \ZZ$, proving \eqref{eq:cot-twisted-trace} via \eqref{eq:group-twisted-trace} in \cref{thm:group-side-twisted}(1) when \textup{($\Honep$)} and \textup{($\Htwoptau$)} hold across $(\Omegamax)^F$); under \textup{($\Honep$)} and \textup{(H3)} alone, \cref{prop:extended-twisted-module}(1)--(2) gives $f_{\base, d\tau_1} \in \Pisett{\mathsf{T}_c}{c}{\mathcal{O}}{d\tau_1}^F$, $F$-stable $\bWeyl{G_c, \mathcal{O}, d\tau_1} = W_{(\mathsf{T}_c, \mathsf{B}_c)}(\mathcal{O}, d\tau_1)$, and \eqref{eq:V-cot-tw-ind}.
\end{proof}

\begin{proof}[Proof of \cref{thm:twisted-little-weyl}]
(1) On $\Omegamax$, \cref{prop:stein-twisted-weyl}(2)--(3) gives $W(\mathcal{O}) \subset W(\mathcal{O}, d\tau_1) \subset \Weyl{G_c}(T)$, \eqref{eq:pi-tw-irr-bij}, and \eqref{eq:pi-tw-card} for \eqref{eq:pi-tw-def}; under \textup{($\Htwoptau$)}, \cref{prop:extended-twisted-module}(3) and trace formula~\eqref{eq:cot-twisted-trace} in \cref{thm:shifted-conormal-lci}(2) yield formula~\eqref{eq:pi-tw-mult}, matching identity~\eqref{eq:omega-tw-mult} (\cref{def:omega-twisted}(3)).

(2) By \cref{lem:shifted-conormal-strata}(1), smoothness of the group scheme $B_c \cap M_y$ for all $y \in \mathcal{O}(\algk)$ gives $\Bmax{\mathcal{O}} = \Bmaxgp{\mathcal{O}}$. Under the hypotheses (automatic for $p > C_{7, (\mathcal{G}, \mathcal{H}, \tilde{\tau}_1)}$ by \cref{thm:spreading-out-tw}(1)), we have $\Bmaxgptw{\mathcal{O}}{\tau_1, \psi} = \Bmaxgptw{\mathcal{O}}{\tau_1} = \Bmaxtw{\mathcal{O}}{d\tau_1}$, so dimension formula~\eqref{eq:vgp-tw-dim} in \cref{thm:group-side-twisted}(2) and \cref{prop:stein-twisted-weyl}(3) give $\dim_{\Qlb} \Vgptw{c}{\mathcal{O}}{\psi} = |\Bmaxtw{\mathcal{O}}{d\tau_1}| = |\Weyl{G_c}(T) / W(\mathcal{O}, d\tau_1)|$; hence $\star_{\tau_1, \psi}$ holds if and only if $W(\mathcal{O}, d\tau_1) = \Weyl{G_c}(T)$ across $\Omegamax$ (collapsing $\Omegatildetw{d\tau_1} \isomto \Omegamax$ canonically via $(c, \mathcal{O}, \mathcal{C}) \mapsto (c, \mathcal{O})$).
\end{proof}

\begin{proof}[Proof of \cref{thm:almost-all-p-twisted}]
For $p > C_{7, (\mathcal{G}, \mathcal{H}, \tilde{\tau}_1)}$, \cref{thm:spreading-out-tw} gives connected reductivity of $G_0$, smoothness, connectedness, and sphericity of $(G_0, H_0)$, \textup{($\Honep$)}, \textup{($\Htwoptau$)}, \textup{(H3)}, connected $(R_g \cap U_T)_{\red}$ and $(U_c \cap M_y)_{\red}$, and $\algclos{\basefield}$-matching of $W(\mathcal{O}) \subset W(\mathcal{O}, d\tau_1)$ across all $T \subset G$ and Borel subgroups $B' \supset T$ of $G_c$; \cref{prop:stein-twisted-weyl}(2)--(3) and \cref{thm:shifted-conormal-lci,thm:twisted-little-weyl} then yield \eqref{eq:omega-tw-mult}, \eqref{eq:cot-twisted-trace}, \eqref{eq:pi-tw-card}, \eqref{eq:pi-tw-mult}, and $\Omegatildetw{d\tau_1} \isomto \Omegamax$ when $W(\mathcal{O}, d\tau_1) = \Weyl{G_c}(T)$, proving \cref{thm:almost-all-p-twisted} (with $C_{(\mathcal{G}, \mathcal{H}, \tilde{\tau}_1)} = C_{7, (\mathcal{G}, \mathcal{H}, \tilde{\tau}_1)}$).
\end{proof}

\begin{proof}[Proof of \cref{thm:psi-scaling-dichotomy}]
(1) For $p = 2$, we have $\Ft^\times = \{1\}$ and there is nothing to prove; assume $p > 2$. Green-function integrality \cite[Prop.~3.3 \& Thm.~4.2]{DL} puts $\DLchar{T}{\chi}{G}(h)$ and $\theta^1(\tau_2(h))^{-1}$ in $L_{p'} := \QQ(\mun{|T^F|}(\Qlb), \mun{|\Ator^F|}(\Qlb))$ ($\gcd(p, |T^F| \, |\Ator^F|) = 1$ \cite[Rem.~12.5]{M}), while $\psi(\Fq) \subset \mun{p}(\Qlb)$. Total ramification of $\QQ(\mun{p}(\Qlb))/\QQ$ at~$p$ against $L_{p'}/\QQ$, which is unramified at~$p$, gives linear disjointness over $\QQ$: each $b \in \Fp^\times \isomto (\ZZ/p\ZZ)^\times$ (canonical group isomorphism) lifts to $\sigma_b \in \Aut(\Qlb / L_{p'})$ sending $\zeta \mapsto \zeta^b$ on $\mun{p}(\Qlb)$, so $\sigma_b(\psi_a(z)) = \psi(a z)^b = \psi(a b z) = \psi_{a b}(z)$ ($z \in \Fq$) fixes the inner product $\ip{\DLchar{T}{\chi}{G}}{\phi_a}{H^F} \in \ZZ$ \cite[0.3, 1.20, \& Cor.~4.3]{DL}, giving $\ip{\DLchar{T}{\chi}{G}}{\phi_{a b}}{H^F} = \ip{\DLchar{T}{\chi}{G}}{\phi_a}{H^F}$.

(2) Under \textup{($\Honep$)} and \textup{($\Htwoptau$)} on $(\Omegamax)^F$, \cref{thm:shifted-fourier-bridge}(2) gives $(\psi, \phi_c, \mathsf{T}_c, \mathsf{B}_c)$-canonical (and \textup{($\Htwoptau$)}(ii)-dependent) isomorphisms $\Vgptw{c}{\mathcal{O}}{\psi_a} \isomto \Vcottw{c}{\mathcal{O}}{a \cdot d\tau_1} \isomto \Vcottw{c}{\mathcal{O}}{d\tau_1} \xleftarrow{\sim} \Vgptw{c}{\mathcal{O}}{\psi}$, so formula~\eqref{eq:group-twisted-trace} in \cref{thm:group-side-twisted}(1) gives $\ip{\DLchar{T}{\chi}{G}}{\phi_a}{H^F} = \ip{\DLchar{T}{\chi}{G}}{\phi}{H^F}$ ($a \in \Fq^\times$).

(3) In the setting of~(3) ($\tau_1 = \tau_{1, \textup{AS}}$ and $\tau_2 = 1$), we have $d\tau_1(Y E_{12}) = -Y$, violating \textup{($\Htwoptau$)}(iii) at $1 \cdot U_0$ since any $\phi_{\{I_2\}}(Y E_{12}) = u(f(Y))$ ($f \in \Fq[Y]$) has $\deg_Y(f(Y)^p - f(Y)) \neq 1$, whereas \textup{(H3)} holds for $p \ge 2$ and \textup{($\Honep$)} and \textup{($\Htwop$)} hold for $p > 2$. On $U_0^F$, Bruhat decomposition of $\DLchar{T_{\spl}}{\chi}{\SL_2} = \Ind_{B_0^F}^{\SL_2^F}(\chi \circ \redquot{B_0})$ \cite[1.10 \& Prop.~8.2]{DL} and $\DLchar{T_{\spl}}{1}{\SL_2} + \DLchar{T_{\ns}}{1}{\SL_2} = 2 \cdot \trivrep_{\SL_2^F}$ \cite[Thm.~4.2 \& Cor.~7.14]{DL} give $\DLchar{T_{\spl}}{\chi}{\SL_2}(u(x)) = 1 + q \indf_{\{0\}}(x)$ and $\DLchar{T_{\ns}}{\chi'}{\SL_2}(u(x)) = 1 - q \indf_{\{0\}}(x)$, so $(\ip{\DLchar{T_{\spl}}{\chi}{\SL_2}}{\eta}{U_0^F}, \, \ip{\DLchar{T_{\ns}}{\chi'}{\SL_2}}{\eta}{U_0^F})$ equals $(2, 0)$ when $\eta = 1$ and $(1, -1)$ when $\eta \neq 1$. Since $\Tr_{\Fq/\Fp}(a(x^p - x)) = \Tr_{\Fq/\Fp}((a^{p^{-1}} - a)x)$, we have $\psi_a \circ \tau_1 = 1$ (giving $(2, 0)$) for $a \in \Fp^\times$, whereas $a^{p^{-1}} - a \in \Fq^\times$ and separability of $\Fq/\Fp$ give $\psi_a \circ \tau_1 \neq 1$ and $(1, -1)$ on $\Fq^\times \setminus \Fp^\times$.
\end{proof}

\end{document}